\documentclass[pdflatex,sn-basic,Numbered]{sn-jnl}

\usepackage{graphicx}
\usepackage{multirow}
\usepackage{amsmath,amssymb,amsfonts}
\usepackage{amsthm}
\usepackage[title]{appendix}
\usepackage{xcolor}
\usepackage{textcomp}
\usepackage{booktabs}
\usepackage{algorithm}
\usepackage{algorithmic}

\usepackage{mathtools}
\usepackage{bm}
\usepackage{placeins}

\usepackage{tabularx}
\usepackage{booktabs}

\newcommand{\kgnet}{KGNet}
\newcommand{\kgnetv}{KGNet-V}
\newcommand{\vect}[1]{\boldsymbol{#1}}
\newcommand{\R}{\mathbb{R}}

\newcommand{\dd}{\mathrm{d}}
\DeclareMathOperator{\Real}{Re}
\DeclareMathOperator{\Imag}{Im}

\theoremstyle{thmstyleone}
\newtheorem{theorem}{Theorem}
\newtheorem{lemma}[theorem]{Lemma}
\newtheorem{proposition}[theorem]{Proposition}
\theoremstyle{thmstyletwo}
\newtheorem{remark}{Remark}

\newcounter{subfig}[figure]
\renewcommand{\thesubfig}{\alph{subfig}}
\newenvironment{subfigure}[2][c]{
  \begin{minipage}[#1]{#2}
  \renewcommand{\caption}[1]{\refstepcounter{subfig}\par\vspace{2pt}{\centering\small(\thesubfig)~##1\par}}
}{\end{minipage}}

\makeatletter
\AtBeginDocument{\renewenvironment{appendices}{\begin{oldappendices}}{\end{oldappendices}}}
\makeatother

\makeatletter
\AtBeginDocument{
\expandafter\let\csname tablestarorg\expandafter\endcsname\csname table*\endcsname
\expandafter\let\csname endtablestarorg\expandafter\endcsname\csname endtable*\endcsname
\renewenvironment{table*}[1][]
{\begin{tablestarorg}[#1]\begin{center}\begin{threeparttable}\tablebodyfont
\renewcommand\footnotetext[2][]{{\removelastskip\vskip3pt\let\tablebodyfont\tablefootnotefont
\hskip0pt\if!##1!\else{\smash{$^{##1}$}}\fi##2\par}}}
{\end{threeparttable}\end{center}\end{tablestarorg}}
\expandafter\let\csname swtablestarorg\expandafter\endcsname\csname sidewaystable*\endcsname
\expandafter\let\csname endswtablestarorg\expandafter\endcsname\csname endsidewaystable*\endcsname
\renewenvironment{sidewaystable*}[1][]
{\begin{swtablestarorg}[#1]\begin{center}\begin{threeparttable}\tablebodyfont
\renewcommand\footnotetext[2][]{{\removelastskip\vskip3pt\let\tablebodyfont\tablefootnotefont
\hskip0pt\if!##1!\else{\smash{$^{##1}$}}\fi##2\par}}}
{\end{threeparttable}\end{center}\end{swtablestarorg}}
}
\makeatother

\makeatletter
\AtBeginDocument{\hypersetup{hypertexnames=false}\def\toclevel@subparagraph{1}}
\makeatother

\begin{document}

\title[KGNet: a kaleidoscopic Green's network]{KGNet: a kaleidoscopic Green's network for elliptic problems on fixed domains}

\author[1]{\fnm{Zexuan} \sur{Xu}%
  \enspace{\small\href{https://orcid.org/0009-0002-3592-6623}{0009-0002-3592-6623}}}

\author*[1]{\fnm{Rami M.} \sur{Younis}%
  \enspace{\small\href{https://orcid.org/0000-0003-1050-2568}{0000-0003-1050-2568}}}%
  \email{younis@tamu.edu}

\affil[1]{\orgname{Texas A\&M University}, \orgaddress{\city{College Station}, \state{Texas}, \country{USA}}}

\abstract{Multi-query problems in engineering often require the solution of an elliptic equation on a fixed domain for many load distributions or source locations. We present the kaleidoscopic Green’s network (\kgnet), which extends the method of images to construct a Green’s function for these repeated solves. The domain is enclosed in a box and the box is divided into cells. As a source moves within a cell, its images outside the domain move with it, while their weights remain fixed. The weights are fitted once for each cell by linear least squares on the boundary, without solution data. For constant coefficients, the resulting Green’s function satisfies the differential equation exactly in the interior and gives the response to a point load directly. For a distributed load, reflections and translations of the load allow the volume integral to be evaluated by a single fast Fourier transform convolution on a padded grid. We bound the approximation error and test the method in two and three dimensions. On the constant-coefficient benchmarks, the selected \kgnet{} models took less time to build than the learned alternatives and often reduced the error by an order of magnitude or more. For sources well inside the domain, the main loss of accuracy comes from using the same weights throughout a cell. Near a boundary that cuts across the lattice, the placement of the images can be the limiting factor. For smoothly varying diffusivities, we reuse the fitted kernel across coefficient fields by solving an integral equation iteratively.}


\maketitle

\section*{Article Highlights}
\begin{itemize}
\item \kgnet fits quickly without solution data and satisfies the interior PDE exactly for any source position.
\item Point loads are evaluated directly and distributed loads by a single FFT convolution, without retraining.
\item One fitted Green’s function served all 30 spatially-varying diffusivity fields tested.
\end{itemize}

\section{Introduction}
\label{sec:introduction}

Our focus is the multi-query solution of linear elliptic boundary value problems over a fixed domain, where instances can vary in the coefficients, forcing functions, and boundary condition data. Such problems arise in ensemble workflows, optimal design, data assimilation, and uncertainty quantification. The relevant application domains are diverse and include steady heat conduction, single-phase incompressible pressure diffusion in porous media, and anti-plane shear and deflection of a membrane. In reservoir engineering, for instance, the placement of wells is assessed by solving the pressure equation over one reservoir geometry for many candidate well positions and rates. Machine learning methods can pay off the cost of building an approximator offline by subsequent inexpensive online evaluations. The premise is that the approximator remains accurate over enough online queries to justify the offline cost. Broadly, reported methods that apply learning in the present context fall into two groups. In the first, methods learn the solution operator itself as a parameterized mapping over query particulars such as the spatial domain, coefficients, or the forcing function. Methods in the second group learn the domain-specific Green's function itself, and then compute particular solutions online by numerical integration.

In the first group, neural operators such as DeepONet~\cite{lu2021deeponet}, the Fourier neural operator (FNO)~\cite{li2021fourier} and its geometry-aware variant Geo-FNO~\cite{li2023geofno} produce approximate solution operators that are parameterized by the load, and possibly the coefficients or domain geometry. They compute the solution in a single inference at a fixed (typically small) cost. Their accuracy, however, degrades for scenarios that are far from the training distribution. This is because the training set is finite, exact solutions can lie outside the span of the truncated representation, and nonconvex training is not guaranteed to find the best fit. The training set is typically built from hundreds to thousands of solver runs, and the errors of these labels are passed into the approximator. Physics-informed neural operators (PINO)~\cite{li2024pino} add the residual of the differential equation to the loss, which imposes the equation through a penalty.

For the class of problems at hand, the domain-specific Green's function serves as the solution kernel. Once it is known, particular queries can be solved by kernel integration~\cite{duffy2015green, stakgold2011green}. A Green's function can be evaluated at any pair of points without a grid, carries the singularity of a point load analytically, and keeps the solution linear in the load by construction. There are classical approaches to building one without solution data. The method of images, for instance, gives it in closed form for a few domain shapes~\cite{evans2010pde, duffy2015green}. On a general domain, the corrector for a given source can be approximated using fundamental solutions placed outside the domain, either alone~\cite{fairweather1998mfs}, or together with images of the source~\cite{chen2010image}. The method of this paper, the kaleidoscopic Green's network (\kgnet), belongs to the second group and builds on these classical constructions.

Learned Green's functions replace the classical constructions with a single model that is evaluated at every source position. Broadly, there are three kinds of such methods that differ in the loss that is minimized. In the first kind, the model is fitted to pairs of loads and solutions that are computed by another solver~\cite{boulle2022data, praveen2023principled, gu2025gon, yoo2025neural}, as for the neural operators. Methods of the second kind do not use solution data and mostly train a network approximation with a loss that penalizes the violation of the differential equation at sampled pairs of field points and source points~\cite{teng2022learning, peng2025dggf, jia2024surrogate, sun2026singularity, negi2024learning}. Subsequently, the differential equation is only satisfied approximately, and the training itself is typically nonconvex and expensive. Moreover, the pairs are sampled from a set of twice the spatial dimension. Methods of the third kind satisfy the differential equation exactly within the interior by construction, and fit the boundary condition. Their field points lie on the boundary, which lowers the dimension of the sampled set by one. BI-GreenNet~\cite{lin2023bigreennet} represents the corrector as a layer potential whose density is a network requiring nonconvex training. The physics-informed kernel function neural network (PIKFNN) of \citet{fu2024pikfnn} fits the output weights of fundamental solutions centered outside the domain. While this fitting is convex, it serves one boundary value problem at a time. For all three kinds, the response to a distributed load requires a sum over all pairs of grid points, unless the model has a low-rank form.

Neither group meets all the needs of a multi-query workflow on a fixed domain. A reusable model for such a workflow should,
\begin{enumerate}
\item not need solution data, to avoid the limitations of finite sampling in a high-dimensional space,
\item be fitted by solving a convex problem, whose minimizers are all global, so that the fit needs neither architecture sweeps nor repeated random seeds,
\item satisfy the differential equation exactly in the interior, so that its error originates at the boundary,
\item give the response at a specified receiver directly from the source and receiver coordinates, without refitting, and
\item give the response to a distributed load at a cost close to that of one fast transform.
\end{enumerate}
Table~\ref{tab:properties} compares the learned methods above with respect to these properties. Each property is found in at least one method, but none of the methods has all five. \kgnet{} is built to have all five.

\begin{table}[t]
    \footnotesize
    \setlength{\tabcolsep}{4pt}
    \caption{Learned methods for linear elliptic boundary value problems on a fixed domain, against the five properties of the text. A check mark means that the method has the property. Property (5) is considered met by a forward pass, a kernel of rank $r$ at a cost of $O(rn)$ on a grid of $n$ points, or by one FFT. It is considered not met by quadrature over all pairs of points at a cost of $O(n^2)$.}
    \label{tab:properties}
    \begin{tabularx}{\textwidth}{@{}>{\raggedright\arraybackslash}X c c c c c@{}}
        \toprule
        & (1) & (2) & (3) & (4) & (5) \\
        Method
        & \begin{tabular}[b]{@{}c@{}}No solution\\data\end{tabular}
        & \begin{tabular}[b]{@{}c@{}}Convex\\fit\end{tabular}
        & \begin{tabular}[b]{@{}c@{}}Equation\\exact\end{tabular}
        & \begin{tabular}[b]{@{}c@{}}Direct source–\\receiver evaluation\end{tabular}
        & \begin{tabular}[b]{@{}c@{}}Fast distributed\\load\end{tabular} \\
        \midrule
        \multicolumn{6}{@{}l}{\textit{Solution operators}} \\
        \quad Neural operators~\cite{lu2021deeponet, li2021fourier, li2023geofno}, PINO~\cite{li2024pino} & -- & -- & -- & -- & $\checkmark$ \\
        \addlinespace
        \multicolumn{6}{@{}l}{\textit{Green's functions fitted to solution data}} \\
        \quad GreenLearning~\cite{boulle2022data} & -- & -- & -- & $\checkmark$ & -- \\
        \quad Empirical Green's functions~\cite{praveen2023principled} & -- & $\checkmark$ & -- & $\checkmark$ & $\checkmark$ \\
        \quad GON~\cite{gu2025gon} & -- & -- & -- & $\checkmark$ & -- \\
        \quad Neural Green's Function~\cite{yoo2025neural} & -- & -- & -- & $\checkmark$ & $\checkmark$ \\
        \addlinespace
        \multicolumn{6}{@{}l}{\textit{Green's functions fitted to the differential equation}} \\
        \quad GF-Net~\cite{teng2022learning} & $\checkmark$ & -- & -- & $\checkmark$ & -- \\
        \quad Deep generalized Green's function~\cite{peng2025dggf} & $\checkmark$ & -- & -- & $\checkmark$ & -- \\
        \quad Singularity-encoded~\cite{sun2026singularity} & $\checkmark$ & -- & -- & $\checkmark$ & -- \\
        \quad Deep surrogate~\cite{jia2024surrogate} & $\checkmark$ & -- & -- & $\checkmark$ & -- \\
        \quad BIN-G$^{\mathrm{a}}$~\cite{negi2024learning} & $\checkmark$ & -- & -- & -- & -- \\
        \addlinespace
        \multicolumn{6}{@{}l}{\textit{Green's functions fitted to the boundary condition}} \\
        \quad BI-GreenNet~\cite{lin2023bigreennet} & $\checkmark$ & -- & $\checkmark$ & $\checkmark$ & -- \\
        \quad PIKFNN$^{\mathrm{b}}$~\cite{fu2024pikfnn} & $\checkmark$ & $\checkmark$ & $\checkmark$ & -- & -- \\
        \quad \kgnet{} (this paper) & $\checkmark$ & $\checkmark$ & $\checkmark$ & $\checkmark$ & $\checkmark$ \\
        \bottomrule
    \end{tabularx}
    \footnotetext[a]{BIN-G learns the free-space Green's function and trains two further networks for each new domain or boundary condition}
    \footnotetext[b]{PIKFNN fits one boundary value problem at a time}
\end{table}

\kgnet{} is a single-layer network whose neurons are fundamental solutions centered at images of the source that are generated by a deterministic rule. The bounding box of the domain is divided into cells that extend beyond the box by a number of layers. The source is copied into the cells of the outer layers by repeated reflection in the faces of the cells, as in a kaleidoscope. The images therefore lie outside the domain, and they move with the source. While the neurons are not trained, the output weights are fitted to the boundary conditions by linear least squares, with one vector of weights for each cell that intersects the domain. That is, the weights are a piecewise constant function of the source position, with one value for each cell. In this respect, \kgnet{} resembles an extreme learning machine~\cite{huang2006universal} in structure, except that the hidden units are set by the image rule and are not drawn at random. The size of the cells and the number of layers are chosen by the user, and they trade the accuracy of the model against the cost of the fit and of a query. The number of layers sets the number of images of a source, and hence the number of neurons. The size of the cells sets how many sources share one vector of weights. With finer cells, each vector serves a smaller region and the fit is more accurate, whereas there are more vectors to fit and more images to evaluate.

This construction meets the five properties. The fit needs no solution data (1), and it is a linear least-squares problem (2). Since the neurons are centered outside the domain, the network satisfies the differential equation exactly in the interior (3). The stored weights of the cells give one model for every source position in the domain, so that a point load is answered without refitting, at the cost of one evaluation per image (4). Within a cell, the image positions are affine functions of the source, and the weights are fixed. As a result, the images are of a few kinds (shifted or flipped along each coordinate direction) and the weighted sum over each kind is a translation-invariant kernel. The boundary correction of a distributed load is therefore computed by a fast Fourier transform (FFT) convolution (5).

Among the reported learned methods, PIKFNN is the closest to \kgnet{}, since it also fits the output weights of fundamental solutions, but it does so for one boundary value problem at a time. The image rule of \kgnet{} comes from the classical method of fundamental solutions with images of the source~\cite{chen2010image}, which treats one source at a time. Our preliminary work introduced a boundary-fitted lattice-image Green’s function for repeated elliptic flow calculations and described an FFT evaluation grouped by image reflections~\cite{xu2026lgnn}. Here, we partition the source domain into cells, fit one weight vector jointly to the sources in each cell, and assemble their weighted images for evaluation by a single convolution. We quantify the accuracy lost through weight sharing and extend the method to smooth heterogeneous coefficients by reusing the fitted kernel in a second-kind integral equation.

The contributions of this paper are as follows.
\begin{itemize}
\item We introduce a lattice of cells in which the images of a source are placed by a deterministic rule and the output weights are piecewise constant in the source position, giving one model for every source position in the domain.
\item We show that this structure reduces the boundary correction of a distributed load to one FFT convolution.
\item We extend the fitted model to heterogeneous media without refitting, through an integral equation of the second kind in which each iteration costs one FFT convolution. We refer to this version of the method as \kgnetv{}.
\item We bound the error of the method in terms of the residual of the fit, the grid spacing, and the tolerance of the iteration.
\end{itemize}

We test \kgnet{} on two-dimensional domains of increasing complexity, on a three-dimensional problem with mixed boundary conditions, and on a range of variable coefficients. The question that we address is how accurate and how inexpensive a learned approximator can be made for this class of problems. Accordingly, we compare \kgnet{} with neural operators and with a data-free learned Green's function on the same test problems, hardware, and timing protocol. \kgnet{} is more accurate than these methods in most comparisons, often by more than an order of magnitude, at a lower offline cost.

The remainder of the paper is organized as follows. Section~\ref{sec:background} establishes notation and reviews Green's functions, classical constructions of the corrector, the treatment of variable coefficients, and the evaluation of volume integrals. Section~\ref{sec:method} develops \kgnet{}, its analysis, and its extension to variable coefficients. Section~\ref{sec:experiments} reports the experiments, and Section~\ref{sec:conclusions} states the findings and their limits. The appendices contain the proofs and the details of the test problems, the lattice selection, and the learned baselines.

\section{Background and preliminaries}
\label{sec:background}

Consider the second-order linear elliptic operator in divergence form,
\begin{equation}\label{eq:elliptic_operator}
    \mathcal{L} u := -\nabla \cdot \bigl(\mathbf{T}(\mathbf{x}) \nabla u\bigr) + \mathbf{b}(\mathbf{x}) \cdot \nabla u + c(\mathbf{x})\, u ,
\end{equation}
where $\mathbf{T}$ is a $d \times d$ coefficient matrix, $\mathbf{b}$ is a vector field, $c$ is a scalar field, and $d$ is the spatial dimension. The coefficients are real and sufficiently smooth, and $\mathbf{T}$ is symmetric and uniformly positive definite, which makes $\mathcal{L}$ elliptic. The boundary value problem is posed on an open, bounded domain $\Omega \subset \R^d$ whose Lipschitz boundary $\partial\Omega$ is divided into a Dirichlet part $\Gamma_D$ and a Neumann part $\Gamma_N$ that do not overlap (i.e., $\Gamma_D\cup \Gamma_N = \partial \Omega$ and $\Gamma_D \cap \Gamma_N = \emptyset$). It reads,
\begin{equation}\label{eq:bvp}
    \begin{cases}
        \mathcal{L} u = f & \text{in } \Omega, \\
        u = u_D & \text{on } \Gamma_D, \\
        \mathbf{n} \cdot (\mathbf{T} \nabla u) = q_N & \text{on } \Gamma_N ,
    \end{cases}
\end{equation}
where $\mathbf{n}$ is the outward unit normal vector, $f$ is the load, $u_D$ is the prescribed boundary value, and $q_N$ is the prescribed conormal flux. We assume that the problem has a unique solution. In a multi-query workflow, the domain and the partition of the boundary stay fixed, while the load, the boundary data, and the coefficients change from one query to the next. The load itself may be distributed over the domain or concentrated at points. Changes in the coefficients are treated in Section~\ref{sec:variable_background}.

\subsection{Green's function}
\label{sec:green_background}

A fundamental solution of a linear elliptic operator is the response to a unit point load at $\vect{\xi}$ in free space. That is, it satisfies $\mathcal{L}_{\mathbf{x}} \Phi = \delta(\mathbf{x} - \vect{\xi})$ in the sense of distributions and without a boundary condition, where $\delta$ is the Dirac delta. Closed-form fundamental solutions are well known for a variety of operators with constant coefficients. For instance, for the operator $-\Delta$, the fundamental solution reads,
\begin{equation}\label{eq:fundamental_solution}
    \Phi(\mathbf{x} - \vect{\xi}) =
    \begin{cases}
        -\dfrac{1}{2\pi} \ln \|\mathbf{x} - \vect{\xi}\| & \text{for } d = 2, \\[1.5ex]
        \dfrac{1}{4\pi \|\mathbf{x} - \vect{\xi}\|} & \text{for } d = 3 .
    \end{cases}
\end{equation}
The Laplacian is but one example, since a linear change of variables and an exponential factor reduce other operators with constant coefficients to the Laplacian plus a constant, for which the fundamental solution is also known in closed form.

The Green's function $G(\mathbf{x}, \vect{\xi})$ of~\eqref{eq:bvp} is the response at $\mathbf{x}$ to a unit point load at $\vect{\xi}$ with homogeneous boundary data. It differs from the fundamental solution by a corrector,
\begin{equation}\label{eq:G_split}
    G(\mathbf{x}, \vect{\xi}) = \Phi(\mathbf{x} - \vect{\xi}) + C(\mathbf{x}, \vect{\xi}) .
\end{equation}
Note that the fundamental solution carries a singularity at $\mathbf{x} = \vect{\xi} \in \Omega$, which the Green's function inherits. The corrector, in contrast, is smooth in $\Omega$ and depends on the boundary. More specifically, for each source $\vect{\xi}$, it satisfies the homogeneous equation on a particular domain, with boundary data that cancel those of the fundamental solution,
\begin{equation}\label{eq:corrector}
    \begin{cases}
        \mathcal{L}_{\mathbf{x}} C = 0 & \text{in } \Omega, \\
        C = -\Phi & \text{on } \Gamma_D, \\
        \mathbf{n} \cdot (\mathbf{T} \nabla_{\mathbf{x}} C) = -\mathbf{n} \cdot (\mathbf{T} \nabla_{\mathbf{x}} \Phi) & \text{on } \Gamma_N .
    \end{cases}
\end{equation}

Once the Green's function is known, the solution for a given load and given boundary data follows by integration~\cite{stakgold2011green, duffy2015green},
\begin{equation}\label{eq:representation}
    \begin{aligned}
    u(\mathbf{x}) = {}& \int_{\Omega} G(\mathbf{x}, \vect{\xi})\, f(\vect{\xi})\, \dd\vect{\xi} \\
    & + \int_{\Gamma_N} G(\mathbf{x}, \vect{\xi})\, q_N(\vect{\xi})\, \dd S_{\vect{\xi}} \\
    & - \int_{\Gamma_D} u_D(\vect{\xi})\, \mathbf{n} \cdot \bigl(\mathbf{T} \nabla_{\vect{\xi}} G(\mathbf{x}, \vect{\xi})\bigr)\, \dd S_{\vect{\xi}} .
    \end{aligned}
\end{equation}
New queries require an integration but do not need a new solution of the differential equation. A point load of strength $s$ at $\vect{\xi}_0$ gives $u = s\, G(\cdot, \vect{\xi}_0)$ directly. Solutions for multiple point loads of various strengths are obtained by linear superposition. For $\mathbf{b} = 0$, the operator is self-adjoint, and the Green's function is then symmetric in its two arguments, $G(\mathbf{x}, \vect{\xi}) = G(\vect{\xi}, \mathbf{x})$. These properties make the Green's function desirable. 

Unfortunately, while fundamental solutions for constant coefficients are readily available and depend only on the operator itself, the corrector is not, and it depends on the particular boundary at hand. \kgnet{} learns the corrector.

\subsection{Classical constructions of the corrector}
\label{sec:classical_background}

Two classical methods give the corrector without solution data. The first is the method of images~\cite{evans2010pde, duffy2015green}, which is analytical and exact. It places mirror images of the source outside the domain, each with a weight of $+1$ or $-1$. For instance, for the operator $-\Delta$ on a half-space with a homogeneous Dirichlet condition, the corrector is,
\begin{equation}\label{eq:image}
    C(\mathbf{x}, \vect{\xi}) = -\Phi(\mathbf{x} - \vect{\xi}^{*}) ,
\end{equation}
where $\vect{\xi}^{*}$ is the mirror image of the source in the boundary plane. Because the image lies outside the domain, the corrector satisfies the homogeneous equation inside it. For a box, repeated reflection in its faces generates a lattice of images, and the corrector is the sum over this lattice. With a Dirichlet condition on every face, an image carries the weight $-1$ after an odd number of reflections and $+1$ after an even number. The method of images is, however, limited to a few domain shapes.

The method of fundamental solutions (MFS)~\cite{fairweather1998mfs} applies to a general domain, but it is approximate. It approximates the corrector for a given source by a weighted sum of fundamental solutions,
\begin{equation}\label{eq:mfs}
    C(\mathbf{x}, \vect{\xi}) \approx \sum_{k=1}^{K} w_k(\vect{\xi})\, \Phi(\mathbf{x} - \mathbf{y}_k) ,
\end{equation}
where the centers $\mathbf{y}_k$ are fixed points placed outside the domain. Unlike in the method of images, the weights are not known in advance and are fitted to the boundary data of~\eqref{eq:corrector} at collocation points by solving a linear problem. Since the weights depend on the source through the boundary data, they are recomputed for each source. In the variant proposed by~\citet{chen2010image}, the centers also include images of the source. 

\kgnet{} reverses these roles. Its centers are images that move with the source, as in the method of images, while its weights are fitted, as in the MFS, and are shared by all sources within a cell of the lattice.

\subsection{Variable coefficients}
\label{sec:variable_background}

For variable coefficients, closed-form fundamental solutions are not generally available. We consider coefficients whose principal part varies in magnitude, $\mathbf{T} = a \mathbf{T}_0$, where $\mathbf{T}_0$ is a constant matrix and $a > 0$ is a scalar field that is twice continuously differentiable. We also take $\Gamma_D = \partial\Omega$ and $u_D = 0$. For such coefficients, a classical change of unknowns moves the variable coefficient out of the principal part. 

For $\mathbf{b} = 0$, the Liouville transformation~\cite{sutradhar2004potential} introduces a new unknown $\chi$ through the relation,
\begin{equation}\label{eq:liouville}
    u = \frac{\chi}{\sqrt{a}} .
\end{equation}
The new unknown satisfies the problem,
\begin{equation}\label{eq:transformed_bvp}
    \begin{cases}
        -\nabla \cdot (\mathbf{T}_0 \nabla\chi) + W \chi = f/\sqrt{a} & \text{in } \Omega, \\
        \chi = 0 & \text{on } \partial\Omega ,
    \end{cases}
\end{equation}
where the potential is,
\begin{equation}\label{eq:liouville_potential}
    W := \frac{c}{a} + \frac{\nabla \cdot (\mathbf{T}_0 \nabla \sqrt{a})}{\sqrt{a}} .
\end{equation}
The principal part is now constant, and the variable coefficient enters through the potential $W$. More generally, for $\mathbf{b} \neq 0$, the change of unknown reads,
\begin{equation}\label{eq:change_unknown}
    \begin{cases}
        u = e^{\varphi} \chi, \\
        \nabla \varphi = \tfrac{1}{2}\, \mathbf{T}_0^{-1} \tilde{\mathbf{b}}, \\
        W := \tilde{c} + \nabla\varphi \cdot \mathbf{T}_0 \nabla\varphi - \nabla \cdot (\mathbf{T}_0 \nabla\varphi),
    \end{cases}
\end{equation}
where $\tilde{\mathbf{b}} := (\mathbf{b} - \mathbf{T}_0 \nabla a)/a$ and $\tilde{c} := c/a$. It requires that $\mathbf{T}_0^{-1} \tilde{\mathbf{b}}$ is a gradient field, and the load in~\eqref{eq:transformed_bvp} becomes $e^{-\varphi} f/a$. Note that $\varphi = -\tfrac{1}{2} \ln a$ recovers the Liouville transformation.

The transformed problem can be written as an integral equation that involves the Green's function of an operator with constant coefficients. Let $\mathcal{L}_0 := -\nabla \cdot (\mathbf{T}_0 \nabla\,\cdot) + c_0$ with a constant $c_0$, and let $G_0$ be its Green's function on $\Omega$ with a homogeneous Dirichlet condition. We denote the volume integral of the representation~\eqref{eq:representation} for $\mathcal{L}_0$ as,
\begin{equation}\label{eq:integral_operators}
    \mathcal{S}_0 g := \int_{\Omega} G_0(\cdot, \vect{\xi})\, g(\vect{\xi})\, \dd\vect{\xi} .
\end{equation}
Moving the term $(W - c_0) \chi$ of~\eqref{eq:transformed_bvp} into the load and applying the representation gives the equation,
\begin{equation}\label{eq:second_kind}
    \bigl(I + \mathcal{S}_0 (W - c_0)\bigr)\, \chi = \mathcal{S}_0 (e^{-\varphi} f/a) ,
\end{equation}
where $W - c_0$ acts by multiplication. This is a Fredholm integral equation of the second kind, which has a unique solution whenever the problem~\eqref{eq:transformed_bvp} does. The solution of~\eqref{eq:bvp} then follows as $u = e^{\varphi} \chi$.

Equation~\eqref{eq:second_kind} is solved by iteration. A fixed-point iteration converges when $\|W - c_0\|_\infty < \Lambda_1$, where $\Lambda_1$ is the first Dirichlet eigenvalue of $\mathcal{L}_0$ on $\Omega$, whereas Krylov methods such as GMRES~\cite{saad1986gmres} do not need this condition. Each iteration applies $\mathcal{S}_0$ once. Since $G_0$ does not depend on $a$, $\mathbf{b}$, or $c$, one Green's function serves every coefficient with the same $\mathcal{L}_0$. Boundaries with a Neumann part, first-order terms that are not gradient fields, and anisotropy that varies in space are outside the scope of this paper.

\subsection{Evaluation of volume integrals}
\label{sec:integration}

Volume integrals of a Green's function arise in two places. The representation~\eqref{eq:representation} contains the volume integral of the load, and the integral equation~\eqref{eq:second_kind} applies the operator $\mathcal{S}_0$ of~\eqref{eq:integral_operators} once to the scaled load and once in every iteration. Both have the form,
\begin{equation}\label{eq:volume_integral}
    v(\mathbf{x}) = \int_\Omega G(\mathbf{x}, \vect{\xi})\, g(\vect{\xi})\, \dd\vect{\xi} ,
\end{equation}
where the density $g$ is the load $f$ in the first case. In the second case, the density is the scaled load or the product of $W - c_0$ and the current iterate, and $G_0$ takes the place of $G$. Two methods evaluate this integral at the $n$ points of a grid. The first is quadrature, which replaces the integral by a weighted sum over the grid points,
\begin{equation}\label{eq:quadrature}
    v(\mathbf{x}_i) \approx \sum_{j=1}^{n} w_j\, G(\mathbf{x}_i, \vect{\xi}_j)\, g(\vect{\xi}_j), \qquad i = 1, \dotsc, n,
\end{equation}
with weights $w_j$. Quadrature applies to every kernel that can be evaluated at pairs of points, although the term with $j = i$ needs a separate rule because $G$ is singular there. Since the sum has $n$ terms for each of the $n$ field points, its cost is $O(n^2)$. The cost decreases to $O(rn)$ for a kernel of rank $r$, that is, a sum of $r$ products of a function of $\mathbf{x}$ and a function of $\vect{\xi}$.

The second method is the fast Fourier transform (FFT), which requires a uniform grid and a kernel that is translation invariant, $K(\mathbf{x}, \vect{\xi}) = k(\mathbf{x} - \vect{\xi})$. The integral is then a convolution, which the FFT computes at a cost of $O(n \log n)$. On a domain that is not a box, the density is extended by zero to a uniform grid on the bounding box. The fundamental solution is translation invariant, and so the FFT applies to the free-space part of $G$. The corrector of a bounded domain, however, is in general not translation invariant, which leaves quadrature. Section~\ref{sec:method} shows that the corrector of \kgnet{} is a sum of a few translation-invariant kernels, to which the FFT applies.

The boundary integrals of~\eqref{eq:representation} account for nonzero boundary data. The Neumann integral involves the values of the Green's function and is evaluated by quadrature on the boundary. The Dirichlet integral, in contrast, involves the derivative of the Green's function with respect to the source. Alternatively, nonzero Dirichlet data can be removed by a lift, that is, by writing $u = u_b + u_0$, where $u_b$ is a smooth function that equals $u_D$ on $\Gamma_D$. The remainder $u_0$ then satisfies~\eqref{eq:bvp} with zero Dirichlet data, the load $f - \mathcal{L} u_b$, and the Neumann data $q_N - \mathbf{n} \cdot (\mathbf{T} \nabla u_b)$.

\section{The kaleidoscopic Green's network}
\label{sec:method}

\kgnet{} learns an approximation to the corrector $C$ of~\eqref{eq:G_split} for an operator with constant coefficients, on a fixed domain with a fixed partition of its boundary. The approximator combines the image positions of the classical method of images with the fitted weights of the classical MFS (Section~\ref{sec:classical_background}). The domain is enclosed in a box, and images of the source are placed in a lattice of cells around it. The corrector is represented by fundamental solutions centered at these images, with weights that are fitted to its boundary conditions. Since the images lie outside the domain, the differential equation is satisfied exactly, and only the boundary conditions are approximated.

\begin{figure*}[t]
    \centering
    \includegraphics[width=0.95\textwidth]{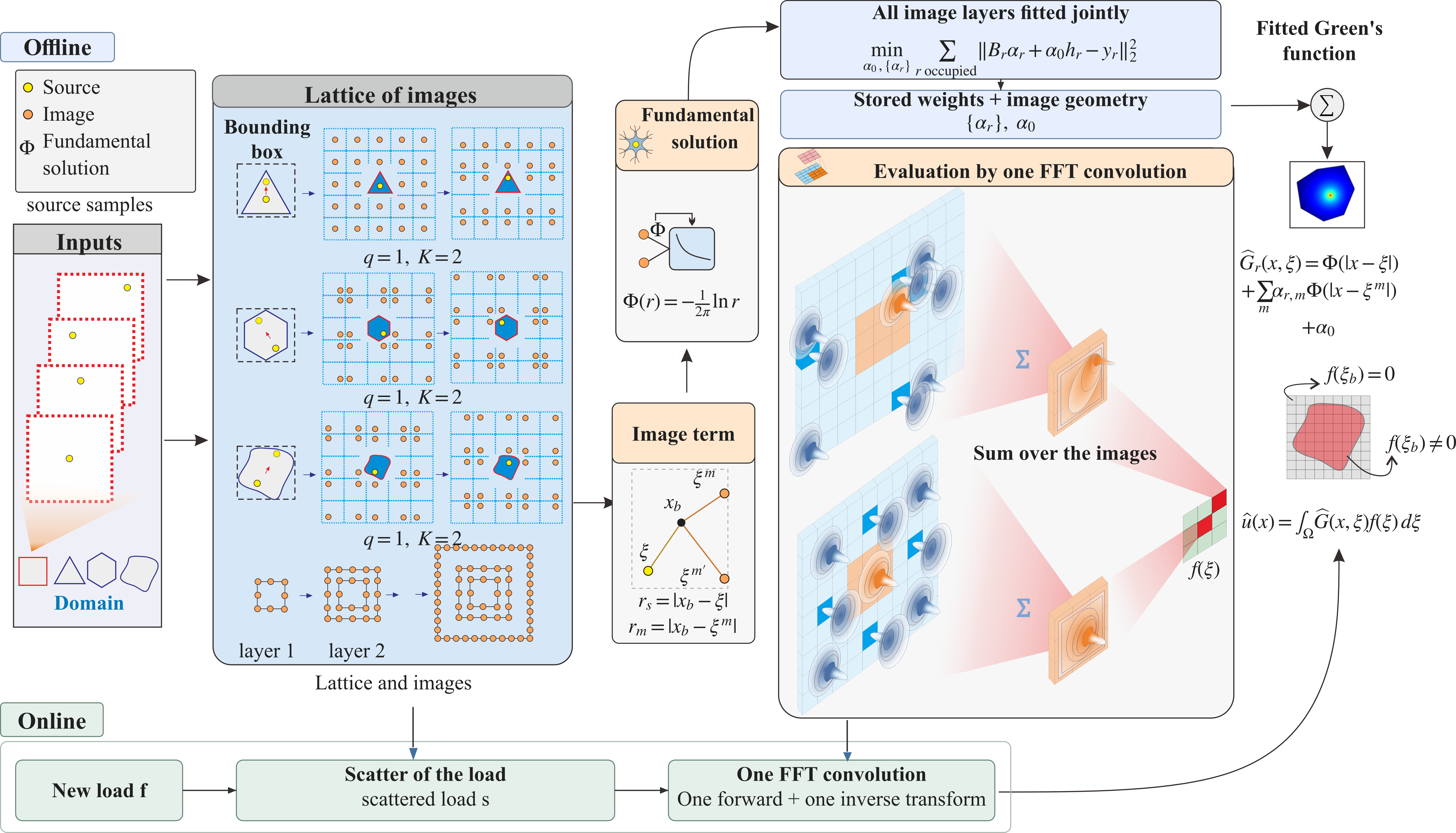}
    \caption{The offline and online stages of \kgnet{}, drawn for $q = 1$}
    \label{fig:framework}
\end{figure*}

The method has two stages (Figure~\ref{fig:framework}). In the offline stage, the lattice is built and the weights are fitted by least squares from pairs of boundary collocation points and source positions. In the online stage, the weights stay fixed, and the fitted Green's function is applied to point loads, distributed loads, and boundary data, and to variable coefficients through~\eqref{eq:second_kind}. Sections~\ref{sec:offline} and~\ref{sec:evaluation} describe the two stages, and Section~\ref{sec:analysis} analyzes the error.

\subsection{Offline stage}
\label{sec:offline}
\label{sec:representation}
\label{sec:training}

We present the offline stage in four steps: a bounding box and a lattice of cells, the images of a source, the approximator, and the fitting process for the approximator's weights.

\subsubsection{A bounding box and its lattice of cells}
\label{sec:lattice}

For a box, the method of images gives the corrector exactly, with images at the repeated reflections of the source in the faces of the box and weights of $+1$ or $-1$ (Section~\ref{sec:classical_background}). This holds when $\Phi$ is invariant under reflections in the coordinate planes~\cite{jackson1999electrodynamics, duffy2015green}. Although a domain with an arbitrary shape has no such image system, it can be enclosed in a \emph{bounding box}. \kgnet{} borrows the image positions of this box, and the weights of $\pm 1$ are then no longer exact and are fitted instead. While the weights of the method of images do not depend on the source position, those of the MFS are fitted anew for each source. \kgnet{} lies between the two. It divides the bounding box into a small number of \emph{cells} each with its vector of weights that are fitted offline and stored.

\begin{figure}[t]
    \centering
    \includegraphics[width=0.85\textwidth]{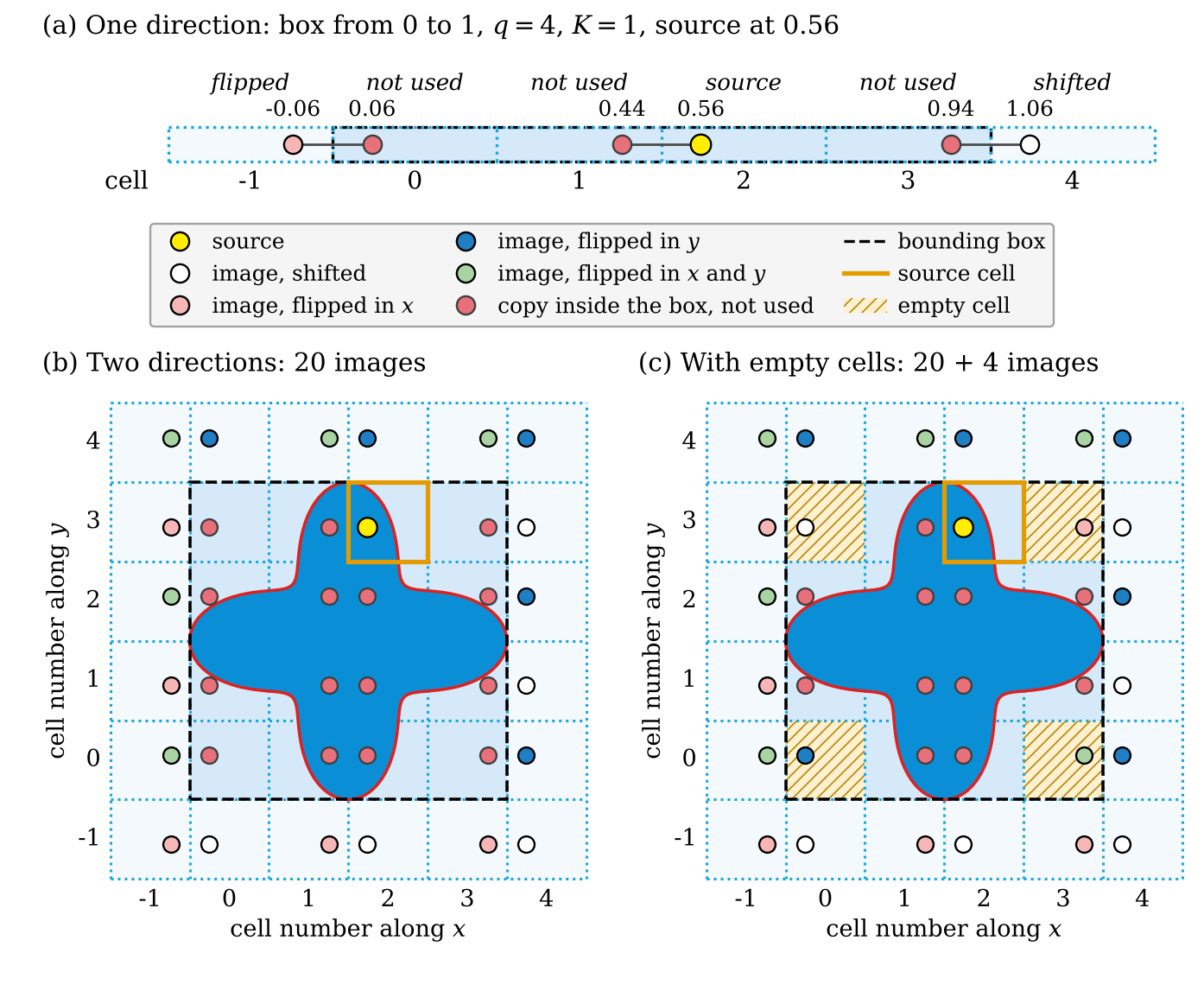}
    \caption{The images of a source for $q = 4$ and $K = 1$, on a domain with four petals. (a) One direction: the images are shifted or flipped according to the number of cells between the image cell and the source cell. (b) Two directions: the rule acts on $x$ and $y$ separately, which gives four kinds of images. The copies inside the bounding box are not used. (c) The same lattice with empty cells: the copies in the cells of the box that do not meet the domain are kept as images}
    \label{fig:lattice_example}
\end{figure}

Let $R = \prod_{i=1}^{d} [a_i, b_i]$ be an axis-aligned bounding box of $\Omega$, with edge lengths $L_i = b_i - a_i$. The \emph{partition factor} $q \ge 1$ divides each edge into $q$ equal parts, and hence the box into $q^d$ congruent cells with the widths,
\begin{equation}\label{eq:cell_width}
    H_i = \frac{L_i}{q}, \qquad i = 1, \dotsc, d.
\end{equation}
The same cells continue outside the box in $K \ge 1$ \emph{layers}, and the box and its layers form the \emph{lattice}. Along each direction, the cells are numbered from the lower corner of the box. The cells of the box then have the numbers $0$ to $q - 1$, and those of the layers continue down to $-K$ and up to $q + K - 1$. This construction is illustrated in Figure~\ref{fig:lattice_example}. A cell is then identified by a tuple of $d$ numbers, $\mathbf{r} = (r_1, \dotsc, r_d)$, and it occupies the region,
\begin{equation}\label{eq:source_cell_def}
    C_{\mathbf{r}} = \prod_{i=1}^{d} \bigl[ a_i + r_i H_i,\; a_i + (r_i + 1) H_i \bigr) .
\end{equation}

A cell is a \emph{source cell} if all its numbers lie between $0$ and $q - 1$, and it is an \emph{image cell} otherwise. The image cells therefore form the set,
\begin{equation}\label{eq:exterior_set}
    \mathcal{I}_{q,K} = \{-K, \dotsc, q+K-1\}^d \setminus \{0, \dotsc, q-1\}^d ,
\end{equation}
and their number is,
\begin{equation}\label{eq:n_images}
    N_{q,K} = (q + 2K)^d - q^d .
\end{equation}
The source cells that intersect $\Omega$ are called the \emph{occupied cells}. Each occupied cell has its own vector of weights, which serves the sources in that cell, and we denote the index set of the occupied cells by $\mathcal{R}_\Omega$ and their number by $n_{\mathrm{cell}}$. Some of the remaining source cells can hold images, as described in Section~\ref{sec:images}.

\subsubsection{The images of a source}
\label{sec:images}
\label{sec:cells}

The image cells are obtained by reflecting the source cell across its faces, again and again, until the lattice is tiled, as in a kaleidoscope. Every cell then holds a copy of the source. The copies in the image cells are the images, whereas the copies in the other source cells are not used, with the exception of the empty cells described below.

The position of an image follows from a rule that acts on each coordinate direction separately. Along the direction $i$, let $r_i$ and $m_i$ be the numbers of the source cell and of the image cell. If the two cells are an even number of cells apart, the image is shifted. That is, it lies at the same offset from the lower face of its cell as the source does in its own cell. If they are an odd number of cells apart, the image is flipped, and it lies at this offset from the upper face of its cell. More specifically, for a source $\vect{\xi}$, the number of the source cell is,
\begin{equation}\label{eq:source_cell_number}
    r_i = \Bigl\lfloor \frac{\xi_i - a_i}{H_i} \Bigr\rfloor ,
\end{equation}
and the offset of the source from the lower face of this cell is,
\begin{equation}\label{eq:source_offset}
    t_i = \xi_i - (a_i + r_i H_i) .
\end{equation}
The coordinate of the image in the cell $\mathbf{m}$ is then,
\begin{equation}\label{eq:image_refined}
    \xi^{m}_i =
    \begin{cases}
        a_i + m_i H_i + t_i, & m_i - r_i \ \text{even (shifted)}, \\
        a_i + m_i H_i + (H_i - t_i), & m_i - r_i \ \text{odd (flipped)}.
    \end{cases}
\end{equation}
Note that a flipped image is the mirror image of the source in the cell face that lies midway between the two cells. Figure~\ref{fig:lattice_example}a shows the rule in one direction for $q = 4$ and $K = 1$.

Since the rule acts on each direction separately, an image can be shifted in one direction and flipped in another. In two dimensions, this gives four kinds of images, which are shifted in both directions, flipped in $x$, flipped in $y$, or flipped in both (Figure~\ref{fig:lattice_example}b). In three dimensions, there are eight kinds. We record the kind of an image by its signs $\vect{\sigma}_{\mathbf{r},\mathbf{m}} \in \{+1, -1\}^d$, with $+1$ for a shifted coordinate and $-1$ for a flipped one.

\begin{figure}[t]
    \centering
    \includegraphics[width=\textwidth]{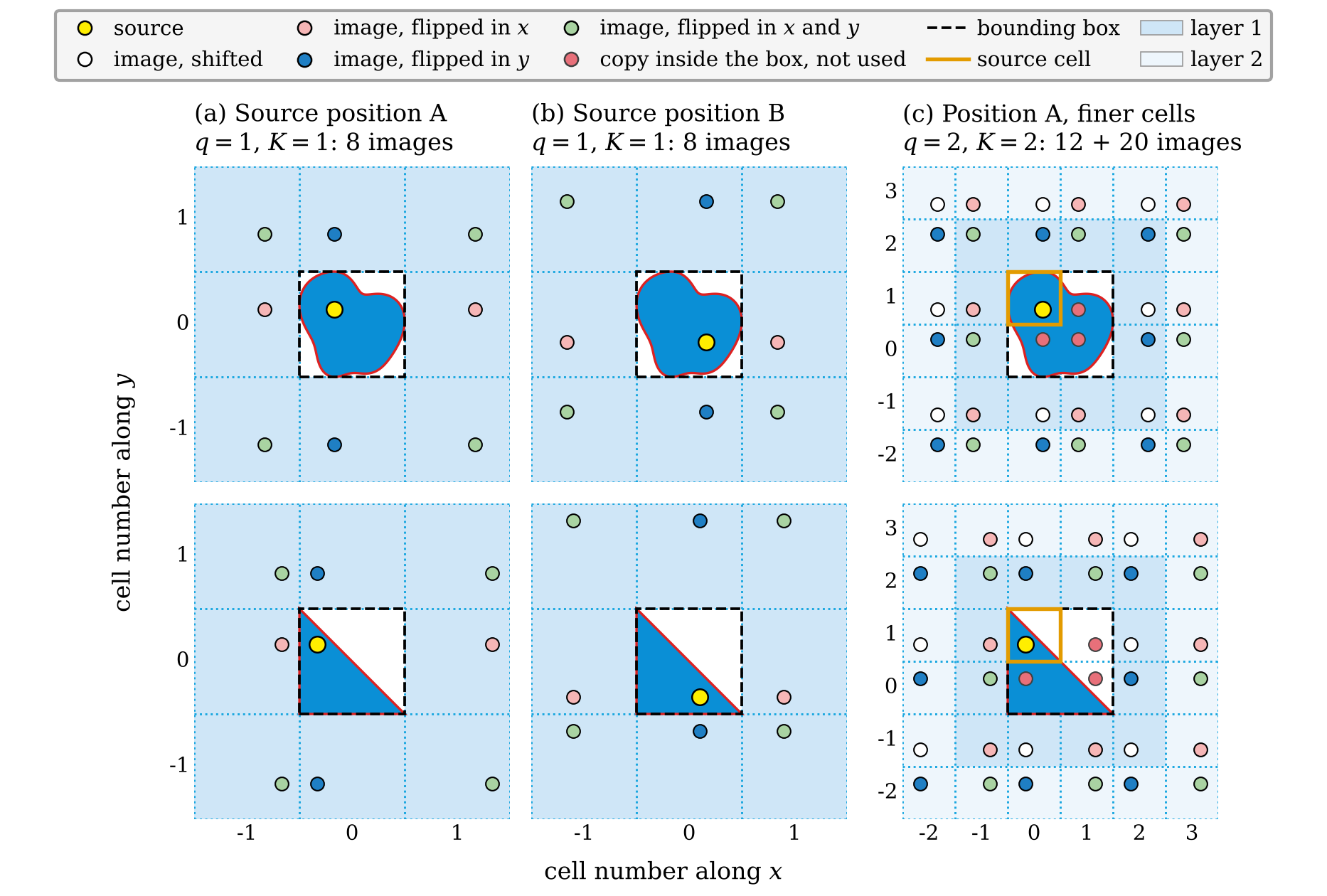}
    \caption{The images of a source in the lattice, on an irregular domain (top) and on a triangle (bottom). (a, b) For $q = 1$ and $K = 1$, with the source at two positions: the images move with the source, and they do not depend on the shape of the domain. (c) For $q = 2$ and $K = 2$, with the source at the first position: the cells are finer, and the layers reach the same distance beyond the bounding box}
    \label{fig:lattice}
\end{figure}

For a source that lies strictly inside its cell, the images in the layers lie outside the closed bounding box, and hence outside $\Omega$. Moreover, the images depend on the source, the bounding box, $q$, and $K$, and not on the shape of the domain inside the box (Figure~\ref{fig:lattice}a,b). For $q = 1$, the bounding box is a single cell, and the images are those of the method of images for the box. For $q > 1$, the reflections are taken in the faces of the cells, so that the images lie one per cell and reach $K/q$ box widths beyond each face (Figure~\ref{fig:lattice}c).

The partition factor sets a trade-off. A larger $q$ lets each weight vector serve fewer sources, at the cost of more weights to fit and store (Figure~\ref{fig:lattice}c). Within a cell, the shared weights fit a single source at best as well as weights fitted to that source alone. Across cells, the weights are fitted separately, and so the approximation jumps slightly, by the size of the fit error, when the source crosses a face between two cells (Section~\ref{sec:structural}). A source on such a face is assigned to the cell on its upper side by~\eqref{eq:source_cell_number}. Some of its images then lie on faces of the lattice, and possibly on the boundary of the bounding box. The source samples of the fit are therefore drawn strictly inside the cells.

For a domain that does not fill its bounding box, some cells of the box lie entirely outside the domain. We refer to a cell of the box whose closure does not meet $\overline{\Omega}$ as an \emph{empty cell} (Figure~\ref{fig:lattice_example}c). The copies of the source in the empty cells also lie outside the domain, and they can therefore be kept as additional images. Their positions follow the rule~\eqref{eq:image_refined}, and they enter the approximator, the fit, and the convolution in the same way as the images in the layers. With $N_{\mathrm{e}}$ empty cells, each source has $N_{q,K} + N_{\mathrm{e}}$ images, and the sums over $\mathcal{I}_{q,K}$ below then include the empty cells. These images matter in scenarios where the boundary lies well inside the box, since the corrector is then singular at points farther from the layers (Section~\ref{sec:grid}). 

\subsubsection{The approximator}
\label{sec:approximator}

With the lattice and the images in place, \kgnet{} approximates the Green's function for a source $\vect{\xi} \in \Omega$ as,
\begin{equation}\label{eq:G_hat_full}
    \begin{aligned}
    \hat{G}(\mathbf{x}, \vect{\xi}) = {}& \Phi(\mathbf{x} - \vect{\xi}) \\
    & + \sum_{\mathbf{m} \in \mathcal{I}_{q,K}} \alpha_{\mathbf{r}(\vect{\xi}),\mathbf{m}}\, \Phi\bigl(\mathbf{x} - \vect{\xi}^{m}(\vect{\xi})\bigr) + \alpha_0 ,
    \end{aligned}
\end{equation}
where $\mathbf{r}(\vect{\xi})$ is the source cell of~\eqref{eq:source_cell_number}, $\vect{\xi}^{m}(\vect{\xi})$ is the image of~\eqref{eq:image_refined}, and $\alpha_{\mathbf{r},\mathbf{m}}$ is the weight of the image cell $\mathbf{m}$ for the sources in the cell $\mathbf{r}$. The sum runs over all image cells. In three dimensions, for instance, it is a triple sum in which each of the three cell numbers runs from $-K$ to $q + K - 1$ and the tuples of the bounding box are left out. Note that the weights are fitted numbers, and that their signs are not prescribed as in the method of images. The first term carries the singularity of $G$, and the remaining terms approximate the corrector. The constant $\alpha_0$ is included when $c = 0$ in~\eqref{eq:elliptic_operator}, since constants then satisfy the homogeneous equation. It completes the boundary values of the image terms, as for the two-dimensional Laplacian, whose logarithmic potentials have traces that are dense only together with a constant~\cite{bogomolny1985fundamental, alves2009choice}.

In network terms, \eqref{eq:G_hat_full} is a single-layer network in which each image term is a neuron with the activation $\Phi$ and the output weight $\alpha_{\mathbf{r},\mathbf{m}}$. The neurons are fixed by the lattice, and the output weights are the trainable parameters. Since the images lie outside $\Omega$, the equation $\mathcal{L}_{\mathbf{x}} \hat{G}(\cdot, \vect{\xi}) = \delta(\cdot - \vect{\xi})$ holds exactly in $\Omega$ for every source, and only the boundary conditions of~\eqref{eq:corrector} are approximated.

The model consists of one weight vector $\vect{\alpha}_{\mathbf{r}} = (\alpha_{\mathbf{r},\mathbf{m}})_{\mathbf{m} \in \mathcal{I}_{q,K}}$ for each occupied cell and the constant $\alpha_0$, which all cells share, for a total of $P = 1 + n_{\mathrm{cell}} N_{q,K}$ weights. Sharing the weights within a cell is what allows the online stage to answer a point load without a fit and to apply a distributed load by convolution (Section~\ref{sec:evaluation}).

\subsubsection{Fitting the weights}
\label{sec:fit}

The weights are determined by the boundary conditions of the corrector in~\eqref{eq:corrector}, imposed at sample points. For each occupied cell $\mathbf{r}$, source samples $\vect{\xi}_1, \dotsc, \vect{\xi}_{n_{\mathbf{r}}}$ are drawn at random, uniformly in $\Omega \cap C_{\mathbf{r}}$, and collocation points $\mathbf{x}_1, \dotsc, \mathbf{x}_{N_b}$ are placed uniformly on $\partial\Omega$. Let $\mathcal{B}_b$ apply the boundary condition at $\mathbf{x}_b$, that is, $\mathcal{B}_b v = v(\mathbf{x}_b)$ on $\Gamma_D$ and $\mathcal{B}_b v = \mathbf{n} \cdot (\mathbf{T} \nabla v)(\mathbf{x}_b)$ on $\Gamma_N$.

For the samples of cell $\mathbf{r}$, the boundary values of~\eqref{eq:G_hat_full} at the collocation points leave the residual $\mathbf{B}_{\mathbf{r}} \vect{\alpha}_{\mathbf{r}} + \alpha_0\, \mathbf{h}_{\mathbf{r}} - \mathbf{y}_{\mathbf{r}}$, with one row for each pair of a collocation point and a source sample. The matrix $\mathbf{B}_{\mathbf{r}}$ holds the boundary values $\mathcal{B}_b\, \Phi(\cdot - \vect{\xi}_s^{m_j})$ of the image terms, for an enumeration $\mathbf{m}_1, \dotsc, \mathbf{m}_{N_{q,K}}$ of the image cells. The vector $\mathbf{h}_{\mathbf{r}}$ holds the boundary values $\mathcal{B}_b\, 1$ of the constant, which are $1$ on Dirichlet rows and $0$ on Neumann rows, and the vector $\mathbf{y}_{\mathbf{r}}$ holds the boundary data $-\mathcal{B}_b\, \Phi(\cdot - \vect{\xi}_s)$ of the corrector. The fit minimizes the squared residual over all occupied cells,
\begin{equation}\label{eq:least_squares}
    \min_{\alpha_0, \{\vect{\alpha}_{\mathbf{r}}\}} \;
    \sum_{\mathbf{r} \in \mathcal{R}_\Omega}
    \bigl\| \mathbf{B}_{\mathbf{r}} \vect{\alpha}_{\mathbf{r}} + \alpha_0 \mathbf{h}_{\mathbf{r}} - \mathbf{y}_{\mathbf{r}} \bigr\|_2^2 ,
\end{equation}
which is an overdetermined problem with $N_b \sum_{\mathbf{r}} n_{\mathbf{r}}$ equations and $P$ unknowns. In network terms, this is the training of the output weights with a loss on the boundary conditions. The cells are coupled through the shared constant $\alpha_0$ and are independent without it. For mixed boundary conditions, the Dirichlet rows are multiplied by the weight $w_D = \sqrt{N_N/N_D}$, where $N_D$ and $N_N$ are the numbers of Dirichlet and Neumann collocation points, so that the two kinds of rows carry the same total weight.

Since the neurons are fixed, the loss is quadratic in the output weights, and~\eqref{eq:least_squares} is a linear least-squares problem. It is convex, so that the fitted residual is unique. The matrices $\mathbf{B}_{\mathbf{r}}$ are, however, ill-conditioned, because their columns are boundary values of fundamental solutions at nearby exterior points and become numerically dependent as the number of images grows.

The solver follows from this structure. Each cell is first solved for its own weights as a function of $\alpha_0$, with the ill-conditioning handled by row compression and truncation, in the manner of the stabilized bases of \citet{antunes2018reducing, antunes2022wellconditioned}. In two dimensions, the rows of each source sample are projected onto an orthonormal basis $\mathbf{Q}_b$ of polynomial boundary traces, which reduces the $N_b$ rows of a sample to the number of columns of $\mathbf{Q}_b$. The singular value decomposition of the compressed matrix is then truncated at a relative threshold $\tau_{\mathrm{svd}}$, which discards the combinations of image terms that nearly vanish on the boundary. The truncated pseudoinverse gives the weights of the cell in the form,
\begin{equation}\label{eq:cell_weights}
    \vect{\alpha}_{\mathbf{r}} = \mathbf{u}_{\mathbf{r}} - \alpha_0 \mathbf{v}_{\mathbf{r}} ,
\end{equation}
where the vectors $\mathbf{u}_{\mathbf{r}}$ and $\mathbf{v}_{\mathbf{r}}$ are obtained from $\mathbf{y}_{\mathbf{r}}$ and $\mathbf{h}_{\mathbf{r}}$.

Substituting this form into~\eqref{eq:least_squares} leaves a scalar quadratic in $\alpha_0$, whose minimizer is,
\begin{equation}\label{eq:shared_constant_solve}
    \alpha_0 = \frac{\sum_{\mathbf{r}} \mathbf{p}_{\mathbf{r}}^{\mathsf{T}} \mathbf{t}_{\mathbf{r}}}{\sum_{\mathbf{r}} \|\mathbf{t}_{\mathbf{r}}\|_2^2} ,
\end{equation}
where $\mathbf{p}_{\mathbf{r}} = \mathbf{B}_{\mathbf{r}} \mathbf{u}_{\mathbf{r}} - \mathbf{y}_{\mathbf{r}}$ and $\mathbf{t}_{\mathbf{r}} = \mathbf{B}_{\mathbf{r}} \mathbf{v}_{\mathbf{r}} - \mathbf{h}_{\mathbf{r}}$. A cell enters~\eqref{eq:shared_constant_solve} through the two numbers $\mathbf{p}_{\mathbf{r}}^{\mathsf{T}} \mathbf{t}_{\mathbf{r}}$ and $\|\mathbf{t}_{\mathbf{r}}\|_2^2$, so that its matrix $\mathbf{B}_{\mathbf{r}}$ need not be kept and the cells are processed one at a time with the memory of a single cell. Algorithm~\ref{alg:train} summarizes the fit, and Appendix~\ref{app:solver} gives the construction and the size of $\mathbf{Q}_b$, the conditioning of the matrices, the retained ranks, the three-dimensional solver, and a comparison with five alternative solvers.

\begin{algorithm*}[t]
\caption{Fit a \kgnet{} model (offline)}
\label{alg:train}
\begin{algorithmic}[1]
\REQUIRE Operator with fundamental solution $\Phi$; domain $\Omega$ with boundary partition; partition factor $q$; layer count $K$; collocation points on $\partial\Omega$; source samples per occupied cell; threshold $\tau_{\mathrm{svd}}$.
\ENSURE Weight blocks $\{\vect{\alpha}_{\mathbf{r}}\}$ and, when $c = 0$, the constant $\alpha_0$.
\STATE Form the box $R$, the occupied cells $\mathcal{R}_\Omega$ and the image set $\mathcal{I}_{q,K}$ of~\eqref{eq:exterior_set}; build the trace basis $\mathbf{Q}_b$.
\FOR{each occupied cell $\mathbf{r}$}
    \STATE Generate the images of every source sample by~\eqref{eq:image_refined} and assemble $\mathbf{B}_{\mathbf{r}}$, $\mathbf{y}_{\mathbf{r}}$, $\mathbf{h}_{\mathbf{r}}$ of~\eqref{eq:least_squares}.
    \STATE Compress the rows, solve the truncated problem for $\mathbf{u}_{\mathbf{r}}$ and $\mathbf{v}_{\mathbf{r}}$, and accumulate $\mathbf{p}_{\mathbf{r}}^{\mathsf{T}} \mathbf{t}_{\mathbf{r}}$ and $\|\mathbf{t}_{\mathbf{r}}\|_2^2$.
\ENDFOR
\STATE Compute $\alpha_0$ by~\eqref{eq:shared_constant_solve} and set $\vect{\alpha}_{\mathbf{r}} = \mathbf{u}_{\mathbf{r}} - \alpha_0 \mathbf{v}_{\mathbf{r}}$.
\STATE Report the boundary residual at the source samples and at held-out sources.
\end{algorithmic}
\end{algorithm*}

\begin{remark}[Relation to earlier constructions]\label{rem:prior}
Two earlier constructions use the ingredients of \kgnet{}. The classical MFS with images of the source~\cite{chen2010image} approximates the corrector of a given source, so that its weights are computed again for each source. Among the learned methods, PIKFNN~\cite{fu2024pikfnn} is the closest. It fits the output weights of fundamental solutions centered outside the domain to the boundary condition of one boundary value problem, by Levenberg--Marquardt or Adam iterations. Since this fit is linear in the output weights, PIKFNN could serve further boundary data through a stored factorization of its collocation matrix, at the cost of one boundary solve per query. \kgnet{} instead stores the weights of its cells and needs no boundary solve online.
\end{remark}

\subsection{Online stage}
\label{sec:evaluation}

After the fit, the weights stay fixed, and queries are answered online. For an operator with constant coefficients, the solution is given by the representation~\eqref{eq:representation} with $\hat{G}$ in place of $G$ and with the data of the query on hand. Variable coefficients are treated last, through the integral equation~\eqref{eq:second_kind}.

\subsubsection{Point loads}
\label{sec:point_loads}

A point load of strength $s$ at $\vect{\xi}_0$ does not need integration, since it gives $\hat{u} = s\, \hat{G}(\cdot, \vect{\xi}_0)$. This field is evaluated from~\eqref{eq:G_hat_full} by applying the stored weights of the cell that contains $\vect{\xi}_0$ to the fundamental solutions at the images of $\vect{\xi}_0$, without a fit and without quadrature. The cost for one field point is that of $N_{q,K} + 1$ evaluations of $\Phi$, wherever the source lies. For a batch of sources and a set of field points, the evaluation is a single tensor contraction on a GPU.

\subsubsection{Distributed loads}
\label{sec:distributed_loads}

A distributed load enters through the volume integral of~\eqref{eq:representation}. The integral is computed by the midpoint rule on a uniform cell-centered grid with $M$ points per direction over the bounding box, and hence $n = M^d$ points. At the singular point, the value of $\Phi$ is replaced by its average over the grid cell. Evaluated directly, this sum costs $O(n^2)$ (Section~\ref{sec:integration}). The lattice of images, however, gives it the structure of a convolution.

By the rule~\eqref{eq:image_refined}, each image is the source with some of its coordinates flipped, plus a fixed displacement,
\begin{equation}\label{eq:affine_form}
    \vect{\xi}^{m} = \vect{\sigma}_{\mathbf{r},\mathbf{m}} \odot \vect{\xi} + \vect{\tau}_{\mathbf{r},\mathbf{m}} ,
\end{equation}
where $\odot$ is the componentwise product. Along the direction $i$, the displacement $\tau_{\mathbf{r},\mathbf{m},i}$ equals $(m_i - r_i) H_i$ for a shifted coordinate and $2 a_i + (m_i + r_i + 1) H_i$ for a flipped one. Note that the signs and the displacement are set by the two cells, and do not depend on the position of the source within its cell.

Consider the sources in one cell $C_{\mathbf{r}}$ and their images with the same signs $\vect{\sigma}$. For all these images,
\begin{equation}\label{eq:kernel_argument}
    \mathbf{x} - \vect{\xi}^{m} = (\mathbf{x} - \vect{\sigma} \odot \vect{\xi}) - \vect{\tau}_{\mathbf{r},\mathbf{m}} ,
\end{equation}
so that the field point and the source enter through the combination $\mathbf{x} - \vect{\sigma} \odot \vect{\xi}$, up to a fixed displacement. Together with the weights, which are fixed within a cell, this makes the terms of these images a convolution of the load in $C_{\mathbf{r}}$, flipped according to $\vect{\sigma}$, with the fixed kernel,
\begin{equation}\label{eq:rigid_kernel}
    K_{\mathbf{r},\vect{\sigma}}(\mathbf{z}) = \sum_{\mathbf{m} \,:\, \vect{\sigma}_{\mathbf{r},\mathbf{m}} = \vect{\sigma}} \alpha_{\mathbf{r},\mathbf{m}}\, \Phi(\mathbf{z} - \vect{\tau}_{\mathbf{r},\mathbf{m}}) .
\end{equation}
There are $2^d$ combinations of signs, and so the volume integral is a sum of $2^d n_{\mathrm{cell}}$ such convolutions. The same decomposition underlies the sine and cosine transform solvers for rectangles~\cite{swarztrauber1977facr}, and here it applies to a general domain inside the box.

These convolutions can be merged into one. Instead of using a kernel for every cell and every combination of signs, each value of the load is copied to the positions of its images with the stored weights, and the fundamental solution is convolved once with the result. More specifically, the scattered field is,
\begin{equation}\label{eq:scatter}
    s(\vect{\eta}) = f(\vect{\eta})
    + \sum_{\mathbf{r} \in \mathcal{R}_\Omega} \sum_{\mathbf{m} \in \mathcal{I}_{q,K}}
      \alpha_{\mathbf{r},\mathbf{m}}\, f_{\mathbf{r}}\bigl(\vect{\sigma}_{\mathbf{r},\mathbf{m}} \odot (\vect{\eta} - \vect{\tau}_{\mathbf{r},\mathbf{m}})\bigr) ,
\end{equation}
where $f$ is extended by zero outside $\Omega$, and $f_{\mathbf{r}}$ equals the load in the cell $\mathbf{r}$ and vanishes elsewhere. That is, the field $s$ is defined on the lattice, and it equals the load itself plus, in every image cell $\mathbf{m}$, the load of each cell $\mathbf{r}$, flipped according to $\vect{\sigma}_{\mathbf{r},\mathbf{m}}$ and multiplied by $\alpha_{\mathbf{r},\mathbf{m}}$. The volume integral then follows from one convolution with the fundamental solution,
\begin{equation}\label{eq:merged_form}
    \hat{v} = \Phi * s + \alpha_0 \int_\Omega f .
\end{equation}

On the grid, $s$ is formed by moving every load sample to its $N_{q,K}$ image positions with the stored weights. These positions are grid points when the cell width is a whole number of grid spacings, that is, when $q$ divides $M$. Otherwise, the scatter is carried out on a finer grid that contains both the grid points and the image positions, at a larger cost. When $q$ divides $M$, the cost per load is that of this scatter, $O(N_{q,K}\, n)$, and of one transform pair on a padded lattice with $2(1 + K/q)M$ points per direction, on which circular convolution equals linear convolution~\cite{hockney1988computer}. The transform of $\Phi$ and, when memory allows, the scatter map are computed once per model and grid. The form with $2^d n_{\mathrm{cell}}$ kernels evaluates the same function, and Appendix~\ref{app:solver} compares the two. All distributed-load results in this paper use the single convolution, which Algorithm~\ref{alg:evaluate} summarizes.

\begin{algorithm*}[t]
\caption{Apply a \kgnet{} model to a distributed load (online)}
\label{alg:evaluate}
\begin{algorithmic}[1]
\REQUIRE Model from Algorithm~\ref{alg:train}; grid of $M$ points per axis with $q \mid M$; load samples $f_j$.
\ENSURE Volume term $\hat{v}$ on the in-domain grid points.
\STATE \textbf{(once per model and grid)} Sample $\Phi$ on the padded lattice with the cell-averaged self value and store its transform; build the scatter map from grid points to image positions.
\STATE Scatter $f_j$ and its images with the stored weights to form $s$ of~\eqref{eq:scatter}.
\STATE Transform $s$, multiply by the stored transform, invert and crop to the physical grid; multiply by the cell measure.
\STATE Add $\alpha_0$ times the discrete integral of $f$.
\end{algorithmic}
\end{algorithm*}

\subsubsection{Boundary data}
\label{sec:boundary_data}

The boundary integrals of~\eqref{eq:representation} complete the solution. Neumann data enter through the Neumann integral with $\hat{G}$ in place of $G$, which is computed by quadrature on the boundary. The Dirichlet integral, however, requires the derivative of $\hat{G}$ with respect to the source, whereas the fit~\eqref{eq:least_squares} imposes the boundary conditions on $\hat{G}(\cdot, \vect{\xi})$ as a function of the field point and does not control this derivative. Nonzero Dirichlet data are therefore treated by the lift of Section~\ref{sec:integration}, so that the stored model is applied to the remainder $u_0$, for which the Dirichlet integral vanishes (Section~\ref{sec:grid}). In the example of this paper, the lift is the solution of the homogeneous equation with the Dirichlet data, so that the load of the remainder is $f$ itself. On the disc, this lift follows from the Fourier series of the data on the circle. On a general domain, it requires a boundary method, at the cost of one boundary solve per query. When the Dirichlet data are the trace of a known smooth function, this function can serve as the lift instead, and the data then enter through the load without a boundary solve.

\subsubsection{Variable coefficients: \kgnetv{}}
\label{sec:variable_online}

The fitted model also serves the variable coefficients of Section~\ref{sec:variable_background} without a new fit, where $\mathcal{L}_0$ is the operator of the model. The operator $\mathcal{S}_0$ of the integral equation~\eqref{eq:second_kind} is the volume integral of~\eqref{eq:representation} for $\mathcal{L}_0$, which Algorithm~\ref{alg:evaluate} evaluates on the grid. We denote this discrete map by $\hat{\mathcal{S}}$. Replacing $\mathcal{S}_0$ with $\hat{\mathcal{S}}$ in~\eqref{eq:second_kind} gives the version of \kgnet{} for variable coefficients, which we refer to as \kgnetv{}. Note that \kgnetv{} uses the fitted weights of \kgnet{} unchanged and adds an iteration to the online stage. A new coefficient enters through the values of $\varphi$ and $W$ at the grid points, which the examples evaluate from closed forms of the coefficient. The discrete system is solved by GMRES (Section~\ref{sec:variable_background}), and each iteration applies $\hat{\mathcal{S}}$ once, that is, it costs one convolution of Algorithm~\ref{alg:evaluate}.

For a distributed load, the right-hand side of~\eqref{eq:second_kind} is the volume integral of the scaled load $e^{-\varphi} f/a$, which Algorithm~\ref{alg:evaluate} evaluates with one convolution. The discrete system of \kgnetv{} is then,
\begin{equation}\label{eq:kgnetv_load}
    \bigl(I + \hat{\mathcal{S}} (W - c_0)\bigr)\, \hat{\chi} = \hat{\mathcal{S}} (e^{-\varphi} f/a) ,
\end{equation}
and the solution is recovered as $\hat{u} = e^{\varphi} \hat{\chi}$, where $\hat{\chi}$ and $\hat{u}$ approximate $\chi$ and $u$ at the grid points in $\Omega$.

For a point load at $\vect{\xi}$, the load in~\eqref{eq:second_kind} is $\delta(\cdot - \vect{\xi})$, and the solution is the Green's function $G_a$ of the operator~\eqref{eq:elliptic_operator} with variable coefficients. Since $\mathcal{S}_0$ maps $e^{-\varphi} \delta(\cdot - \vect{\xi})/a$ to $G_0(\cdot, \vect{\xi})\, e^{-\varphi(\vect{\xi})}/a(\vect{\xi})$, the solution of~\eqref{eq:second_kind} has the form $\chi = (G_0(\cdot, \vect{\xi}) + D)\, e^{-\varphi(\vect{\xi})}/a(\vect{\xi})$, where the correction $D$ solves~\eqref{eq:second_kind} with the right-hand side $-\mathcal{S}_0\bigl((W - c_0)\, G_0(\cdot, \vect{\xi})\bigr)$. Replacing $\mathcal{S}_0$ by $\hat{\mathcal{S}}$ and $G_0$ by $\hat{G}$ gives, for each fixed $\vect{\xi}$, the discrete equation,
\begin{equation}\label{eq:kgnetv_point}
    \bigl(I + \hat{\mathcal{S}} (W - c_0)\bigr)\, D = -\hat{\mathcal{S}}\bigl((W - c_0) \hat{G}\bigr) ,
\end{equation}
and the approximation of the Green's function,
\begin{equation}\label{eq:kgnetv_green}
    \hat{G}_a(\mathbf{x}, \vect{\xi}) = \frac{e^{\varphi(\mathbf{x}) - \varphi(\vect{\xi})}}{a(\vect{\xi})} \bigl(\hat{G}(\mathbf{x}, \vect{\xi}) + D(\mathbf{x}, \vect{\xi})\bigr) .
\end{equation}
The singular part of $G_a$ is $e^{\varphi(\mathbf{x}) - \varphi(\vect{\xi})} \Phi(\mathbf{x} - \vect{\xi})/a(\vect{\xi})$, so that its corrector is continuous, as for constant coefficients. Since $\hat{G}$ is singular at the source, the right-hand side of~\eqref{eq:kgnetv_point} uses the exact average of $\Phi$ over the grid cell that contains $\vect{\xi}$.

The two cases share the operator $I + \hat{\mathcal{S}}(W - c_0)$ and differ in the right-hand side and in the recovery of the solution. Both are therefore evaluated by the same procedure, which Algorithm~\ref{alg:variable} summarizes. A query costs one convolution for the right-hand side and one for each GMRES iteration.

\begin{algorithm*}[t]
\caption{\kgnetv{}: apply a \kgnet{} model to a variable coefficient (online)}
\label{alg:variable}
\begin{algorithmic}[1]
\REQUIRE Model of $\mathcal{L}_0$ from Algorithm~\ref{alg:train} with $\Gamma_D = \partial\Omega$; coefficients of~\eqref{eq:elliptic_operator}; a source $\vect{\xi}$ or load samples $f_j$; GMRES restart length and tolerance.
\ENSURE $\hat{G}_a(\cdot, \vect{\xi})$ or $\hat{u}$ on the in-domain grid points.
\STATE \textbf{(once per coefficient)} Evaluate $\varphi$ and $W$ of~\eqref{eq:change_unknown} at the grid points.
\STATE Form the right-hand side $-\hat{\mathcal{S}}((W - c_0)\hat{G}(\cdot, \vect{\xi}))$, or $\hat{\mathcal{S}}(e^{-\varphi} f/a)$, by Algorithm~\ref{alg:evaluate}.
\STATE Solve~\eqref{eq:kgnetv_point}, or~\eqref{eq:kgnetv_load}, by restarted GMRES; each product with $I + \hat{\mathcal{S}}(W - c_0)$ costs one convolution.
\STATE Return $\hat{G}_a$ by~\eqref{eq:kgnetv_green}, or $\hat{u} = e^{\varphi}\hat{\chi}$.
\end{algorithmic}
\end{algorithm*}

\subsection{Error analysis}
\label{sec:analysis}

We analyze the error for a load $f$ with zero boundary data, for any partition of $\partial\Omega$ into $\Gamma_D$ and $\Gamma_N$. The solution $u$ is then the volume integral of~\eqref{eq:representation}, and the online stage approximates it by a grid field $\hat{u}$. For constant coefficients, where $\mathcal{L} = \mathcal{L}_0$, Algorithm~\ref{alg:evaluate} gives $\hat{u} = \hat{\mathcal{S}} f$ without iteration. For variable coefficients, Algorithm~\ref{alg:variable} obtains $\hat{u}$ from~\eqref{eq:kgnetv_load} by GMRES. 

There are three sources of approximation error between $\hat{u}$ and $u$: the fit approximates $G_0$ by $\hat{G}$, the integrals are computed on the grid, and the discrete system is solved iteratively. Let $\bar{u}$ be the field obtained with $\hat{G}$ in place of $G_0$ and with exact integrals, and let $\tilde{u}$ be the grid field obtained when the discrete system is solved exactly. At the grid points, the error then splits as,
\begin{equation}\label{eq:error_split}
    u - \hat{u} = (u - \bar{u}) + (\bar{u} - \tilde{u}) + (\tilde{u} - \hat{u}) ,
\end{equation}
where the three terms are the fit error, the quadrature error, and the solver error.

The fit error is a function on $\Omega$ and is measured in $L^2(\Omega)$. The other two errors are vectors of values at the grid points, which are spaced $L_i/M$ along the direction $i$, with $h := 1/M$, and they are measured in the discrete norm,
\begin{equation}\label{eq:grid_norm}
    \|v\|_{h,\delta} := \Bigl( h^d |R| \sum_{i \in \mathcal{P}_\delta} |v_i|^2 \Bigr)^{1/2} ,
\end{equation}
where $\mathcal{P}_\delta$ indexes the grid points $\mathbf{x}_i$ in $\Omega$ at a distance of at least $\delta \ge 0$ from $\partial\Omega$, $v_i$ is the value at $\mathbf{x}_i$, and $h^d |R|$ is the measure of a grid cell, with $|R|$ the measure of the bounding box. The square of this norm is the midpoint rule for the integral of $|v|^2$ over the cells of these points. The norm is a constant multiple of the Euclidean norm of the vector $(v_i)_{i \in \mathcal{P}_\delta}$, so that a relative error is the same in both.

\subsubsection{Fit error}
\label{sec:fit_error}

The fit error is the part of the error that remains when the integrals and the iteration are exact. It comes entirely from the boundary, since $\hat{G}$ satisfies the equation exactly in $\Omega$ and can therefore differ from $G_0$ through its boundary values alone. We bound it in three steps. We first measure how well $\hat{G}$ satisfies the boundary conditions, we then bound the error of $\hat{G}$ inside the domain by this measure, and we finally carry the bound over to the solution.

We measure the boundary values of $\hat{G}$ by their residual, integrated over the boundary and over the sources,
\begin{equation}\label{eq:residual_norm}
    \varepsilon_\rho^2 := \int_\Omega \int_{\partial\Omega} \bigl| \mathcal{B}_{\mathbf{x}} \hat{G}(\mathbf{x}, \vect{\xi}) \bigr|^2 \, \dd S_{\mathbf{x}}\, \dd\vect{\xi} ,
\end{equation}
where $\mathcal{B}_{\mathbf{x}}$ applies the boundary condition at $\mathbf{x}$ as $\mathcal{B}_b$ does at $\mathbf{x}_b$. For the exact Green's function, this residual is zero. The fit~\eqref{eq:least_squares} minimizes a sampled version of $\varepsilon_\rho$. The functions at its disposal are the boundary values of the image terms and of the constant, and these depend on $K$ and $q$. At a fixed $q$ and with fixed samples, an added layer appends columns to every matrix $\mathbf{B}_{\mathbf{r}}$, so that the exact minimum of~\eqref{eq:least_squares} cannot increase (Proposition~\ref{prop:monotonicity} in Appendix~\ref{app:proofs}). The computed fit is truncated, however, and its residual can increase for some $K$.

A natural question is how much a further layer can help. The answer depends on the number of independent directions that the boundary values of the images span. For the two-dimensional Laplacian with Dirichlet conditions and a single source, Theorem~\ref{thm:effective_dimension} in Appendix~\ref{app:proofs} bounds this number. At fixed $q$, adding layers increases the number of images, while the effective dimension for a single source remains bounded independently of $K$. A larger $q$, in contrast, places the nearest images closer to the box and raises the limit. For the shared fit, which stacks the sources of a cell, we assess this number numerically (Appendix~\ref{app:solver}).

The residual $\varepsilon_\rho$ measures $\hat{G}$ on the boundary, whereas the solution integrates $\hat{G}$ over $\Omega$. The quantity that matters for the solution is therefore the error of $\hat{G}$ inside the domain,
\begin{equation}\label{eq:green_error_norm}
    \varepsilon_G^2 := \int_\Omega \int_\Omega |G_0(\mathbf{x}, \vect{\xi}) - \hat{G}(\mathbf{x}, \vect{\xi})|^2 \, \dd\vect{\xi}\, \dd\mathbf{x} .
\end{equation}
The two quantities are linked by a boundary value problem. For a fixed source, the difference $G_0(\cdot, \vect{\xi}) - \hat{G}(\cdot, \vect{\xi})$ solves the homogeneous equation $\mathcal{L}_0 v = 0$ with the boundary data $-\mathcal{B}_{\mathbf{x}} \hat{G}(\mathbf{x}, \vect{\xi})$. A bound on $\varepsilon_G$ therefore requires that the solution of this problem be controlled by its boundary data in $L^2$.

\begin{theorem}[Green's function error]\label{thm:green_error}
Suppose that every solution $v$ of $\mathcal{L}_0 v = 0$ in $\Omega$ with $\mathcal{B}_{\mathbf{x}} v \in L^2(\partial\Omega)$ satisfies $\|v\|_{L^2(\Omega)} \le C_\Omega \|\mathcal{B}_{\mathbf{x}} v\|_{L^2(\partial\Omega)}$. Then $\varepsilon_G \le C_\Omega\, \varepsilon_\rho$.
\end{theorem}

The hypothesis of Theorem~\ref{thm:green_error} is a stability estimate for the homogeneous problem. It holds, for instance, for the Laplacian with Dirichlet conditions on every bounded Lipschitz domain (Appendix~\ref{app:proofs}). Note that $\varepsilon_G$ averages over the sources, and so it does not bound the error for a particular point load. The same argument, however, applies to each source separately. For a point load at $\vect{\xi}_0$, it gives,
\begin{equation}\label{eq:per_source}
    \bigl\| G_0(\cdot, \vect{\xi}_0) - \hat{G}(\cdot, \vect{\xi}_0) \bigr\|_{L^2(\Omega)} \le C_\Omega\, \bigl\| \mathcal{B}_{\mathbf{x}} \hat{G}(\cdot, \vect{\xi}_0) \bigr\|_{L^2(\partial\Omega)} ,
\end{equation}
where the right-hand side can be evaluated for the source of the query.

Two remarks on these bounds are in order. First, the bounds are a posteriori. That is, they bound the error by the residual that the fit leaves, and they do not show that this residual tends to zero as $K$ or $q$ increases. Second, $\varepsilon_\rho$ is an integral over the boundary and over all sources, whereas the fit controls the residual at the collocation points and at the source samples. In practice, we therefore estimate $\varepsilon_\rho$ from the boundary residual at held-out sources, evaluated at the collocation points, which Algorithm~\ref{alg:train} reports (Appendix~\ref{app:proofs}). The bounds are also stated in exact arithmetic, and we assess the effect of the ill-conditioning on the computed weights numerically (Appendix~\ref{app:solver}).

It remains to carry the error of $\hat{G}$ over to the solution. For constant coefficients, $u$ and $\bar{u}$ are the volume integrals of $f$ with the kernels $G_0$ and $\hat{G}$. For variable coefficients, they follow from~\eqref{eq:second_kind} with the same two kernels. Since the fit does not depend on the coefficients, the coefficients enter the bound through two constants, namely, $\kappa_W := \|(I + \mathcal{S}_0 (W - c_0))^{-1}\|$ on $L^2(\Omega)$ and $\omega := \|W - c_0\|_\infty$, with $\kappa_W = 1$ and $\omega = 0$ for constant coefficients.

\begin{theorem}[Fit error]\label{thm:training_error}
For variable coefficients let $\Gamma_D = \partial\Omega$. If $\kappa_W\, \varepsilon_G\, \omega < 1$, then
\begin{equation}\label{eq:training_bound}
    \|u - \bar{u}\|_{L^2(\Omega)} \le C_W\, \|f\|_{L^2(\Omega)}\, \varepsilon_G ,
\end{equation}
where $C_W$ depends on the coefficients and on $\kappa_W \varepsilon_G \omega$, and $C_W = 1$ for constant coefficients.
\end{theorem}

Theorem~\ref{thm:training_error} bounds the fit error in $L^2(\Omega)$, whereas the other two errors are measured in the grid norm~\eqref{eq:grid_norm}. To combine the three, we also need the fit error in the grid norm. Like $G_0 - \hat{G}$, the fit error solves the homogeneous equation in $\Omega$, and such a solution is bounded at an interior point by its $L^2$ norm over a ball around that point~\cite{gilbarg2001elliptic}. For $\delta > 0$, this gives,
\begin{equation}\label{eq:grid_norm_bound}
    \|u - \bar{u}\|_{h,\delta} \le C_\delta\, \|u - \bar{u}\|_{L^2(\Omega)} ,
\end{equation}
where $C_\delta$ depends on $\delta$, the grid, and the coefficients (Lemma~\ref{lem:grid_norm} in Appendix~\ref{app:proofs}).

\subsubsection{Quadrature and solver errors}
\label{sec:quadrature_error}

The quadrature error is bounded separately for the image sum with the constant, which is smooth in $\vect{\xi}$ on each source region $\Omega \cap C_{\mathbf{r}}$, and for the free-space term $\Phi$, which is singular at the field point.

\begin{theorem}[Quadrature error]\label{thm:quadrature}
Suppose that $\Omega$ and every source region $\Omega \cap C_{\mathbf{r}}$, $\mathbf{r} \in \mathcal{R}_\Omega$, are unions of grid cells, that $f \in C^2(\overline{\Omega})$, and that the image sum has bounded second derivatives in $\vect{\xi}$ on each source region. Then, for constant coefficients and $\delta > 0$,
\begin{equation}\label{eq:quadrature_norm}
    \|\bar{u} - \tilde{u}\|_{h,\delta} \le C_Q\, h^2 \bigl( 1 + \log(1/h) \bigr) ,
\end{equation}
with $C_Q = |\Omega|^{1/2} \max\{C_{\mathrm{im}}, C_\Phi\}$, where at every grid point
\begin{equation}\label{eq:quadrature_bound}
    |\bar{u}(\mathbf{x}_i) - \tilde{u}_i| \le C_{\mathrm{im}}\, h^2 + C_\Phi\, h^2 \log(1/h) , \qquad i \in \mathcal{P}_\delta .
\end{equation}
The constants $C_{\mathrm{im}}$ of the image sum and the constant and $C_\Phi$ of the free-space term depend on the fitted model, on $f$ and on $\delta$, and are independent of $h$.
\end{theorem}

In the computations, $\Omega$ is represented by the grid cells whose centers lie in $\Omega$, which form the index set $\mathcal{P}_0$ of~\eqref{eq:grid_norm}. With $q$ dividing $M$, the faces of the source regions lie on grid lines. On a curved boundary, a cell that is cut by $\partial\Omega$ enters the integration when its center lies in $\Omega$, so that the integration region differs from $\Omega$ in a layer of one cell along the boundary. The hypothesis of Theorem~\ref{thm:quadrature} is then not met. This layer has a measure of order $h$, and so the quadrature error is of first order in general. It is smaller where the integrand is small in the layer, as near a Dirichlet boundary, where the Green's function vanishes (Appendix~\ref{app:proofs}). On the disc, the observed rate lies between one and two before the error reaches the level of the fit error (Section~\ref{sec:grid}).

For variable coefficients, $\tilde{u}$ solves the discrete system~\eqref{eq:kgnetv_load}, in which every application of $\hat{\mathcal{S}}$ has a quadrature error of the form~\eqref{eq:quadrature_bound}. These errors reach $\tilde{u}$ through the inverse of $I + \hat{\mathcal{S}}(W - c_0)$, which couples all grid points in $\Omega$, including those within $\delta$ of the boundary. We assume that this inverse is bounded uniformly in $h$ and that the quadrature error near the boundary has the same order as in the interior. Under these two assumptions, \eqref{eq:quadrature_norm} also holds for variable coefficients, with a constant $C_Q$ that depends on the coefficients as well.

The solver error $\tilde{u} - \hat{u}$ is controlled by the stopping rule of GMRES, which ends the iteration once the residual of~\eqref{eq:kgnetv_load} has fallen below a relative tolerance $\varepsilon_{\mathrm{tol}}$. The residual equals $I + \hat{\mathcal{S}}(W - c_0)$ applied to the error of the iterate. Since this operator and, by the first assumption above, its inverse are bounded uniformly in $h$, the iteration error satisfies,
\begin{equation}\label{eq:iteration_bound}
    \|\tilde{u} - \hat{u}\|_{h,0} \le C_I\, \varepsilon_{\mathrm{tol}}\, \|\tilde{u}\|_{h,0} ,
\end{equation}
where $C_I$ depends on the condition number of the discrete system and on the coefficients.

\subsubsection{Combined bound}
\label{sec:combined_bound}

For $\delta > 0$, under the hypotheses of Theorems~\ref{thm:training_error} and~\ref{thm:quadrature}, and for variable coefficients under the two assumptions above, the split~\eqref{eq:error_split}, the triangle inequality, and the bounds~\eqref{eq:training_bound}, \eqref{eq:grid_norm_bound}, \eqref{eq:quadrature_norm}, and~\eqref{eq:iteration_bound} combine into,
\begin{equation}\label{eq:combined_bound}
    \begin{aligned}
    \|u - \hat{u}\|_{h,\delta} \le {}& C_1 \|f\|_{L^2(\Omega)}\, \varepsilon_G \\
    & + C_2\, h^2 \bigl( 1 + \log(1/h) \bigr) \\
    & + C_3\, \varepsilon_{\mathrm{tol}}\, \|\tilde{u}\|_{h,0} ,
    \end{aligned}
\end{equation}
with $C_1 = C_\delta C_W$, $C_2 = C_Q$, and $C_3 = C_I$. Dividing by $\|u\|_{h,\delta}$ gives a bound on the relative error. As the grid is refined at fixed $(q, K)$ with a small tolerance, the bound tends to the fit term $C_1 \|f\|_{L^2(\Omega)}\, \varepsilon_G$, which Theorem~\ref{thm:green_error} bounds through the residual $\varepsilon_\rho$ of the fit. The proofs are in Appendix~\ref{app:proofs}.

\section{Numerical examples}
\label{sec:experiments}

This section evaluates \kgnet{} on fixed domains, where one model is fitted for a domain and its boundary partition and is then evaluated for many loads. Section~\ref{sec:setup} describes the domains, the loads, the error measures, and the timing. Sections~\ref{sec:grid} to~\ref{sec:cost} treat the Laplacian in two dimensions. They report the accuracy for point loads and distributed loads and its dependence on the grid and on the lattice, the symmetry and the continuity of the fitted Green's function, and the computational cost. Section~\ref{sec:learned_distributed} compares the accuracy and the cost with those of learned methods on the same problems. Section~\ref{sec:variable} follows the same order for variable coefficients with \kgnetv{}, which reuses one fitted Laplace model. Section~\ref{sec:cube} gives a three-dimensional example, the screened Poisson equation on a cube with Dirichlet and with mixed boundary conditions.

\subsection{Problem setup}
\label{sec:setup}

The two-dimensional examples solve the Poisson equation $-\Delta u = f$ with homogeneous Dirichlet conditions, for which $\Phi(\mathbf{x} - \vect{\xi}) = -\ln\|\mathbf{x} - \vect{\xi}\|/(2\pi)$, on five domains in the box $[0, 500]^2$. The domains are the square, which coincides with the box, the right isosceles triangle with vertices $(0,0)$, $(500,0)$, and $(0,500)$, the disc of radius $250$ centered at $(250, 250)$, an irregular heptagon, and a non-convex engine bracket (Appendix~\ref{app:domains}). For $q = 1$, the images of the square are the exact image system of Section~\ref{sec:lattice}, truncated to $K$ layers.

We present point load cases that test the fitted Green's function itself. On each domain, we draw $1000$ source positions uniformly and evaluate $\hat{G}(\cdot, \vect{\xi})$ at the receivers, which are the in-domain cell centers of a $64 \times 64$ or a $128 \times 128$ grid. The reference Green's function is known in closed form on the disc and in Jacobi theta functions on the square~\cite{mamode2014fundamental}. On the triangle, it follows from that of the square by one reflection in the hypotenuse, $G_\triangle(\mathbf{x}, \vect{\xi}) = G_\square(\mathbf{x}, \vect{\xi}) - G_\square(\mathbf{x}, \vect{\xi}^*)$ with $\vect{\xi}^* = (500 - \xi_2, 500 - \xi_1)$. On the heptagon and the bracket, the reference is a fine-grid finite-difference solution.

We report the errors near the boundary separately. A source is a near source if its distance to $\partial\Omega$ is below $15$, which is about four cells of the finer grid, and it is a far source otherwise. In both groups, we measure two errors. The corrector error, $\|\hat{C}(\cdot, \vect{\xi}) - C(\cdot, \vect{\xi})\|_2 / \|C(\cdot, \vect{\xi})\|_2$ with $\hat{C} := \hat{G} - \Phi$, measures the fit through the smooth part over all receivers. The masked error, $\|\hat{G}(\cdot, \vect{\xi}) - G(\cdot, \vect{\xi})\|_2 / \|G(\cdot, \vect{\xi})\|_2$, measures the Green's function itself away from its singularity, over the receivers outside a disc of radius three cells of the finer grid around the source. We summarize each error by its median and its 95th percentile over a group.

Distributed load scenarios test the solution of the boundary value problem as a whole. We take them from manufactured solutions $u = b_\Omega w$, where $b_\Omega$ is a polynomial that vanishes on $\partial\Omega$ and $w$ is a smooth profile, so that the load $f = -\Delta(b_\Omega w)$ and the reference solution are both available in closed form. Each domain has $50$ test loads, whose profiles $w_s$ are a constant plus one to five anisotropic Gaussians with random centers, widths, and amplitudes (Appendix~\ref{app:domains}). The error of the load $s$ is the relative $\ell^2$ error of the grid values over the in-domain cell centers, that is, over the index set $\mathcal{P}_0$ of~\eqref{eq:grid_norm},
\begin{equation}\label{eq:discrete_rel_l2}
    E_s = \Bigl( \sum_{i \in \mathcal{P}_0} |u_{s,i} - u_s(\mathbf{x}_i)|^2 \Big/ \sum_{i \in \mathcal{P}_0} |u_s(\mathbf{x}_i)|^2 \Bigr)^{1/2} ,
\end{equation}
where $u_{s,i}$ is the computed value at $\mathbf{x}_i$. We report the mean $E$ of $E_s$ over the $50$ loads.

We fit one model per domain and apply it to all the scenarios and grids tested. The fit uses $\max\{16, \lceil 1024/q^2 \rceil\}$ source samples per occupied cell, $2000$ collocation points, and $\tau_{\mathrm{svd}} = 10^{-12}$. We selected the partition factor $q$ and the layer count $K$ of the lattice (Section~\ref{sec:lattice}) on one fixed manufactured problem per domain (Section~\ref{sec:grid}) and on sweeps with a fixed source (Appendix~\ref{app:lattice}). These data are separate from the test loads and sources. At the singular point, the results for the test loads use the average of $\Phi$ over the grid cell (Section~\ref{sec:distributed_loads}), whereas the grid studies with one fixed load in Figs.~\ref{fig:grid_square} and~\ref{fig:grid_others} use its average over the disc of equal area.

All runs are conducted on a platform with an NVIDIA GeForce RTX 3070 GPU (8~GiB) and an AMD Ryzen~7 5800H CPU, PyTorch 2.8 with CUDA 12.6, eight CPU threads, and TF32 disabled. \kgnet{} runs in double precision. The offline cost $A$ is the median of three cold-process runs. For \kgnet{}, it covers the fit and the preparation of the transform and the scatter map, and for the learned methods, it covers the generation of the training data and the training. The online cost $b$ is the median host-to-host time per load or per source over $20$ timed batches of $50$ loads or $1000$ sources, after three warm-up batches.

\subsection{Accuracy and convergence}
\label{sec:grid}

\subsubsection{Point loads}
We first measure the accuracy of the fitted Green's function with point loads, which read $\hat{G}(\cdot, \vect{\xi})$ directly from the models. The models are $(q, K) = (16, 3)$ on the disc, $(16, 5)$ on the triangle, and $(1, 3)$ on the square, selected as in Section~\ref{sec:setup}. For comparison, we also report $q = 4$ on the disc and the triangle and $q = 16$ on the square (Table~\ref{tab:pointload_reusable}). At $q = 16$, the corrector error of the far sources is about $10^{-4}$ on the disc and the triangle, which is about $15$ times below that at $q = 4$. On the square at $q = 1$, it is below $10^{-7}$.

The error is larger near the boundary. Relative to the far sources, the corrector error of the near sources is larger by an order of magnitude on the disc and by factors of $1.1$ on the triangle and $4.2$ on the square. The masked errors of the near sources are about two orders of magnitude above their corrector errors, since they are normalized by the small values of $G(\cdot, \vect{\xi})$ near the boundary.
Near the corners, the median corrector error is $6.9 \times 10^{-7}$ for $20$ sources at the four corners of the square at $q = 1$ and $6.8 \times 10^{-4}$ for $15$ sources at the three corners of the triangle at $q = 16$.

On the non-convex bracket, the model is $(q, K) = (10, 2)$ with images in the empty cells of the box (Section~\ref{sec:images}, Appendix~\ref{app:domains}). Over $200$ sources, the median and the 95th percentile of its corrector error are $3.1 \times 10^{-2}$ and $8.9 \times 10^{-2}$.

\begin{table*}[t]
    \centering
    \footnotesize
    \setlength{\tabcolsep}{2.5pt}
    \caption{Point-load errors of the \kgnet{} models}
    \label{tab:pointload_reusable}
    \begin{tabular}{@{} llcccc @{}}
        \toprule
        & & \multicolumn{2}{c}{Far sources$^{\mathrm{a}}$} & \multicolumn{2}{c}{Near sources$^{\mathrm{b}}$} \\
        \cmidrule(lr){3-4} \cmidrule(lr){5-6}
        Domain & $(q, K)$ & \begin{tabular}[c]{@{}c@{}}Corrector,\\median\end{tabular} & \begin{tabular}[c]{@{}c@{}}Masked, median\\/ 95th\end{tabular} & \begin{tabular}[c]{@{}c@{}}Corrector,\\median\end{tabular} & \begin{tabular}[c]{@{}c@{}}Masked, median\\/ 95th\end{tabular} \\
        \midrule
        Disc     & $(16, 3)$ & $1.2 \times 10^{-4}$ & $1.4 \times 10^{-3}$ / $2.6 \times 10^{-2}$ & $1.5 \times 10^{-3}$ & $0.13$ / $4.0$ \\
        Disc     & $(4, 3)$  & $1.7 \times 10^{-3}$ & $2.3 \times 10^{-2}$ / $0.15$ & $7.3 \times 10^{-3}$ & $0.61$ / $16$ \\
        Triangle & $(16, 5)$ & $1.3 \times 10^{-4}$ & $1.8 \times 10^{-3}$ / $3.3 \times 10^{-2}$ & $1.4 \times 10^{-4}$ & $1.5 \times 10^{-2}$ / $1.3$ \\
        Triangle & $(4, 5)$  & $1.9 \times 10^{-3}$ & $2.7 \times 10^{-2}$ / $0.21$ & $3.5 \times 10^{-3}$ & $0.37$ / $6.4$ \\
        Square   & $(1, 3)$  & $8.1 \times 10^{-8}$ & $1.2 \times 10^{-6}$ / $1.0 \times 10^{-5}$ & $3.4 \times 10^{-7}$ & $4.9 \times 10^{-5}$ / $3.8 \times 10^{-4}$ \\
        Square   & $(16, 3)$ & $1.1 \times 10^{-5}$ & $1.8 \times 10^{-4}$ / $9.4 \times 10^{-4}$ & $8.8 \times 10^{-6}$ & $1.2 \times 10^{-3}$ / $1.2 \times 10^{-2}$ \\
        \bottomrule
    \end{tabular}
    \footnotetext[a]{Sources farther than $15$ from $\partial\Omega$, of $1000$ per domain; $128 \times 128$ receivers}
    \footnotetext[b]{$102$ sources on the disc, $209$ on the triangle and $104$ on the square lie within $15$ of $\partial\Omega$}
\end{table*}

\subsubsection{Sharing of the weights and reach of the images}
\label{sec:weight_sharing}

The error of a shared model combines two effects. The first is the limit of the images, which bounds the accuracy that can be reached for a single source. The second is the cost of sharing one weight vector among the sources of a cell (Section~\ref{sec:images}). To separate them, we also fit each of the $1000$ test sources on its own, with the images, the collocation points, and the solver of the shared model, which gives the best weights for that source. Far from the boundary, this per-source fit reaches a median corrector error of $1.4 \times 10^{-12}$ on the disc and $2.1 \times 10^{-7}$ on the triangle, which is about eight and three orders of magnitude below the shared model. The images therefore represent the corrector of a far source almost exactly, and the error of the shared model there is the cost of sharing.

This cost falls as $q$ grows, since each weight vector then serves fewer sources. Between $q = 4$ and $q = 16$, the median far-source error of the shared model decreases as about $q^{-1.9}$ on both domains, while the offline cost grows about thirtyfold (Table~\ref{tab:plateau_q}). On the disc, the per-source error stays at least two orders of magnitude below the shared one at every $q$, so that sharing sets the far-source error throughout.

For the near sources, the error also depends on where the corrector is singular. Continued outside the domain, the corrector is singular at the reflection of the source in the boundary. The images in the layers lie outside the bounding box, and they can approach this point only when it lies outside the bounding box as well. On the disc, the reflection is the Kelvin point, that is, the inverse of the source in the circle, and the exact corrector is the field of a single image there~\cite{jackson1999electrodynamics}. For a source close to the circle, the Kelvin point lies just outside the circle. In the directions of the corners of the bounding box, it then falls between the circle and the box, and hence inside the bounding box.

\begin{figure*}[tp]
    \centering
    \begin{subfigure}[t]{0.42\textwidth}
        \centering
        \includegraphics[width=\textwidth]{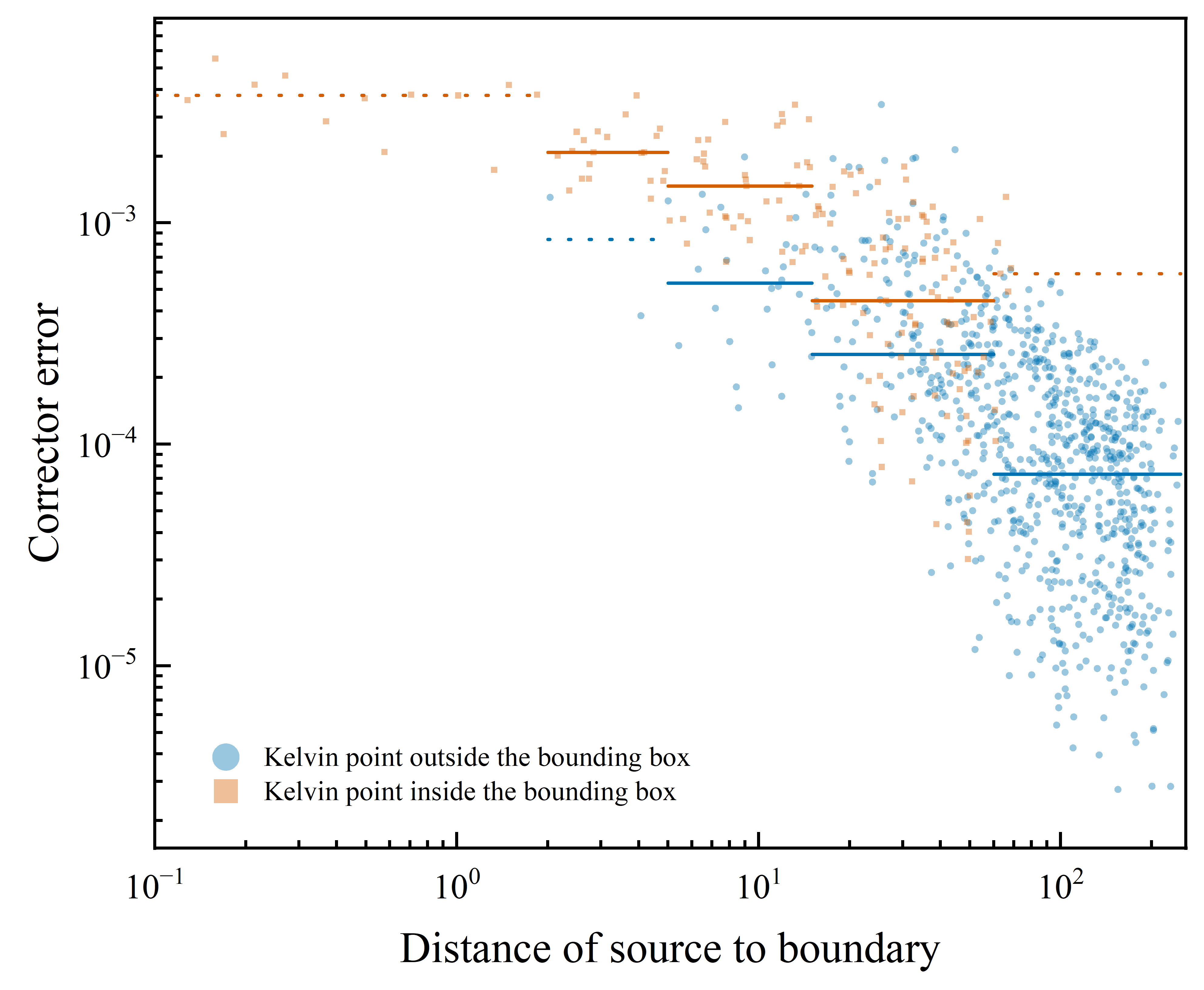}
        \caption{Corrector error on the disc, by Kelvin point}
    \end{subfigure}\hspace{0.04\textwidth}
    \begin{subfigure}[t]{0.42\textwidth}
        \centering
        \includegraphics[width=\textwidth]{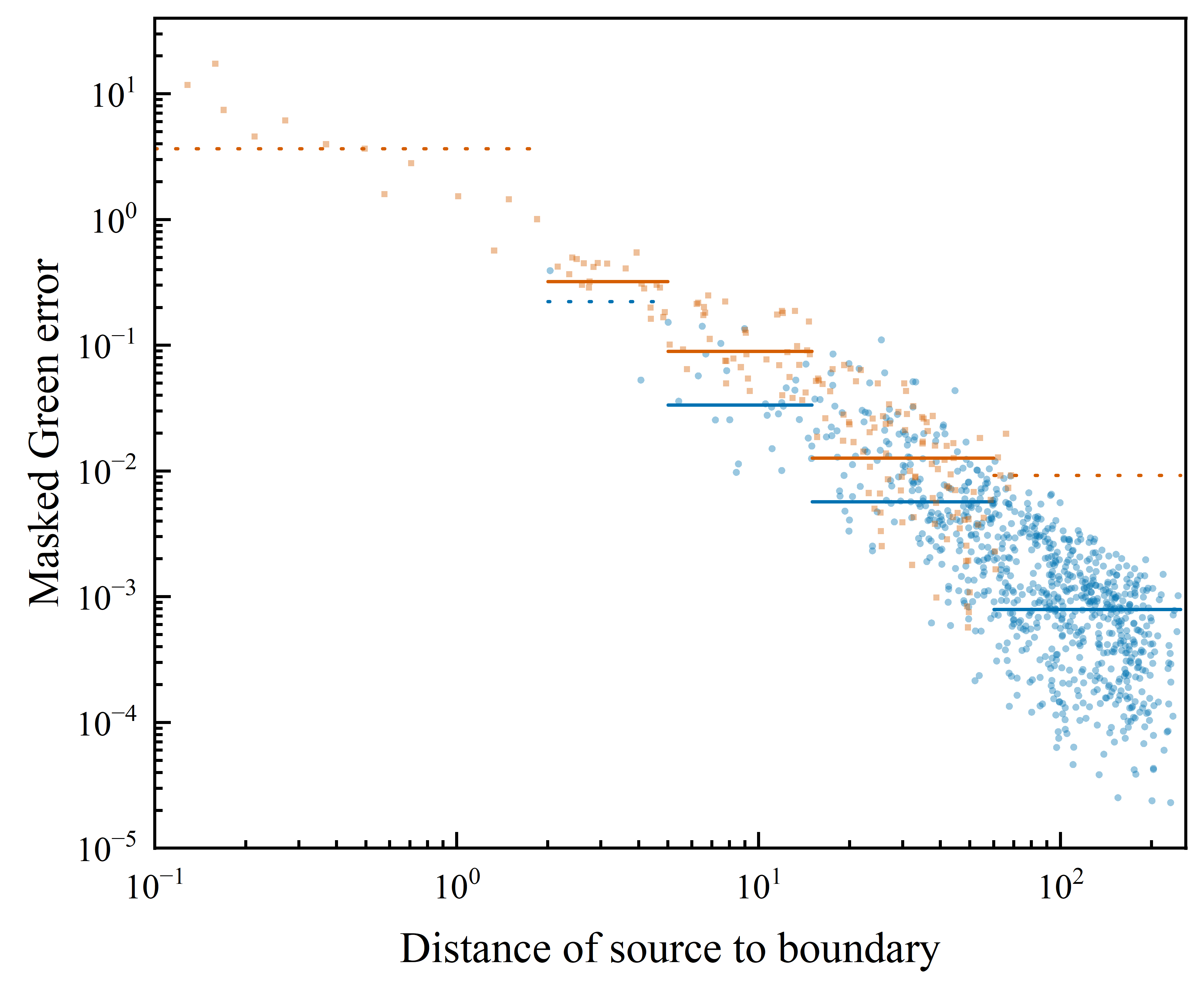}
        \caption{Masked error on the disc, same groups}
    \end{subfigure}

    \begin{subfigure}[t]{0.42\textwidth}
        \centering
        \includegraphics[width=\textwidth]{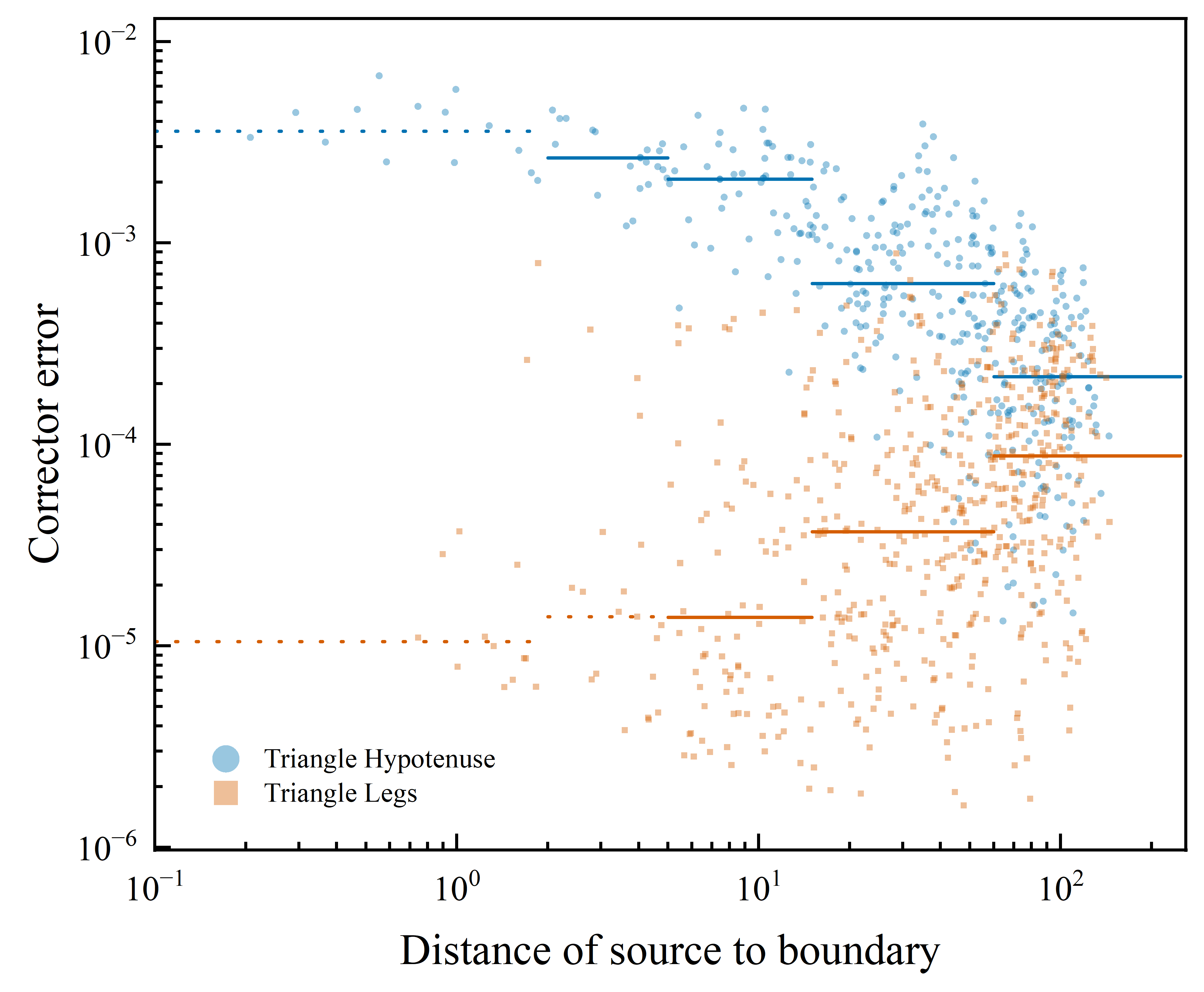}
        \caption{Triangle, by leg or hypotenuse}
    \end{subfigure}\hspace{0.04\textwidth}
    \begin{subfigure}[t]{0.42\textwidth}
        \centering
        \includegraphics[width=\textwidth]{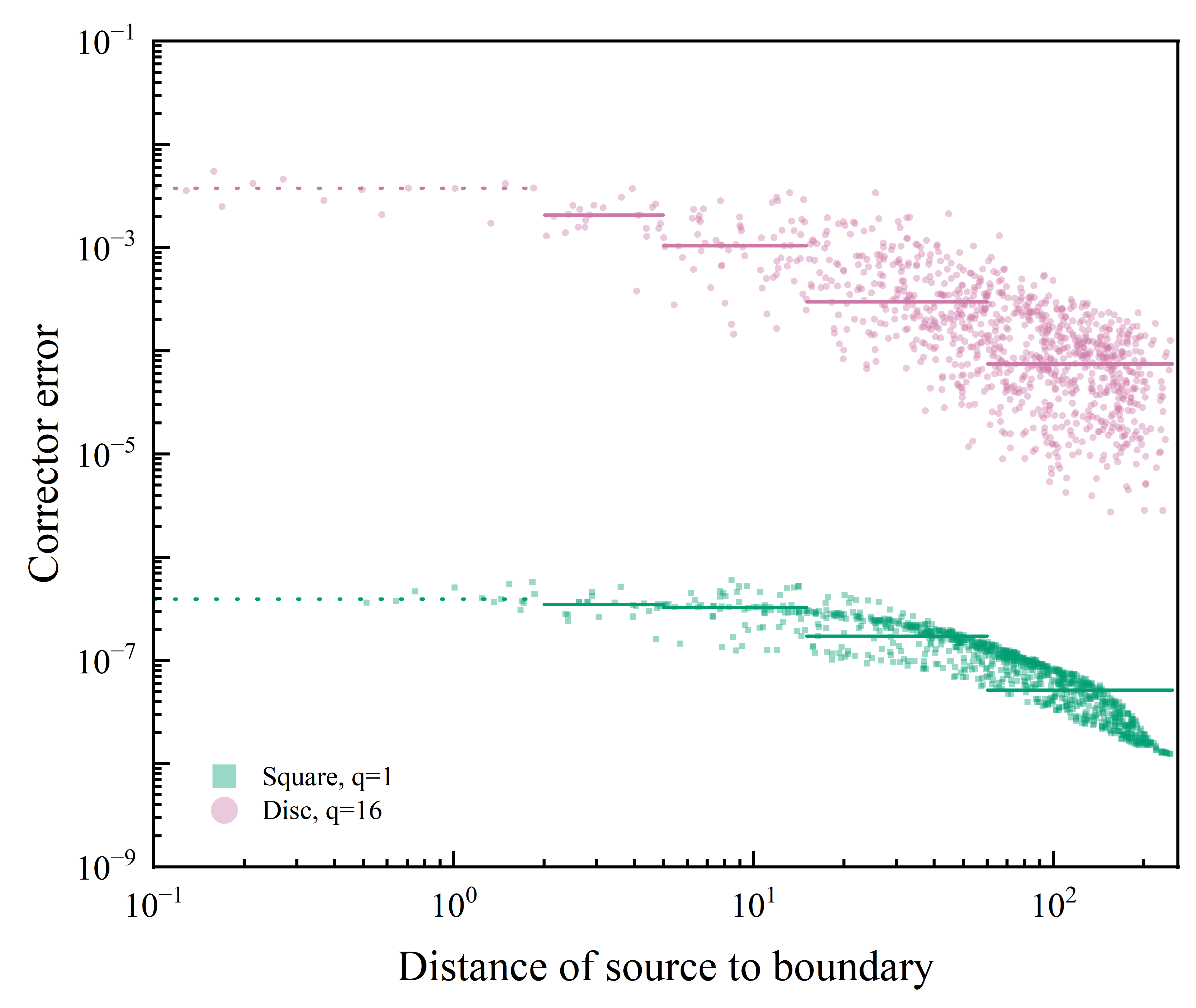}
        \caption{Corrector error on the square and the disc}
    \end{subfigure}
    \caption{Point-load errors of the shared models against the distance of the source to the boundary. Markers are sources, and segments are band medians, dotted for bands with fewer than $20$ sources. (a, b)~Disc at $(q, K) = (16, 3)$, grouped by the Kelvin point inside or outside the bounding box; (c)~triangle at $(16, 5)$, grouped by the nearest side; (d)~square at $(1, 3)$ and disc at $(16, 3)$}
    \label{fig:plateau}
\end{figure*}

Figure~\ref{fig:plateau} plots the errors of the shared models against the distance of the source to the boundary. In Fig.~\ref{fig:plateau}a, the disc sources whose Kelvin point lies inside the bounding box have higher corrector errors than the others in every distance band, and about three times higher at distances between $5$ and $15$. Figure~\ref{fig:plateau}b shows the same ordering for the masked error, which grows toward the boundary.

On the triangle and the square, part or all of the boundary lies on the faces of the bounding box. On the triangle, the reflection of a source in a leg, which lies on a face of the bounding box, is one of the images, whereas its reflection $\vect{\xi}^*$ in the hypotenuse (Section~\ref{sec:setup}) lies inside the bounding box. The near sources closest to the hypotenuse have median corrector errors more than two orders of magnitude above those closest to a leg, and the two groups approach each other as the distance to the boundary grows (Fig.~\ref{fig:plateau}c). On the square at $q = 1$, the reflections of a source in all four sides are images, and the median corrector error stays below $4 \times 10^{-7}$ at every distance to the boundary. On the disc at $q = 16$, in contrast, it rises from $7.5 \times 10^{-5}$ for the sources farther than $60$ from the boundary to $3.8 \times 10^{-3}$ for those within $2$ of it (Fig.~\ref{fig:plateau}d).

The per-source fit reduces the near-boundary errors far less than those of the far sources. Its median corrector error is $2$ times lower than that of the shared model for the near sources of the triangle closest to the hypotenuse and $20$ times lower for the near sources of the disc. Away from the boundary, the error of a shared model therefore comes from the sharing of the weights. Near a boundary that does not lie on the faces of the bounding box, it comes from the reflection of the source, which lies inside the bounding box and out of reach of the images in the layers.

\begin{table*}[t]
    \centering
    \footnotesize
    \setlength{\tabcolsep}{4.5pt}
    \caption{Accuracy plateau against the partition factor $q$}
    \label{tab:plateau_q}
    \begin{tabular}{@{} r ccc ccc c @{}}
        \toprule
        & \multicolumn{3}{c}{Disc, $K = 3$} & \multicolumn{3}{c}{Triangle, $K = 5$} & Square, $K = 3$ \\
        \cmidrule(lr){2-4} \cmidrule(lr){5-7} \cmidrule(lr){8-8}
        $q$ & $E$$^{\mathrm{a}}$ & Far median$^{\mathrm{b}}$ & $A$ (s)$^{\mathrm{c}}$ & $E$$^{\mathrm{a}}$ & Far median$^{\mathrm{b}}$ & $A$ (s)$^{\mathrm{c}}$ & $E$$^{\mathrm{a}}$ \\
        \midrule
        $1$  & $6.4 \times 10^{-2}$ & $6.2 \times 10^{-3}$ & $1.4$ & $0.13$ & $9.1 \times 10^{-3}$ & $2.8$ & $5.4 \times 10^{-5}$ \\
        $2$  & $3.5 \times 10^{-2}$ & $4.6 \times 10^{-3}$ & $1.7$ & $6.1 \times 10^{-2}$ & $5.9 \times 10^{-3}$ & $3.4$ & $9.9 \times 10^{-5}$ \\
        $4$  & $1.0 \times 10^{-2}$ & $1.6 \times 10^{-3}$ & $3.0$ & $2.0 \times 10^{-2}$ & $1.9 \times 10^{-3}$ & $6.9$ & $2.7 \times 10^{-4}$ \\
        $8$  & $2.4 \times 10^{-3}$ & $5.1 \times 10^{-4}$ & $13$  & $4.4 \times 10^{-3}$ & $5.3 \times 10^{-4}$ & $29$  & $2.3 \times 10^{-4}$ \\
        $16$ & $2.8 \times 10^{-4}$ & $1.1 \times 10^{-4}$ & $98$  & $7.0 \times 10^{-4}$ & $1.4 \times 10^{-4}$ & $220$ & $6.9 \times 10^{-5}$ \\
        \bottomrule
    \end{tabular}
    \footnotetext[a]{Mean relative $\ell^2$ error $E$ over the $50$ test loads at $M = 256$, with $K$ fixed for each domain}
    \footnotetext[b]{Median corrector error of the far sources among the first $200$ test sources; $256 \times 256$ receivers}
    \footnotetext[c]{Offline cost of the fit and preparation}
\end{table*}

\subsubsection{Distributed loads and the grid}
\begin{figure*}[t]
    \centering
    \begin{subfigure}[b]{0.48\textwidth}
        \centering
        \includegraphics[width=\textwidth]{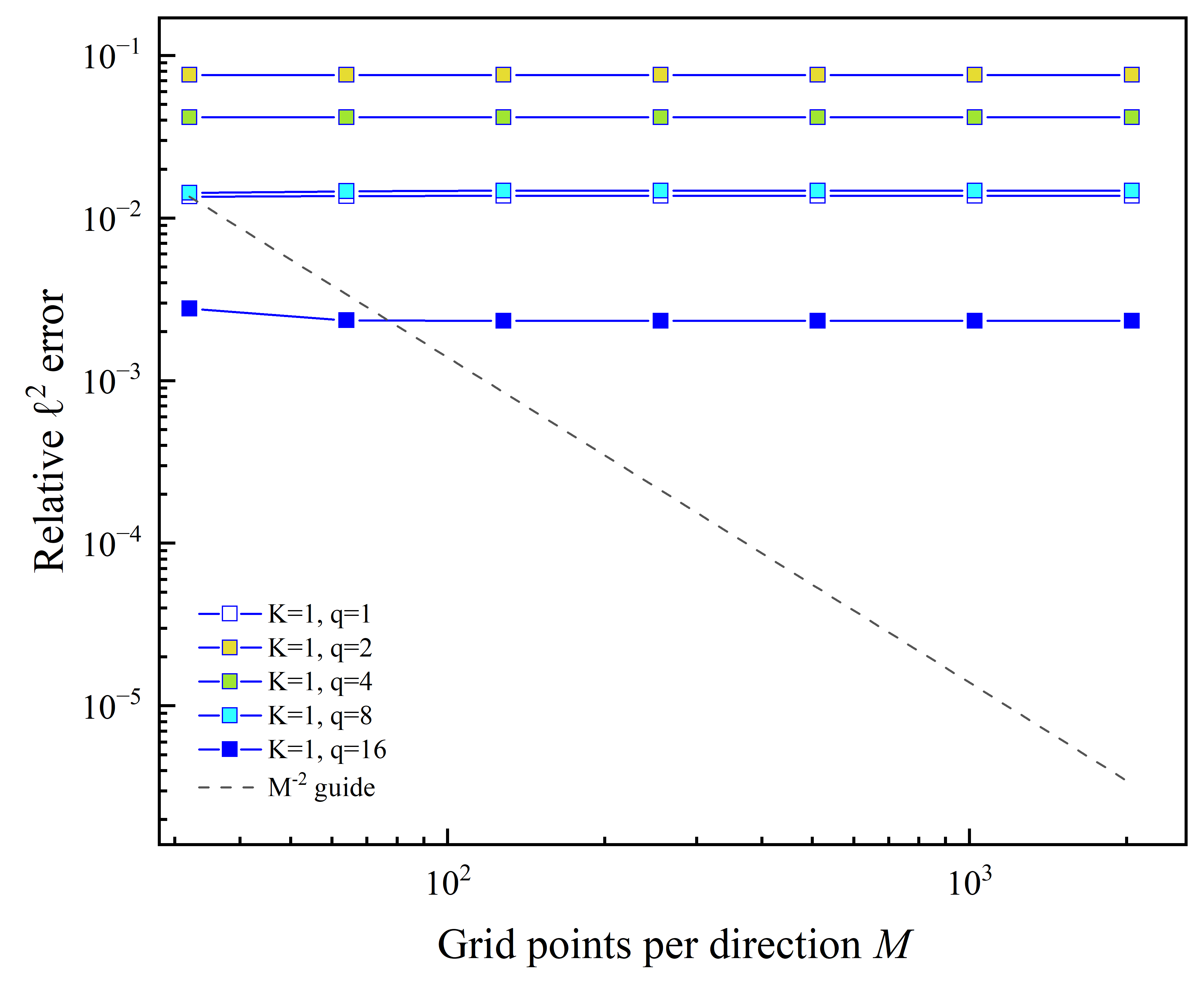}
        \caption{$K = 1$}
    \end{subfigure}\hfill
    \begin{subfigure}[b]{0.48\textwidth}
        \centering
        \includegraphics[width=\textwidth]{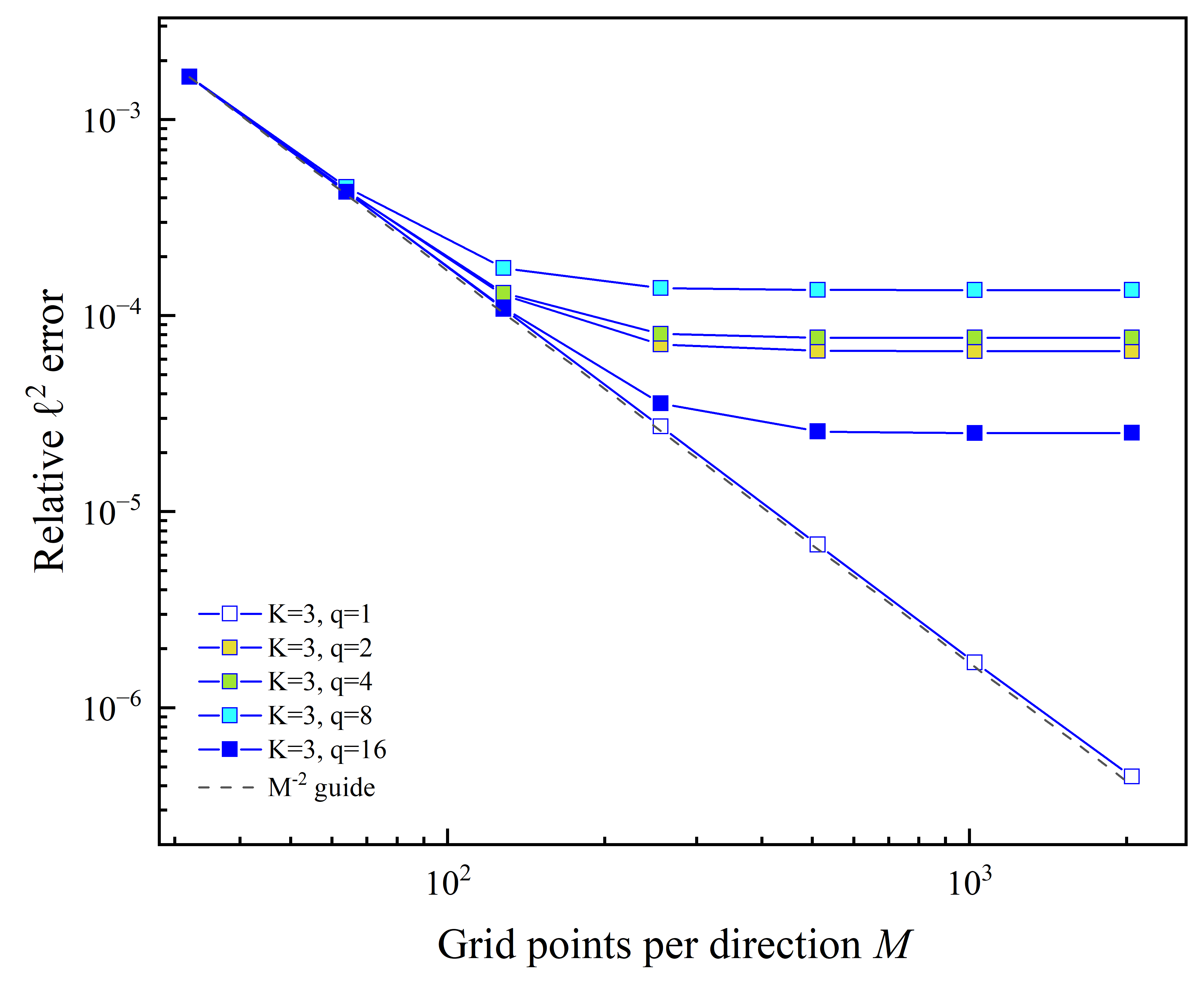}
        \caption{$K = 3$}
    \end{subfigure}
    \caption{Grid convergence on the square for one manufactured load, with $q = 1$ (circles), $2$ (squares), $4$ (triangles), $8$ (diamonds) and $16$ (inverted triangles). The dashed line has slope $M^{-2}$}
    \label{fig:grid_square}
\end{figure*}

A distributed load adds the quadrature error of the grid to the fit error of $\hat{G}$. Figure~\ref{fig:grid_square} shows the relative $\ell^2$ error $E_s$ of one fixed manufactured load on the square against the number $M$ of grid points per direction, for $K = 1$ and $K = 3$ and for $q$ from $1$ to $16$. For $q = 1$, the images of the square are the exact image system (Section~\ref{sec:setup}). With one layer, the error stays at $1.4 \times 10^{-2}$ from $M = 64$ to $M = 2048$, which is the level of the fit error. With three layers, it falls from $1.65 \times 10^{-3}$ at $M = 32$ to $4.46 \times 10^{-7}$ at $M = 2048$. This is a factor of about four per doubling of $M$, which is the second-order rate of the quadrature error in Theorem~\ref{thm:quadrature}. The curves for $K = 5$ and $K = 7$ coincide with that for $K = 3$, and so $K = 3$ suffices.

With $K = 3$, a partition factor $q > 1$ acts on the square in two ways. The lattice holds fewer of the exact reflections, since $K$ layers of cells reach $K/q$ box widths beyond each face (Section~\ref{sec:images}), and the approximate images that replace them carry shared weights, whose error falls as $q$ grows. At $M = 2048$, the error rises from $4.46 \times 10^{-7}$ at $q = 1$ to $1.35 \times 10^{-4}$ at $q = 8$ and falls to $2.5 \times 10^{-5}$ at $q = 16$ (Fig.~\ref{fig:grid_square}). The square therefore uses $q = 1$. On the other domains, every $q$ gives an approximate image system, and we use the largest $q$ with an acceptable fit cost, $q = 16$ (Section~\ref{sec:cost}).

On the disc, the triangle, and the heptagon at $q = 16$, the error falls at second order with $M$ until it reaches the level of the fit error. This level is about $3 \times 10^{-4}$ on the disc at $K = 3$, and $10^{-3}$ on the triangle and $3.5 \times 10^{-4}$ on the heptagon at $K = 5$ (Fig.~\ref{fig:grid_others} in Appendix~\ref{app:lattice}), and Section~\ref{sec:s_grid_refinement} of Online Resource~1 gives the other values of $K$. On the non-convex bracket, the discrepancy with the finite-difference reference levels off near $10^{-2}$. The mean error $E$ over the $50$ test loads levels off in the same way (Table~\ref{tab:kgnet_cost} in Section~\ref{sec:cost}), and at $M = 256$ it decreases as about $q^{-2.5}$ between $q = 4$ and $q = 16$ (Table~\ref{tab:plateau_q}). On fine grids, the fit error of $\hat{G}$ therefore sets the error of a distributed load, and the partition factor $q$ controls it.

\subsubsection{Nonzero Dirichlet data}
The examples above have homogeneous Dirichlet data. Nonzero data are treated by the lift $u = u_b + u_0$ of Section~\ref{sec:boundary_data}. On the disc, we prescribe Dirichlet data that are a non-polynomial function on the circle and whose contribution to $u$ has the same size as that of the load. The lift $u_b$ is the harmonic extension of these data, which we compute from the Fourier series of their samples on the circle.
The relative $\ell^2$ error of $u$ is then $4.4 \times 10^{-3}$ at $(q, K) = (4, 3)$ and $1.5 \times 10^{-4}$ at $(16, 3)$, which is of the same order as the errors for homogeneous data in Table~\ref{tab:kgnet_cost}.

For comparison, we also apply the Dirichlet data $u_D = x_1^2 - x_2^2 + 0.3 x_1 x_2 + 5$ directly through the Dirichlet integral of~\eqref{eq:representation}, with $\hat{G}$ in place of $G$. In this integral, we take the normal derivatives of the image terms in closed form and integrate the term of $\Phi$ against a trigonometric interpolant of $u_D$ on the circle. The relative $\ell^2$ error of $u$ is then $0.13$ at $(4, 3)$ and ranges from $0.06$ to $0.08$ at $(16, 3)$. The lift therefore carries the accuracy for homogeneous data over to nonzero Dirichlet data, whereas the direct integral does not.

\subsection{Symmetry and continuity of the fitted Green's function}
\label{sec:structural}

The fit~\eqref{eq:least_squares} imposes the boundary conditions on $\hat{G}(\cdot, \vect{\xi})$ as a function of the field point, whereas $\hat{G}$ depends on the source through the shared weights of its cell and the images that move with it (Section~\ref{sec:approximator}). We therefore examine two properties of the exact Green's function in the source variable on the models of Section~\ref{sec:grid}. The first is the symmetry $G(\mathbf{x}, \vect{\xi}) = G(\vect{\xi}, \mathbf{x})$ of the self-adjoint Laplacian, and the second is the continuity of $G$ in $\vect{\xi}$.

We measure the symmetry by the asymmetry $|\hat{G}(\mathbf{x}, \vect{\xi}) - \hat{G}(\vect{\xi}, \mathbf{x})|$ over random pairs of points in $\Omega$, and we normalize it in two ways (Table~\ref{tab:symmetry}). The first is by $|G(\mathbf{x}, \vect{\xi})|$. The second is by the corrector scale $\max_{\mathbf{x}} |C(\mathbf{x}, \vect{\xi})|$, which separates the effect of the small values of $G$ near the boundary and allows a comparison with the corrector errors of Section~\ref{sec:grid}. For the pairs with one point near the boundary, where $|G|$ is small, the asymmetry relative to $|G|$ is large, and these pairs set the 95th percentiles and the maxima on every domain. Relative to the corrector scale, the median for every model lies below the median corrector error of the far sources for the same model (Table~\ref{tab:pointload_reusable}). The asymmetry decreases as $q$ grows on the disc and the triangle, and it is smallest on the square at $q = 1$. The symmetry of $\hat{G}$ therefore holds to the level of its fit error.

\begin{table*}[t]
    \centering
    \footnotesize
    \setlength{\tabcolsep}{4pt}
    \caption{Symmetry of the \kgnet{} models}
    \label{tab:symmetry}
    \begin{tabular}{@{} llcccccc @{}}
        \toprule
        & & \multicolumn{3}{c}{Relative to $|G|$$^{\mathrm{a}}$} & \multicolumn{3}{c}{Relative to the corrector scale$^{\mathrm{b}}$} \\
        \cmidrule(lr){3-5} \cmidrule(lr){6-8}
        Domain & $(q, K)$ & Median & 95th perc. & Maximum & Median & 95th perc. & Maximum \\
        \midrule
        Disc     & $(4, 3)$  & $3.9 \times 10^{-2}$ & $1.9$ & $1.8 \times 10^{2}$ & $6.1 \times 10^{-4}$ & $6.2 \times 10^{-3}$ & $4.1 \times 10^{-2}$ \\
        Disc     & $(16, 3)$ & $3.0 \times 10^{-3}$ & $0.19$ & $25$ & $4.2 \times 10^{-5}$ & $5.7 \times 10^{-4}$ & $8.1 \times 10^{-3}$ \\
        Triangle & $(4, 5)$  & $0.13$ & $3.9$ & $2.2 \times 10^{3}$ & $5.3 \times 10^{-4}$ & $9.3 \times 10^{-3}$ & $6.0 \times 10^{-2}$ \\
        Triangle & $(16, 5)$ & $9.2 \times 10^{-3}$ & $1.0$ & $1.2 \times 10^{3}$ & $3.6 \times 10^{-5}$ & $7.5 \times 10^{-4}$ & $1.8 \times 10^{-2}$ \\
        Square   & $(1, 3)$  & $7.4 \times 10^{-7}$ & $1.1 \times 10^{-4}$ & $3.2 \times 10^{-2}$ & $9.2 \times 10^{-9}$ & $4.6 \times 10^{-8}$ & $1.2 \times 10^{-7}$ \\
        Square   & $(16, 3)$ & $5.2 \times 10^{-4}$ & $8.1 \times 10^{-2}$ & $20$ & $5.9 \times 10^{-6}$ & $4.7 \times 10^{-5}$ & $5.3 \times 10^{-4}$ \\
        \bottomrule
    \end{tabular}
    \footnotetext[a]{Asymmetry relative to $|G(\mathbf{x}, \vect{\xi})|$, over $2000$ random pairs per model}
    \footnotetext[b]{Asymmetry relative to $\max_{\mathbf{x}} |C(\mathbf{x}, \vect{\xi})|$}
\end{table*}

We examine the continuity in the source across the faces between neighboring occupied cells, where the weights of~\eqref{eq:G_hat_full} change from one cell to the next. On the square, the model at $q = 1$ has a single cell, and so we measure the jump at $(q, K) = (16, 3)$. With $\vect{\xi}^\pm$ at a distance of $10^{-6}$ on either side of a face, we evaluate the relative jump $|\hat{G}(\mathbf{x}, \vect{\xi}^+) - \hat{G}(\mathbf{x}, \vect{\xi}^-)| / |G(\mathbf{x}, \vect{\xi})|$ at $200$ face points and $2000$ receivers per model. At $q = 16$, its median is $2.7 \times 10^{-3}$ on the disc, $6.6 \times 10^{-3}$ on the triangle, and $6.9 \times 10^{-4}$ on the square, which is of the same order as the median asymmetry relative to $|G|$ in Table~\ref{tab:symmetry}. At $q = 4$, the jump and the asymmetry are both more than $10$ times larger on the disc and the triangle. Note that the cell faces have zero area in the domain, so that the jump does not change the convolution of a distributed load.

\subsection{Computational cost}
\label{sec:cost}

Table~\ref{tab:kgnet_cost} gives the offline cost $A$ and the per-load cost $b$ of the models of Section~\ref{sec:grid}. The fit of Section~\ref{sec:fit} computes one truncated singular value decomposition per occupied cell on the boundary collocation points, and both the number of cells and the number $N_{q,K}$ of images per source grow with $q$. The grid enters $A$ only through the preparation of the transform and the scatter map. The offline cost therefore rises from seconds for $q \le 4$ to a few minutes at $q = 16$, and it changes little with $M$. At $q = 16$, a profile with GPU synchronization attributes $84\%$ of $A$ on the disc and $80\%$ on the triangle to the singular value decompositions of the compressed cell matrices, so that the fit of the cells dominates the offline cost.

In the online stage, a point load costs less than $1$~ms per source in a batched evaluation at $64 \times 64$ receivers and at most $3.1$~ms at $128 \times 128$. A distributed load costs the scatter and one convolution on the padded lattice of Section~\ref{sec:distributed_loads}, and its per-load cost $b$ grows with the number of grid points (Table~\ref{tab:kgnet_cost}).

The fitted weights occupy less than $1$~MiB. The scatter map serves every load on a given grid and is cached, and its memory grows with the grid. It reaches $108$~MiB on the triangle at $(q, K) = (16, 5)$ and $M = 128$, and $0.92$ and $1.7$~GiB on the disc and the triangle at $M = 512$. When the map is instead rebuilt for every load, this memory is not needed, and the per-load cost becomes $1.1$ to $5$ times larger.

\begin{table*}[t]
    \centering
    \footnotesize
    \setlength{\tabcolsep}{5pt}
    \caption{Accuracy and cost of the \kgnet{} models}
    \label{tab:kgnet_cost}
    \begin{tabular}{@{} llrccc @{}}
        \toprule
        Domain & $(q, K)$ & $M$ & $E$$^{\mathrm{a}}$ & $A$ (s)$^{\mathrm{b}}$ & $b$ (ms)$^{\mathrm{c}}$ \\
        \midrule
        Disc     & $(16, 3)$ & $64$  & $8.9 \times 10^{-4}$ & $101$ & $0.14$ \\
                 &           & $128$ & $3.6 \times 10^{-4}$ & $97$  & $0.50$ \\
                 &           & $256$ & $2.8 \times 10^{-4}$ & $98$  & $1.9$ \\
                 &           & $512$ & $2.8 \times 10^{-4}$ & $99$  & $12.8$ \\
        Disc     & $(4, 3)$  & $64$ to $512$ & $1.0 \times 10^{-2}$ & $3.2$ to $4.4$ & $0.11$ to $6.6$ \\
        Triangle & $(16, 5)$ & $64$  & $1.3 \times 10^{-3}$ & $226$ & $0.22$ \\
                 &           & $128$ & $7.3 \times 10^{-4}$ & $208$ & $0.77$ \\
                 &           & $256$ & $7.0 \times 10^{-4}$ & $207$ & $3.2$ \\
                 &           & $512$ & $7.1 \times 10^{-4}$ & $208$ & $14.7$ \\
        Triangle & $(16, 3)$ & $128$ to $512$ & $8.9 \times 10^{-4}$ to $9.1 \times 10^{-4}$ & $77$ to $80$ & $0.51$ to $13.4$ \\
        Square   & $(1, 3)$  & $64$  & $8.4 \times 10^{-4}$ & $2.6$ & $0.30$ \\
                 &           & $512$ & $1.3 \times 10^{-5}$ & $3.7$ & $23.9$ \\
        \bottomrule
    \end{tabular}
    \footnotetext[a]{Mean over the $50$ test loads}
    \footnotetext[b]{Fit and preparation}
    \footnotetext[c]{Scatter map cached}
\end{table*}

\subsection{Comparison with learned methods}
\label{sec:learned_distributed}

We compare \kgnet{} with three learned methods on the test loads and sources of Section~\ref{sec:setup} and on the same workstation. Geo-FNO~\cite{li2023geofno} represents neural operators on general geometries, and on the square we add a plain FNO~\cite{li2021fourier}. The singularity-encoded Green's function of \citet{sun2026singularity} is the learned Green's function closest to \kgnet{}, since it encodes the singular part and is fitted to the equation alone.

The neural operators learn from exact labels on the $64 \times 64$ grid, so that the comparison is not affected by the errors of their training data. For distributed loads, the labels are the manufactured solutions of $1000$ loads per domain. For point loads, they are the correctors of the reference Green's functions of Section~\ref{sec:setup} for $1000$ source positions per domain. We select each distributed-load architecture by its validation error on these labels and train it with three seeds in single precision (Appendix~\ref{app:baselines}).

We retrain the network of \citet{sun2026singularity} from its authors' code, and it passes a check against their logged test error (Appendix~\ref{app:sun}). This network is trained on the unit disc and mapped to our disc by scaling, under which the Dirichlet Green's function of the Laplacian is invariant, and so we compare it on the disc. The offline costs of all methods exclude the selection of parameters.
For reference, the fits of the $48$ distinct configurations in the sweep of Section~\ref{sec:variable} sum to about $34$ minutes for \kgnet{}, and the training runs of the $22$ candidate architectures of the neural operators sum to about $11$ hours.

For point loads, we measure the corrector errors at the $64 \times 64$ receivers (Table~\ref{tab:learned_point}). At a lower offline cost, the median corrector error of \kgnet{} at $q = 16$ is $6$ to $125$ times lower than that of Geo-FNO, and its 95th percentile is $1.3$ to $62$ times lower. On the square at $q = 1$, both are about $10^{4}$ times lower. Against the network of \citet{sun2026singularity} on the disc, the median of \kgnet{} is $21$ times lower and the 95th percentile is $3.4$ times lower.

The advantage over the network of \citet{sun2026singularity} is largest away from the boundary. At the $128 \times 128$ receivers, the median of \kgnet{} is $40$ times lower than that of the network for the sources farther than $60$ from the boundary. Near the boundary, the corrector error of \kgnet{} rises (Section~\ref{sec:grid}), and its median is $2$ times lower than that of the network for the sources within $2$ of the boundary. For point loads, \kgnet{} is therefore more accurate than both learned methods on every domain tested.

\begin{table*}[t]
    \centering
    \footnotesize
    \setlength{\tabcolsep}{4pt}
    \caption{Point loads against learned methods}
    \label{tab:learned_point}
    \begin{tabular}{@{} lllccrrl @{}}
        \toprule
        Domain & Method & Configuration & Median$^{\mathrm{a}}$ & 95th perc.$^{\mathrm{a}}$ & $A$ (s) & $b$ (ms)$^{\mathrm{b}}$ & Precision \\
        \midrule
        \multirow{3}{*}{Disc}
          & \kgnet{} & $(16, 3)$ & $1.4 \times 10^{-4}$ & $1.7 \times 10^{-3}$ & $96$ & $0.68$ & fp64 \\
          & Geo-FNO & width 32, 12 modes & $8.5 \times 10^{-4}$ & $2.2 \times 10^{-3}$ & $274$ & $0.59$ & fp32 \\
          & Sun et al. & original & $2.9 \times 10^{-3}$ & $5.8 \times 10^{-3}$ & $36\,784$ & $0.80$ & fp64 \\
        \midrule
        \multirow{3}{*}{Square}
          & \kgnet{} & $(1, 3)$ & $9.2 \times 10^{-8}$ & $3.5 \times 10^{-7}$ & $2.0$ & $0.24$ & fp64 \\
          & \kgnet{} & $(16, 3)$ & $1.0 \times 10^{-5}$ & $4.9 \times 10^{-5}$ & $98$ & $0.84$ & fp64 \\
          & Geo-FNO & width 32, 12 modes & $1.3 \times 10^{-3}$ & $3.0 \times 10^{-3}$ & $190$ & $0.67$ & fp32 \\
        \midrule
        \multirow{2}{*}{Triangle}
          & \kgnet{} & $(16, 5)$ & $1.2 \times 10^{-4}$ & $2.0 \times 10^{-3}$ & $206$ & $0.79$ & fp64 \\
          & Geo-FNO & width 32, 12 modes & $1.4 \times 10^{-3}$ & $3.8 \times 10^{-3}$ & $389$ & $0.45$ & fp32 \\
        \bottomrule
    \end{tabular}
    \footnotetext[a]{Corrector error, $1000$ sources, $64 \times 64$ receivers}
    \footnotetext[b]{Per source, in batches of $1000$}
\end{table*}

For distributed loads, we compare the errors at $M = 64$, which is the grid on which the neural operators are trained (Table~\ref{tab:learned_distributed}). The mean error of \kgnet{} at $q = 16$ is $10$ times lower than that of Geo-FNO on the disc, $19$ times lower on the square, and $1.3$ times lower on the triangle. The errors of Geo-FNO vary between its seeds, most on the square. Its best seed reaches the error of \kgnet{} on the triangle and has $2.2$ to $3.4$ times that error on the other two domains. The plain FNO on the square has $3.5$ times the error of \kgnet{} at $q = 1$, and the network of \citet{sun2026singularity} on the disc has $42$ times that of \kgnet{} at $q = 16$.

We also test the effect of the grid. The FNO is trained and tested at $M = 128$ as well, and the network of \citet{sun2026singularity} is also evaluated at $M = 128$. The error of the FNO is $3.0 \times 10^{-3}$, which is close to its value at $M = 64$, and that of the network equals its value at $M = 64$, whereas the error of \kgnet{} falls with $M$ (Section~\ref{sec:grid}). At $M = 128$, \kgnet{} on the disc is $103$ times more accurate than the network of \citet{sun2026singularity}. The advantage of \kgnet{} over the FNO and over this network therefore grows with the grid.

\begin{table*}[t]
    \centering
    \footnotesize
    \setlength{\tabcolsep}{3.5pt}
    \caption{Distributed loads against learned methods at $M = 64$}
    \label{tab:learned_distributed}
    
    \begin{tabular}{@{} llllrrl @{}}
        \toprule
        Domain & Method & Configuration & $E$$^{\mathrm{a}}$ & $A$ (s) & $b$ (ms) & \begin{tabular}[c]{@{}l@{}}Parameters,\\precision\end{tabular} \\
        \midrule
        \multirow{4}{*}{Disc}
          & \kgnet{} & $(16, 3)$ & $8.9 \times 10^{-4}$ & $101$ & $0.14$ & \begin{tabular}[c]{@{}l@{}}$< 1$~MiB,\\fp64\end{tabular} \\
          & \kgnet{} & $(4, 3)$  & $1.0 \times 10^{-2}$ & $3.6$ & $0.11$ & fp64 \\
          & Geo-FNO & \begin{tabular}[c]{@{}l@{}}width 32,\\16 modes\end{tabular} & \begin{tabular}[c]{@{}l@{}}$9.0 \times 10^{-3}$\\$[3.0 \times 10^{-3}, 2.1 \times 10^{-2}]$\end{tabular} & $1429$ & $0.53$ & \begin{tabular}[c]{@{}l@{}}$5.3 \times 10^{6}$,\\fp32\end{tabular} \\
          & Sun et al. & original & $3.7 \times 10^{-2}$ & $36\,784$ & $50$$^{\mathrm{b}}$ & \begin{tabular}[c]{@{}l@{}}$1.0 \times 10^{4}$,\\fp64\end{tabular} \\
        \midrule
        \multirow{4}{*}{Square}
          & \kgnet{} & $(1, 3)$ & $8.4 \times 10^{-4}$ & $2.6$ & $0.30$ & fp64 \\
          & \kgnet{} & $(16, 3)$ & $8.4 \times 10^{-4}$ & $118$ & $0.14$ & fp64 \\
          & Geo-FNO & \begin{tabular}[c]{@{}l@{}}width 32,\\20 modes\end{tabular} & \begin{tabular}[c]{@{}l@{}}$1.6 \times 10^{-2}$\\$[1.8 \times 10^{-3}, 3.4 \times 10^{-2}]$\end{tabular} & $2113$ & $0.71$ & \begin{tabular}[c]{@{}l@{}}$8.3 \times 10^{6}$,\\fp32\end{tabular} \\
          & FNO & \begin{tabular}[c]{@{}l@{}}width 64,\\16 modes\end{tabular} & \begin{tabular}[c]{@{}l@{}}$2.9 \times 10^{-3}$\\$[2.9 \times 10^{-3}, 3.1 \times 10^{-3}]$\end{tabular} & $1602$ & $0.45$ & \begin{tabular}[c]{@{}l@{}}$1.7 \times 10^{7}$,\\fp32\end{tabular} \\
        \midrule
        \multirow{3}{*}{Triangle}
          & \kgnet{} & $(16, 5)$ & $1.3 \times 10^{-3}$ & $226$ & $0.22$ & fp64 \\
          & \kgnet{} & $(4, 5)$  & $1.9 \times 10^{-2}$ & $7.1$ & $0.19$ & fp64 \\
          & Geo-FNO & \begin{tabular}[c]{@{}l@{}}width 32,\\16 modes\end{tabular} & \begin{tabular}[c]{@{}l@{}}$1.8 \times 10^{-3}$\\$[1.4 \times 10^{-3}, 2.4 \times 10^{-3}]$\end{tabular} & $1159$ & $0.44$ & \begin{tabular}[c]{@{}l@{}}$5.3 \times 10^{6}$,\\fp32\end{tabular} \\
        \bottomrule
    \end{tabular}
    \footnotetext[a]{Mean over the $50$ test loads, and for the neural operators the mean of three seeds with the range in brackets}
    \footnotetext[b]{Direct summation over all grid pairs}
\end{table*}

\begin{figure*}[tp]
    \centering
    \begin{subfigure}[t]{0.42\textwidth}
        \centering
        \includegraphics[width=\textwidth]{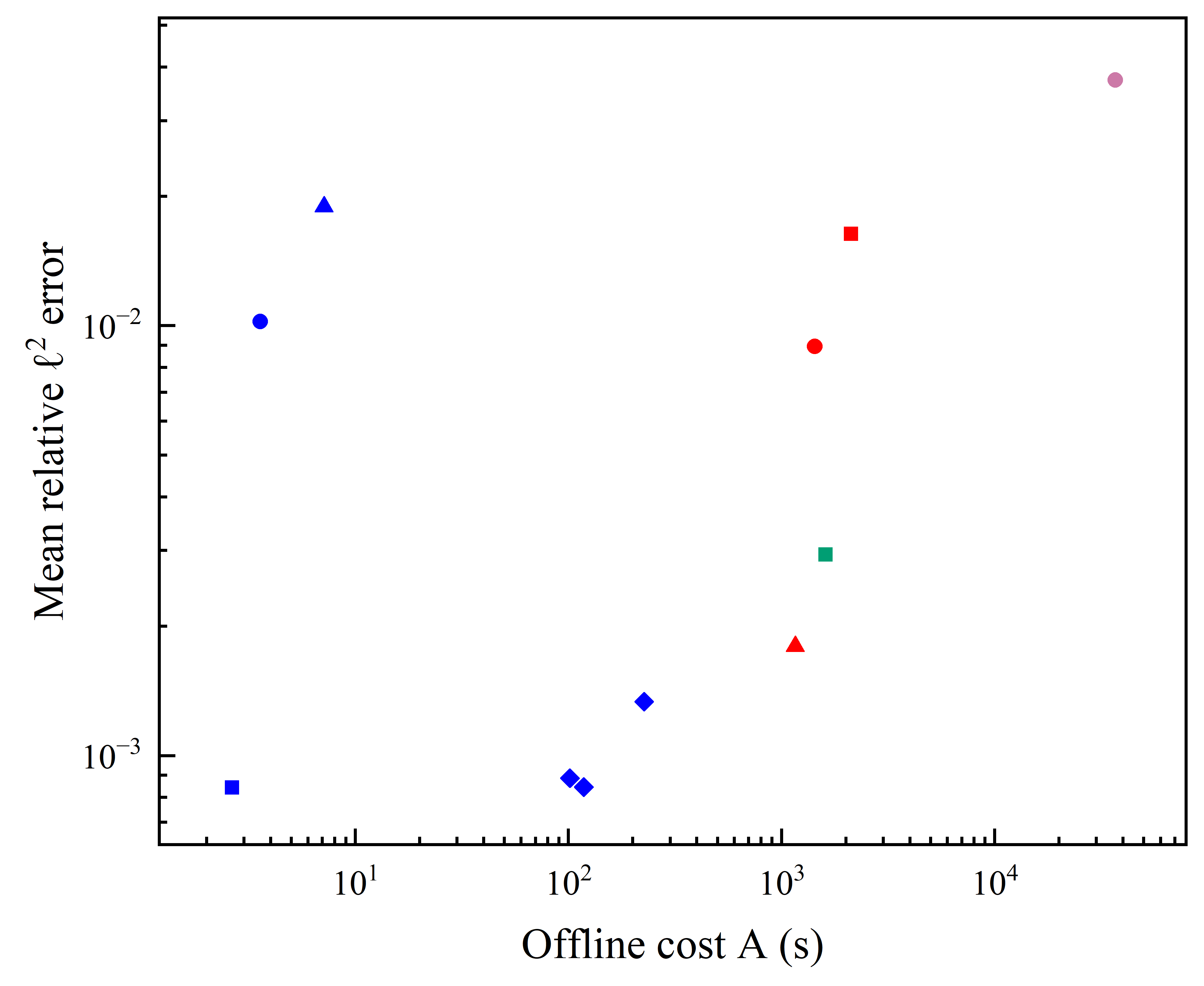}
        \caption{Offline cost, distributed loads}
    \end{subfigure}\hspace{0.04\textwidth}
    \begin{subfigure}[t]{0.42\textwidth}
        \centering
        \includegraphics[width=\textwidth]{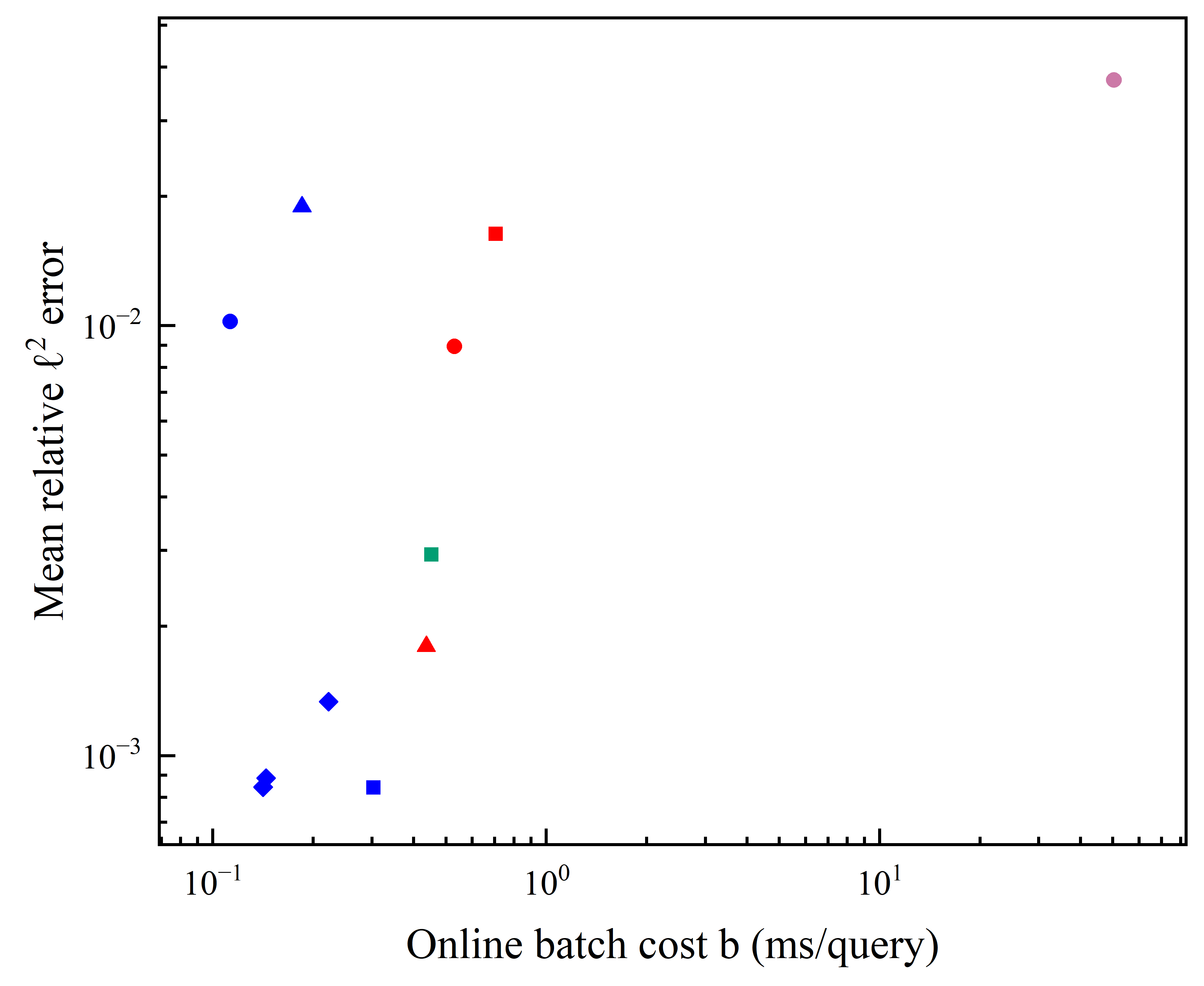}
        \caption{Per-load cost, distributed loads}
    \end{subfigure}

    \begin{subfigure}[t]{0.42\textwidth}
        \centering
        \includegraphics[width=\textwidth]{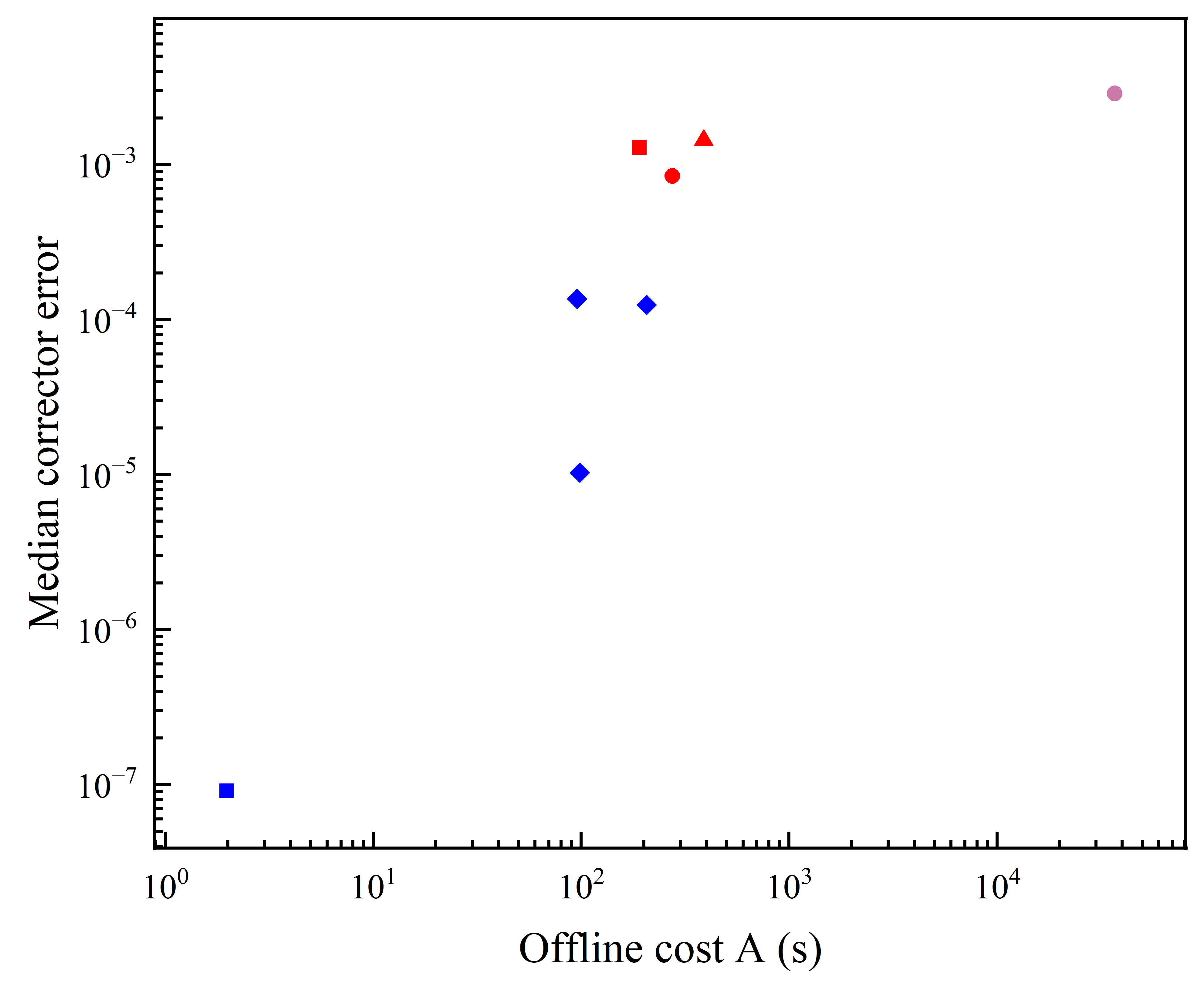}
        \caption{Offline cost, point loads}
    \end{subfigure}\hspace{0.04\textwidth}
    \begin{subfigure}[t]{0.42\textwidth}
        \centering
        \includegraphics[width=\textwidth]{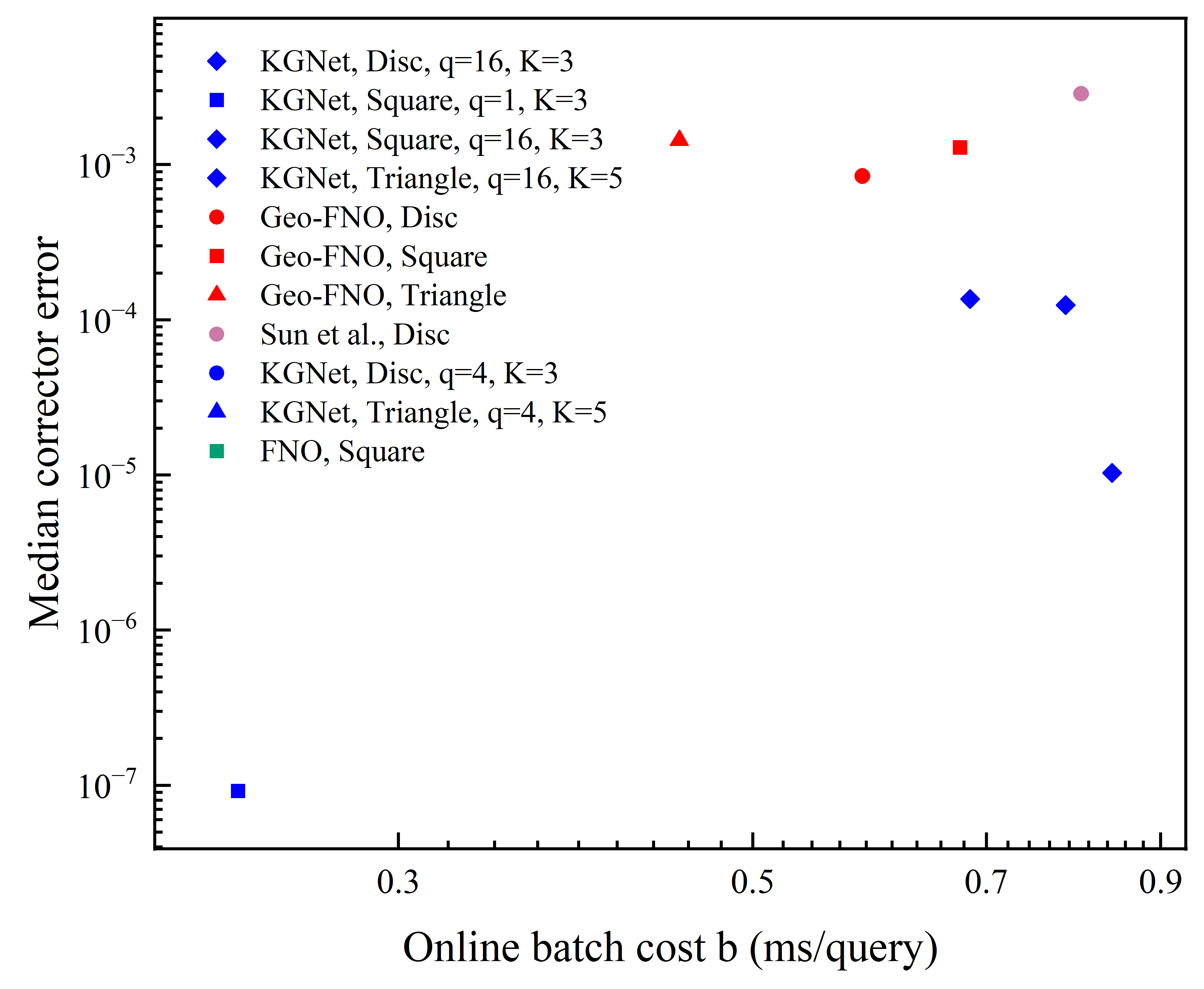}
        \caption{Per-source cost, point loads}
    \end{subfigure}
    \caption{Accuracy and cost of \kgnet{} and the learned methods, with $A$ in s and $b$ in ms. The legend in (d) applies to all subfigures, and the neural-operator markers in (a, b) are means over three seeds}
    \label{fig:learned_accuracy_cost}
\end{figure*}

Figure~\ref{fig:learned_accuracy_cost} places the errors of both tables against the offline cost $A$ and the per-query cost $b$. For distributed loads, the offline cost of \kgnet{} at $q = 16$ is $5$ to $18$ times below that of Geo-FNO, and its per-load cost is $2$ to $5$ times below. At comparable accuracy, \kgnet{} at $q = 4$ on the disc, whose error is close to the mean of Geo-FNO, is fitted $400$ times faster. On the square at $q = 1$, \kgnet{} is fitted about $600$ times faster than the FNO.

For point loads, Geo-FNO costs less per source than the models at $q = 16$. We therefore compare the two through the total time $A + Nb$ for $N$ sources. That of Geo-FNO falls below that of \kgnet{} beyond about $5.4 \times 10^{5}$ sources on the triangle, $5.6 \times 10^{5}$ on the square, and $1.8 \times 10^{6}$ on the disc, with its larger median errors. On the square at $q = 1$, \kgnet{} costs less in both $A$ and $b$. The offline cost of the network of \citet{sun2026singularity} is about $383$ times that of the point-load model of \kgnet{} on the disc. It equals the total cost of \kgnet{} for about $2.6 \times 10^{8}$ distributed loads at $M = 64$ or $5.4 \times 10^{7}$ point loads. In summary, \kgnet{} costs less offline and per load than every learned method for distributed loads, whereas the lower per-source cost of Geo-FNO for point loads pays off after many sources, at larger errors.

\subsection{Problems with variable coefficients}
\label{sec:variable}

We test \kgnetv{} and the reuse of one fit across coefficients on the equation $-\nabla\cdot(a\nabla u) = f$ with $u = 0$ on $\partial\Omega$, posed on the flower domain $\Omega = \{(r\cos t, r\sin t) : r < 0.8 + 0.15\cos 5t\}$. Here, $\mathbf{T} = a\mathbf{I}$, $\mathbf{b} = 0$, and $c = 0$. With $\mathcal{L}_0 = -\Delta$ and $c_0 = 0$, the change of unknown is the Liouville transformation~\eqref{eq:liouville} of Section~\ref{sec:variable_background}, and the potential~\eqref{eq:liouville_potential} is $W = \Delta\sqrt{a}/\sqrt{a}$.

The coefficients are the benchmark H1 of \citet{sun2026singularity} and three further families, H2 to H4, which vary the contrast of $a$, the sign of $W$, and the roughness of $a$ (Table~\ref{tab:vc_families}). We draw the loads and the sources as in Section~\ref{sec:setup}, and we add the load $f = 1 + x_1 + x_2$ and the three sources of \citet{sun2026singularity}. The references are Shortley--Weller finite-difference solutions, and we mark errors below $2$ times the resolution of the reference as unresolved (Appendix~\ref{app:vc_setup}).

\begin{figure}[t]
    \centering
    \includegraphics[width=0.55\textwidth]{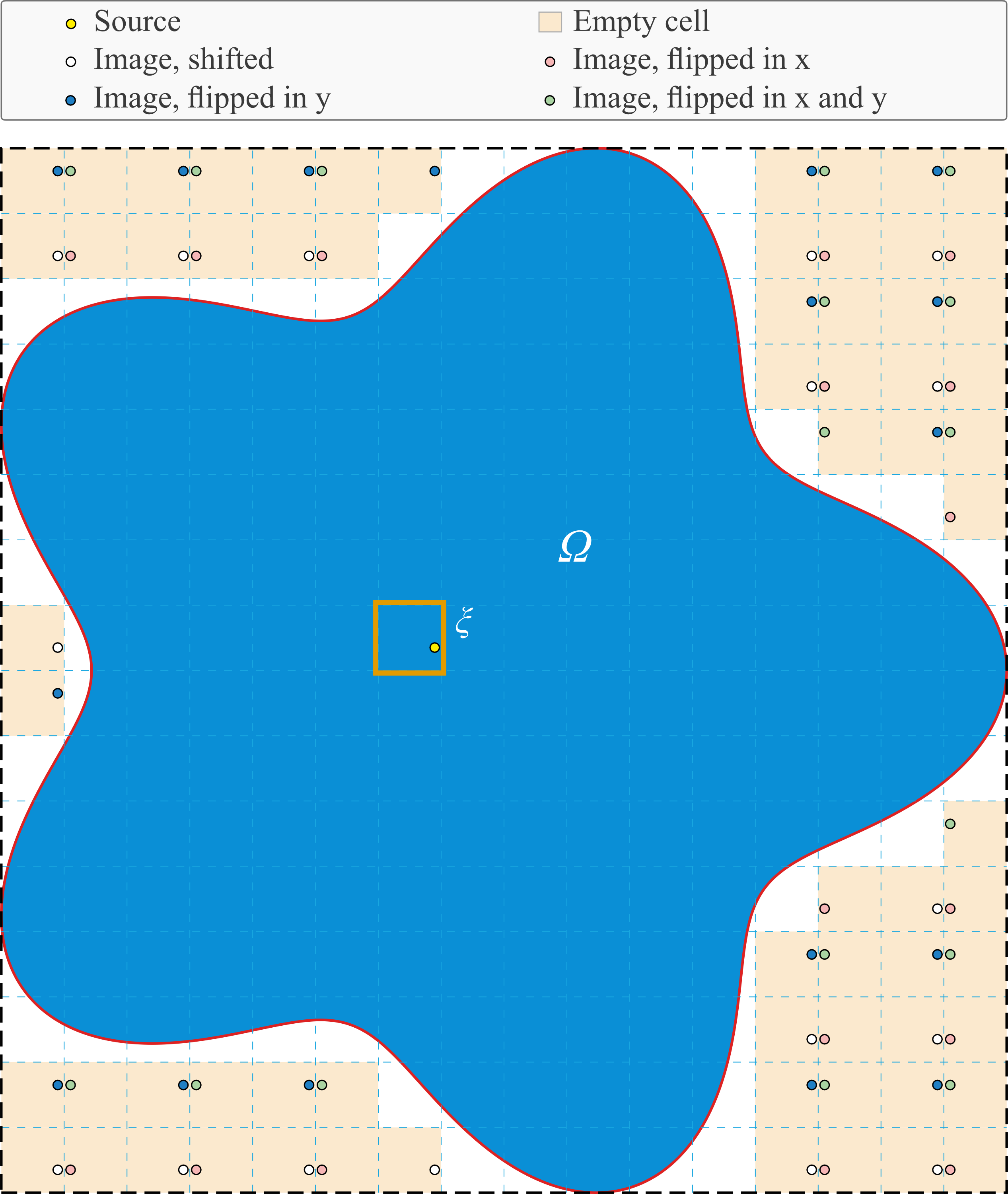}
    \caption{The $68$ empty cells of the flower domain in its bounding box for $q = 16$, and the images of one source $\vect{\xi}$ in these cells. The accurate configuration also has images in $K = 5$ layers of cells outside the bounding box, which are not shown}
    \label{fig:flower_empty}
\end{figure}

For a given configuration of the lattice, one Laplace model, fitted on the tightest bounding box of the flower domain, serves all $30$ fields. We use two configurations, which we selected on a separate tuning load (Appendix~\ref{app:vc_setup}).  The accurate configuration, at $(q, K) = (16, 5)$, has images in the empty cells of the box (Fig.~\ref{fig:flower_empty}), as on the bracket. The inexpensive configuration, at $(8, 5)$, has images in the layers only. GMRES is restarted every 50 iterations and stopped when the projected relative residual falls below $10^{-8}$.

\begin{table*}[t]
    \centering
    \footnotesize
    \setlength{\tabcolsep}{4pt}
    \caption{Coefficient families on the flower domain}
    \label{tab:vc_families}
    
    \begin{tabular}{@{} l l l c c c @{}}
        \toprule
        Family$^{\mathrm{a}}$ & Coefficient & Parameters & Fields$^{\mathrm{b}}$ & $a_{\max}/a_{\min}$$^{\mathrm{c}}$ & $\|W\|_\infty/\Lambda_1$$^{\mathrm{d}}$ \\
        \midrule
        H1 & $a = 1 + x_1^2$ & none & $1$ & $1.9$ & $0.09$ \\
        H2 & $a = 1 + \theta x_1^2$ & $\theta \in \{4, 16, 64\}$ & $3$ & $4.6$ to $58$ & $0.38$ to $6.0$ \\
        H3 & $a^{1/2} = 1 + \beta \sin(2x_1 + 1)\cos 3x_2$ & $\beta \in \{0.3, 0.6\}$ & $2$ & $3.2$ to $12$ & $0.46$ to $1.5$ \\
        H4 & $a = e^{Z}$ & \begin{tabular}[c]{@{}l@{}}$\sigma_Z \in \{0.5, 1, 2\}$,\\$\ell_Z = 0.25$\end{tabular} & $12$ & $4.4$ to $9.1 \times 10^{3}$ & $2.4$ to $28$ \\
        H4 & $a = e^{Z}$ & \begin{tabular}[c]{@{}l@{}}$\sigma_Z \in \{0.5, 1, 2\}$,\\$\ell_Z = 0.1$\end{tabular} & $12$ & $13$ to $5.7 \times 10^{5}$ & $17$ to $173$ \\
        \bottomrule
    \end{tabular}
    \footnotetext[a]{H1 is taken from \citet{sun2026singularity}, and $Z$ is a Gaussian random field}
    \footnotetext[b]{Four realizations per pair $(\sigma_Z, \ell_Z)$ for H4 (Appendix~\ref{app:vc_setup})}
    \footnotetext[c]{On the finest evaluation grid}
    \footnotetext[d]{$\Lambda_1 = 10.6$, first Dirichlet eigenvalue of $-\Delta$}
\end{table*}

\begin{figure*}[tp]
    \centering
    \begin{subfigure}[t]{0.42\textwidth}
        \centering
        \includegraphics[width=\textwidth]{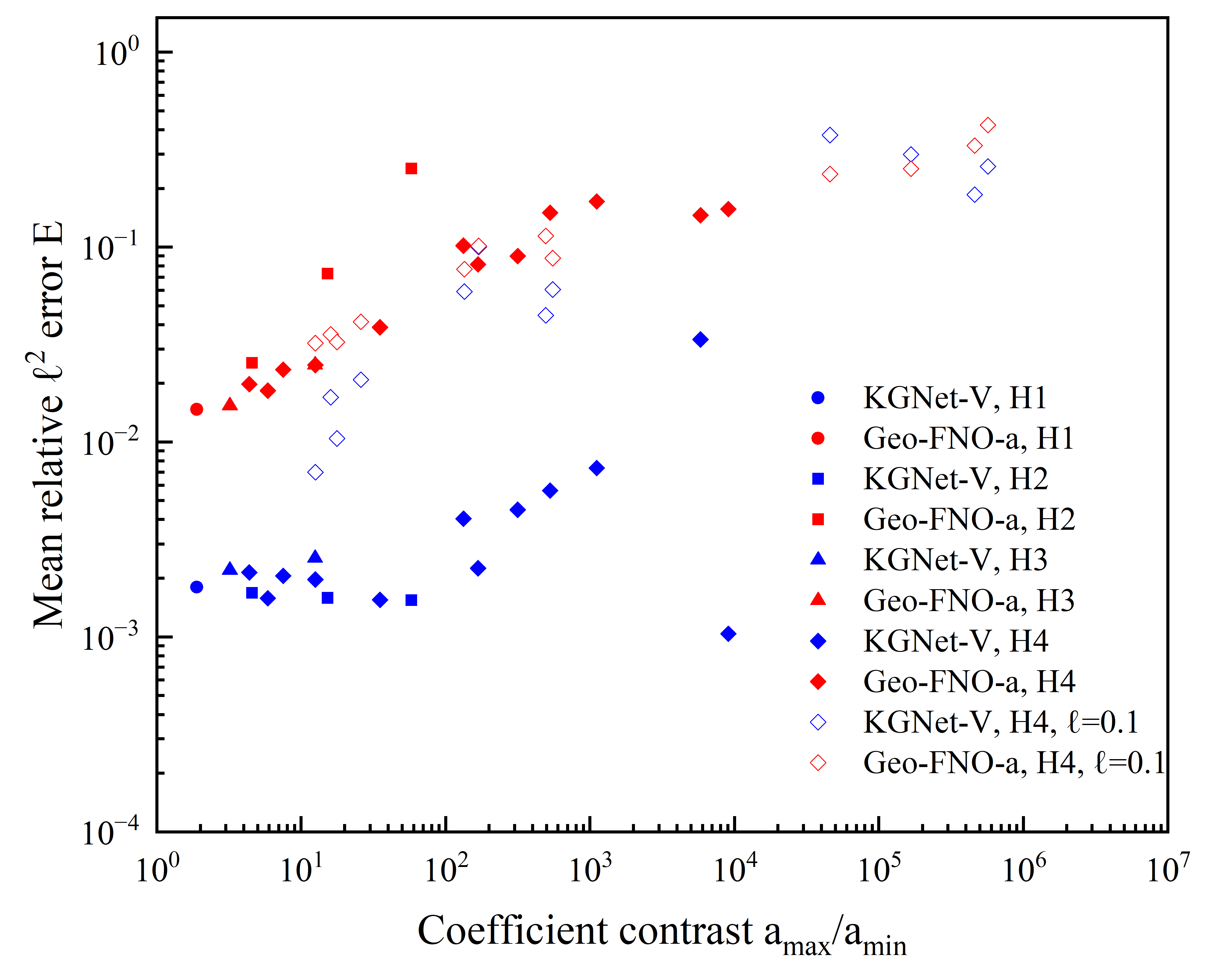}
        \caption{Error against contrast, $M = 64$}
    \end{subfigure}\hspace{0.04\textwidth}
    \begin{subfigure}[t]{0.42\textwidth}
        \centering
        \includegraphics[width=\textwidth]{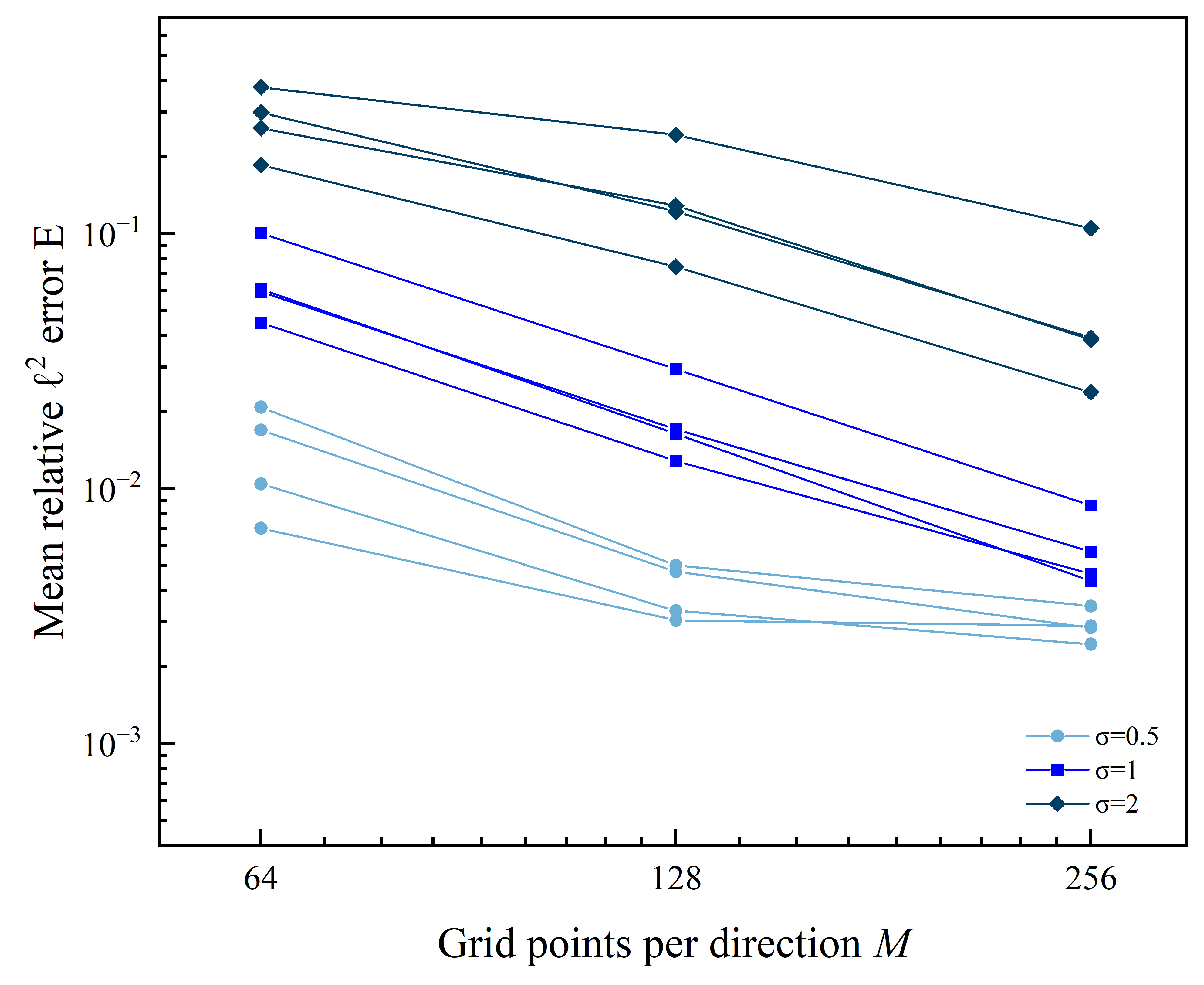}
        \caption{H4 fields with $\ell_Z = 0.1$ under refinement}
    \end{subfigure}

    \medskip
    \begin{subfigure}[t]{0.42\textwidth}
        \centering
        \includegraphics[width=\textwidth]{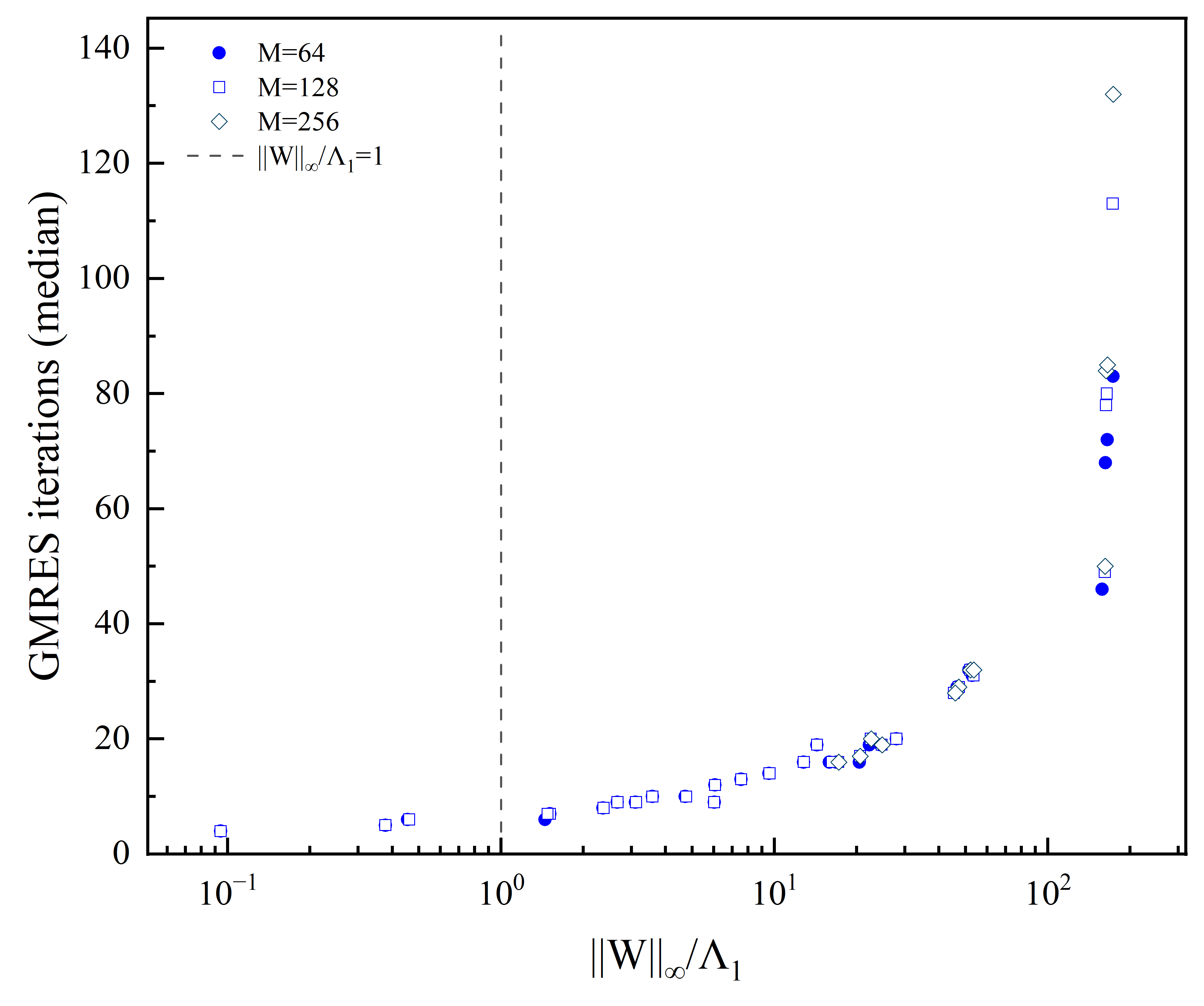}
        \caption{GMRES iterations}
    \end{subfigure}\hspace{0.04\textwidth}
    \begin{subfigure}[t]{0.42\textwidth}
        \centering
        \includegraphics[width=\textwidth]{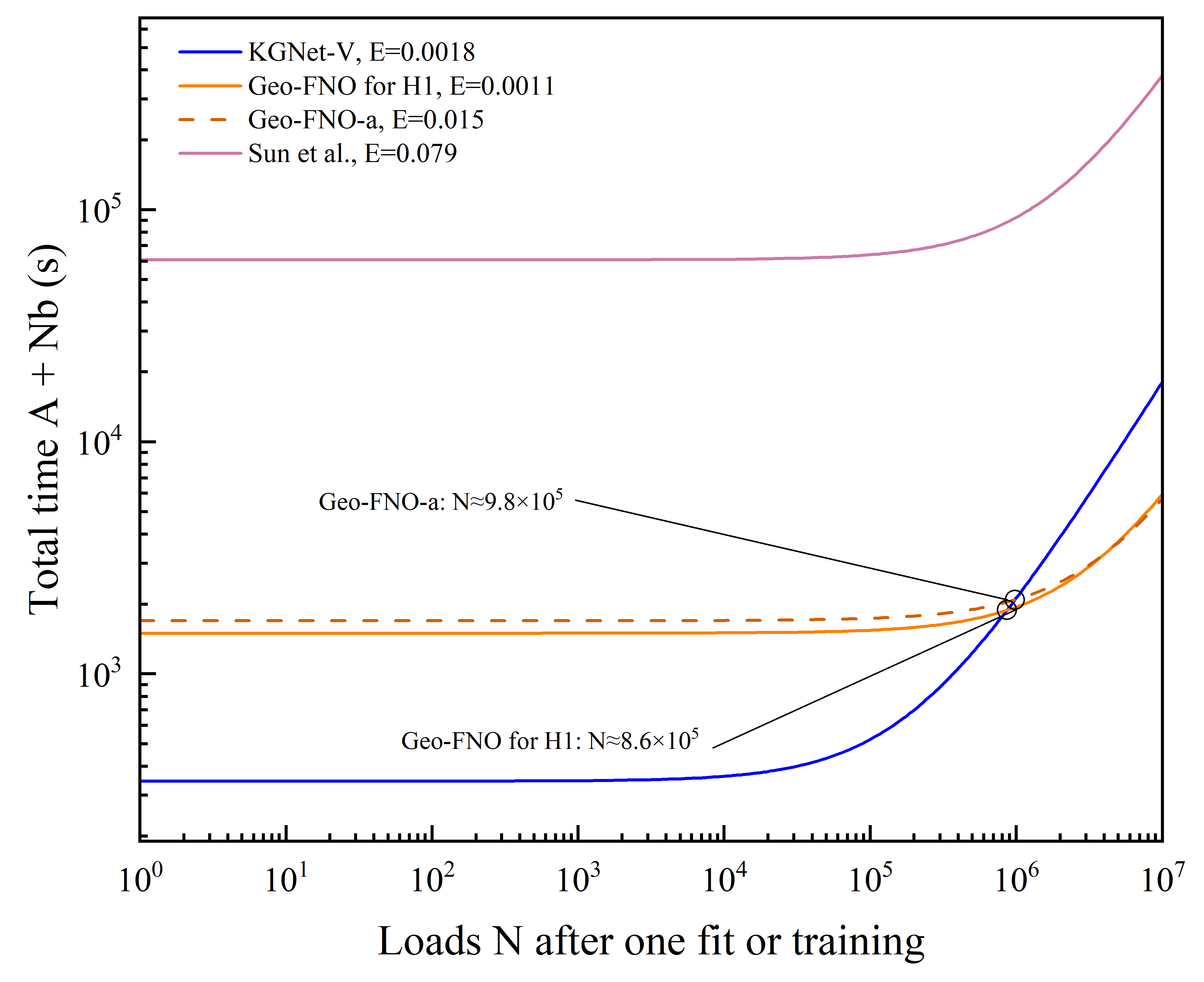}
        \caption{One training and $N$ queries, H1}
    \end{subfigure}
    \caption{\kgnetv{} over the four coefficient families. Marker shapes identify the family, hollow markers are the H4 fields with $\ell_Z = 0.1$, and Geo-FNO-a markers in (a) are means over three seeds. The dashed line in (c) is $\|W\|_\infty = \Lambda_1$, and the circles in (d) mark where the total times cross}
    \label{fig:vc_families}
\end{figure*}

On the smooth coefficients H1 to H3, with contrasts up to $58$, the mean errors of \kgnetv{} for distributed loads at $M = 64$ are of the same order (Table~\ref{tab:vc_cross}). Figure~\ref{fig:vc_families}a plots the error against the contrast of the coefficient. Over the same range of contrast, the error grows with the roughness of the coefficient. An H4 field with $\sigma_Z = 2$, $\ell_Z = 0.25$, and contrast $9.0 \times 10^{3}$ has an error of $1.0 \times 10^{-3}$. The $12$ fields with $\ell_Z = 0.1$, one of which is shown in Fig.~\ref{fig:vc_coefficients}c, have errors between $7.0 \times 10^{-3}$ and $0.38$, however. Under grid refinement, which resolves $W$ more finely, the errors of these fields decrease. For $\sigma_Z = 2$, their mean falls from $0.28$ at $M = 64$ to $0.14$ at $M = 128$ and $5.2 \times 10^{-2}$ at $M = 256$ (Fig.~\ref{fig:vc_families}b).

We also check the hypothesis $\kappa_W \varepsilon_G \omega < 1$ of Theorem~\ref{thm:training_error}. We estimate the product at $M = 128$, with $\varepsilon_G$ from the difference between the computed operator and a refined finite-difference inverse and $\kappa_W$ from the smallest singular value of $I + \mathcal{S}_0 W$. The product lies between $2.1 \times 10^{-3}$ and $0.32$ on H1, on the H2 and H3 fields of highest contrast, and on an H4 field with $\sigma_Z = 1$ and $\ell_Z = 0.25$, which is within the hypothesis. On an H4 field with $\sigma_Z = 2$ and $\ell_Z = 0.1$, it is $549$, which is outside the hypothesis.

Figure~\ref{fig:vc_families}c shows the median number of GMRES iterations against $\|W\|_\infty/\Lambda_1$ for all fields and grids. The count grows with this ratio, from $4$ on H1, where the ratio is $0.09$, to between $46$ and $132$ on the fields with $\sigma_Z = 2$ and $\ell_Z = 0.1$, where the ratio reaches $173$. Most fields have a ratio above $1$, which is outside the convergence condition of the fixed-point iteration in Section~\ref{sec:variable_background}, and GMRES converges on all fields. From $M = 64$ to $M = 256$, the count of each field is constant on the smoother fields and rises by up to $59\%$ on the roughest ones. The per-load cost of \kgnetv{} follows the iteration count, from $1.8$ to $61$~ms at $M = 64$, and the evaluation of $\sqrt{a}$ and $W$ adds at most $39$~ms per coefficient.

We next compare \kgnetv{} with learned methods on the single coefficient H1 (Table~\ref{tab:vc_h1}). The first is the network of \citet{sun2026singularity}, trained with the variable-coefficient residual of their paper (Appendix~\ref{app:sun}), and the second is Geo-FNO, trained on $1000$ solutions for H1 (Appendix~\ref{app:baselines}). For point loads, the median and the 95th-percentile corrector errors of \kgnetv{} are $17$ and $9.5$ times lower than those of the network. Those of Geo-FNO trained on H1 source positions, however, are $2.0$ and $1.4$ times lower than those of \kgnetv{}. Within $0.06$ of the boundary, the median of \kgnetv{} rises to $1.3 \times 10^{-2}$, which is close to the $1.1 \times 10^{-2}$ of Geo-FNO.

\begin{figure*}[tp]
    \centering
    \begin{subfigure}[t]{0.32\textwidth}
        \centering
        \includegraphics[width=\textwidth]{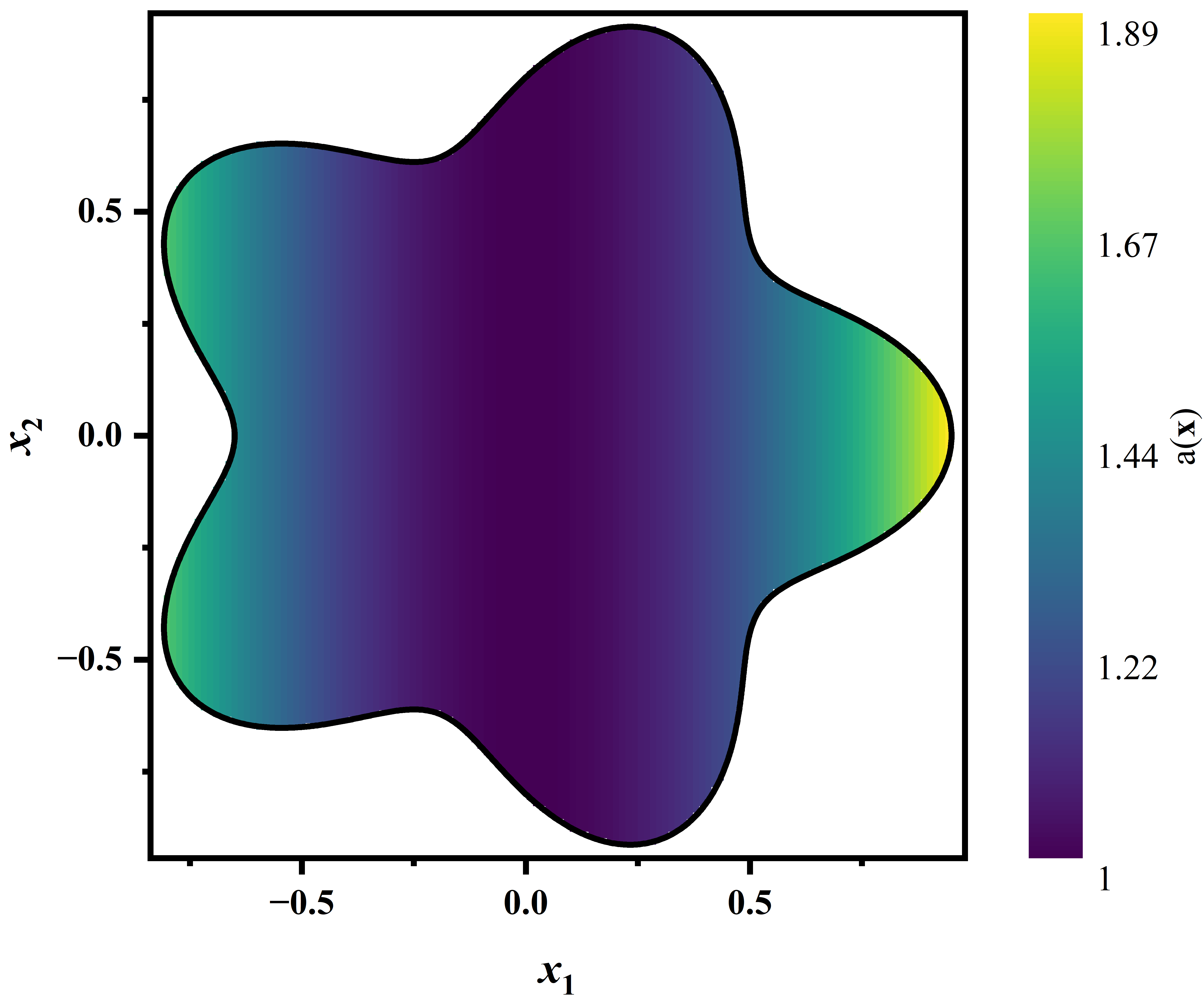}
        \caption{Coefficient $a$}
    \end{subfigure}\hfill
    \begin{subfigure}[t]{0.32\textwidth}
        \centering
        \includegraphics[width=\textwidth]{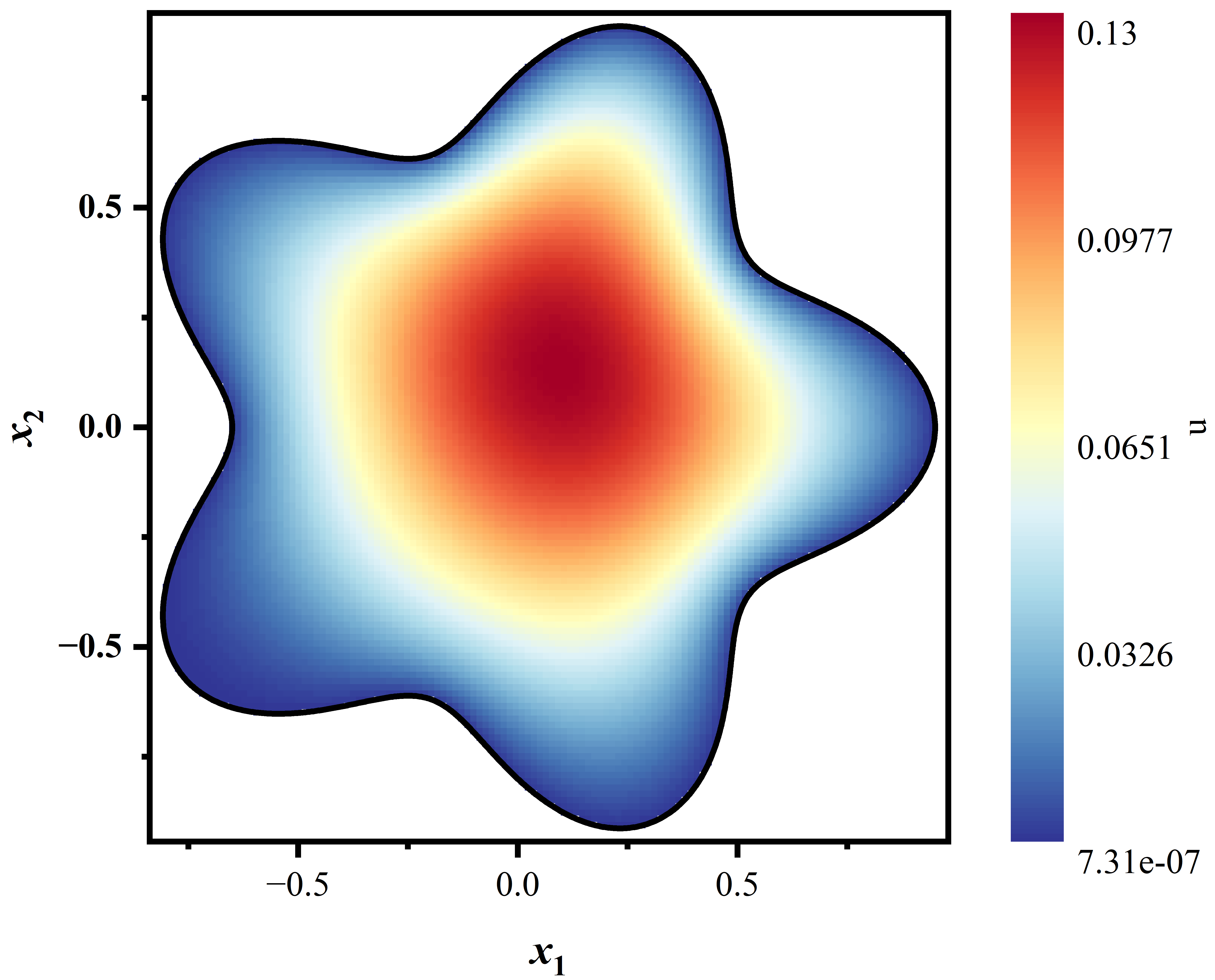}
        \caption{Reference $u$}
    \end{subfigure}\hfill
    \begin{subfigure}[t]{0.32\textwidth}
        \centering
        \includegraphics[width=\textwidth]{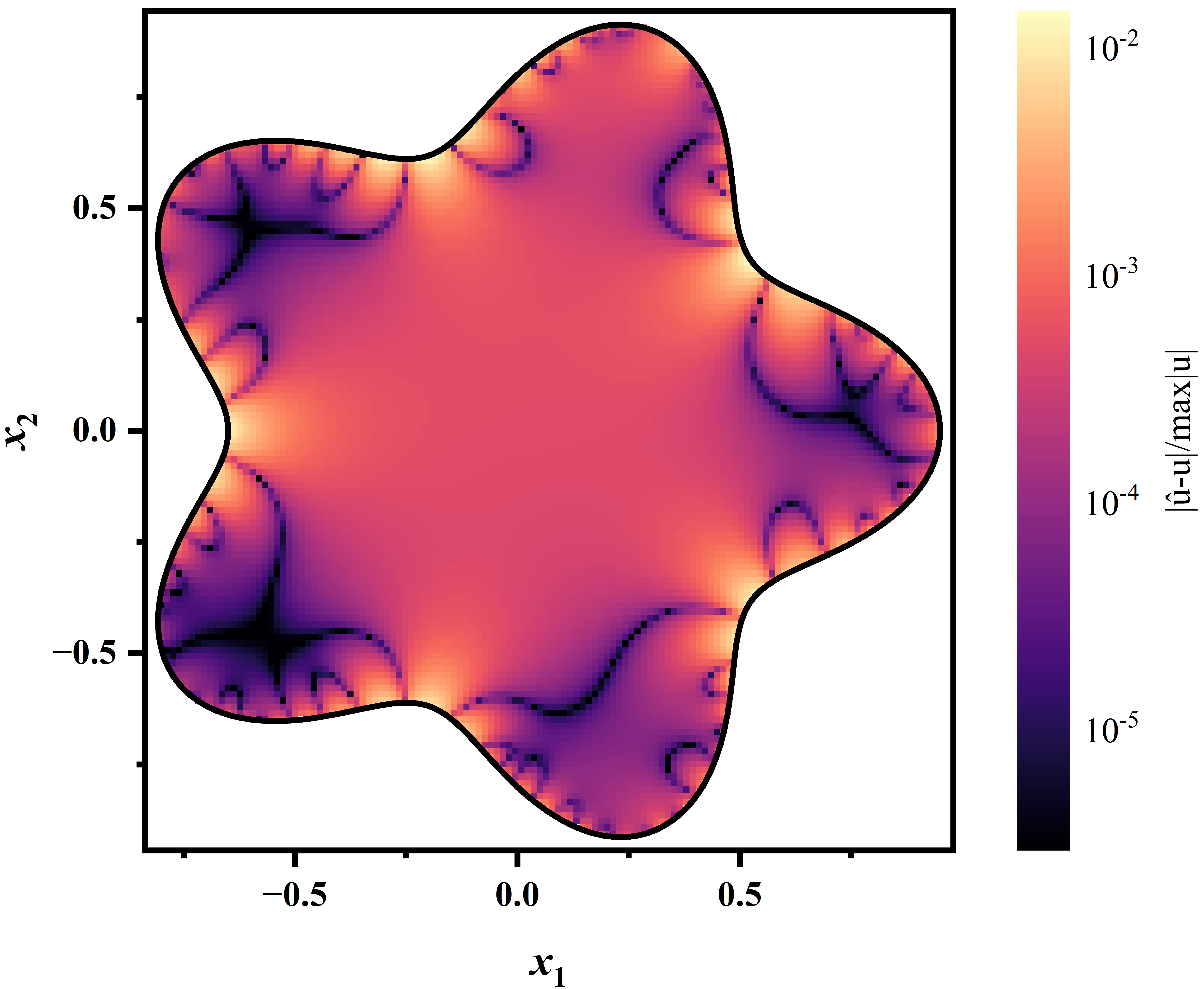}
        \caption{Error of \kgnetv{} in $u$}
    \end{subfigure}

    \medskip
    \begin{subfigure}[t]{0.32\textwidth}
        \centering
        \includegraphics[width=\textwidth]{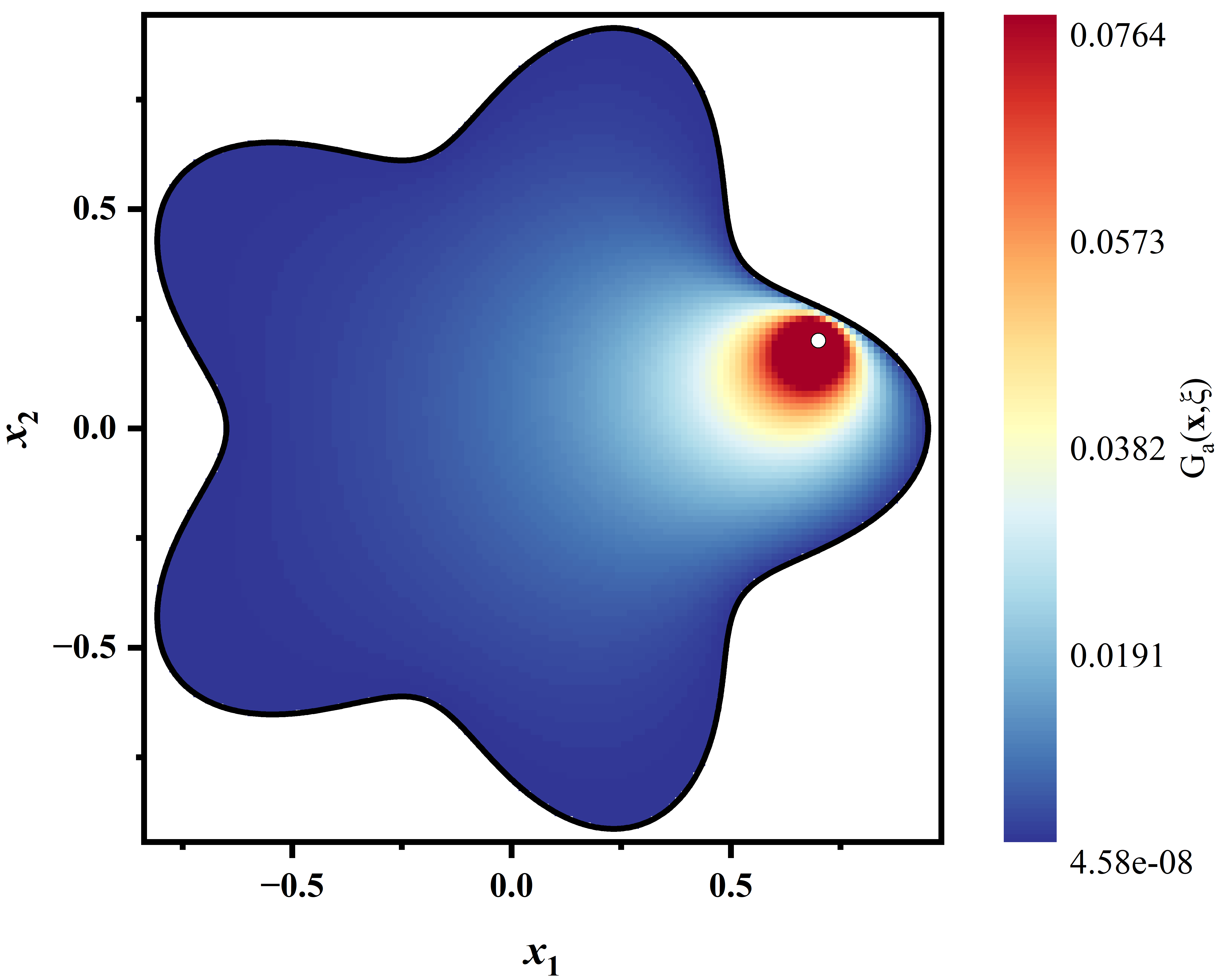}
        \caption{Reference $G_a(\cdot, \vect{\xi})$}
    \end{subfigure}\hfill
    \begin{subfigure}[t]{0.32\textwidth}
        \centering
        \includegraphics[width=\textwidth]{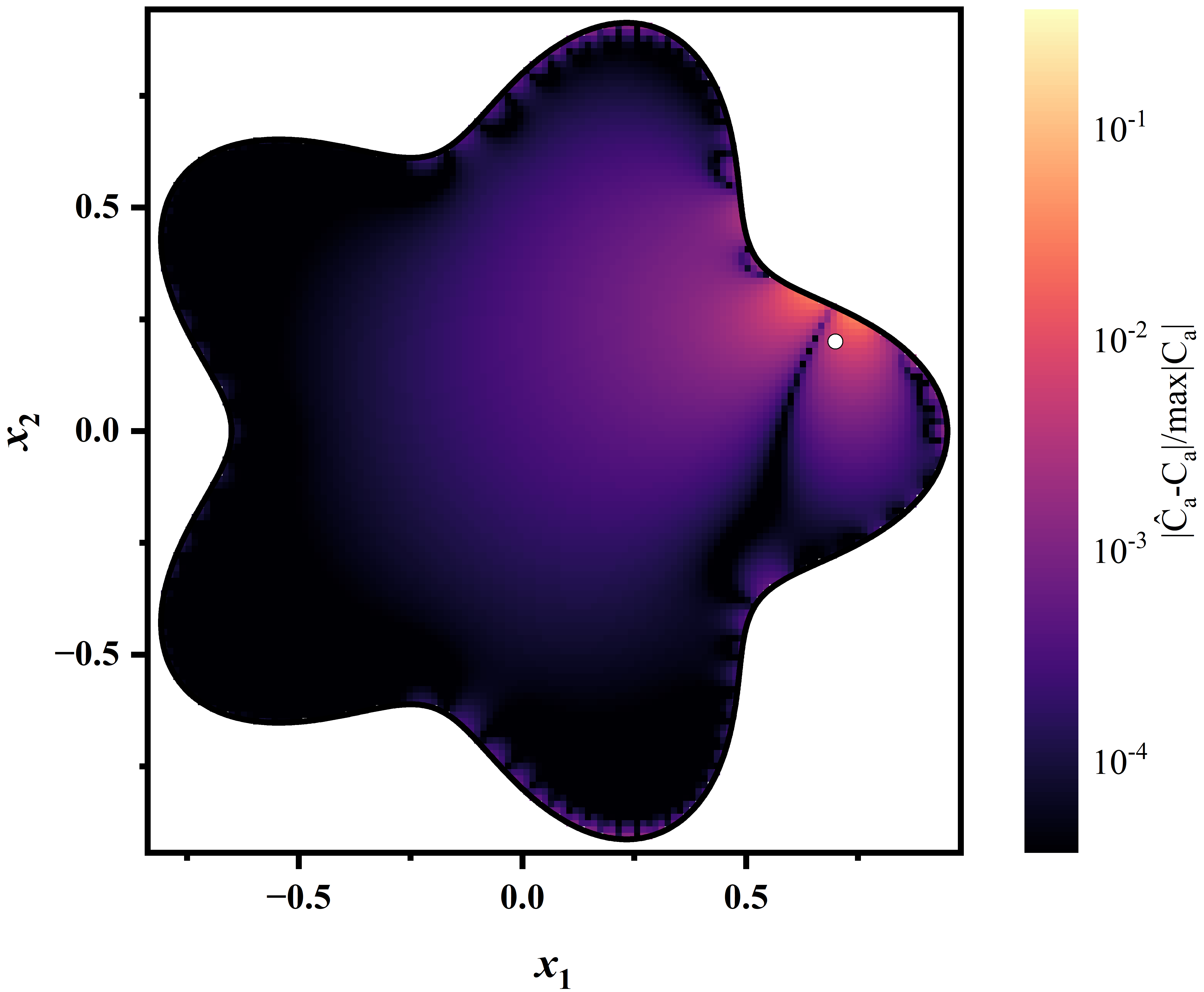}
        \caption{Corrector error of \kgnetv{}}
    \end{subfigure}\hfill
    \begin{subfigure}[t]{0.32\textwidth}
        \centering
        \includegraphics[width=\textwidth]{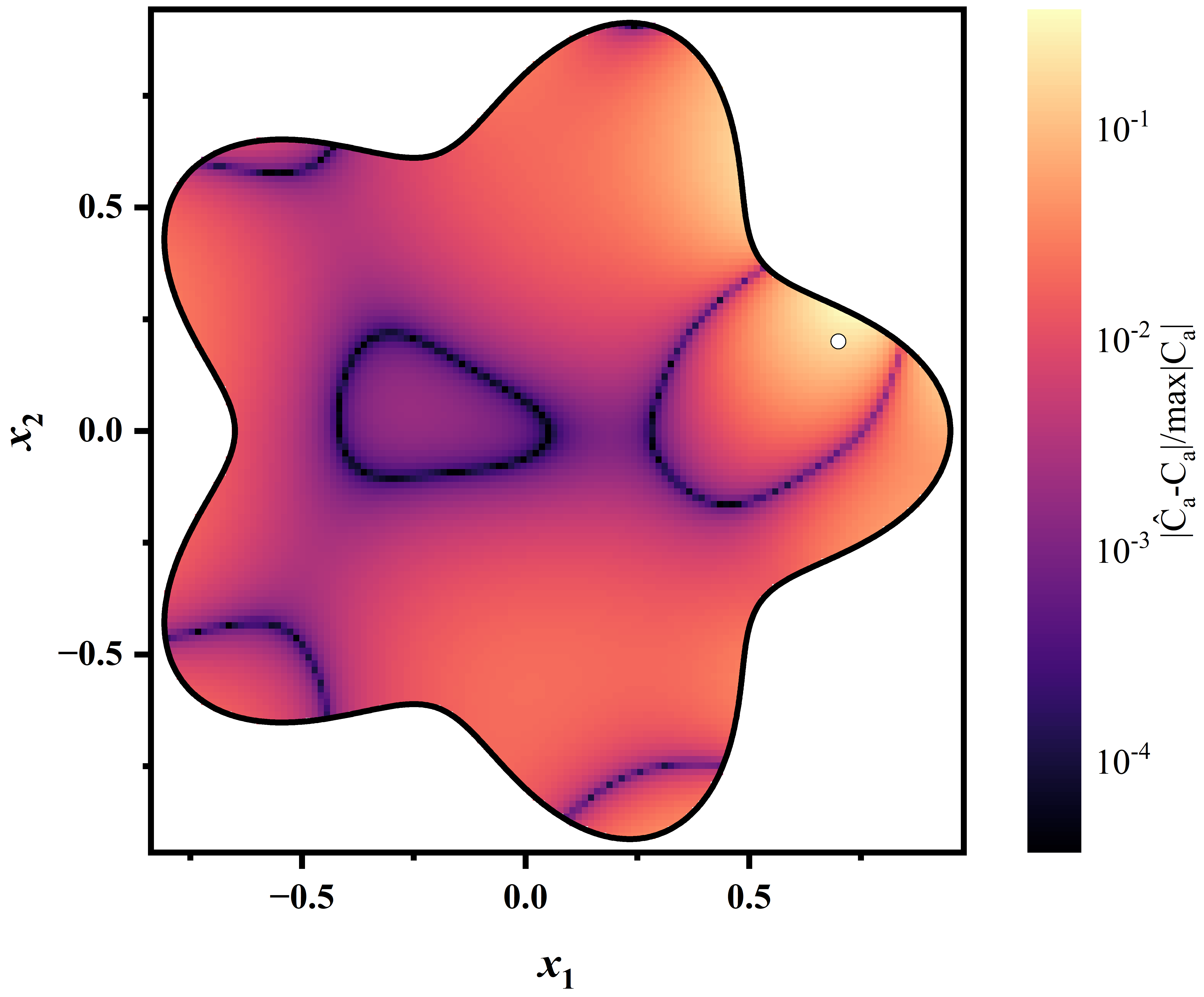}
        \caption{Corrector error of Sun et al.}
    \end{subfigure}
    \caption{Variable coefficient H1 on the flower domain, $128 \times 128$ grid, for the load $f = 1 + x_1 + x_2$ and the source $\vect{\xi} = (0.7, 0.2)$. The error in (c) is relative to $\max|u|$ and those in (e, f) to $\max|C_a|$, on one logarithmic scale. In (d) the source is marked in white and the color range is clipped at the 99th percentile}
    \label{fig:vc_fields}
\end{figure*}

For distributed loads at $M = 64$, \kgnetv{} is $44$ times more accurate than the network, at an $18$ times lower per-load cost and a $176$ times lower offline cost. Geo-FNO trained for H1 is $1.6$ times more accurate than \kgnetv{} at $4.3$ times its offline cost. On the load of \citet{sun2026singularity}, which lies outside the training family of Geo-FNO, \kgnetv{} is $2$ times more accurate. Figure~\ref{fig:vc_fields} shows the fields for this load and for one source of \citet{sun2026singularity}. The corrector error of \kgnetv{} exceeds $10^{-3}$ of $\max|C_a|$ at $4\%$ of the receivers, and that of the network at $88\%$.

\begin{table*}[t]
    \centering
    \footnotesize
    \setlength{\tabcolsep}{3.5pt}
    \caption{Variable coefficient H1 on the flower domain}
    \label{tab:vc_h1}
    
    \begin{tabular}{@{} l l l l l r r l @{}}
        \toprule
        \multicolumn{8}{@{}l}{\emph{Point loads}} \\
        Method & Configuration & Median$^{\mathrm{a}}$ & 95th perc.$^{\mathrm{a}}$ & New $a$$^{\mathrm{b}}$ & $A$ (s) & $b$ (ms) & Precision \\
        \midrule
        \kgnetv{} & $(16, 5)$ & $5.5 \times 10^{-3}$ & $2.1 \times 10^{-2}$ & \begin{tabular}[c]{@{}l@{}}$\sqrt{a}$, $W$\\on the grid\end{tabular} & $345$ & $3.0$ & fp64 \\
        \kgnetv{} & $(8, 5)$ & $2.3 \times 10^{-2}$ & $6.6 \times 10^{-2}$ & \begin{tabular}[c]{@{}l@{}}$\sqrt{a}$, $W$\\on the grid\end{tabular} & $33$ & $2.0$ & fp64 \\
        Geo-FNO & \begin{tabular}[c]{@{}l@{}}width 32,\\12 modes\end{tabular} & $2.8 \times 10^{-3}$ & $1.5 \times 10^{-2}$ & retraining & $626$ & $0.46$ & fp32 \\
        Sun et al. & \begin{tabular}[c]{@{}l@{}}as in\\the paper\end{tabular} & $9.5 \times 10^{-2}$ & $0.20$ & retraining & $60\,808$ & $0.64$ & fp64 \\
        \midrule
        \multicolumn{8}{@{}l}{\emph{Distributed loads}} \\
        Method & Configuration & $E$$^{\mathrm{c}}$ & $E_{\mathrm{J}}$$^{\mathrm{d}}$ & New $a$$^{\mathrm{b}}$ & $A$ (s) & $b$ (ms) & Precision \\
        \midrule
        \kgnetv{} & $(16, 5)$ & $1.8 \times 10^{-3}$ & $1.7 \times 10^{-3}$ & \begin{tabular}[c]{@{}l@{}}$\sqrt{a}$, $W$\\on the grid\end{tabular} & $345$ & $1.8$ & fp64 \\
        \kgnetv{} & $(8, 5)$ & $1.3 \times 10^{-2}$ & $1.4 \times 10^{-2}$ & \begin{tabular}[c]{@{}l@{}}$\sqrt{a}$, $W$\\on the grid\end{tabular} & $33$ & $1.4$ & fp64 \\
        Geo-FNO & \begin{tabular}[c]{@{}l@{}}width 32,\\16 modes\end{tabular} & \begin{tabular}[c]{@{}l@{}}$1.1 \times 10^{-3}$\\$[7.7 \times 10^{-4}, 1.8 \times 10^{-3}]$\end{tabular} & $3.6 \times 10^{-3}$ & retraining & $1498$ & $0.45$ & fp32 \\
        Sun et al. & \begin{tabular}[c]{@{}l@{}}as in\\the paper\end{tabular} & $7.9 \times 10^{-2}$ & $8.0 \times 10^{-2}$ & retraining & $60\,808$ & $32$$^{\mathrm{e}}$ & fp64 \\
        \bottomrule
    \end{tabular}
    \footnotetext[a]{Corrector error, $1000$ sources, $64 \times 64$ receivers}
    \footnotetext[b]{Work for a new coefficient}
    \footnotetext[c]{Mean over the $50$ test loads at $M = 64$, and for Geo-FNO the mean of three seeds with the range in brackets}
    \footnotetext[d]{Load $f = 1 + x_1 + x_2$ of \citet{sun2026singularity}}
    \footnotetext[e]{Direct summation over all grid pairs}
    \end{table*}

A learned method needs a network conditioned on the coefficient in order to reuse one model across coefficients, as \kgnetv{} does. Geo-FNO-a takes $\log a$ and the load as input and is trained on $2000$ solutions for H4 coefficients from all six pairs $(\sigma_Z, \ell_Z)$ (Appendix~\ref{app:baselines}). Table~\ref{tab:vc_cross} and Fig.~\ref{fig:vc_families}a compare it with \kgnetv{} at $M = 64$, and Section~\ref{sec:s_variable_coefficients} of Online Resource~1 lists the values of every field. On H1 to H3, which lie outside the H4 training family of Geo-FNO-a, \kgnetv{} is more accurate on every field. On the H4 test fields, which come from that family, it has the lower mean and median errors. Geo-FNO-a is more accurate on two H4 fields with $\sigma_Z = 2$ and $\ell_Z = 0.1$, where the grid sets the error of \kgnetv{}. One fit of \kgnetv{} is therefore more accurate than Geo-FNO-a on $28$ of the $30$ fields.

Geo-FNO-a has the lower per-load cost. To compare the total costs, Fig.~\ref{fig:vc_families}d gives, for H1, the total time $T(N) = A + Nb$ of one training, or one fit, followed by $N$ distributed loads at $M = 64$. \kgnetv{} answers the first loads earliest, followed by Geo-FNO, Geo-FNO-a, and the network of \citet{sun2026singularity}. For one coefficient, the total times of the two Geo-FNO models fall below that of \kgnetv{} beyond about $8.6 \times 10^{5}$ and $9.8 \times 10^{5}$ loads. The offline cost of the network of \citet{sun2026singularity} equals the total cost of \kgnetv{} for about $3.4 \times 10^{7}$ loads. For every further coefficient, Geo-FNO and the network of \citet{sun2026singularity} are trained again, whereas Geo-FNO-a and \kgnetv{} reuse their training and their fit. A new coefficient adds to \kgnetv{} only the evaluation of $\sqrt{a}$ and $W$.

\begin{table*}[t]
    \centering
    \footnotesize
    \setlength{\tabcolsep}{1.5pt}
    \caption{Reuse across coefficients at $M = 64$}
    \label{tab:vc_cross}
    
    \begin{tabular}{@{} l l c c c c c c r @{}}
        \toprule
        & & \multicolumn{3}{c}{\kgnetv{}$^{\mathrm{a}}$} & \multicolumn{3}{c}{Geo-FNO-a$^{\mathrm{b}}$} & \\
        \cmidrule(lr){3-5} \cmidrule(lr){6-8}
        Family & Fields$^{\mathrm{c}}$ & Mean & Median & Maximum & Mean & Median & Maximum & Ratio$^{\mathrm{d}}$ \\
        \midrule
        \multicolumn{9}{@{}l}{\emph{Outside the training family of Geo-FNO-a}} \\
        H1 & $1$ & $1.8 \times 10^{-3}$ & $1.8 \times 10^{-3}$ & $2.0 \times 10^{-3}$ & \begin{tabular}[c]{@{}c@{}}$1.5 \times 10^{-2}$\\$[7.6 \times 10^{-3}, 2.2 \times 10^{-2}]$\end{tabular} & $1.4 \times 10^{-2}$ & $3.7 \times 10^{-2}$ & $8.3$ \\
        H2 & $3$ & $1.6 \times 10^{-3}$ & $1.6 \times 10^{-3}$ & $1.9 \times 10^{-3}$ & \begin{tabular}[c]{@{}c@{}}$0.12$\\$[8.9 \times 10^{-2}, 0.15]$\end{tabular} & $6.8 \times 10^{-2}$ & $0.50$ & $75$ \\
        H3 & $2$ & $2.4 \times 10^{-3}$ & $2.4 \times 10^{-3}$ & $2.8 \times 10^{-3}$ & \begin{tabular}[c]{@{}c@{}}$2.0 \times 10^{-2}$\\$[1.0 \times 10^{-2}, 2.9 \times 10^{-2}]$\end{tabular} & $1.9 \times 10^{-2}$ & $5.4 \times 10^{-2}$ & $8.3$ \\
        \midrule
        \multicolumn{9}{@{}l}{\emph{Inside the training family of Geo-FNO-a}} \\
        H4 & $24$ & $6.3 \times 10^{-2}$ & $9.2 \times 10^{-3}$ & $0.49$ & \begin{tabular}[c]{@{}c@{}}$0.12$\\$[6.6 \times 10^{-2}, 0.16]$\end{tabular} & $7.3 \times 10^{-2}$ & $0.77$ & $1.9$ \\
        \bottomrule
    \end{tabular}
    \footnotetext[a]{At $(16, 5)$, one fit}
    \footnotetext[b]{Trained on H4; three seeds pooled, range of seed means in brackets}
    \footnotetext[c]{Relative $\ell^2$ errors; $50$ loads per field for H1 to H3, $10$ for H4}
    \footnotetext[d]{Mean of Geo-FNO-a over mean of \kgnetv{}}
\end{table*}

\subsection{Three-dimensional examples}
\label{sec:cube}

\begin{figure*}[!t]
    \centering
    \begin{subfigure}[b]{0.98\textwidth}
        \centering
        \includegraphics[width=\textwidth]{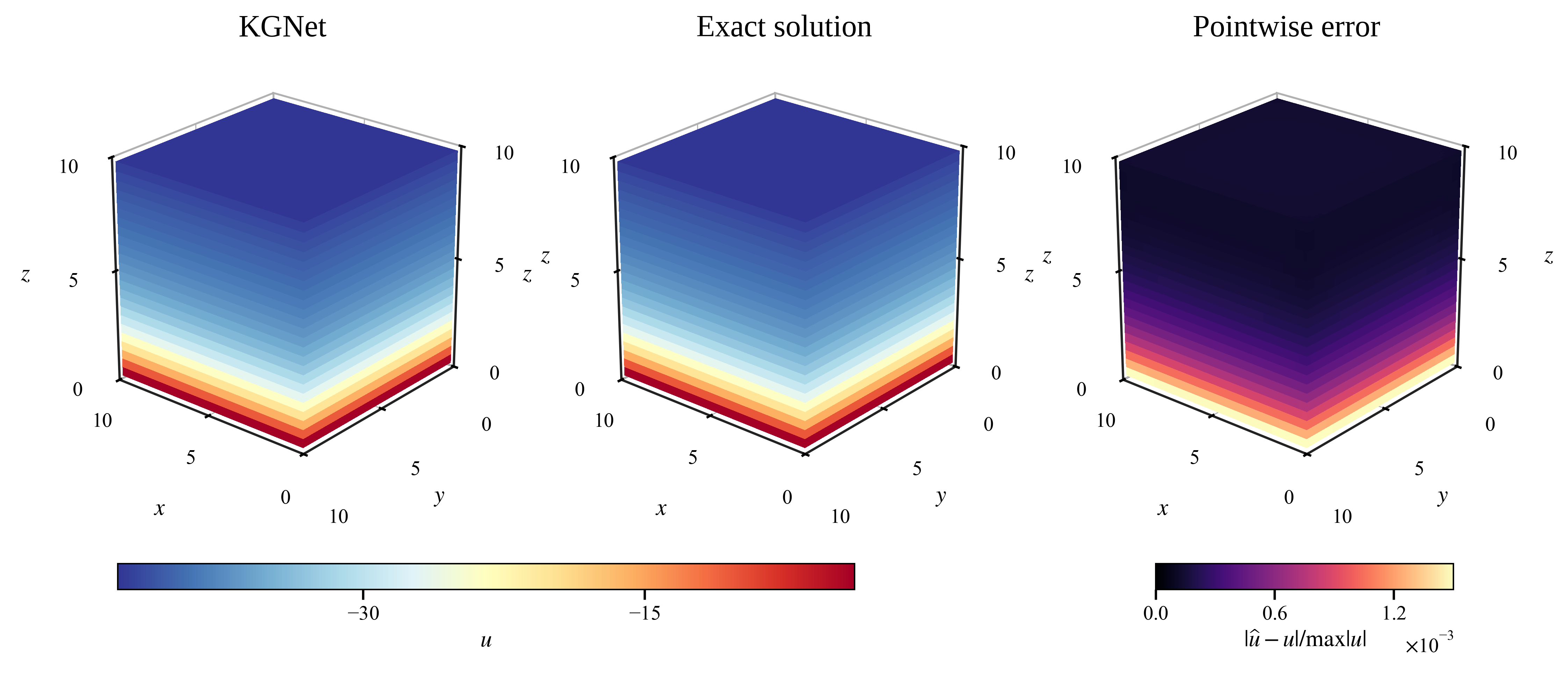}
        \caption{Mixed benchmark~\eqref{eq:cube_mixed}}
    \end{subfigure}

    \medskip
    \begin{subfigure}[b]{0.98\textwidth}
        \centering
        \includegraphics[width=\textwidth]{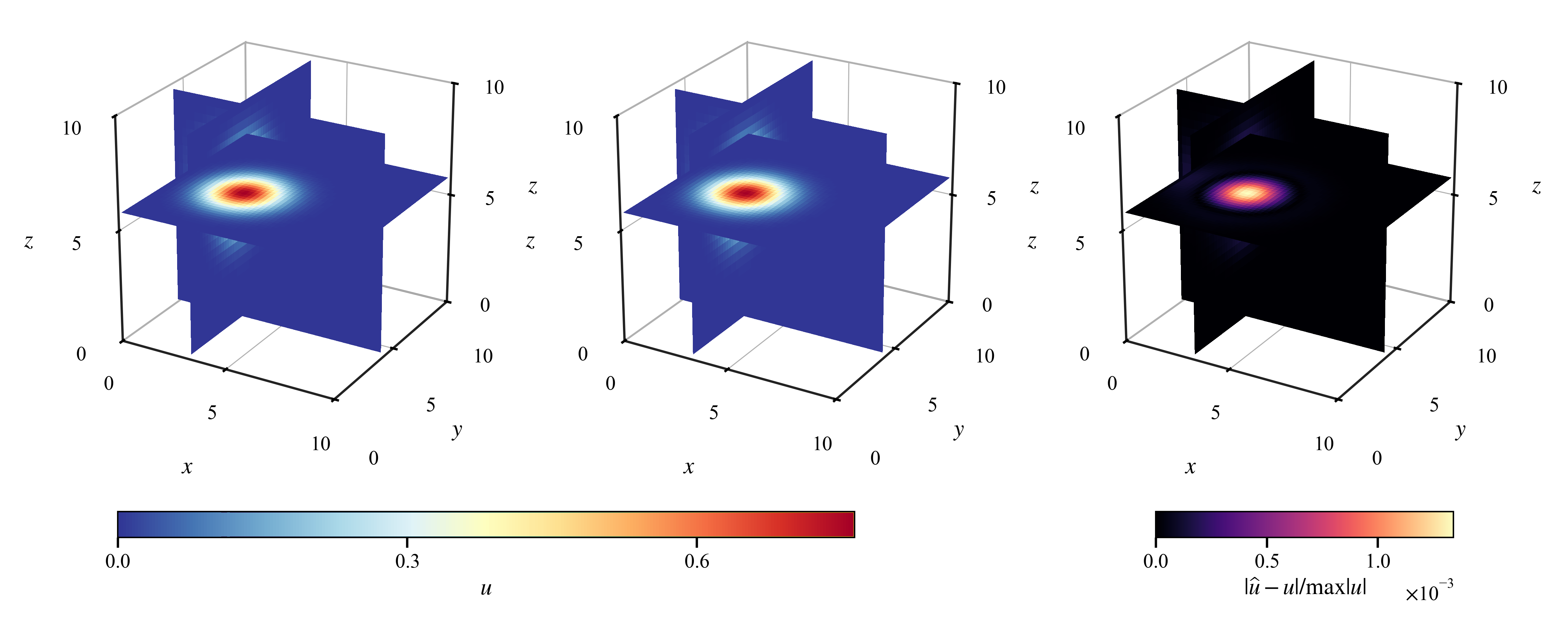}
        \caption{Dirichlet benchmark~\eqref{eq:cube_dirichlet}, sections through the maximum of $|u|$}
    \end{subfigure}
    \caption{Screened Poisson equation on the cube, $q = 1$, $K = 2$. Each row shows the \kgnet{} solution, the exact solution and the pointwise error $|\hat{u} - u|/\max|u|$, and the first two plots share one colorbar}
    \label{fig:cube}
\end{figure*}

We test \kgnet{} with another operator, in three dimensions, and with mixed boundary conditions. The two benchmarks are posed on the cube $\Omega = [0, 10]^3$, with coordinates $\mathbf{x} = (x_1, x_2, x_3)$, for the screened Poisson operator $-\Delta + \kappa^2$ with $\kappa = 0.5$. Its fundamental solution is the Yukawa kernel $\Phi(\mathbf{x} - \vect{\xi}) = e^{-\kappa r}/(4\pi r)$ with $r := \|\mathbf{x} - \vect{\xi}\|$, and the operator describes, for instance, a body on a distributed elastic foundation~\cite{winkler1867lehre, selvadurai1979elastic}. The first benchmark has mixed conditions,
\begin{equation}\label{eq:cube_mixed}
    \begin{cases}
        -\Delta u + \kappa^2 u = -10 & \text{in } \Omega , \\
        u = 0 & \text{on } x_3 = 0 , \\
        \partial_{x_3} u = -2 & \text{on } x_3 = 10 , \\
        \partial_{\mathbf{n}} u = 0 & \text{on the sides} ,
    \end{cases}
\end{equation}
where the sides are the four faces normal to the $x_1$ and $x_2$ axes. The second benchmark has homogeneous Dirichlet conditions,
\begin{equation}\label{eq:cube_dirichlet}
    \begin{cases}
        -\Delta u + \kappa^2 u = f & \text{in } \Omega , \\
        u = 0 & \text{on } \partial\Omega ,
    \end{cases}
\end{equation}
where $f$ follows from the manufactured solution,
\begin{equation*}
    u = \sin\frac{\pi x_1}{10} \sin\frac{\pi x_2}{10} \sin\frac{\pi x_3}{10}\, \exp\Bigl(-\frac{\|\mathbf{x} - \mathbf{x}_0\|^2}{2 \cdot 1.2^2}\Bigr) ,
\end{equation*}
with $\mathbf{x}_0 = (3, 4, 6)$. The exact solution of~\eqref{eq:cube_mixed} depends on $x_3$ only, and \kgnet{} solves it as a full three-dimensional problem.

The cube coincides with its bounding box, and for $q = 1$ its images are the exact image system of Section~\ref{sec:lattice}. Both benchmarks use $q = 1$ and $K = 2$, which gives $124$ images per source. Since $c = \kappa^2 > 0$, the constant $\alpha_0$ is omitted (Section~\ref{sec:approximator}). Each benchmark has its own fit, with $500$ source samples and $20 \times 20$ collocation points per face, and the loads are distributed on a $50 \times 50 \times 25$ cell-centered grid. At the singular point, the value of $\Phi$ is replaced by the average of the Laplace kernel over the ball with the volume of a grid cell, multiplied by $e^{-\kappa a}$, where $a$ is the radius of this ball.

In the mixed benchmark~\eqref{eq:cube_mixed}, the Dirichlet rows of the fit are weighted as in Section~\ref{sec:fit}, and the flux on $x_3 = 10$ enters through the Neumann integral of Section~\ref{sec:boundary_data}. The fitted Green's function has a maximum Dirichlet residual of $1.1 \times 10^{-6}$ and a maximum Neumann residual of $1.1 \times 10^{-4}$. The relative $\ell^2$ error of the solution is $6.9 \times 10^{-4}$, and it is largest near the face $x_3 = 10$ (Fig.~\ref{fig:cube}a). In the Dirichlet benchmark~\eqref{eq:cube_dirichlet}, the relative $\ell^2$ error at the $62\,500$ cell centers is $8.8 \times 10^{-4}$ (Fig.~\ref{fig:cube}b). Both errors are of the same order as the error on the square at $q = 1$ and $M = 64$ (Table~\ref{tab:kgnet_cost}). With the exact image system, the third dimension, the Yukawa kernel, and the mixed conditions therefore keep the error at the level of the two-dimensional Dirichlet problem.

In three dimensions, the padded lattice of Section~\ref{sec:distributed_loads} sets the cost. It has $300 \times 300 \times 150$ points here, which is $216$ times the grid. The fit and the preparation take $3.3$~s for the Dirichlet benchmark and $3.2$~s for the mixed one. A load costs $27$ and $75$~ms, where the mixed benchmark includes its flux term, at peak GPU memories of $0.63$ and $0.72$~GiB, with the scatter map rebuilt for every load (Section~\ref{sec:cost}). On a grid with $2$ times as many points per direction, the estimated peak memory is $6.45$~GiB, which is above the free GPU memory of $4.17$~GiB. In three dimensions, memory therefore limits the grid before time does.

\section{Conclusions}
\label{sec:conclusions}

We have presented \kgnet{}, a learned Green's function for elliptic operators with constant coefficients on a fixed domain, which is fitted to the boundary conditions alone. \kgnet{} is a single-layer network whose neurons are fundamental solutions centered at the images of the source in a lattice of cells around the bounding box of the domain. The fit of its output weights is a linear least-squares problem at boundary collocation points, and the differential equation holds exactly in the interior. The sources in a cell share one weight vector, and their images are shifted or flipped copies of the source. As a result, the response to a distributed load is computed by one FFT convolution. Through a classical change of unknown, the same model serves variable coefficients as the operator of an integral equation of the second kind, which gives \kgnetv{}.

The error analysis splits the error into the fit, quadrature, and solver errors, and it bounds each of them. For the two-dimensional Laplacian and a single source, it also bounds the effective dimension of the boundary traces of the images independently of the number of layers.

For point loads at $q = 16$, the fitted Green's function reaches corrector errors near $10^{-4}$ on the disc and the triangle for sources away from the boundary. This error comes from the sharing of the weights within a cell. That is, a fit of each source on its own is far more accurate there, and the error of the shared model falls as $q$ grows. Near a boundary that does not lie on the faces of the bounding box, the error comes instead from the reflection of the source in the boundary, when this reflection lies inside the bounding box. A fit of each source on its own improves this error much less.

For distributed loads, the error converges at second order with the grid on the square. On the other domains, it levels off at the fit error, which is near $10^{-2}$ on the non-convex bracket. Nonzero Dirichlet data, which are treated by a lift (Section~\ref{sec:boundary_data}), give errors of the same order as homogeneous data. The fitted Green's function is symmetric and continuous in the source to the level of its fit error. In a three-dimensional example, the screened Poisson equation on a cube with mixed boundary conditions, the error is of the same order as in two dimensions.

We compared \kgnet{} with Geo-FNO and a plain FNO, both trained on exact solutions, and with the data-free network of \citet{sun2026singularity}, on the same test problems and workstation. For distributed loads, \kgnet{} had a lower mean error than Geo-FNO and the plain FNO, by the smallest margin on the triangle, and it also had the lower offline and per-load costs. For point loads, \kgnet{} was more accurate than Geo-FNO at a lower offline cost. The per-source cost of Geo-FNO is lower, however, so that its total time falls below that of \kgnet{} after many sources, still with larger errors. The network of \citet{sun2026singularity} was less accurate than \kgnet{} for both kinds of load, with the smallest gap near the boundary, and its training alone costs as much as tens of millions of \kgnet{} queries.
The comparisons in this paper are among learned methods, and a comparison of cost with classical solvers is outside its scope.

With variable coefficients, one fitted Laplace model served all $30$ fields of the four coefficient families. On smooth coefficients, the error of \kgnetv{} is of the same order over a wide range of contrast, whereas on rough coefficients it is set by how well the grid resolves the coefficient. A Geo-FNO that was trained for one coefficient was more accurate on that coefficient, at a higher offline cost than \kgnetv{}, and it must be trained again for every further coefficient. A Geo-FNO that was trained on a family of coefficients serves many coefficients, as \kgnetv{} does, but it was less accurate than \kgnetv{} on $28$ of the $30$ fields.

The method has limits. \kgnet{} applies to scalar operators with a closed-form fundamental solution, and \kgnetv{} applies to principal parts of the form $a\mathbf{T}_0$ with Dirichlet conditions. Anisotropic and discontinuous coefficients, Neumann conditions with a variable coefficient, and vector problems remain for future work. With a variable coefficient, the grid must resolve the coefficient, and the number of GMRES iterations grows with $\|W\|_\infty/\Lambda_1$. The domains that we tested are simply connected, and the lattice is built on an axis-aligned bounding box.
Mixed conditions were tested in the three-dimensional example alone, and nonzero Dirichlet data require the lift of Section~\ref{sec:boundary_data}.

The accuracy and the cost of the method are also limited. The fitted Green's function jumps across the faces between cells by the size of the fit error. The per-load cost and the memory of the cached scatter map grow with the grid and with the number of images, and the fine partitions that give the best accuracy are the most expensive to fit. In three dimensions, the padded lattice is much larger than the grid, so that memory limits the grid before time does.
Moreover, the error bounds are a posteriori, and they do not show that the residual of the fit tends to zero as the lattice is refined.

\FloatBarrier
\begin{appendices}
\section{Proofs}
\label{app:proofs}

\subsection{Monotonicity of the least-squares minimum}
\label{app:monotonicity}

\begin{proposition}\label{prop:monotonicity}
Fix $q$, the source and collocation samples, and let $\varepsilon_K$ be the exact minimum of the residual norm in~\eqref{eq:least_squares} with $K$ layers. Then $\varepsilon_{K+1} \le \varepsilon_K$, with strict inequality if and only if the optimal residual at $K$ layers has a nonzero projection onto the part of the column space at $K+1$ layers that is orthogonal to the column space at $K$ layers.
\end{proposition}

\begin{proof}
Adding a layer appends columns to every cell block and leaves the existing columns unchanged, so the column spaces are nested. Setting the new coefficients to zero gives a feasible vector that attains $\varepsilon_K$. Orthogonal projection of the right-hand side onto the nested spaces gives $\varepsilon_K^2 = \varepsilon_{K+1}^2 + \|P_\Delta \mathbf{r}_K\|^2$, where $P_\Delta$ projects onto the added orthogonal complement and $\mathbf{r}_K$ is the optimal residual at $K$ layers.
\end{proof}

The proposition concerns the exact minimum of the unprojected problem. With the row compression and truncation of Section~\ref{sec:fit}, the column spaces are nested only approximately, and the computed residual can increase at some $K$.

\subsection{Effective dimension}
\label{app:effective_dimension}

How far the minimum of~\eqref{eq:least_squares} decreases with added layers depends on how many independent directions the boundary values of the image terms span, which we measure by an effective dimension. As an example, we bound this dimension for the two-dimensional Laplacian with $\Gamma_D = \partial\Omega$ and a single source off the cell faces, with the images in the layers. The images in empty cells lie inside the box, where the expansion below does not apply. The boundary values are then the traces $\psi_{\mathbf{m}} = \Phi(\cdot - \vect{\xi}^{m})|_{\partial\Omega}$ of the image terms, together with $\psi_0 = 1$ for the constant. Let $\lambda_1 \ge \lambda_2 \ge \dotsb \ge 0$ be the eigenvalues of their Gram matrix in $L^2(\partial\Omega)$. For a threshold $\tau \in (0, 1)$, the effective dimension is $r_\infty(q, K; \Omega, \tau) := \max\{ r : \lambda_r > \tau^2 \lambda_1 \}$. It is the number of combinations of the traces whose norm exceeds $\tau$ times the largest. When $\tau = \tau_{\mathrm{svd}}$ and the collocation points are dense, it is also the number of singular values that the truncation of Section~\ref{sec:fit} keeps for this source (Theorem~\ref{thm:discrete_convergence}).

To bound $r_\infty$ we extend the argument of \citet{antunes2022wellconditioned}, who expand MFS kernels in harmonic polynomials on a disc that contains the domain. The images of \kgnet{} lie outside the box but can lie inside such a disc, so we expand instead in the Faber polynomials of the box, which are bounded by $2$ on every compact convex set~\cite{kovari1967faber}. Let $\varphi_R$ map the exterior of $\overline{R}$ conformally onto $\{|w| > 1\}$. The value $|\varphi_R(\vect{\xi}^m)| > 1$ measures how far an image lies from the box, and its smallest value $\rho_{\min}$ over the images of all layers is independent of $K$ and decreases toward one as the source approaches a cell face. On $\partial\Omega$, the trace of each image can be approximated by a combination of the real and imaginary parts of the Faber polynomials of degree at most $\nu$. The error of this approximation decreases like $\rho_{\min}^{-\nu}$, so it falls below $\tau$ at a degree of order $\log(1/\tau) / \log \rho_{\min}$, which is the same for all images.

\begin{theorem}[Effective dimension]\label{thm:effective_dimension}
In this example there is a degree $\nu_\tau$, depending on $q$, the box, $|\partial\Omega|$, $\rho_{\min}$ and $\tau$ and independent of $K$, with $\nu_\tau = O(\log(1/\tau) / \log \rho_{\min})$ as $\tau \to 0$, such that for every $K \ge 1$
\begin{equation}\label{eq:rank_bound}
    r_\infty(q, K; \Omega, \tau) \le \min\{ N_{q,K} + 1,\; 2\nu_\tau + 1 \} .
\end{equation}
\end{theorem}

The first bound in~\eqref{eq:rank_bound} is the number of columns and grows with $K$, while the second is independent of $K$. Once $N_{q,K}+1$ exceeds $2\nu_\tau+1$, the latter gives the tighter of the two bounds. A larger $q$ places the nearest images closer to the box, so $\rho_{\min}$ decreases toward one and $\nu_\tau$, and with it the bound, increases. Theorem~\ref{thm:effective_dimension} characterizes the image family of a single source and shows how $K$ and $q$ limit the space in which the fit lowers $\varepsilon_\rho$ for that source. The stacked system of the shared fit, which combines the sources of a cell, is assessed numerically (Appendix~\ref{app:solver}).

\emph{Proof of Theorem~\ref{thm:effective_dimension}.}
We identify $\mathbf{x} = (x_1, x_2)$ with $x_1 + \mathrm{i} x_2$. Let $\mathbf{x}_c$ be the center of the bounding box $R$, $R_D = \tfrac12 (L_1^2 + L_2^2)^{1/2}$ its half-diagonal and $L_{\min} = \min(L_1, L_2)$. Since $\overline{R}$ is compact and convex, there is a conformal map $\Psi_R$ from $\{|w| > 1\}$ onto the exterior of $\overline{R}$ with Laurent expansion
\begin{equation}\label{eq:psi_R}
    \Psi_R(w) = c_R\, w + c_0 + \sum_{k \ge 1} c_k w^{-k} ,
\end{equation}
where $c_R > 0$. For a square of side $L$, $c_R = L\,\Gamma(1/4)^2/(4\pi^{3/2}) \approx 0.590\,L$~\cite{ransford1995potential}. Let $\varphi_R = \Psi_R^{-1}$. The Faber polynomials $F_n$ of $R$ are defined by the generating function, valid for $z \in \overline{R}$ and $|w| > 1$,
\begin{equation}\label{eq:faber_gen}
    \frac{\Psi_R'(w)}{\Psi_R(w) - z} = \sum_{n \ge 0} F_n(z)\, w^{-n-1} .
\end{equation}
Each $F_n$ has degree $n$, and for a disc the $F_n$ reduce to the monomials used by \citet{antunes2022wellconditioned}. The property used below is the uniform bound
\begin{equation}\label{eq:faber_bound}
    \max_{z \in \overline{R}} |F_n(z)| \le 2, \qquad n \ge 1,
\end{equation}
which holds on every compact convex set~\cite{kovari1967faber}. Integrating~\eqref{eq:faber_gen} in $w$ and taking real parts gives, for $\vect{\zeta} \notin \overline{R}$ with $w = \varphi_R(\vect{\zeta})$ and $z \in \overline{R}$, the expansion
\begin{equation}\label{eq:log_faber}
    \ln\|\vect{\zeta} - z\| = \ln c_R + \ln|w| - \Real \sum_{n \ge 1} \frac{F_n(z)}{n\, w^n} ,
\end{equation}
which converges absolutely and uniformly on $\overline{R}$~\cite{curtiss1971faber}.

For an image $\vect{\xi}^m$ write $w_{\mathbf{m}} = \varphi_R(\vect{\xi}^m) = \rho_{\mathbf{m}} e^{\mathrm{i}\vartheta_{\mathbf{m}}}$ with $\rho_{\mathbf{m}} > 1$. The images of all layers form a set whose accumulation points lie at infinity, so $\rho_{\min} := \min_{\mathbf{m}} \rho_{\mathbf{m}} > 1$ is attained and is independent of $K$. An image in layer $k$ lies at distance at least $L_i(k-1)/q$ beyond a face of $R$, so $\|\vect{\xi}^m - \mathbf{x}_c\| \ge L_{\min}(\tfrac12 + \tfrac{k-1}{q})$. Because $\overline{R}$ lies in the disc of radius $R_D$ about $\mathbf{x}_c$ and the Green's function with pole at infinity increases with the domain~\cite[Section~4.4]{ransford1995potential}, $|\varphi_R(z)| \ge \|z - \mathbf{x}_c\|/R_D$ outside that disc, and therefore
\begin{equation}\label{eq:rho_lower}
    \begin{aligned}
    \rho_{\mathbf{m}} \ge {}& \max\Bigl\{ \rho_{\min},\; \frac{L_{\min}}{R_D}\Bigl(\frac12 + \frac{k-1}{q}\Bigr) \Bigr\} \\
    & \text{for } \mathbf{m} \text{ in layer } k .
    \end{aligned}
\end{equation}

By~\eqref{eq:log_faber} with $\Phi = -(2\pi)^{-1}\ln\|\cdot\|$, each image trace on $\partial\Omega \subset \overline{R}$ is
\begin{equation}\label{eq:phi_faber}
    \begin{aligned}
    \psi_{\mathbf{m}} = {}& -\frac{\ln c_R + \ln\rho_{\mathbf{m}}}{2\pi} \\
    & + \frac{1}{2\pi} \sum_{n \ge 1} \frac{\rho_{\mathbf{m}}^{-n}}{n} \Bigl[ \cos(n\vartheta_{\mathbf{m}}) \Real F_n \\
    & \qquad + \sin(n\vartheta_{\mathbf{m}}) \Imag F_n \Bigr] .
    \end{aligned}
\end{equation}
Truncating at degree $\nu$ splits $\psi_{\mathbf{m}} = P_{\mathbf{m}} + R_{\nu,\mathbf{m}}$, with $P_{\mathbf{m}}$ in the space
\begin{equation*}
    \mathcal{P}_\nu = \operatorname{span}\{1, \Real F_1, \Imag F_1, \dotsc, \Real F_\nu, \Imag F_\nu\} ,
\end{equation*}
of dimension at most $2\nu + 1$ and independent of $K$, $q$ and the source. The constant trace $\psi_0 = 1$ lies in $\mathcal{P}_\nu$.

\emph{Step 1 (remainder).} By~\eqref{eq:faber_bound}, $|R_{\nu,\mathbf{m}}| \le \rho_{\mathbf{m}}^{-(\nu+1)} / (\pi(\nu+1)(1 - \rho_{\mathbf{m}}^{-1}))$ on $\partial\Omega$. Squaring, integrating, using $\rho_{\mathbf{m}}^{-2(\nu+1)} \le \rho_{\min}^{-2(\nu-1)} \rho_{\mathbf{m}}^{-4}$, and grouping the $4(q + 2k - 1)$ cells of layer $k$ with~\eqref{eq:rho_lower} gives
\begin{equation}\label{eq:E_p}
    \begin{aligned}
    & \sum_{\mathbf{m}} \|R_{\nu,\mathbf{m}}\|_{L^2(\partial\Omega)}^2 \le \mathcal{E}_\nu^2 \\
    & := \frac{|\partial\Omega|\, \rho_{\min}^{-2(\nu-1)}}{\pi^2(\nu+1)^2(1 - \rho_{\min}^{-1})^2} \sum_{k \ge 1} 4(q + 2k - 1) \\
    & \quad \times \max\Bigl\{\rho_{\min}, \frac{L_{\min}}{R_D}\Bigl(\frac12 + \frac{k-1}{q}\Bigr)\Bigr\}^{-4} .
    \end{aligned}
\end{equation}
The series has terms of order $k^{-3}$ and converges, so $\mathcal{E}_\nu$ is finite, independent of $K$, and decays geometrically in $\nu$ at rate $\rho_{\min}^{-1}$. Let $\nu_\tau$ be the smallest $\nu \ge 1$ with $\mathcal{E}_\nu \le \tau |\partial\Omega|^{1/2}$, so that $\nu_\tau = O(\log(1/\tau)/\log\rho_{\min})$.

\emph{Step 2 (rank).} The first bound in~\eqref{eq:rank_bound} is the size $N_{q,K} + 1 = 4K(q+K) + 1$ of the Gram matrix $\mathsf{G}$. For the second, let $\nu = \nu_\tau$ and $n = N_{q,K} + 1 > 2\nu + 1$. The map $\mathbf{c} \mapsto \sum_j c_j P_j$ into $\mathcal{P}_\nu$ has a kernel of dimension at least $n - (2\nu + 1)$. Let $\mathcal{N}$ be a subspace of it of exactly that dimension. For $\mathbf{c} \in \mathcal{N}$, the Cauchy--Schwarz inequality gives
\begin{equation*}
    \begin{aligned}
    \mathbf{c}^{\mathsf{T}} \mathsf{G} \mathbf{c} &= \Bigl\| \sum_j c_j R_{\nu,j} \Bigr\|^2 \\
    &\le \|\mathbf{c}\|^2 \sum_j \|R_{\nu,j}\|^2 \le \|\mathbf{c}\|^2 \mathcal{E}_\nu^2 .
    \end{aligned}
\end{equation*}
By the Courant--Fischer characterization~\cite{horn2013matrix}, $\lambda_{2\nu+2} \le \max_{\mathbf{c} \in \mathcal{N}, \|\mathbf{c}\| = 1} \mathbf{c}^{\mathsf{T}} \mathsf{G} \mathbf{c} \le \mathcal{E}_\nu^2 \le \tau^2 |\partial\Omega| \le \tau^2 \lambda_1$, since $\lambda_1 \ge \mathsf{G}_{00} = |\partial\Omega|$. Hence $r_\infty \le 2\nu_\tau + 1$, which completes the proof of Theorem~\ref{thm:effective_dimension}.

\subsection{Numerical rank}
\label{app:numerical_rank}

Let $\mathbf{A}^{(s)} = [\mathbf{h}^{(s)}\ \mathbf{B}^{(s)}]$ be the single-source matrix on a collocation set $\mathcal{C}$ of $N_b$ points, with singular values $\sigma_1 \ge \sigma_2 \ge \dotsb$, and let $r_{\mathrm{num}}(q, K; \mathcal{C}, \tau) := \max\{ r : \sigma_r > \tau \sigma_1 \}$.

\begin{theorem}[Convergence of the numerical rank]\label{thm:discrete_convergence}
Let $\mathcal{C}_\ell$ be collocation sets with $N_b^{(\ell)} \to \infty$ whose points are asymptotically uniformly distributed on $\partial\Omega$. For a fixed source and fixed $(q, K)$, the scaled matrices $(|\partial\Omega|/N_b^{(\ell)}) (\mathbf{A}^{(s)})^{\mathsf{T}} \mathbf{A}^{(s)}$ converge to the Gram matrix $\mathsf{G}$, and each $(|\partial\Omega|/N_b^{(\ell)})\, \sigma_r^2$ converges to $\lambda_r$. If $\tau^2\lambda_1$ differs from every eigenvalue of $\mathsf{G}$, then $r_{\mathrm{num}}(q, K; \mathcal{C}_\ell, \tau) = r_\infty(q, K; \Omega, \tau)$ for all sufficiently large $\ell$.
\end{theorem}

\begin{proof}
The images lie outside $\overline{R} \supseteq \partial\Omega$, so the products of traces are bounded and continuous on $\partial\Omega$, and the Riemann sums that form the scaled matrix converge to the integrals that form $\mathsf{G}$. Entrywise convergence of symmetric matrices of fixed size implies convergence in the spectral norm, and Weyl's inequality~\cite{horn2013matrix} gives convergence of each eigenvalue. If every $\lambda_r$ differs from $\tau^2\lambda_1$, each scaled $\sigma_r^2$ eventually lies on the same side of the threshold as $\lambda_r$, and the two counts agree.
\end{proof}

For sampled sources of the models of Section~\ref{sec:experiments}, the numerical rank of the single-source matrix at $\tau = 10^{-12}$ is $138$ to $164$ of $229$ columns on the disc and $29$ to $33$ of $49$ on the square, whereas the matrix stacked over the sources of a disc cell has full rank (Appendix~\ref{app:solver}).

\subsection{Green's function error (Theorem~\ref{thm:green_error})}

For a fixed $\vect{\xi} \in \Omega$, let $e_{\vect{\xi}} := G_0(\cdot, \vect{\xi}) - \hat{G}(\cdot, \vect{\xi})$. Both terms satisfy $\mathcal{L}_{0,\mathbf{x}} \cdot = \delta(\cdot - \vect{\xi})$ in $\Omega$, so $\mathcal{L}_0 e_{\vect{\xi}} = 0$ in $\Omega$, and $\mathcal{B}_{\mathbf{x}} e_{\vect{\xi}} = -\mathcal{B}_{\mathbf{x}} \hat{G}(\cdot, \vect{\xi})$ on $\partial\Omega$ because $G_0(\cdot, \vect{\xi})$ satisfies the homogeneous boundary conditions. The singularities cancel and the images lie outside $\overline{\Omega}$, so $\mathcal{B}_{\mathbf{x}} \hat{G}(\cdot, \vect{\xi})$ is bounded on $\partial\Omega$ and $e_{\vect{\xi}}$ satisfies the hypothesis of the theorem. The assumption gives $\int_\Omega |e_{\vect{\xi}}|^2 \, \dd\mathbf{x} \le C_\Omega^2 \int_{\partial\Omega} |\mathcal{B}_{\mathbf{x}} \hat{G}(\mathbf{x}, \vect{\xi})|^2 \, \dd S_{\mathbf{x}}$, which is the bound~\eqref{eq:per_source} for a single source. Integration over $\vect{\xi}$ with Fubini's theorem then gives $\varepsilon_G^2 \le C_\Omega^2 \varepsilon_\rho^2$. As an example, for the Laplacian with $\Gamma_D = \partial\Omega$ the assumption holds on every bounded Lipschitz domain, as a consequence of the solvability of the Dirichlet problem with boundary data in $L^2(\partial\Omega)$~\cite{dahlberg1977estimates}. For other operators and other partitions of the boundary, it is an assumption.

\subsection{Estimate of the residual}
\label{app:residual_estimate}

Theorem~\ref{thm:green_error} involves the residual $\varepsilon_\rho$ of~\eqref{eq:residual_norm}, which is an integral over the boundary and over all sources, whereas the fit~\eqref{eq:least_squares} controls the residual at the collocation points and at the source samples. Two steps separate the two. The first concerns the boundary. For a fixed source in $\Omega$ and fixed weights, the boundary values $\mathcal{B}_{\mathbf{x}} \hat{G}(\cdot, \vect{\xi})$ are bounded and piecewise continuous on a piecewise smooth boundary, since the images lie outside $\overline{R}$. The scaled sum $(|\partial\Omega|/N_b) \sum_b |\mathcal{B}_b \hat{G}(\cdot, \vect{\xi})|^2$ therefore converges to the boundary integral in~\eqref{eq:per_source} as the collocation points become dense, by the Riemann-sum argument of Theorem~\ref{thm:discrete_convergence}. For a finite number of points, however, the residual between the collocation points can exceed the residual at them.
The second step concerns the sources. The weights are fitted to the source samples, so that the residual at these samples tends to underestimate the residual at the other sources of the cell. The average of the squared boundary residual over held-out sources, evaluated at the collocation points and weighted by the measure of $\Omega \cap C_{\mathbf{r}}$ and summed over the cells, is the estimate of $\varepsilon_\rho^2$ that Algorithm~\ref{alg:train} reports. Note that it is an estimate and not a bound.

\subsection{Fit error (Theorem~\ref{thm:training_error})}
\label{app:vc_proof}

Let $\mathcal{S}_{\hat{G}}$ be the integral operator with kernel $\hat{G}$. The operator $\mathcal{S}_{\hat{G}} - \mathcal{S}_0$ has the kernel $\hat{G} - G_0$, so its norm on $L^2(\Omega)$ is at most its Hilbert--Schmidt norm $\varepsilon_G$. For constant coefficients and any partition of $\partial\Omega$, $u = \mathcal{S}_0 f$ and $\bar{u} = \mathcal{S}_{\hat{G}} f$, so $\|u - \bar{u}\|_{L^2(\Omega)} \le \varepsilon_G \|f\|_{L^2(\Omega)}$, which is~\eqref{eq:training_bound} with $C_W = 1$. For variable coefficients, let $\widetilde{W} := W - c_0$ and $g := e^{-\varphi} f/a$. The functions $\chi = e^{-\varphi} u$ and $\bar{\chi} = e^{-\varphi} \bar{u}$ solve~\eqref{eq:second_kind} with $\mathcal{S}_0$ and with $\mathcal{S}_{\hat{G}}$, and subtracting the two equations gives
\begin{equation*}
    (I + \mathcal{S}_{\hat{G}}\widetilde{W})(\chi - \bar{\chi}) = (\mathcal{S}_{\hat{G}} - \mathcal{S}_0)(\widetilde{W}\chi - g) .
\end{equation*}
Since $I + \mathcal{S}_{\hat{G}}\widetilde{W} = (I + \mathcal{S}_0\widetilde{W})\bigl[I + (I + \mathcal{S}_0\widetilde{W})^{-1}(\mathcal{S}_{\hat{G}} - \mathcal{S}_0)\widetilde{W}\bigr]$ and the second term in the bracket has norm at most $\kappa_W \varepsilon_G \omega < 1$, a Neumann series gives $\|(I + \mathcal{S}_{\hat{G}}\widetilde{W})^{-1}\| \le \kappa_W/(1 - \kappa_W \varepsilon_G \omega)$. Since $\mathcal{L}_0$ is self-adjoint, $\|\mathcal{S}_0\| = 1/\Lambda_1$ on $L^2(\Omega)$, where $\Lambda_1$ is the first Dirichlet eigenvalue of $\mathcal{L}_0$ on $\Omega$. Hence $\|\chi\| \le \kappa_W \|g\|/\Lambda_1$ and $\|\widetilde{W}\chi - g\| \le (1 + \kappa_W \omega/\Lambda_1) \|g\|$. Since $u - \bar{u} = e^{\varphi}(\chi - \bar{\chi})$ and $\|g\| \le \|e^{-\varphi}/a\|_\infty \|f\|$, this gives~\eqref{eq:training_bound} with
\begin{equation*}
    C_W = \frac{\|e^{\varphi}\|_\infty\, \|e^{-\varphi}/a\|_\infty\, \kappa_W (1 + \kappa_W \omega/\Lambda_1)}{1 - \kappa_W \varepsilon_G \omega} ,
\end{equation*}
which reduces to one when $\varphi = 0$, $a = 1$, $\kappa_W = 1$ and $\omega = 0$.

\subsection{Grid norm}

\begin{lemma}[Grid norm]\label{lem:grid_norm}
For $\delta > 0$, $\|u - \bar{u}\|_{h,\delta} \le C_\delta\, \|u - \bar{u}\|_{L^2(\Omega)}$, where $C_\delta$ depends on $\delta$, the grid and the coefficients. For example, for $\mathcal{L} = -\Delta + c$ with a constant $c \ge 0$, $C_\delta = (1 + \ell/(2\delta))^{d/2}$, where $\ell$ is the diameter of a grid cell.
\end{lemma}

\emph{Proof.}

The function $e := e^{-\varphi}(u - \bar{u}) = \chi - \bar{\chi}$ solves $-\nabla \cdot (\mathbf{T}_0 \nabla e) + W e = 0$ in $\Omega$ and is smooth there~\cite{gilbarg2001elliptic}. For $i \in \mathcal{P}_\delta$ the ball $B_\delta(\mathbf{x}_i)$ lies in $\Omega$. The local boundedness of solutions~\cite[Theorem~8.17]{gilbarg2001elliptic} gives $|e(\mathbf{x}_i)| \le C \delta^{-d/2} \|e\|_{L^2(B_\delta(\mathbf{x}_i))}$, with $C$ depending on $d$, on the ellipticity of $\mathbf{T}_0$ and on $\delta^2 \|W\|_\infty$. Since the cells of the points of $\mathcal{P}_\delta$ are disjoint and lie in $\Omega$, summation gives $\|e\|_{h,\delta} \le |\Omega|^{1/2} C \delta^{-d/2} \|e\|_{L^2(\Omega)}$, and the factors $e^{\pm\varphi}$ give the lemma. For $\mathcal{L} = -\Delta + c$ with a constant $c \ge 0$, $e = u - \bar{u}$ and $\Delta(e^2) = 2|\nabla e|^2 + 2c\, e^2 \ge 0$, so $e^2$ is subharmonic, and the mean value inequality for subharmonic functions~\cite[Theorem~2.1]{gilbarg2001elliptic} gives $e(\mathbf{x}_i)^2 \le |B_\delta|^{-1} \int_{B_\delta(\mathbf{x}_i)} e^2$. Multiplying by $h^d |R|$ and summing over $\mathcal{P}_\delta$,
\begin{equation*}
    \|e\|_{h,\delta}^2 \le \frac{1}{|B_\delta|} \int_\Omega e(\mathbf{y})^2\, h^d |R|\, N(\mathbf{y}) \, \dd\mathbf{y} ,
\end{equation*}
where $N(\mathbf{y})$ is the number of points $\mathbf{x}_i$, $i \in \mathcal{P}_\delta$, with $|\mathbf{x}_i - \mathbf{y}| < \delta$. The cells of these points are disjoint and lie in the ball of radius $\delta + \ell/2$ about $\mathbf{y}$, so $h^d |R|\, N(\mathbf{y}) \le |B_{\delta + \ell/2}| = (1 + \ell/(2\delta))^d\, |B_\delta|$, which gives $C_\delta = (1 + \ell/(2\delta))^{d/2}$.

\subsection{Quadrature error (Theorem~\ref{thm:quadrature})}

Each grid cell lies in $\Omega$ and in one region of the source partition, so on each source region the image sum and the constant are integrated by the midpoint rule with the accuracy of a smooth integrand. At grid points at distance at least $\delta$ from $\partial\Omega$, all images are at positive distance, so the second derivatives are bounded by constants depending on $\delta$, and the error of these terms is at most a constant times $h^2$~\cite{davis1984methods}. For the free-space term we compare cell by cell. On the self cell, the rule uses the average of $\Phi$ over the cell, so that the error comes from the variation of $f$ over the cell and is at most $O(h^2)$. When this average is replaced by the average over the disc or ball of the cell's measure, the two averages differ by $O(h^{2-d})$, and multiplication by the cell measure $O(h^d)$ again gives $O(h^2)$. On a cell at distance $kh$, $k \ge 1$, the midpoint error is at most $C h^{d+2} (kh)^{-d}$, since second derivatives of $\Phi$ grow as $r^{-d}$, and there are $O(k^{d-1})$ such cells, so shell $k$ contributes $O(h^2/k)$, and the sum over $k \le 1/h$ is $O(h^2 \log(1/h))$. This gives~\eqref{eq:quadrature_bound}. The cells of the points of $\mathcal{P}_\delta$ are disjoint and lie in $\Omega$, so $\|v\|_{h,\delta} \le |\Omega|^{1/2} \max_{i \in \mathcal{P}_\delta} |v_i|$, and~\eqref{eq:quadrature_bound} gives~\eqref{eq:quadrature_norm}.

When $\Omega$ is not a union of grid cells, the theorem does not apply as stated. The grid cells whose centers lie in $\Omega$ then cover a region that differs from $\Omega$ by a layer of width $O(h)$ along $\partial\Omega$. For a field point at a distance of at least $\delta$ from $\partial\Omega$, the integrand is bounded on this layer, so that the layer contributes an error of at most $O(h)$. The contribution is smaller where the integrand is small in the layer, as near a Dirichlet boundary, where $G_0(\mathbf{x}_i, \cdot)$ vanishes.

\section{Domains, test problems, and the selection of solver and lattice}
\label{app:selection}

\subsection{Domains and test problems}
\label{app:domains}

All two-dimensional domains lie in the box $[0, 500]^2$. We draw the $50$ test loads and the $1000$ test sources of each domain with the seeds $20260924$ and $20260926$. The theta-function reference on the square agrees with an arbitrary-precision evaluation to $2.1 \times 10^{-12}$ in relative terms.

The heptagon has the vertices $(250, 50)$, $(400, 100)$, $(480, 300)$, $(400, 480)$, $(200, 450)$, $(50, 350)$, and $(80, 150)$. The engine bracket has the vertices $(40, 110)$, $(80, 55)$, $(170, 30)$, $(350, 40)$, $(440, 100)$, $(475, 175)$, $(475, 235)$, $(360, 235)$, $(335, 175)$, $(280, 135)$, $(200, 120)$, $(145, 145)$, $(115, 205)$, $(115, 300)$, $(150, 365)$, $(220, 395)$, $(300, 385)$, $(350, 345)$, $(365, 285)$, $(475, 285)$, $(475, 350)$, $(435, 425)$, $(340, 475)$, $(170, 480)$, $(75, 430)$, and $(30, 340)$. On the bracket, the box has $11$ empty cells at $q = 8$ and $93$ at $q = 16$, and these cells hold images (Section~\ref{sec:images}).

The manufactured solutions are $u = b_\Omega w$. For a polygon, $b_\Omega(\mathbf{x}) = \prod_e d_e(\mathbf{x})/d_e^{\max}$, where $d_e$ is the signed distance to the edge $e$, positive inside, and $d_e^{\max}$ is its maximum over $\Omega$. For the disc of radius $R$ and center $\mathbf{x}_0$, $b_\Omega = 1 - \|\mathbf{x} - \mathbf{x}_0\|^2/R^2$. The load $f = -\Delta(b_\Omega w)$ is computed in closed form. The test profiles are,
\begin{equation}\label{eq:random_profile}
    \begin{aligned}
    w_s(\mathbf{x}) = {}& \beta_s + \sum_{\ell = 1}^{n_s} A_{s\ell} \exp\Bigl[ -\frac{(x_1 - c_{1,s\ell})^2}{2\sigma_{1,s\ell}^2} \\
    & - \frac{(x_2 - c_{2,s\ell})^2}{2\sigma_{2,s\ell}^2} \Bigr],
    \end{aligned}
\end{equation}
with $1 \le n_s \le 5$, $\beta_s \sim \mathcal{U}(0.5, 1.5)$, $A_{s\ell} \sim \mathcal{U}(0.5, 2.0)$, $\sigma_{1,s\ell}, \sigma_{2,s\ell} \sim \mathcal{U}(0.04\,L_{\min}, 0.14\,L_{\min})$, and centers that are uniform in $\Omega$. The training and validation loads of the neural operators are drawn from the same family with other seeds.

The point-load references on the heptagon and the bracket are cell-centered finite-difference solutions on the box. We select the grid from $M = 100, 200, \dotsc, 1000$ as the first one for which the relative change at a fixed monitor point falls below $2 \times 10^{-3}$ for two consecutive refinements. This rule gives $M = 600$ for the heptagon and $M = 500$ for the bracket. For the point-load statistics of the bracket in Section~\ref{sec:grid}, the reference is a Shortley--Weller corrector at $M = 1024$, and we mark errors below its difference from $M = 512$ as unresolved.

\subsection{Solver}
\label{app:solver}

\subsubsection{The trace basis}
The row compression of Section~\ref{sec:fit} projects the rows of each source sample onto an orthonormal basis $\mathbf{Q}_b$ of polynomial boundary traces. Let $z$ be the complex coordinate of the bounding box, scaled so that the box is $[-1, 1]^2$. On the disc, the triangle, and the flower domain, $\mathbf{Q}_b$ spans the values at the collocation points of the real and imaginary parts of $1, z, \dotsc, z^p$, which we orthogonalize by an Arnoldi process. For $n$ image columns, the degree is $p = \min\{768, \max\{128, \lceil (n-1)/2 \rceil + 8\}\}$. On the square, $\mathbf{Q}_b$ consists instead of four blocks of polynomials of degree $p$, each supported on one side.

The trace basis has degree $128$ on the disc and $218$ on the triangle, with $257$ and $437$ columns, and degree $128$ on each side of the square, with $516$ columns. The truncation threshold is $\tau_{\mathrm{svd}} = 10^{-12}$. Table~\ref{tab:basis} refits the disc and the triangle with half and with twice this basis. The retained rank and the errors agree to three digits, the held-out residual changes by at most $0.2\%$, and the fit time grows with the basis.

\subsubsection{Conditioning and retained rank}
For the lattices of Section~\ref{sec:experiments}, the matrix of a single source has a condition number above $10^{17}$. Stacking the samples of a cell restores independent directions. The truncation therefore keeps all $228$ image columns in every cell of the disc, where the column-scaled cell matrix has a condition number of about $10^{9}$, and $341$ to $351$ of the $420$ columns on the triangle.

\subsubsection{Three dimensions}
The three-dimensional fit of Section~\ref{sec:cube} does not use the trace basis. It scales the columns and computes a $QR$ factorization and a singular value decomposition of a calibration matrix, which is assembled for $12$ sources. The retained singular vectors define a change of coordinates for the weights, and the fit is then accumulated in these coordinates over all collocation rows.

\subsubsection{Comparison with other solvers}
We check the solver of Section~\ref{sec:fit} against five alternatives on one point load on the disc with a closed-form reference. The alternatives are the direct least-squares solution, pivoted $QR$ with the tolerance $10^{-10}$, and column-normalized least squares with the reciprocal-condition cutoffs $10^{-10}$, $10^{-12}$, and $10^{-14}$. Each is run at $q = 1$, $2$, and $4$ with increasing $K$. Figure~\ref{fig:solver_comparison} plots the residual of the fit, the masked field error, and the condition number of the matrix that each solver forms against the number of columns for a single source, $N_{q,K} + 1$. Section~\ref{sec:s_solver_comparison} of Online Resource~1 gives $q = 2$, the square, and the triangle.

For every solver, the residual of the fit and the field error fall over the first few layers and level off at the same layer, at a level that falls as $q$ increases. The dependence on $q$ therefore comes from the images and not from the solver. At $q = 1$, over an intermediate range of column counts, the direct and the column-normalized solvers reach field errors between $10^{-8}$ and $10^{-7}$, with a minimum that moves with the truncation threshold, whereas the solver of Section~\ref{sec:fit} stays near $10^{-6}$. This solver keeps its transformed system well conditioned over the whole range and carries the shared constant of the model, and its error on this problem lies below the errors of the distributed-load studies.

\subsubsection{The two evaluation forms}
Table~\ref{tab:equiv} compares the two evaluation forms of Section~\ref{sec:distributed_loads}, that is, the form with one kernel per cell and combination of signs and the single convolution. The two agree to rounding. The single convolution is faster for $q > 1$. At $q = 1$, with one cell, four kernels, and a smaller padded lattice, the form with kernels is faster.

\begin{table*}[t]
    \centering
    \footnotesize
    \setlength{\tabcolsep}{3.5pt}
    \caption{Sensitivity of the fit to the size of the trace basis}
    \label{tab:basis}
    \begin{tabular}{@{} l c r r c c c c r @{}}
        \toprule
        Model & Factor$^{\mathrm{a}}$ & Degree$^{\mathrm{b}}$ & $n_Q$$^{\mathrm{c}}$ & Rank$^{\mathrm{d}}$ & $R_{\mathrm{ho}}$$^{\mathrm{e}}$ & $E$$^{\mathrm{f}}$ & Far median$^{\mathrm{g}}$ & $A$ (s) \\
        \midrule
        Disc, $(16,3)$ & $0.5$ & $64$ & $129$ & $228$ & $5.27 \times 10^{-3}$ & $2.83 \times 10^{-4}$ & $1.17 \times 10^{-4}$ & $92.1$ \\
        Disc, $(16,3)$ & $1$ & $128$ & $257$ & $228$ & $5.27 \times 10^{-3}$ & $2.83 \times 10^{-4}$ & $1.17 \times 10^{-4}$ & $98.0$ \\
        Disc, $(16,3)$ & $2$ & $256$ & $513$ & $228$ & $5.27 \times 10^{-3}$ & $2.83 \times 10^{-4}$ & $1.18 \times 10^{-4}$ & $112$ \\
        Triangle, $(16,5)$ & $0.5$ & $109$ & $219$ & $341$ to $351$ & $5.26 \times 10^{-3}$ & $6.98 \times 10^{-4}$ & $1.32 \times 10^{-4}$ & $206$ \\
        Triangle, $(16,5)$ & $1$ & $218$ & $437$ & $341$ to $351$ & $5.27 \times 10^{-3}$ & $6.98 \times 10^{-4}$ & $1.32 \times 10^{-4}$ & $220$ \\
        Triangle, $(16,5)$ & $2$ & $436$ & $873$ & $341$ to $351$ & $5.27 \times 10^{-3}$ & $6.98 \times 10^{-4}$ & $1.32 \times 10^{-4}$ & $245$ \\
        \bottomrule
    \end{tabular}
    \footnotetext[a]{Factor $1$ is the model of Section~\ref{sec:experiments}}
    \footnotetext[b]{Polynomial degree of the trace basis}
    \footnotetext[c]{Columns of $\mathbf{Q}_b$}
    \footnotetext[d]{Retained rank of the image block over the cells}
    \footnotetext[e]{Raw held-out boundary residual}
    \footnotetext[f]{Mean error of the $50$ test loads at $M = 256$}
    \footnotetext[g]{Far-source median corrector error at $128 \times 128$ receivers}
\end{table*}

\begin{table*}[t]
    \centering
    \footnotesize
    \caption{Evaluation with kernels per cell against the single convolution}
    \label{tab:equiv}
    \begin{tabular}{@{} l c r l c @{}}
        \toprule
        Domain & $(q, K)$ & Images & Weights & Relative difference$^{\mathrm{a}}$ \\
        \midrule
        Square & $(1, 3)$ & $48$ & one vector & $5.1 \times 10^{-16}$ \\
        Disc & $(2, 3)$ & $60$ & per cell & $6.9 \times 10^{-16}$ \\
        Triangle & $(4, 3)$ & $84$ & per cell & $6.0 \times 10^{-16}$ \\
        Disc & $(16, 3)$ & $228$ & per cell & $8.1 \times 10^{-16}$ \\
        Bracket & $(8, 2)$ & $91$ & per cell & $5.3 \times 10^{-16}$ \\
        \bottomrule
    \end{tabular}

    \medskip
    \begin{tabular}{@{} l c c c c c @{}}
        \toprule
        Model & Per-cell (ms)$^{\mathrm{b}}$ & Single (ms)$^{\mathrm{b}}$ & Ratio & Side, per-cell$^{\mathrm{c}}$ & Side, single$^{\mathrm{c}}$ \\
        \midrule
        Square, $(1, 3)$ & $0.91$ & $1.7$ & $0.52$ & $256$ & $1024$ \\
        Disc, $(16, 3)$ & $31$ & $0.91$ & $34$ & $256$ & $304$ \\
        \bottomrule
    \end{tabular}
    \footnotetext[a]{Of the two volume terms at $M = 32$, with nonzero weights}
    \footnotetext[b]{Median of $50$ host-to-host queries at $M = 128$}
    \footnotetext[c]{Side of the padded lattice of each form}
\end{table*}

\begin{figure*}[t]
    \centering
    \setlength{\tabcolsep}{2pt}
    \begin{tabular}{@{}ccc@{}}
        \includegraphics[width=0.32\textwidth]{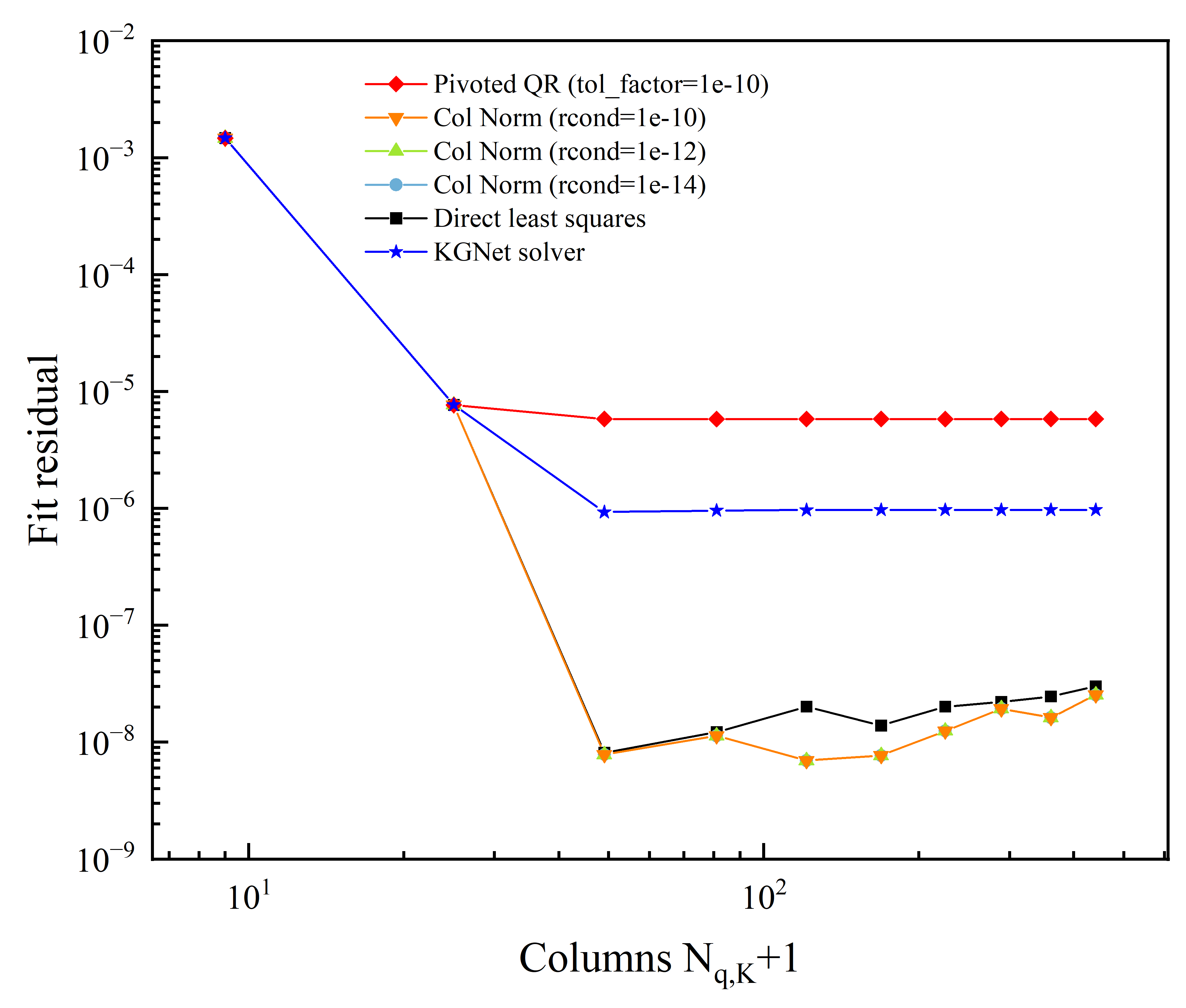} &
        \includegraphics[width=0.32\textwidth]{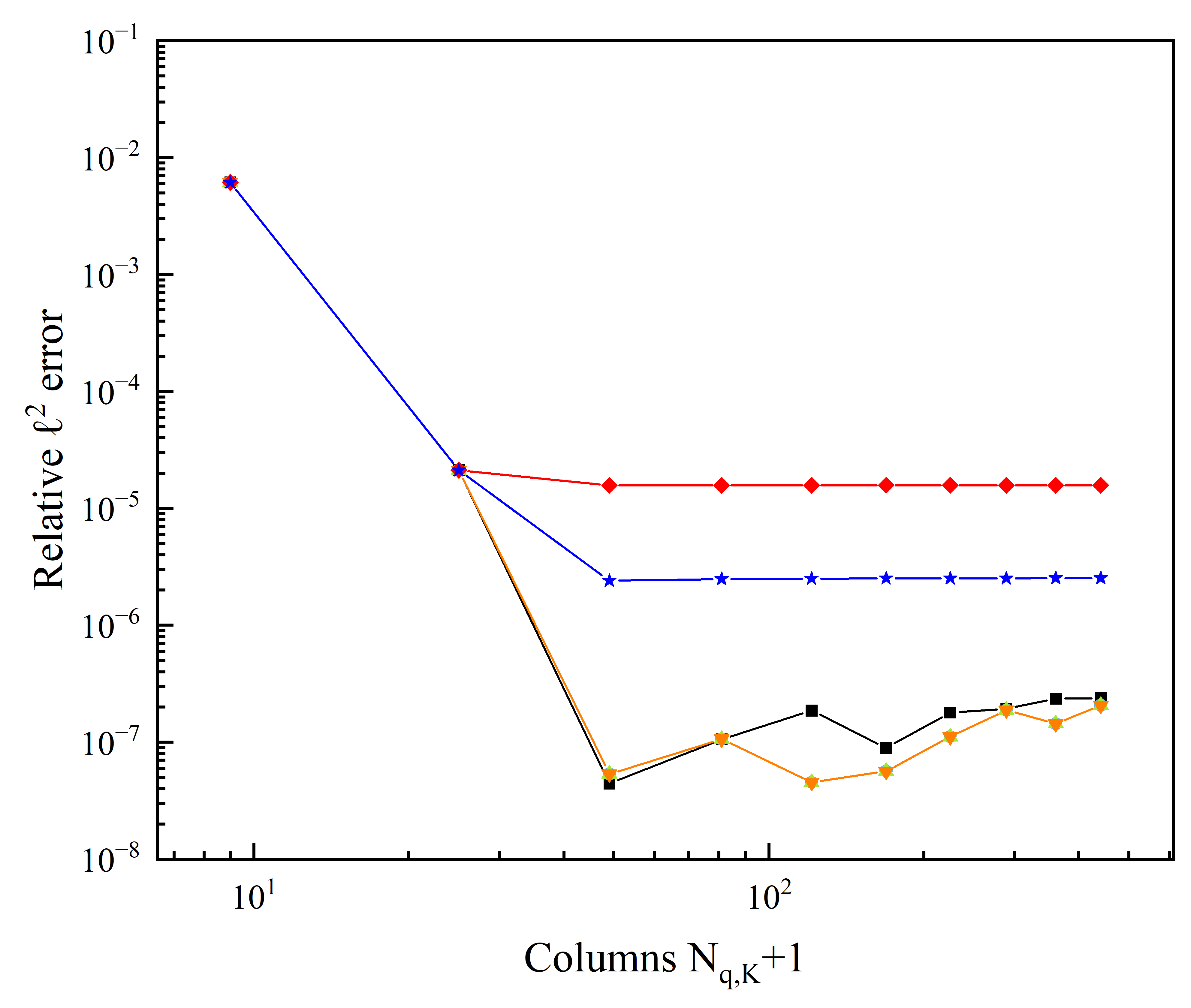} &
        \includegraphics[width=0.32\textwidth]{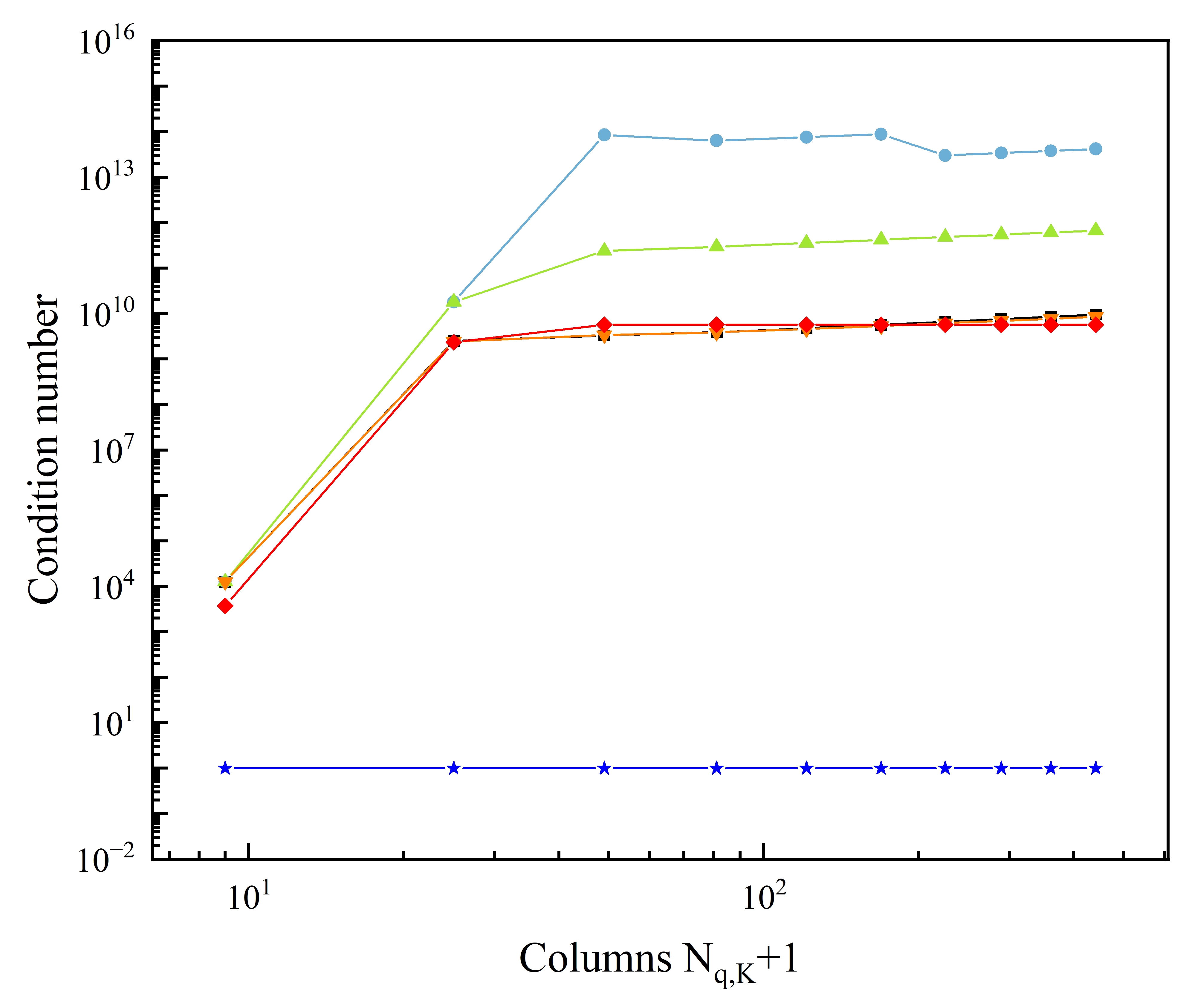} \\[-2pt]
        \multicolumn{3}{c}{\small (a) $q = 1$} \\[2pt]
        \includegraphics[width=0.32\textwidth]{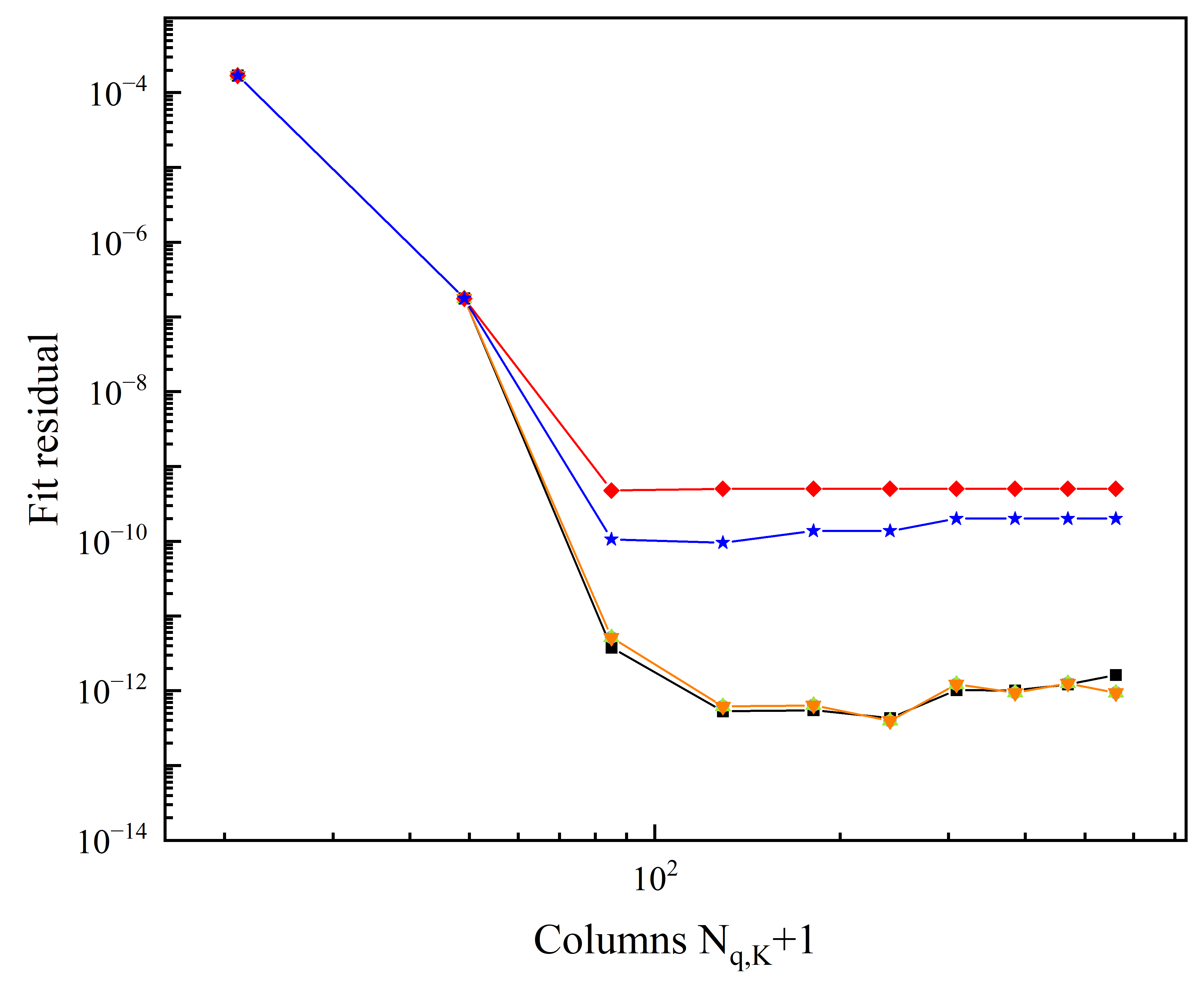} &
        \includegraphics[width=0.32\textwidth]{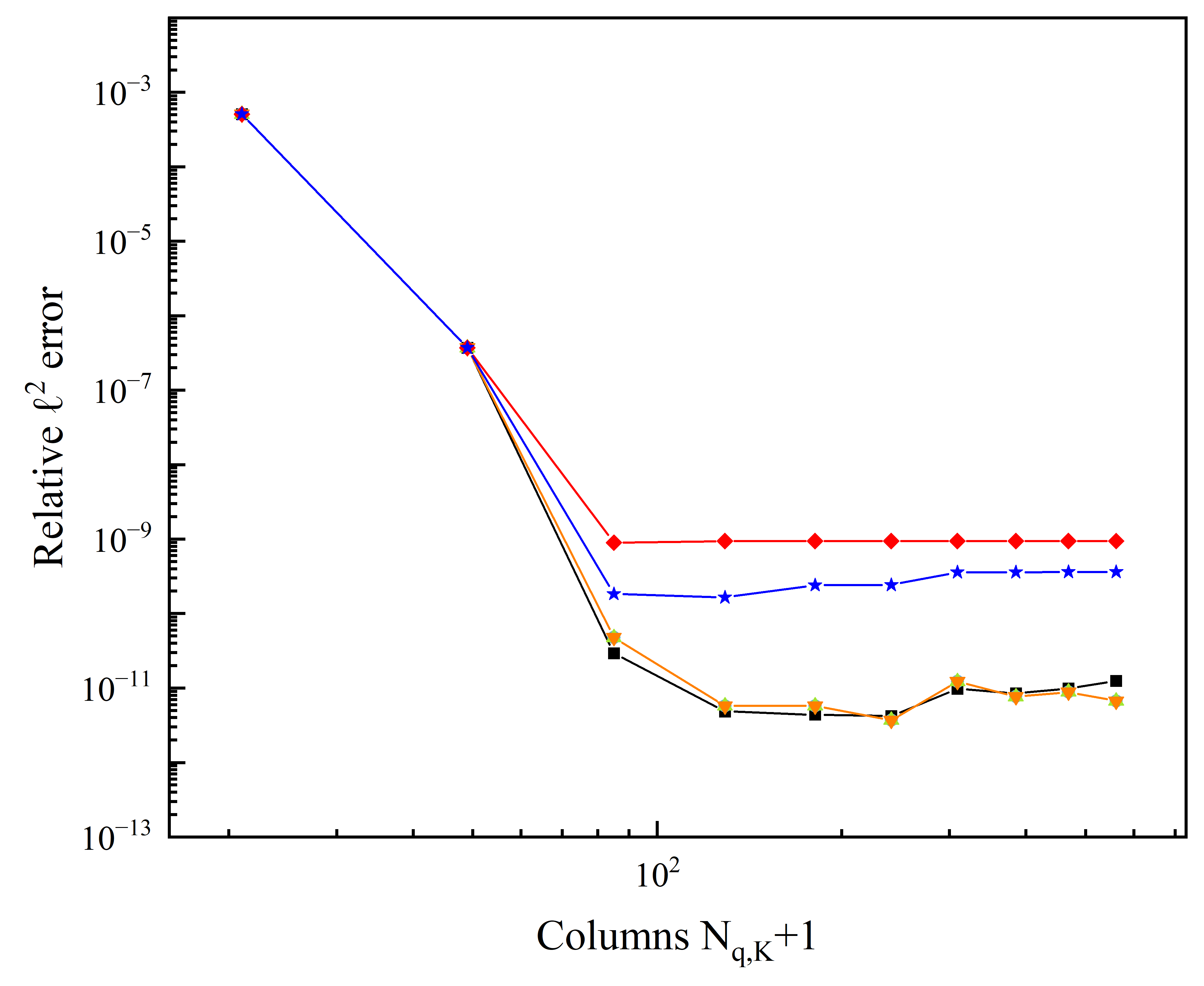} &
        \includegraphics[width=0.32\textwidth]{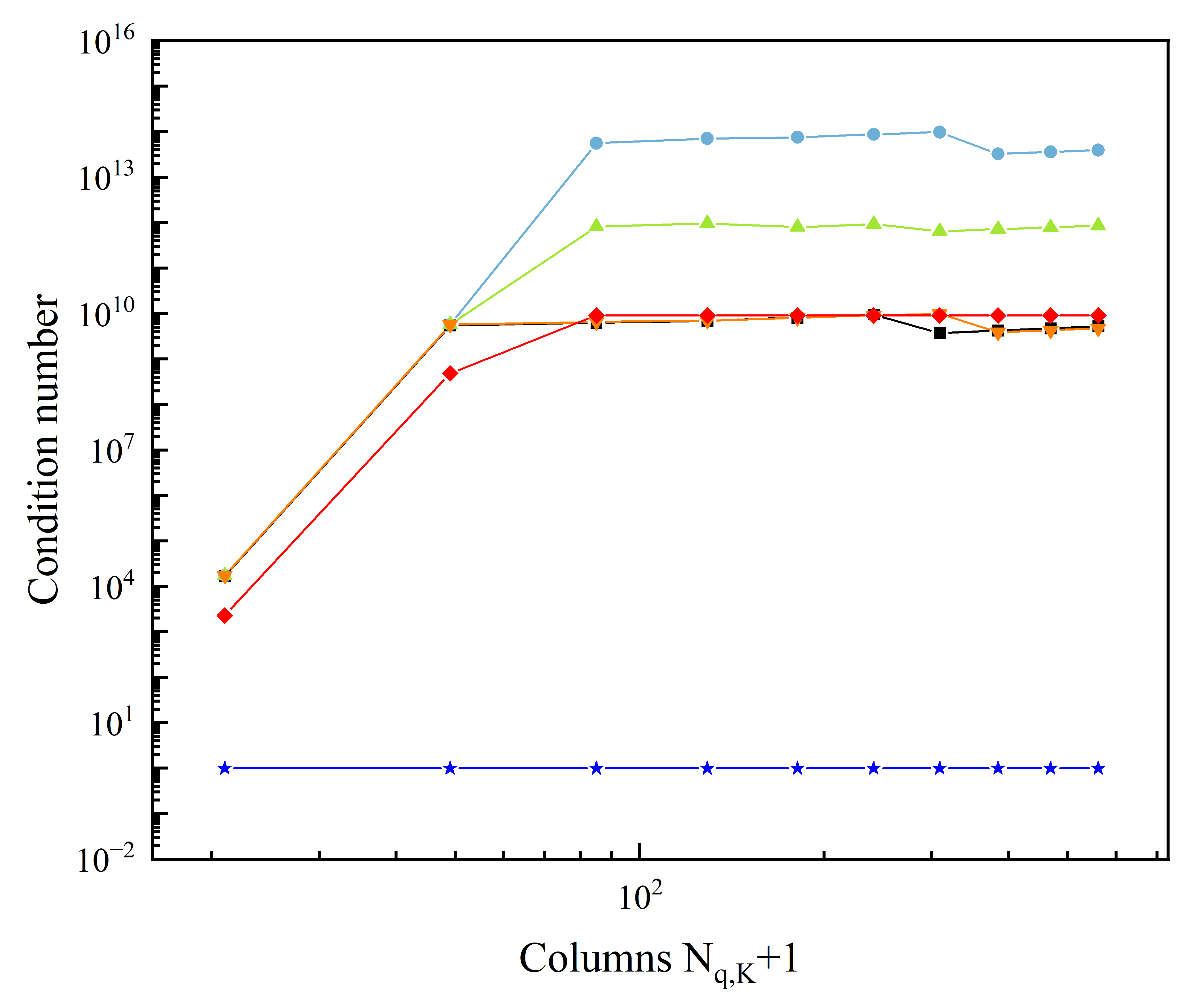} \\[-2pt]
        \multicolumn{3}{c}{\small (b) $q = 4$}
    \end{tabular}
    \caption{Solver comparison on a point load on the disc. For pivoted $QR$ the condition number is the diagonal ratio $|R_{11}|/|R_{rr}|$, a lower bound}
    \label{fig:solver_comparison}
\end{figure*}

\subsection{Lattice parameters}
\label{app:lattice}

\begin{figure*}[t]
    \centering
    \setlength{\tabcolsep}{2pt}
    \begin{tabular}{@{}cc@{}}
        \includegraphics[width=0.45\textwidth]{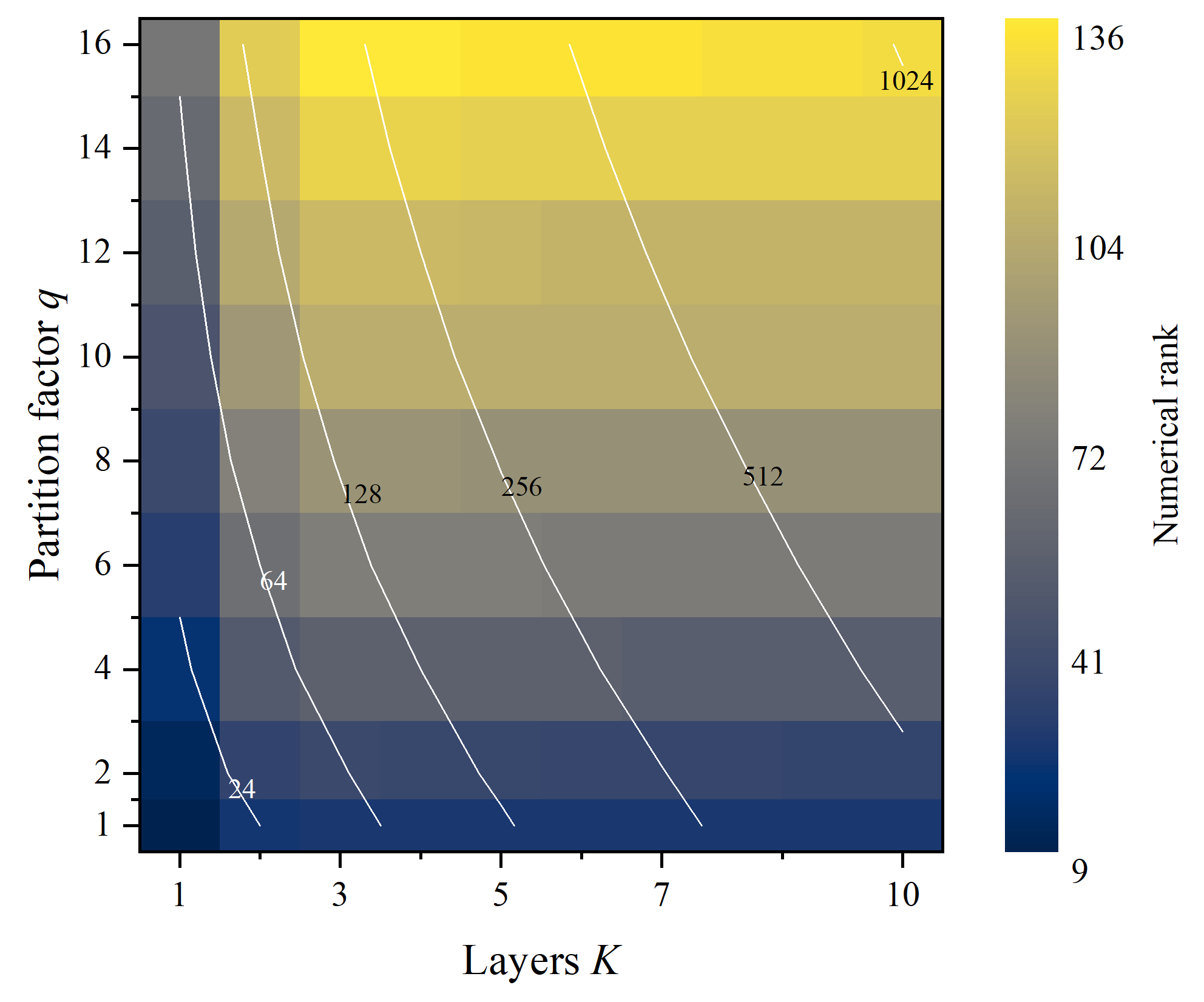} &
        \includegraphics[width=0.45\textwidth]{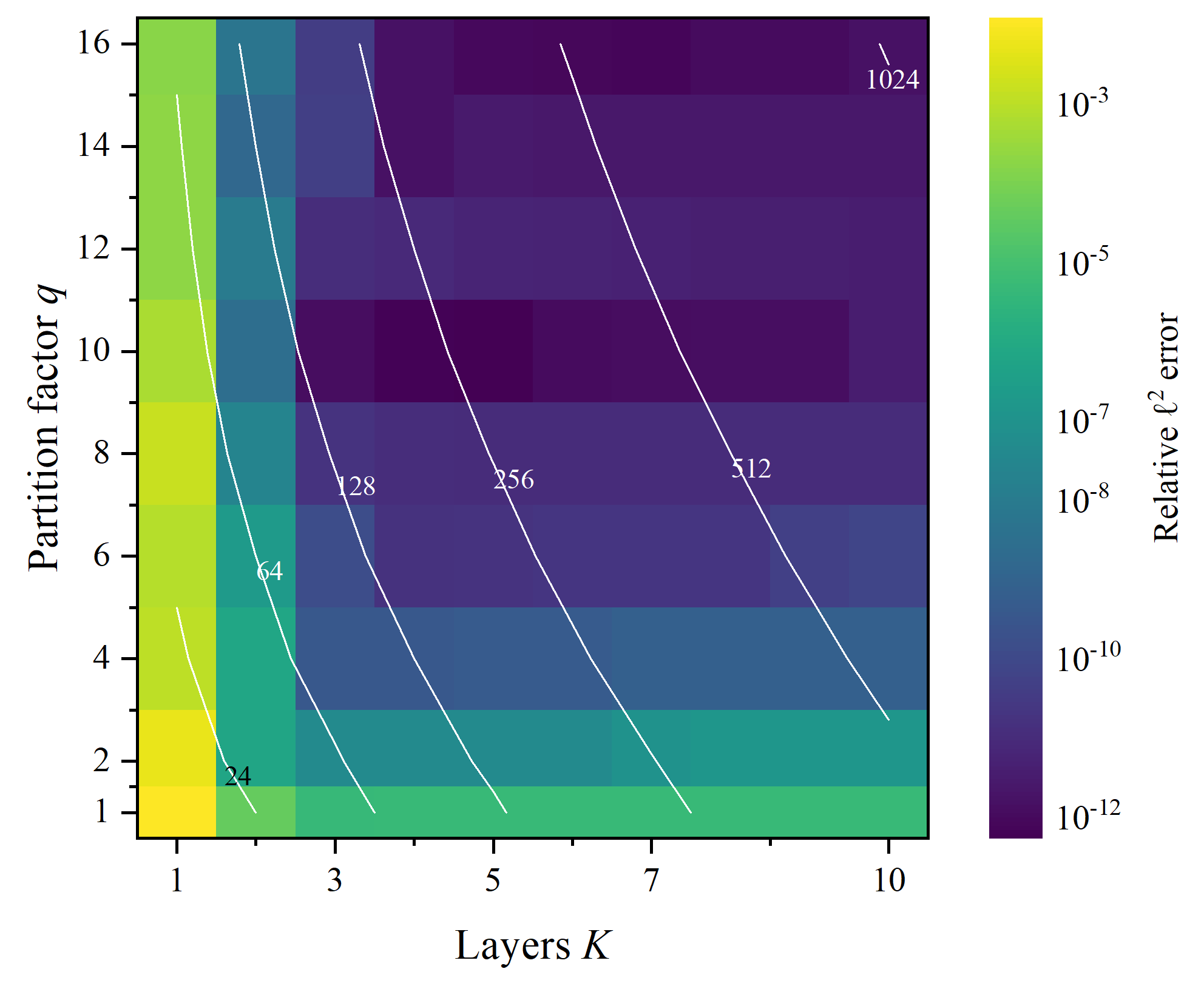} \\[-2pt]
        {\small (a) Disc, rank} & {\small (b) Disc, error} \\[2pt]
        \includegraphics[width=0.45\textwidth]{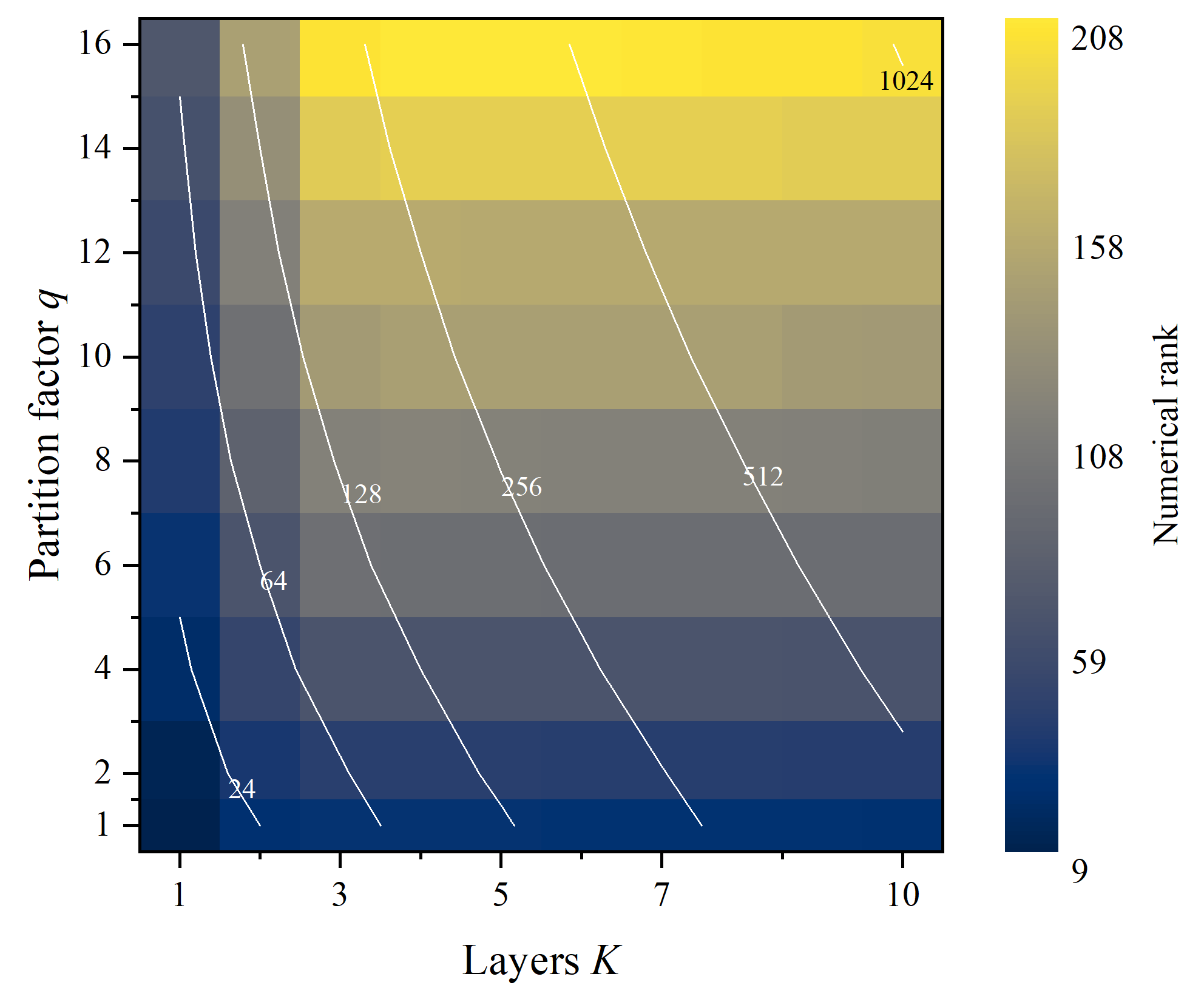} &
        \includegraphics[width=0.45\textwidth]{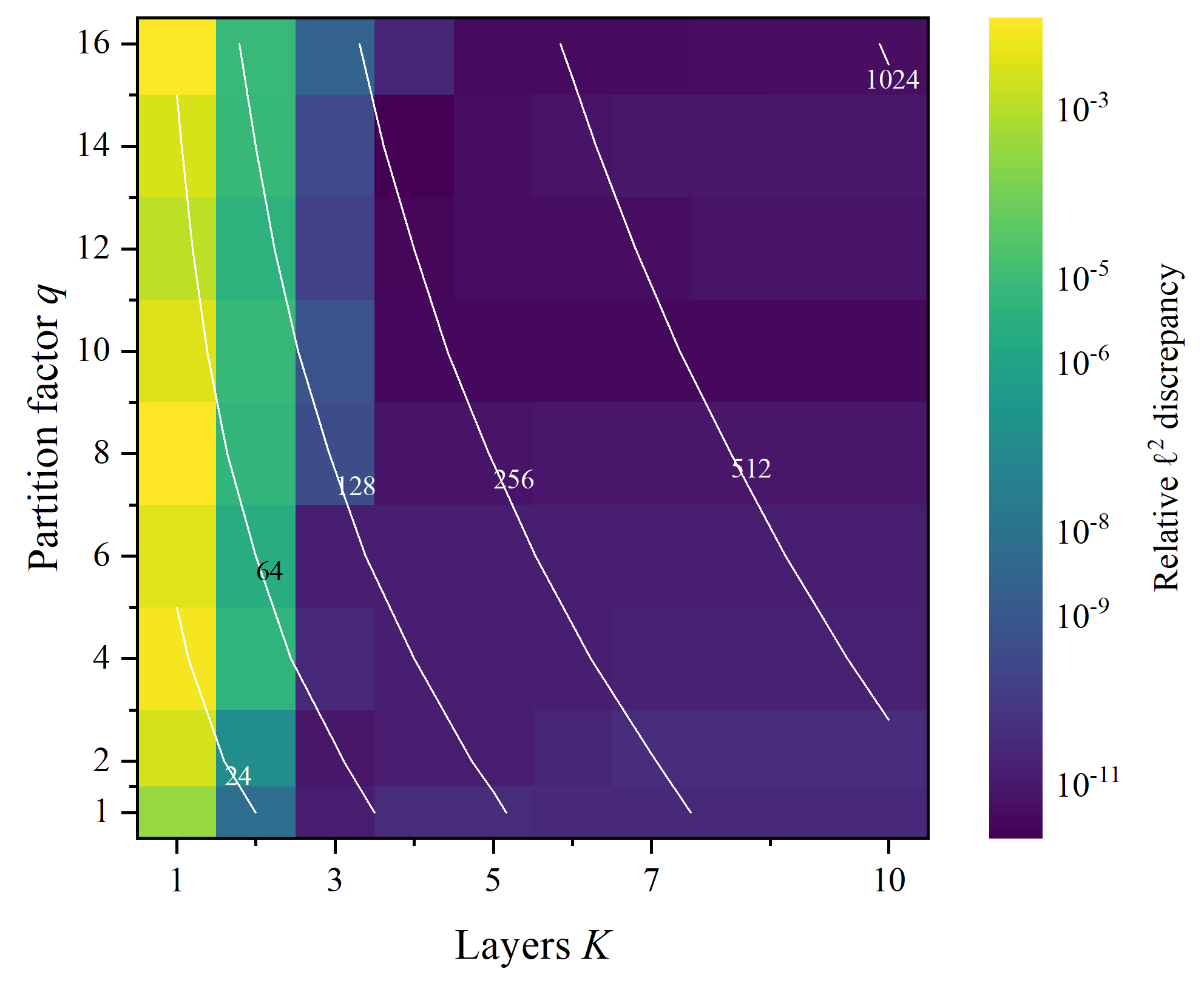} \\[-2pt]
        {\small (c) Square, rank} & {\small (d) Square, error}
    \end{tabular}
    \caption{Numerical rank and point-load error over the lattice parameters}
    \label{fig:lattice_maps}
\end{figure*}

For point loads, we read the lattice parameters from sweeps of fits with a fixed source over $(q, K)$. The sweeps record the numerical rank of the unscaled single-source matrix at the relative threshold $10^{-10}$ and the error of the point-load field (Fig.~\ref{fig:lattice_maps}, with contours of the image count $N_{q,K}$). At fixed $q$, the rank and the error improve over the first few layers and then stop changing. Across $q$, the plateau of the rank rises and that of the error falls. Both observations agree with Theorem~\ref{thm:effective_dimension}, whose bound is independent of $K$ and loosens as $q$ grows. We take the least expensive pair that reaches the observed plateau of the rank,
\begin{equation}\label{eq:param_choice}
    \begin{aligned}
    (q^*, K^*) = {}& \arg\min_{(q, K)} N_{q,K} \\
    & \text{subject to } r_{\mathrm{num}}(q, K) = \max_{(q,K)} r_{\mathrm{num}},
    \end{aligned}
\end{equation}
over the tested range. Along a contour of constant image count, the rank rises toward larger $q$ and smaller $K$. A larger $q$, however, also raises the number of source cells and hence the fit time of the model, from seconds at $q = 4$ to minutes at $q = 16$.

\begin{figure*}[t]
    \centering
    \setlength{\tabcolsep}{2pt}
    \begin{tabular}{@{}cc@{}}
        \includegraphics[width=0.42\textwidth]{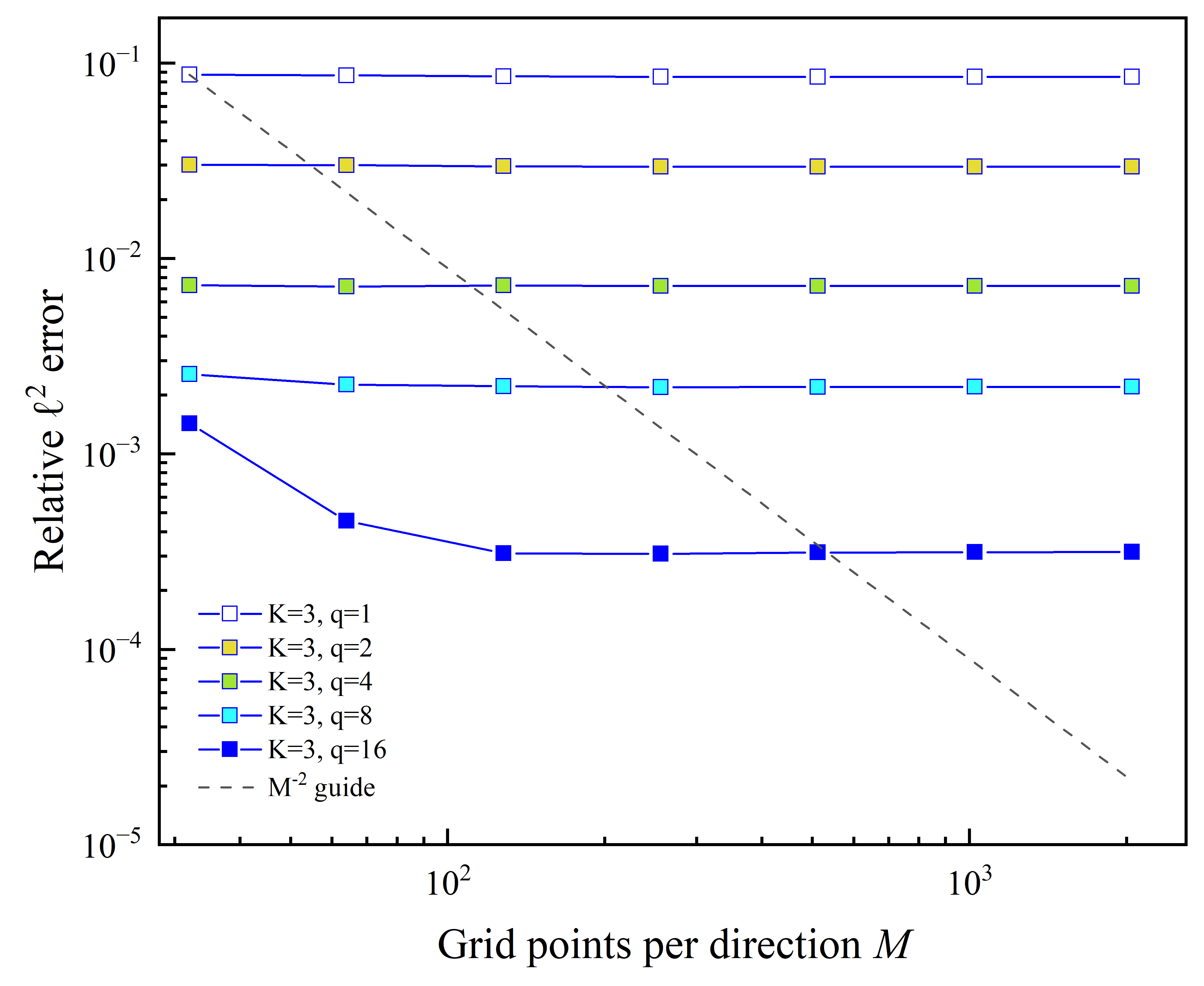} &
        \includegraphics[width=0.42\textwidth]{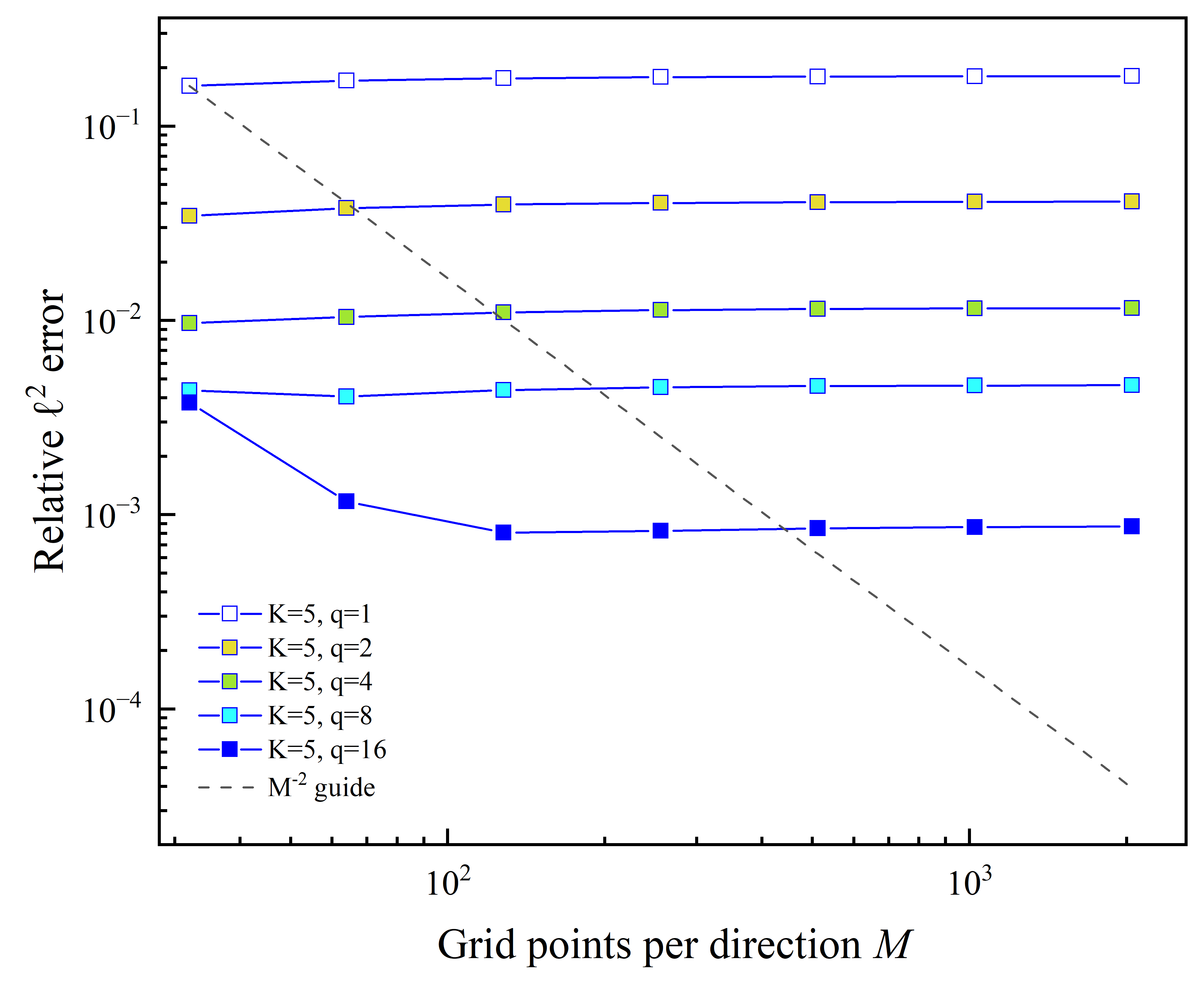} \\[-2pt]
        {\small (a) Disc, $K = 3$} & {\small (b) Triangle, $K = 5$} \\[2pt]
        \multicolumn{2}{c}{\includegraphics[width=0.42\textwidth]{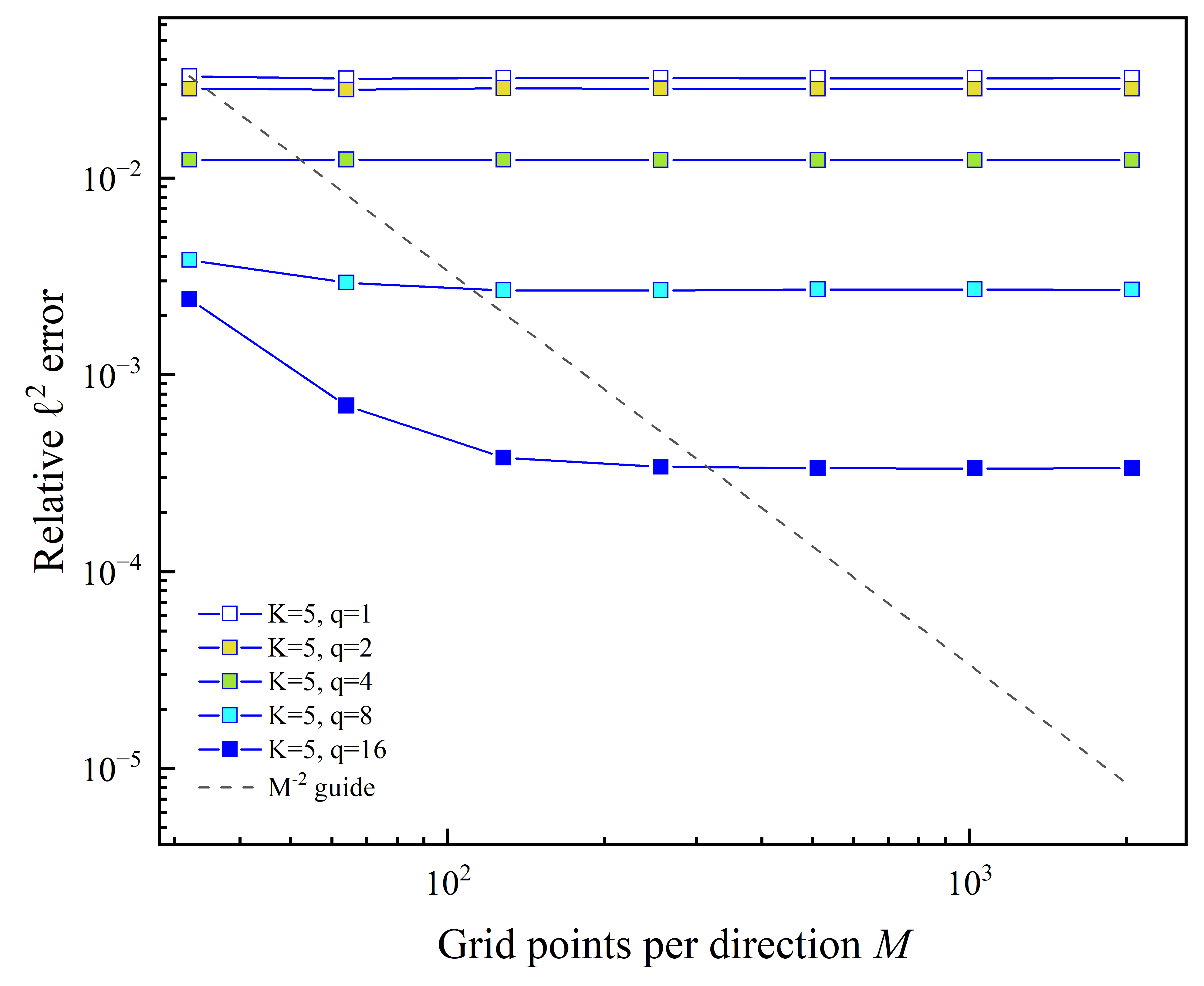}} \\[-2pt]
        \multicolumn{2}{c}{\small (c) Heptagon, $K = 5$}
    \end{tabular}
    \caption{Grid convergence on the disc, the triangle and the heptagon for one manufactured load, markers as in Fig.~\ref{fig:grid_square}}
    \label{fig:grid_others}
\end{figure*}

For distributed loads, we chose the parameters from the grid studies of Section~\ref{sec:grid} and Fig.~\ref{fig:grid_others}. On the square and the triangle, the sweeps with a fixed source were scored against a $512$-term Fourier series, and their smallest values, near $10^{-9}$, measure the discrepancy with that series. The maps for the triangle, the heptagon, and the bracket are in Section~\ref{sec:s_lattice_maps} of Online Resource~1. On the bracket, the discrepancy with the finite-difference reference levels off near $10^{-2}$ while the rank still rises, and so we used the rank map alone.

\subsection{Variable-coefficient study}
\label{app:vc_setup}

\subsubsection{Domain, coefficients and test problems}
The flower domain of Section~\ref{sec:variable} lies in the tight bounding box $[-0.8078, 0.9500] \times [-0.9131, 0.9131]$, on which we build the Laplace model and the evaluation grids. The H4 coefficients are $a = e^{Z}$ with,
\begin{equation}\label{eq:h4_field}
    Z(\mathbf{x}) = \sigma_Z \Bigl(\frac{2}{N_Z}\Bigr)^{1/2} \sum_{j=1}^{N_Z} \cos(\mathbf{w}_j\cdot\mathbf{x} + p_j) ,
\end{equation}
where $N_Z = 256$, and the frequencies $\mathbf{w}_j \sim \mathcal{N}(\mathbf{0}, \ell_Z^{-2}\mathbf{I})$ and the phases $p_j \sim \mathcal{U}(0, 2\pi)$ are drawn independently. These random features approximate a Gaussian field whose covariance at the lag $\mathbf{d}$ is $\sigma_Z^2 \exp(-|\mathbf{d}|^2/(2\ell_Z^2))$. Then $\sqrt{a} = e^{Z/2}$ and $W = \tfrac12\Delta Z + \tfrac14|\nabla Z|^2$, both in closed form. For H2, $W = \theta/(1 + \theta x_1^2)^2$, and for H3, $W = -13\beta \sin(2x_1 + 1)\cos 3x_2/\sqrt{a}$.

\begin{figure*}[t]
    \centering
    \begin{subfigure}[t]{0.32\textwidth}
        \centering
        \includegraphics[width=\textwidth]{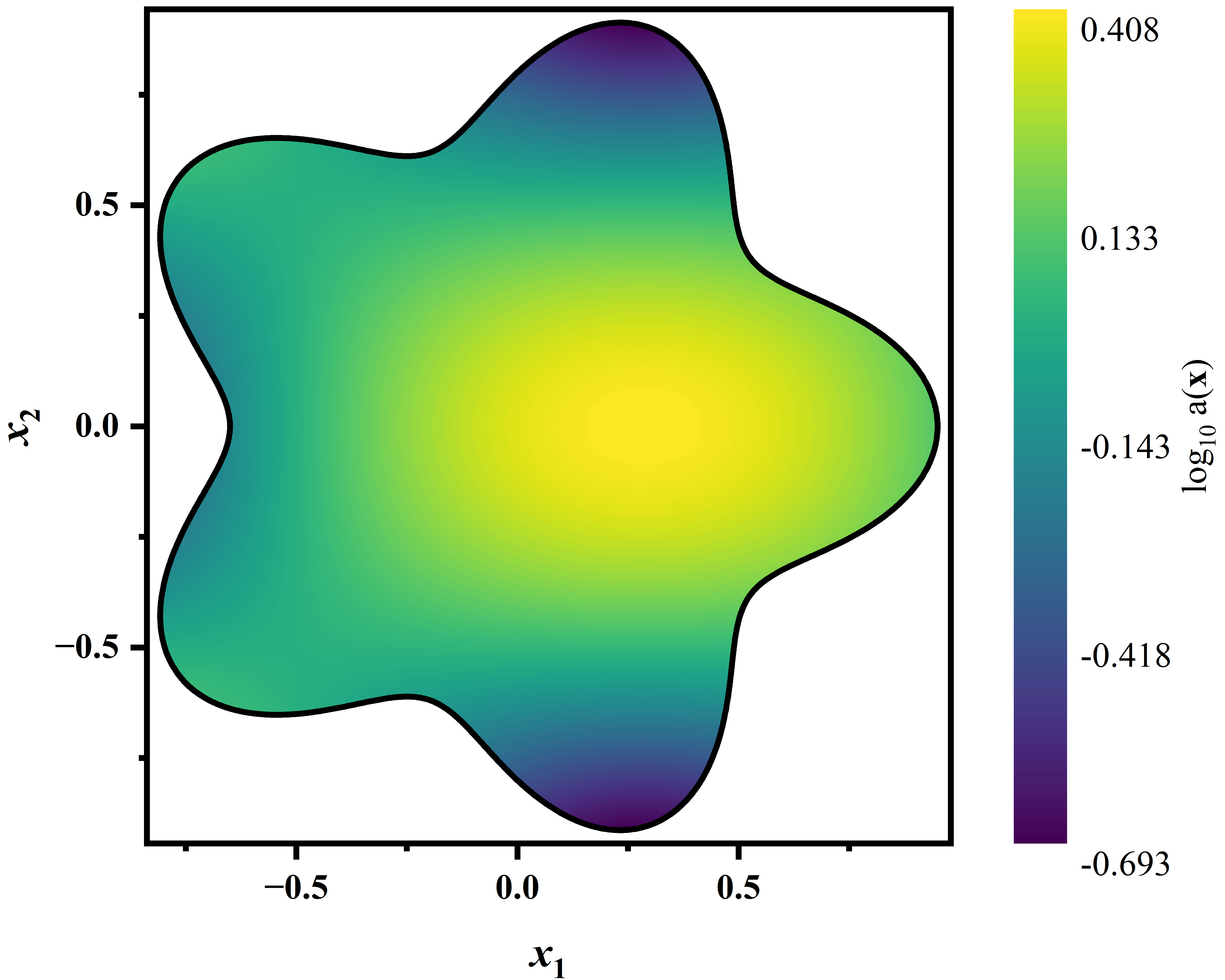}
        \caption{H3, $\beta = 0.6$}
    \end{subfigure}\hfill
    \begin{subfigure}[t]{0.32\textwidth}
        \centering
        \includegraphics[width=\textwidth]{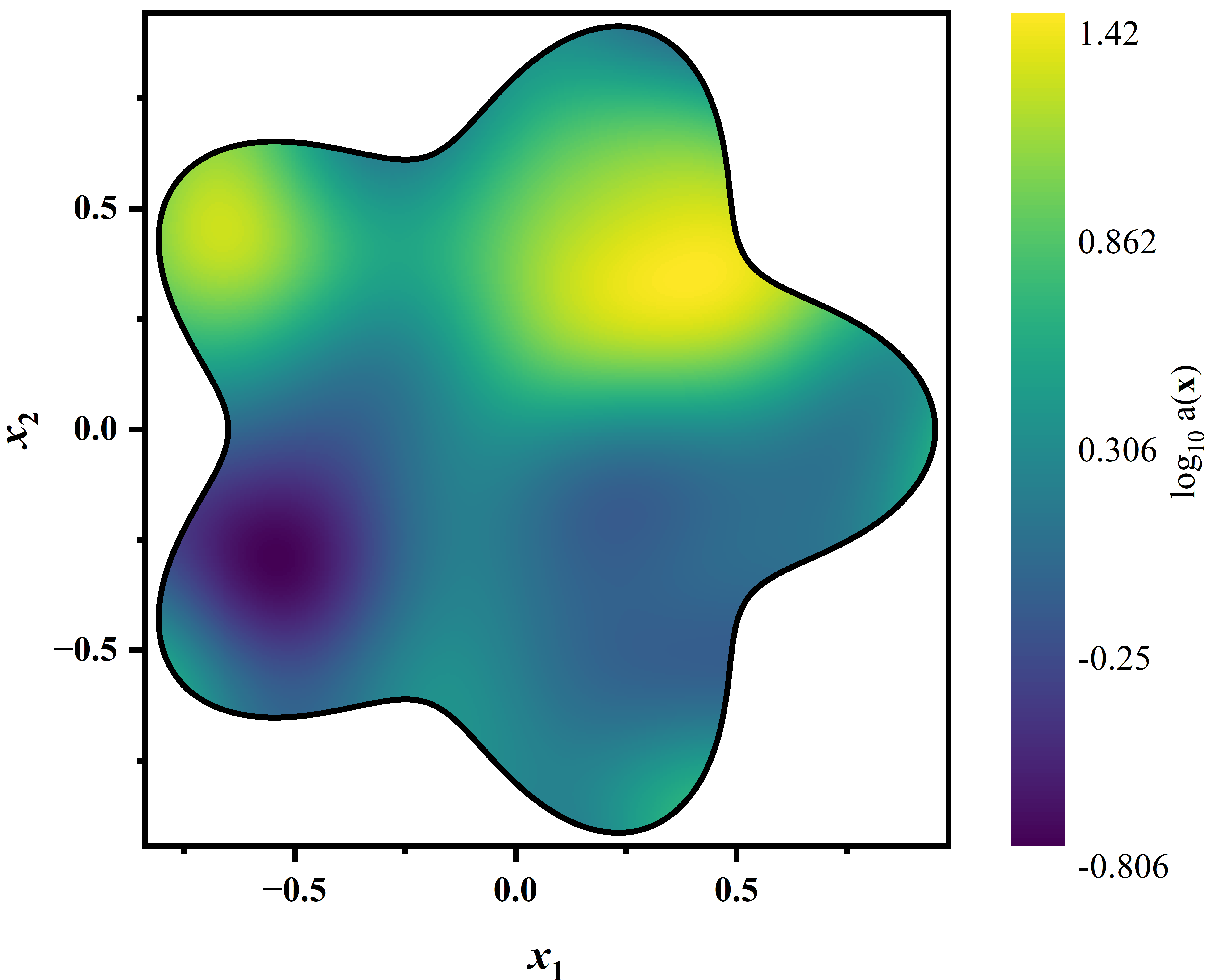}
        \caption{H4, $\sigma_Z = 1$, $\ell_Z = 0.25$}
    \end{subfigure}\hfill
    \begin{subfigure}[t]{0.32\textwidth}
        \centering
        \includegraphics[width=\textwidth]{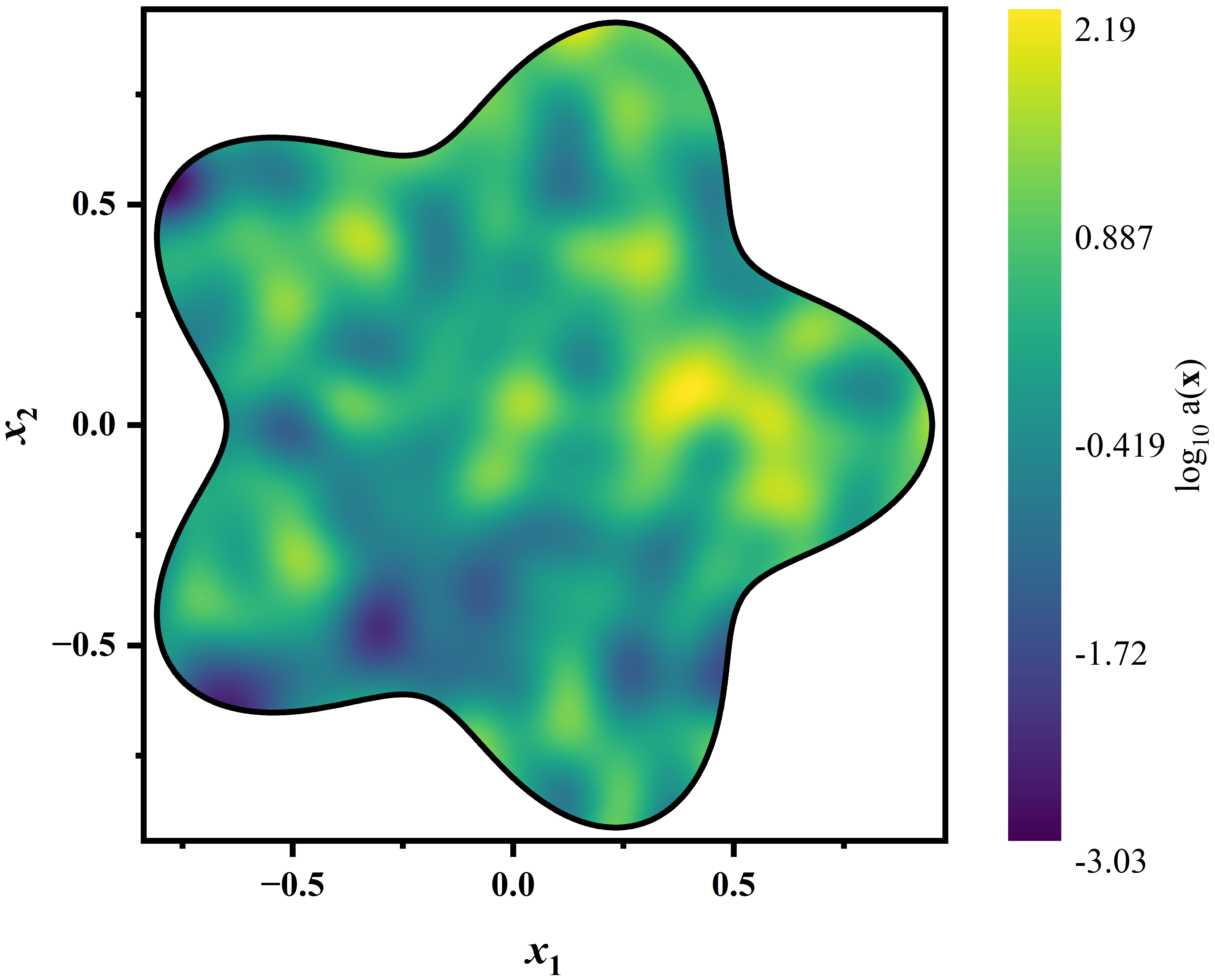}
        \caption{H4, $\sigma_Z = 2$, $\ell_Z = 0.1$}
    \end{subfigure}
    \caption{Three test coefficients on the flower domain}
    \label{fig:vc_coefficients}
\end{figure*}

The four test realizations of each pair $(\sigma_Z, \ell_Z)$ use the seeds $2026101700 + 10i + k$, where $i$ indexes the pair and $k$ the realization. The $50$ test loads are drawn from the family of Appendix~\ref{app:domains} with the length $2$ in place of $L_{\min}$ (seed $20261015$), and the $1000$ test sources are drawn uniformly in $\Omega$ (seed $20261016$). The H4 test fields use the first $10$ test loads. A source is a near source when its distance to $\partial\Omega$ is below $0.06$, which is $3\%$ of the side of the bounding box as in Section~\ref{sec:setup}. The masked error uses the receivers outside a disc of radius three cells of the $128 \times 128$ grid around the source. Figure~\ref{fig:vc_coefficients} shows $\log_{10} a$ for three of the test coefficients, with contrasts $12.6$, $167$, and $1.7 \times 10^{5}$.

\subsubsection{References}
The reference for an evaluation grid of $M$ points per direction is a Shortley--Weller finite-difference solution on a grid that is refined by an odd factor, so that its points contain the evaluation points. It has $960$ points per direction for $M = 64$, $1152$ for $M = 128$, and $1280$ for $M = 256$. A second solution on a check grid, with $832$, $896$, and $768$ points, estimates the resolution $\rho$ of each load and each source. We mark a reported statistic of the error as unresolved when it is below $2$ times the same statistic of $\rho$. For the remaining fields, $\rho$ is taken from the 95th percentile of the same family and grid.

\subsubsection{Configuration selection}
The sweep covered $q \in \{1, 2, 4, 8, 16\}$, $K \in \{2, 3, 5\}$, the bounding box $[-1, 1]^2$ and the tight one, and lattices with and without images in the empty cells, which gives $60$ configurations in all. We fitted each with the protocol of Section~\ref{sec:setup} and scored it on one tuning load and $200$ tuning sources (seed $20261018$), at $M = 128$, against a reference at $1152$. The accurate configuration minimizes the tuning-load error, which is $1.9 \times 10^{-3}$. The inexpensive configuration minimizes the time of the fit and the preparation among those within $10$ times that error. The selection uses these tuning data only, which are separate from the test loads, sources, and coefficients.

\subsubsection{Solver and timing}
GMRES uses modified Gram--Schmidt orthogonalization, restarts every $50$ iterations, performs at most $400$ iterations, and stops when the projected residual falls below $10^{-8}$. The matrix-vector product of \kgnetv{} has a rounding level $\epsilon_{\mathrm{mv}}$ between $4.7 \times 10^{-8}$ and $2.7 \times 10^{-7}$ relative to its output, which we measure by repeated applications. We accept a run when the true relative residual is also below $\max\{10^{-6}, 5\epsilon_{\mathrm{mv}}\}$.

The offline cost $A$ of \kgnetv{} is the fit and the preparation of the three evaluation grids, taken as the median of three cold-process runs, and it is shared by all coefficients. We report the cost of evaluating $\sqrt{a}$ and $W$ for a new coefficient separately. The online cost $b$ follows Section~\ref{sec:setup} and includes all GMRES iterations, in batches of up to $50$ loads or $100$ sources.
\section{Configuration of the learned baselines}
\label{app:baselines}

All learned baselines run on the workstation of Section~\ref{sec:setup}, with TF32 and automatic mixed precision disabled, and are timed under the protocol stated there. Training, selection, and stopping use data that are separate from the test loads and sources.

\subsection{Geo-FNO, distributed loads}
We use the reference implementation of Geo-FNO~\cite{li2023geofno} at the commit \texttt{d499bde15104} in single precision, with latent and physical grids of $64 \times 64$. For each domain, we draw $1000$ training and $200$ validation loads from the load family of Appendix~\ref{app:domains} with seeds that differ from the test seed. The training and validation targets are the manufactured solutions of these loads at the cell centers of the same $64 \times 64$ grid, which are the values against which the test errors are measured. Their evaluation takes under $1$~s per domain and is included in the offline cost.

Training uses batches of $20$, Adam with the learning rate $10^{-3}$ and the weight decay $10^{-4}$, a step schedule that halves the rate every $100$ epochs, at most $1000$ epochs, and early stopping on the validation loss with a patience of $100$, keeping the best validation checkpoint. The sweep covers the widths $\{32, 64\}$ and the Fourier modes $\{12, 16, 20\}$ per domain, and we retrained the configuration with the lowest validation error with two further seeds ($20261010$ and $20261011$). The selected configurations are width $32$ with $16$ modes on the disc ($5.3 \times 10^{6}$ parameters), width $32$ with $20$ modes on the square ($8.3 \times 10^{6}$), and width $32$ with $16$ modes on the triangle ($5.3 \times 10^{6}$). Two of the $24$ runs stopped on patience, after $169$ and $502$ epochs, and the others reached the epoch limit. The offline cost is the median over the three seeds of the median of three cold fits per seed. The per-load cost, measured in batches of $50$ loads, is that of the first seed.

\subsection{FNO, distributed loads on the square}
The plain FNO~\cite{li2021fourier} takes the load and the two coordinates as input channels and has four Fourier layers. The data, the optimizer, the schedule, the stopping rule, and the timing are those of Geo-FNO. The sweep covers the widths $\{32, 64\}$ and the modes $\{12, 16\}$ at $M = 64$. We retrained the selected configuration, width $64$ with $16$ modes ($1.7 \times 10^{7}$ parameters), with two further seeds at $M = 64$, and we trained it once at $M = 128$ on $1000$ and $200$ new solutions at that grid.

\subsection{Geo-FNO, point loads}
The point-load Geo-FNO has width $32$ and $12$ modes. Its input adds to the coordinate channels a normalized Gaussian of standard deviation one cell centered at the source, and its target is the corrector of the reference Green's function of Section~\ref{sec:setup} at the in-domain cell centers of the $64 \times 64$ grid. Each domain uses $1000$ training and $200$ validation source positions, drawn by the rule of the test set with other seeds. Training uses the optimizer above with at most $500$ epochs and early stopping with a patience of $12$ validations, taken every $5$ epochs, which ended the training after $170$ to $365$ epochs. The offline cost includes the evaluation of the labels, which takes $1.4$ to $16$~s per domain.

\subsection{Singularity-encoded Green's function}
\label{app:sun}
We reproduced the method of \citet{sun2026singularity} from its authors' repository (\texttt{github.com/q1sun/SgEncd\_Green\_Function}, two-dimensional Poisson example on the unit disc). The network takes the two points and $\ln\|\mathbf{x} - \mathbf{y}\|$ as input. Its loss combines the residual of the equation away from the diagonal, a singularity term, the boundary condition, and symmetry, with each penalty weighted by $400$. We changed the paths, the device, and a recorded seed ($20261007$) of the training script, and nothing else. The script uses width $40$, depth $3$ (the README of the repository gives $4$ for two dimensions), double precision, AdamW, and $30\,000$ epochs. Training took $36\,784$~s, that is, $10.2$ GPU-hours.

We check the reproduction against the authors' training log. The log reports the test error of $G$ against the exact Green's function of the disc, with a minimum of $4.87 \times 10^{-6}$, and we require that our best test error lies within $2$ times of it. Our best test error is $5.52 \times 10^{-6}$, which is a ratio of $1.13$. Our final value is $7.98 \times 10^{-6}$, against $7.20 \times 10^{-6}$ in the log. The authors' stored checkpoint, which is selected by the training loss, scores $7.74 \times 10^{-6}$ on the same test sampler. The model that we evaluate in Section~\ref{sec:experiments} is also selected by the minimum training loss.
Note that the logged test error is the mean squared error of the Green's function at random pairs of points in the unit disc. Our tables report the median over the sources of the relative corrector error on a grid, and so the two values are not the same measure.

The model is mapped to our disc of radius $R = 250$ and center $\mathbf{c}$ by $\mathbf{x} \mapsto (\mathbf{x} - \mathbf{c})/R$, under which the Dirichlet Green's function of the Laplacian is invariant. The corrector in our units is therefore $C(\mathbf{z}, \mathbf{w}) = G_{\mathrm{unit}} + (2\pi)^{-1} \ln\|\hat{\mathbf{z}} - \hat{\mathbf{w}}\| + (2\pi)^{-1}\ln R$. On the diagonal, where the network is undefined, the self-cell term of the distributed-load sum uses the average of four half-cell offsets. The sensitivity of the solution to this choice, measured by the half-offset variants, is at most $4.1 \times 10^{-5}$ in relative terms.
\subsection{Geo-FNO, variable coefficient}
For H1, we train Geo-FNO as in the constant-coefficient case on $1000$ training and $200$ validation loads (seeds $20261019$ and $20261020$). The labels are Shortley--Weller solutions at $M = 64$ for $a = 1 + x_1^2$, whose generation time is included in the offline cost. The sweep over the widths $\{32, 64\}$ and the modes $\{12, 16, 20\}$ selected width $32$ with $16$ modes, which we retrained with two further seeds. The point-load Geo-FNO for H1 has width $32$ and $12$ modes and is trained on $1000$ source positions with Shortley--Weller corrector labels.

Geo-FNO-a takes the coordinates, $\log a$, and $f$ as input channels and predicts $u$ at $M = 64$. Each of its $2000$ training and $400$ validation pairs combines a new H4 realization, with $(\sigma_Z, \ell_Z)$ drawn uniformly from the six pairs, and a load from the family of Appendix~\ref{app:vc_setup}, labeled by one Shortley--Weller solve. The sweep over the widths $\{32, 64\}$ and the modes $\{12, 16\}$ selected width $32$ with $12$ modes ($3.0 \times 10^{6}$ parameters), which we retrained with two further seeds, and Table~\ref{tab:vc_cross} pools the three seeds. In every case, we selected the architecture by the validation error on data that are separate from the test set.

\subsection{Singularity-encoded Green's function, variable coefficient}
For the variable-coefficient example, we added the variable-coefficient residual and the coefficient-weighted flux to the two-dimensional Poisson training script of the repository of \citet{sun2026singularity} (commit \texttt{b867c0e}). We kept the rest of the script, including width $40$, the depth and the sample sizes of its Table~3, the penalty weights of $400$, AdamW, double precision, $30\,000$ epochs, and the selection by training loss (seed $20261015$). Training took $60\,808$~s. For this example, the paper reports solver results only, and the modified script and its difference from the original are deposited with the data.

\end{appendices}

\backmatter

\bmhead{Supplementary information}

Online Resource~1 contains the lattice-parameter maps for the triangle, the heptagon and the bracket; the grid-refinement figures at the values of $K$ not shown here; the selection of the finite-difference references on the heptagon and the bracket; the solver comparison at $q = 2$ and on the square and the triangle; the numerical ranks and singular values of the single-source and cell matrices; the shared and per-source errors of the test sources; the stage profile of the offline cost; and, for the variable-coefficient study, the errors of every coefficient field and grid and the error bands by distance to the boundary.

\section*{Statements and Declarations}

\bmhead{Funding}
The authors acknowledge financial support from the 2025 and 2026 members of the Computational Reservoir Engineering (CoRE) industry--university consortium at the Texas A\&M Engineering Experiment Station.

\bmhead{Competing interests}
The authors have no relevant financial or non-financial interests to disclose.

\bmhead{Ethics approval and consent}
Not applicable.

\bmhead{Data availability}
The numerical result data underlying the tables and figures in this article and its supplementary information are publicly available in the KGNet
repository at \url{https://github.com/core-tees/KGNet}.

\bmhead{Code availability}
The \texttt{kgnet} package, fitted models, and scripts for reproducing the reported KGNet results are available at \url{https://github.com/core-tees/KGNet}. The repository also contains the scripts used for the learned baselines.

\bmhead{Author contributions}
Zexuan Xu: conceptualization, methodology, software, validation, writing (original draft). Rami M. Younis: conceptualization, methodology, supervision, writing (review and editing), funding acquisition.

\bmhead{Use of generative AI}
During the preparation of this work the authors used Claude (Anthropic) to assist with drafting, editing, and with verifying the consistency of the reported numbers and tabular information. The authors also used ChatGPT (OpenAI) to assist in drafting and revising the abstract and article highlights. The authors reviewed and edited the content and take full responsibility for it.

\bibliography{reference_v3}

\clearpage
\makeatletter
\@ifundefined{lineno@off}{}{\lineno@off}
\makeatother
\newgeometry{margin=25mm,bindingoffset=0pt}
\begingroup
\setcounter{section}{0}
\setcounter{figure}{0}
\setcounter{table}{0}
\renewcommand{\thesection}{S\arabic{section}}
\renewcommand{\thefigure}{S\arabic{figure}}
\renewcommand{\thetable}{S\arabic{table}}
\renewcommand{\theHsection}{supp.\arabic{section}}
\renewcommand{\theHfigure}{supp.\arabic{figure}}
\renewcommand{\theHtable}{supp.\arabic{table}}
\section*{Online Resource 1: Supplementary Information}

This online resource collects the figures and tables that the paper refers to but does not show. Reference numbers without the prefix S refer to the paper. All runs use the workstation, the test problems and the protocol of Section~\ref{sec:setup} of the paper unless stated otherwise.

\section{Lattice-parameter maps}
\label{sec:s_lattice_maps}

Figure~\ref{fig:s_maps} completes Fig.~\ref{fig:lattice_maps} of the paper for the triangle, the heptagon and the bracket. On the triangle the error is scored against a $512$-term Fourier series, and on the heptagon and the bracket against the finite-difference references of Section~\ref{sec:s_refs}, so the smallest values are discrepancies with respect to these references. On the bracket the discrepancy levels off near $10^{-2}$ where the rank is still rising, and the rank map alone was used to select the lattice.

\begin{figure}[!htbp]
    \centering
    \setlength{\tabcolsep}{2pt}
    \begin{tabular}{@{}cc@{}}
        \includegraphics[width=0.42\textwidth]{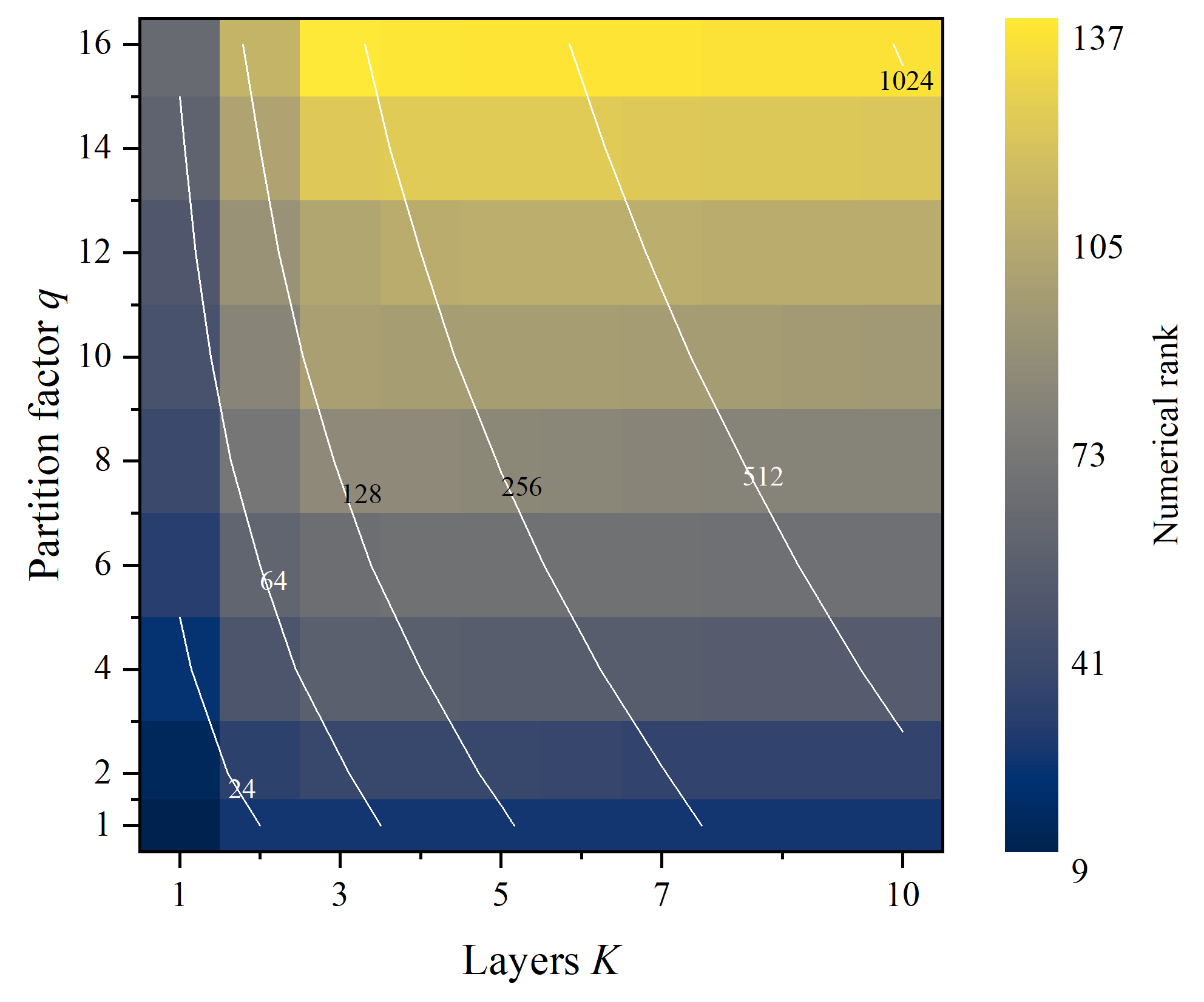} &
        \includegraphics[width=0.42\textwidth]{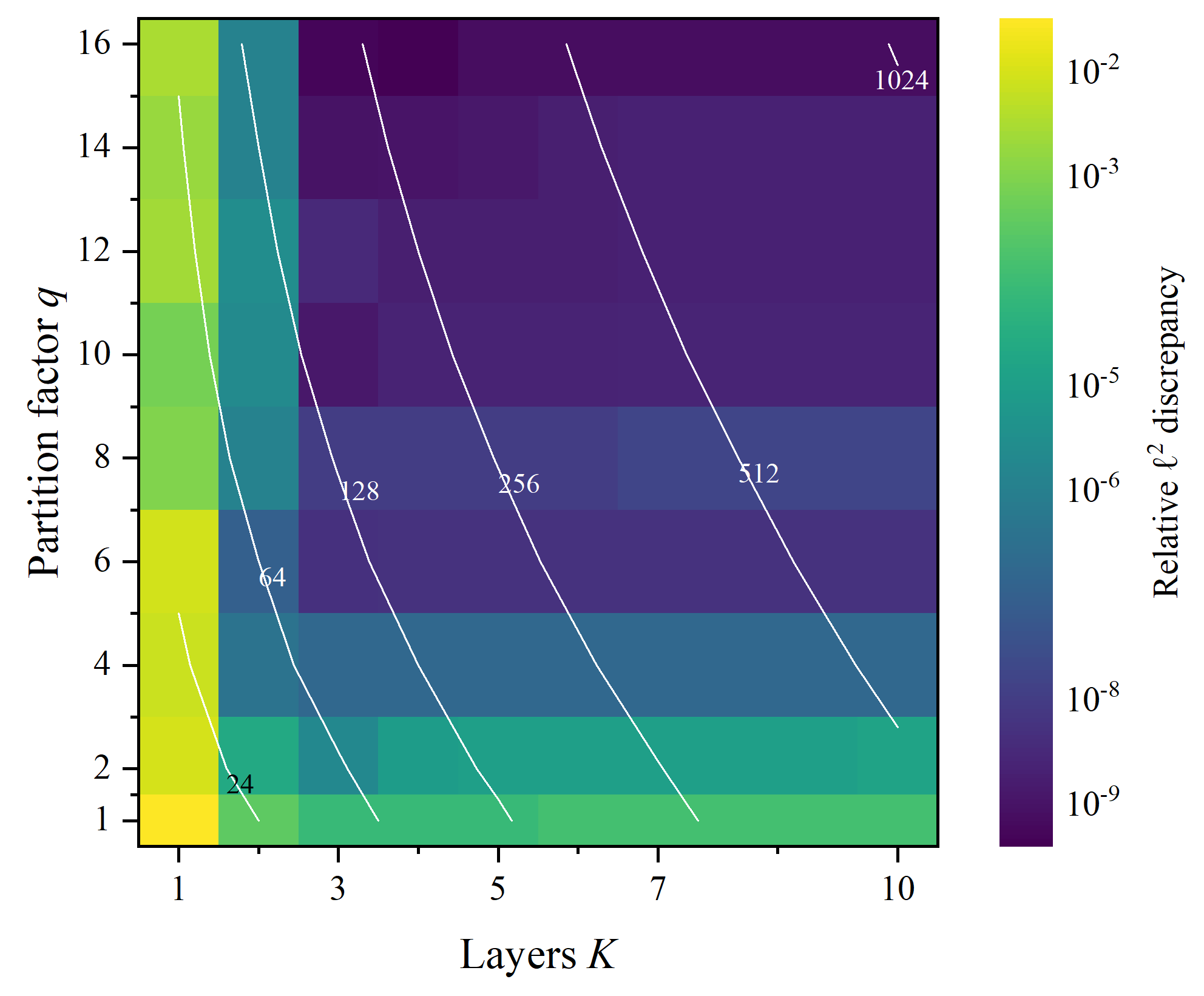} \\[-2pt]
        {\small (a) Triangle, rank} & {\small (b) Triangle, error} \\[2pt]
        \includegraphics[width=0.42\textwidth]{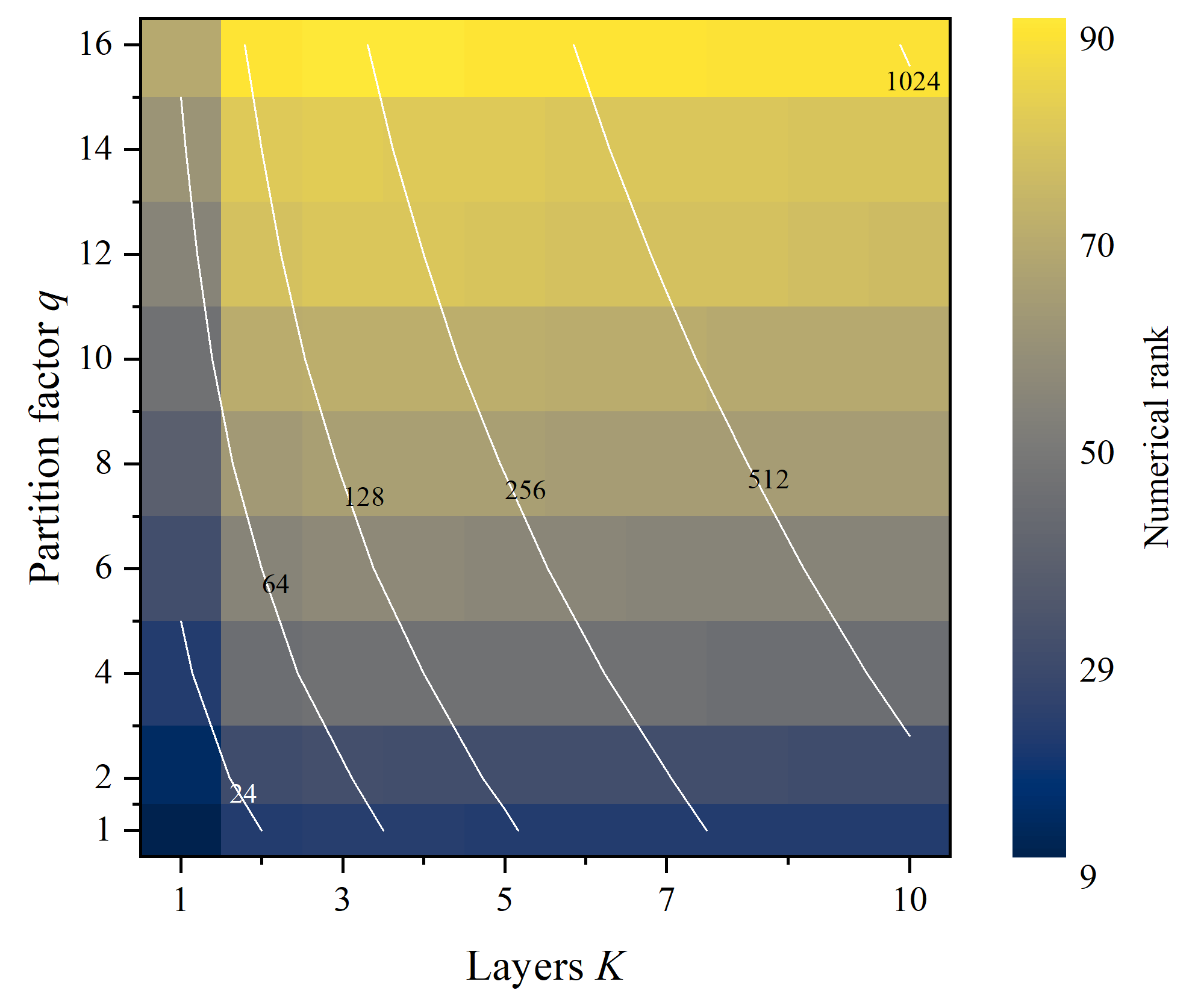} &
        \includegraphics[width=0.42\textwidth]{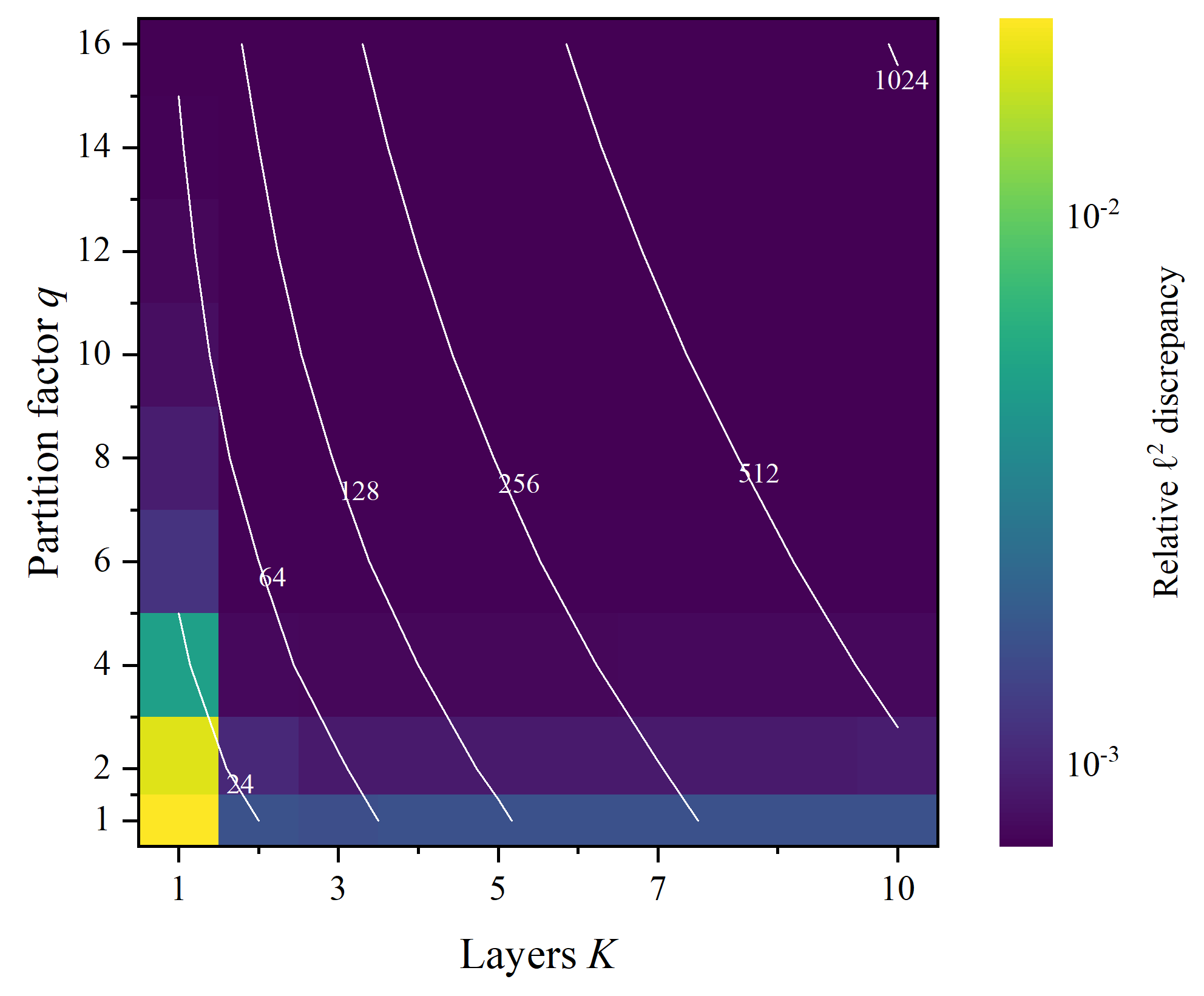} \\[-2pt]
        {\small (c) Heptagon, rank} & {\small (d) Heptagon, error} \\[2pt]
        \includegraphics[width=0.42\textwidth]{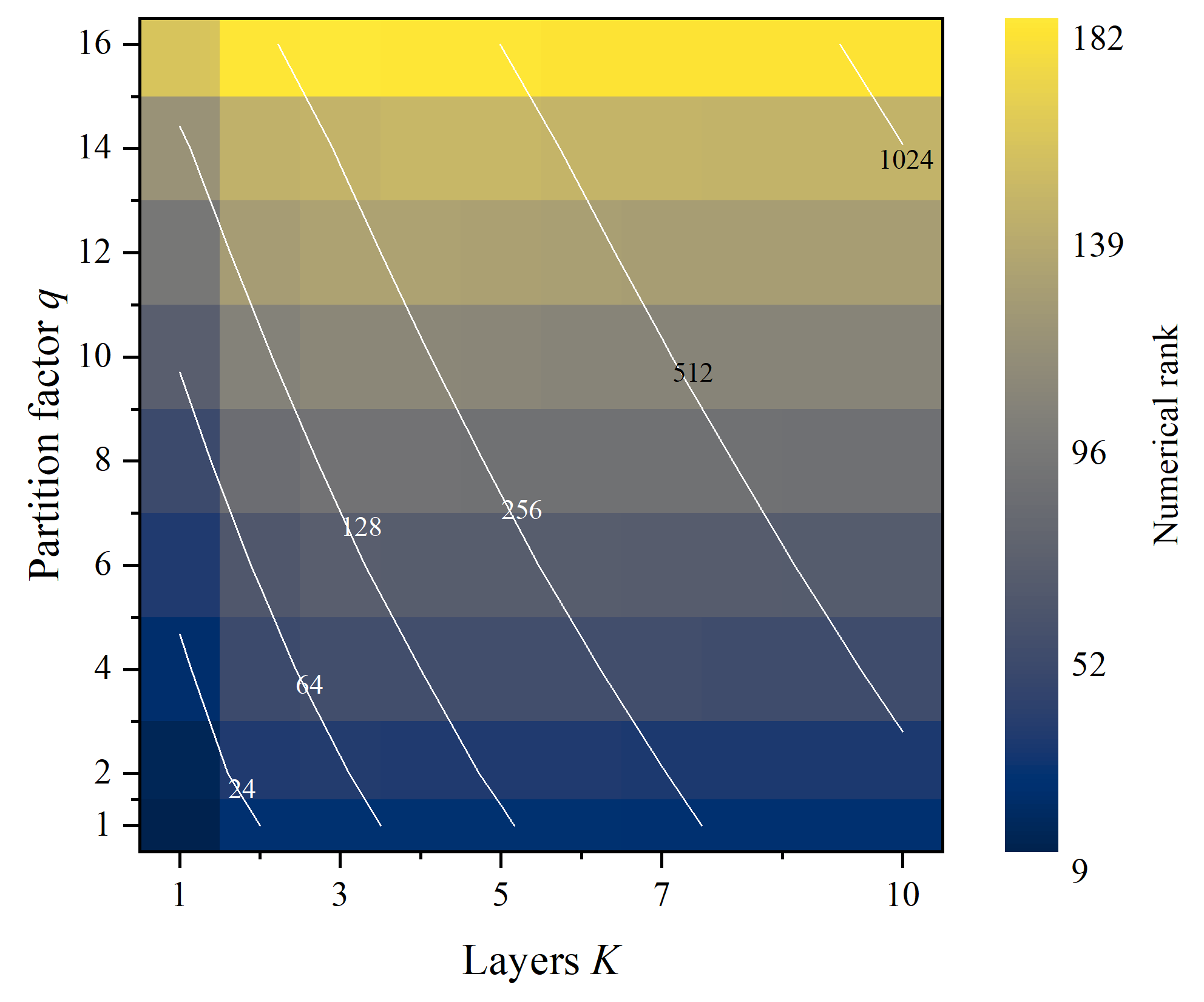} &
        \includegraphics[width=0.42\textwidth]{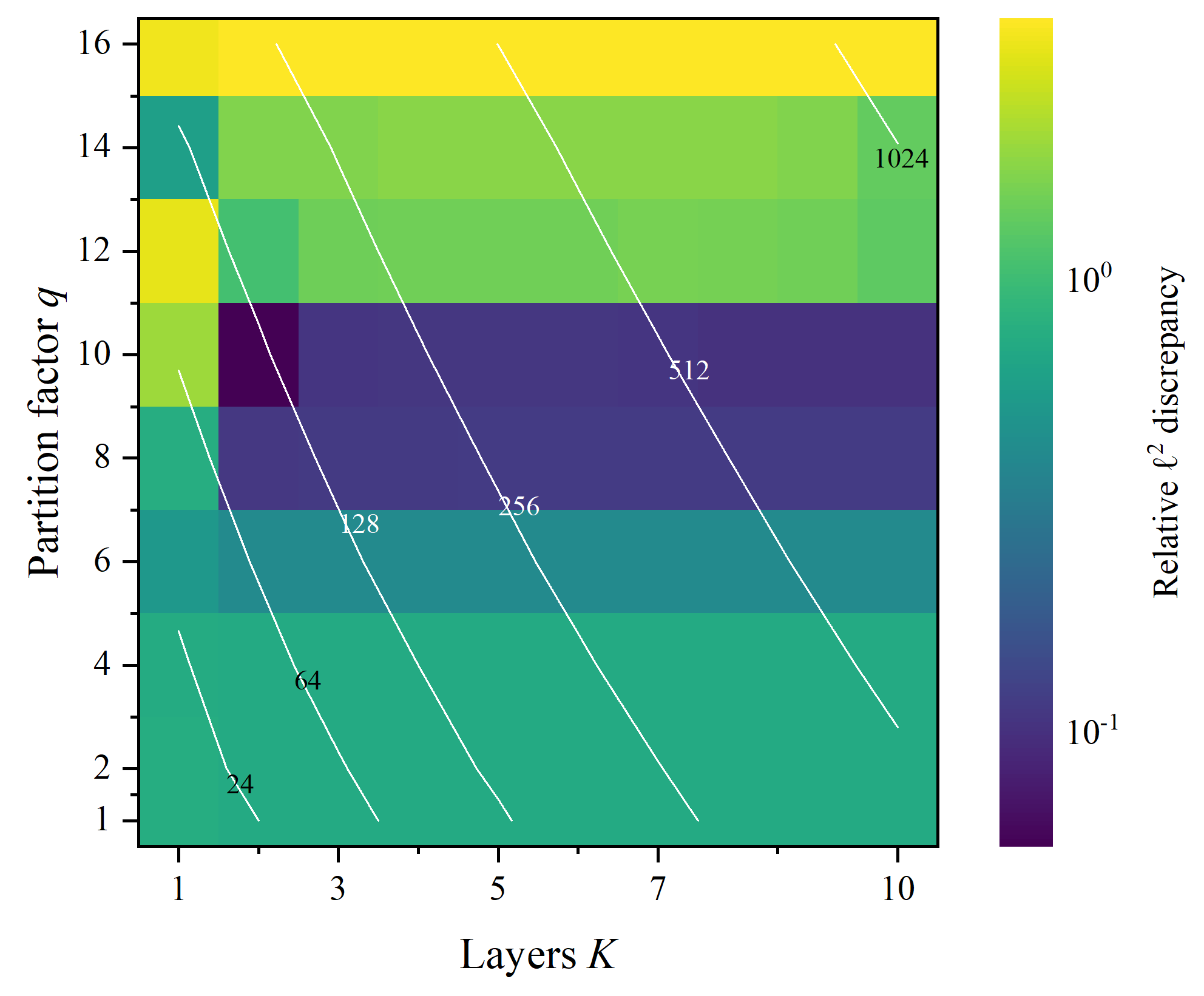} \\[-2pt]
        {\small (e) Bracket, rank} & {\small (f) Bracket, error}
    \end{tabular}
    \caption{Numerical rank of the unscaled single-source matrix at the relative threshold $10^{-10}$ and relative error of a concentrated-load field over the lattice parameters, with contours of the image count $N_{q,K}$.}
    \label{fig:s_maps}
\end{figure}

\section{Grid refinement}
\label{sec:s_grid_refinement}

Figures~\ref{fig:s_grid_disc} to~\ref{fig:s_grid_square} complete Figs.~\ref{fig:grid_square} and~\ref{fig:grid_others} of the paper, which show the square at $K = 1$ and $3$, the disc at $K = 3$ and the triangle and the heptagon at $K = 5$. Each shows one fixed manufactured distributed load, the load on which the lattice parameters were chosen, and the relative $L^2$ error against the number $M$ of grid points per axis for $q = 1$ (circles), $2$ (squares), $4$ (triangles), $8$ (diamonds) and $16$ (inverted triangles). The dashed line is an $M^{-2}$ guide. On the disc, the triangle and the heptagon the error falls at second order until it levels off at a value set by the lattice, and the level falls with $q$. On the square the curves at $K = 5$ and $7$ coincide with those at $K = 3$ to within a few percent.

\begin{figure}[!htbp]
    \centering
    \setlength{\tabcolsep}{2pt}
    \begin{tabular}{@{}cc@{}}
        \includegraphics[width=0.45\textwidth]{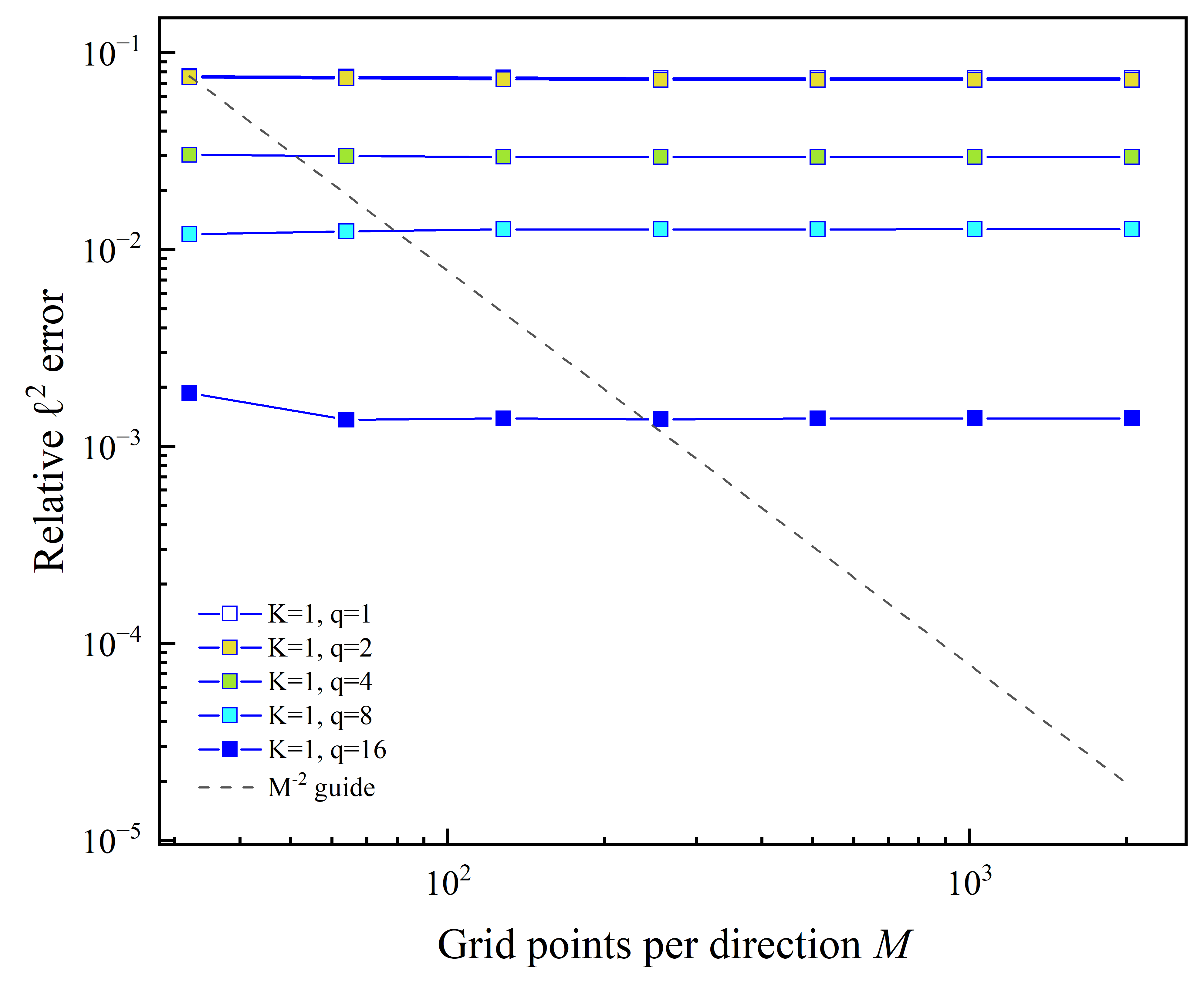} &
        \includegraphics[width=0.45\textwidth]{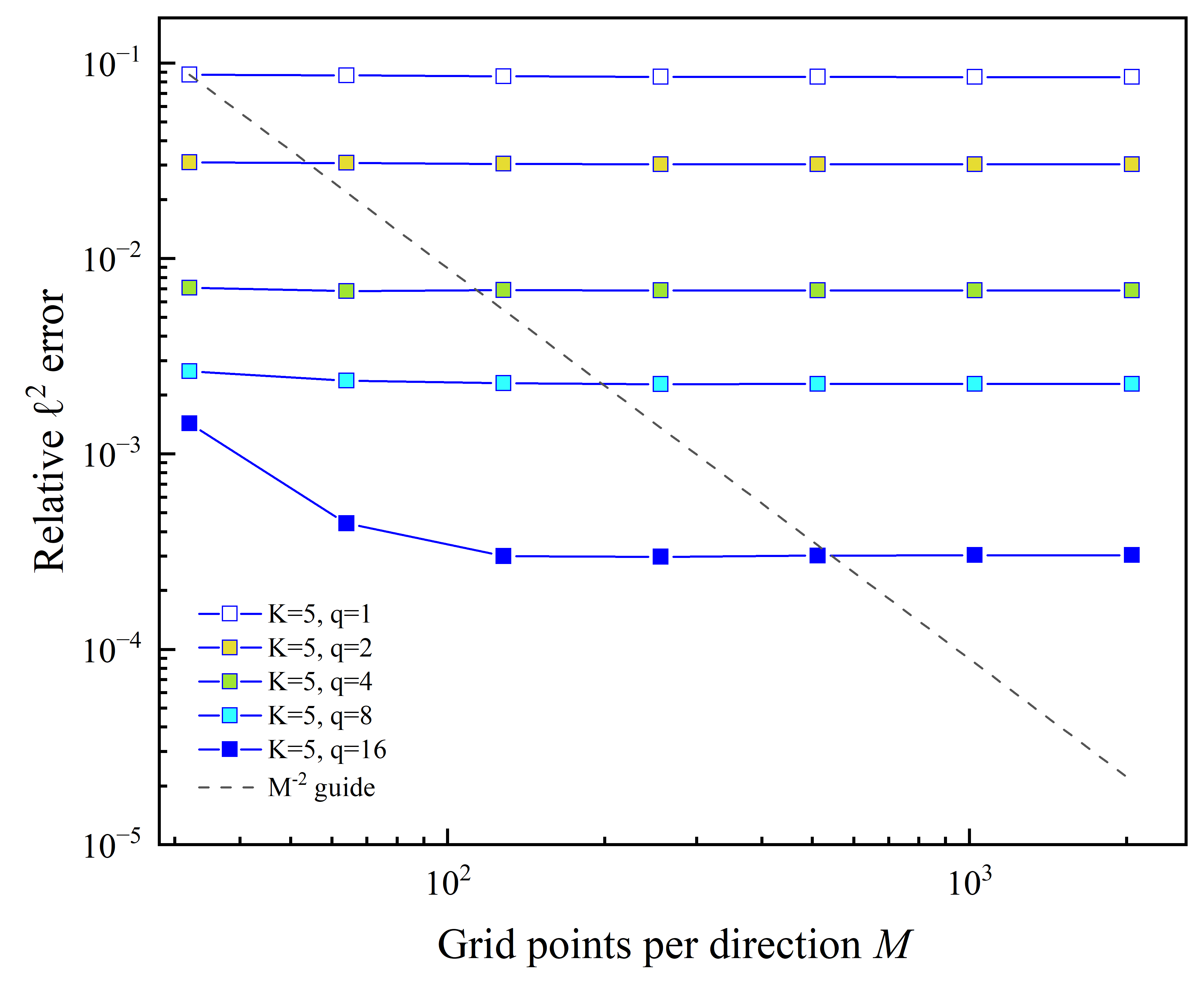} \\[-2pt]
        {\small (a) $K = 1$} & {\small (b) $K = 5$} \\[2pt]
        \multicolumn{2}{c}{\includegraphics[width=0.45\textwidth]{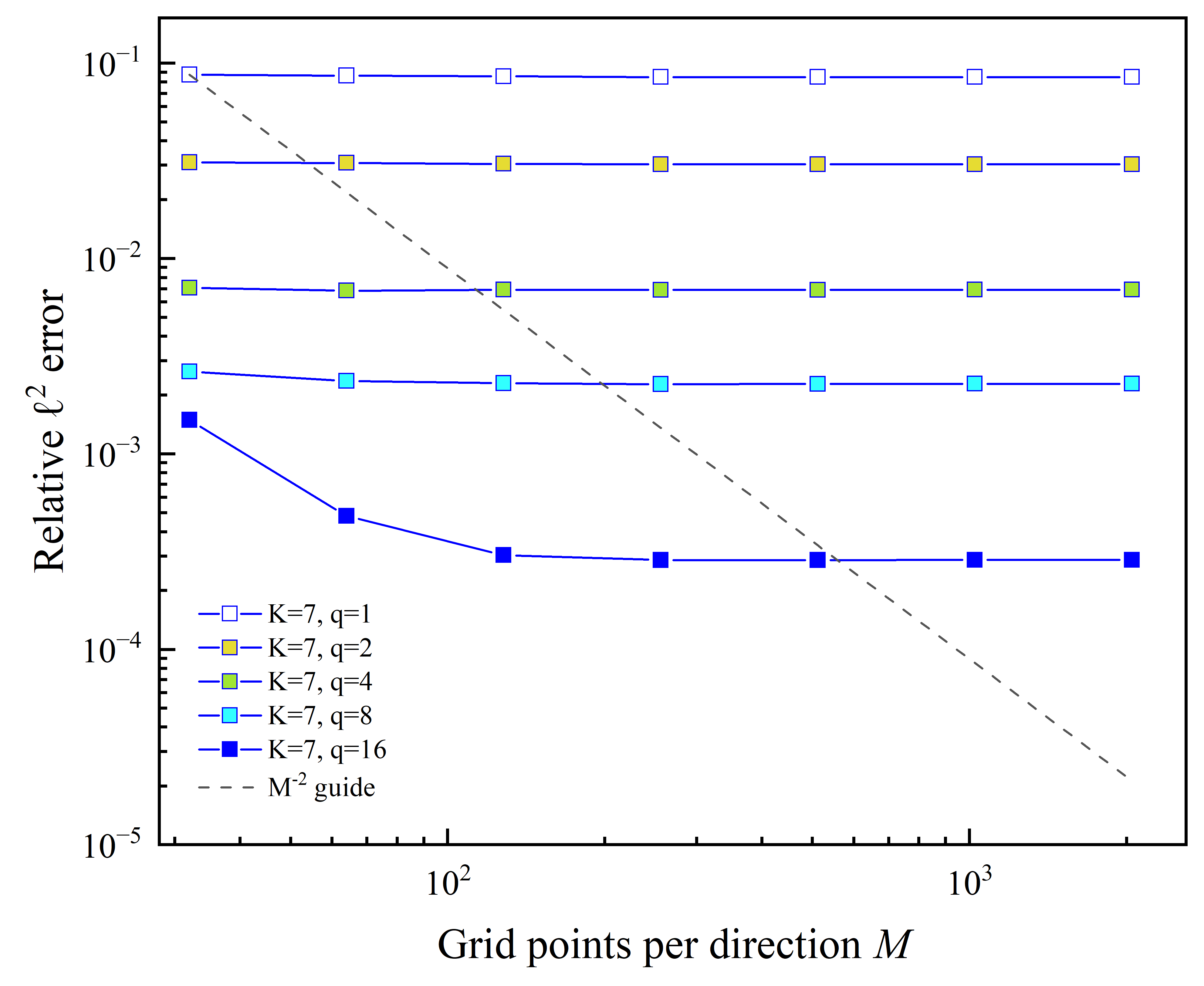}} \\[-2pt]
        \multicolumn{2}{c}{\small (c) $K = 7$}
    \end{tabular}
    \caption{Disc, one manufactured distributed load: relative $L^2$ error against $M$ for $q = 1$ (circles), $2$ (squares), $4$ (triangles), $8$ (diamonds) and $16$ (inverted triangles).}
    \label{fig:s_grid_disc}
\end{figure}

\begin{figure}[!htbp]
    \centering
    \setlength{\tabcolsep}{2pt}
    \begin{tabular}{@{}cc@{}}
        \includegraphics[width=0.45\textwidth]{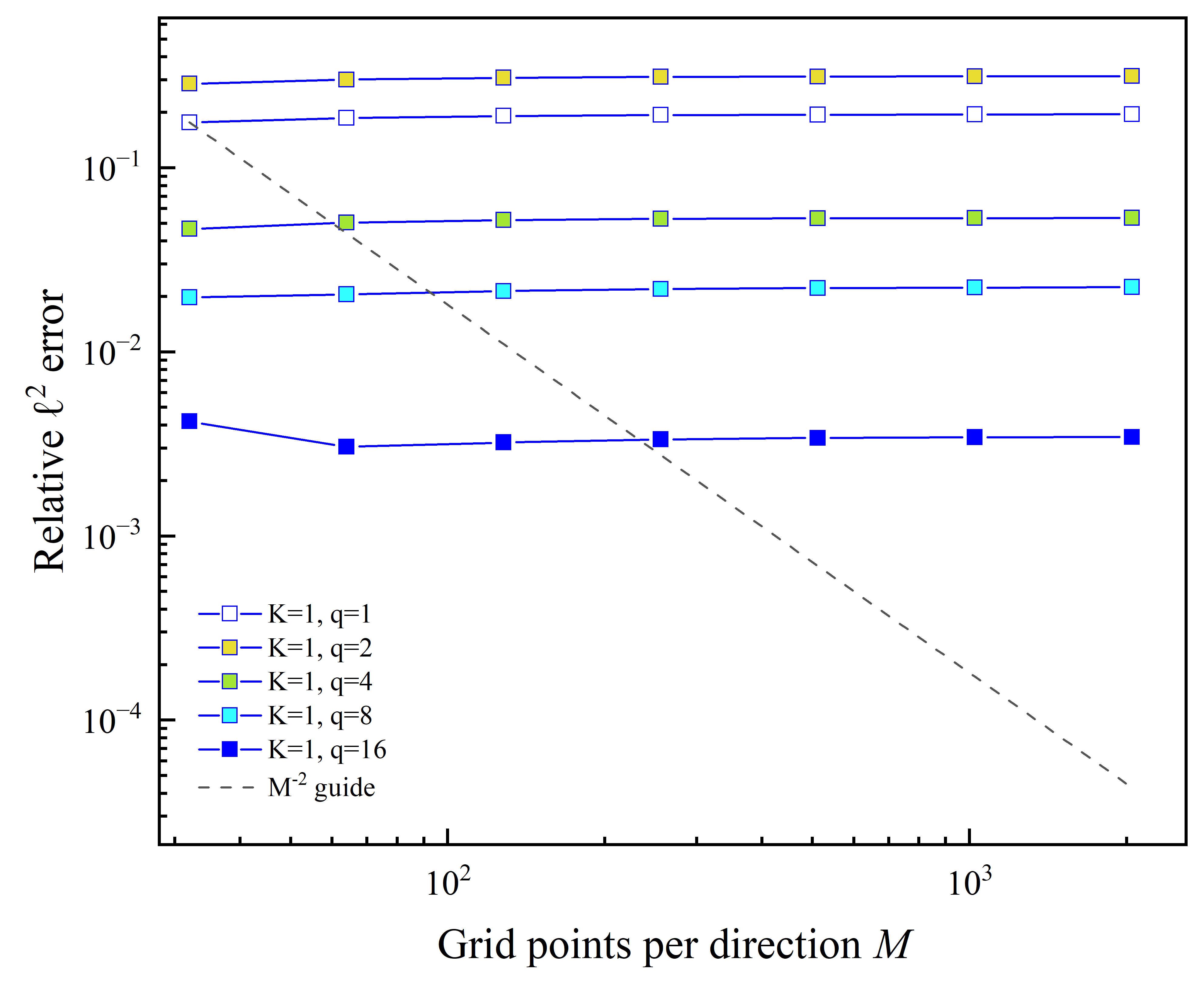} &
        \includegraphics[width=0.45\textwidth]{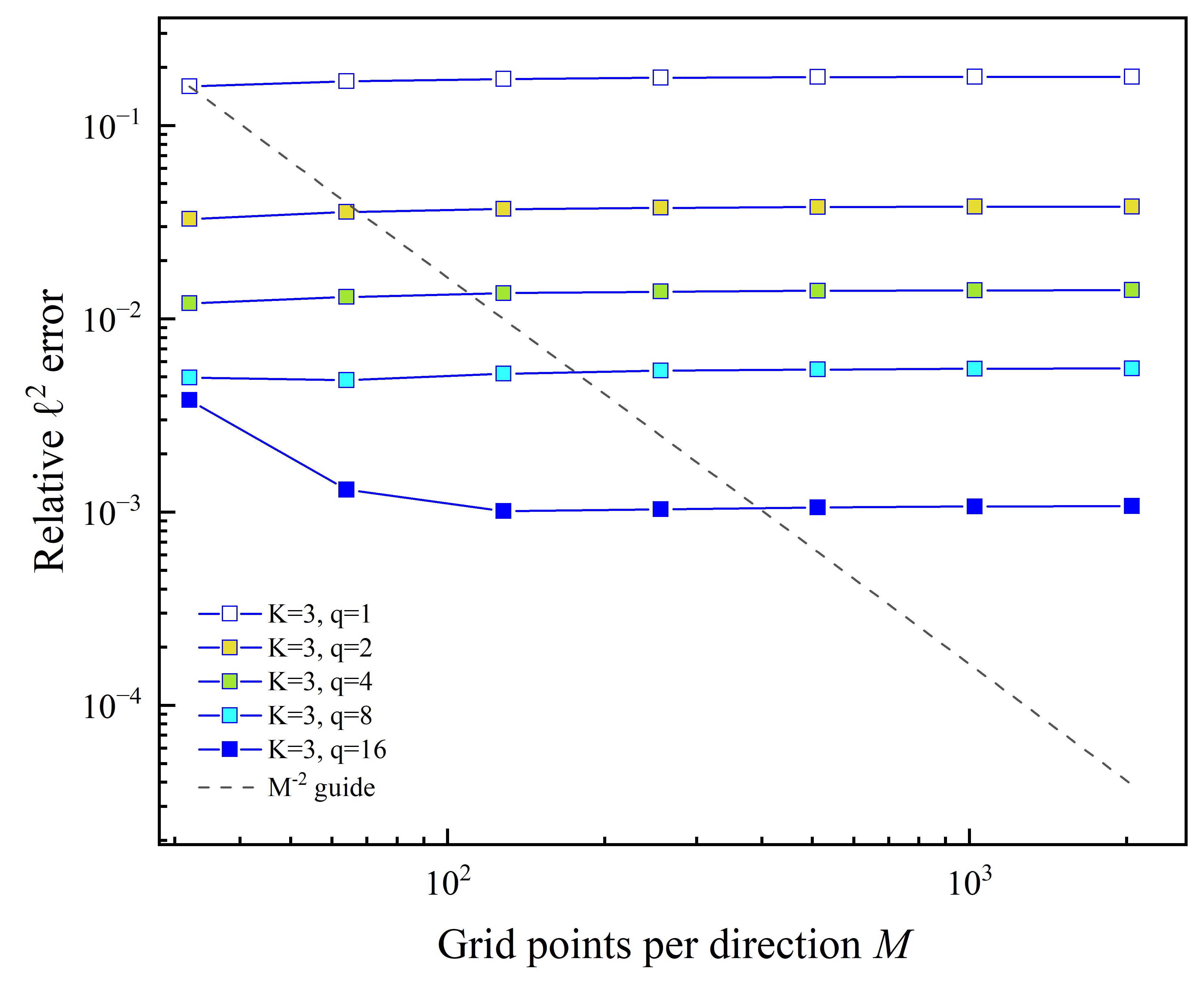} \\[-2pt]
        {\small (a) $K = 1$} & {\small (b) $K = 3$} \\[2pt]
        \multicolumn{2}{c}{\includegraphics[width=0.45\textwidth]{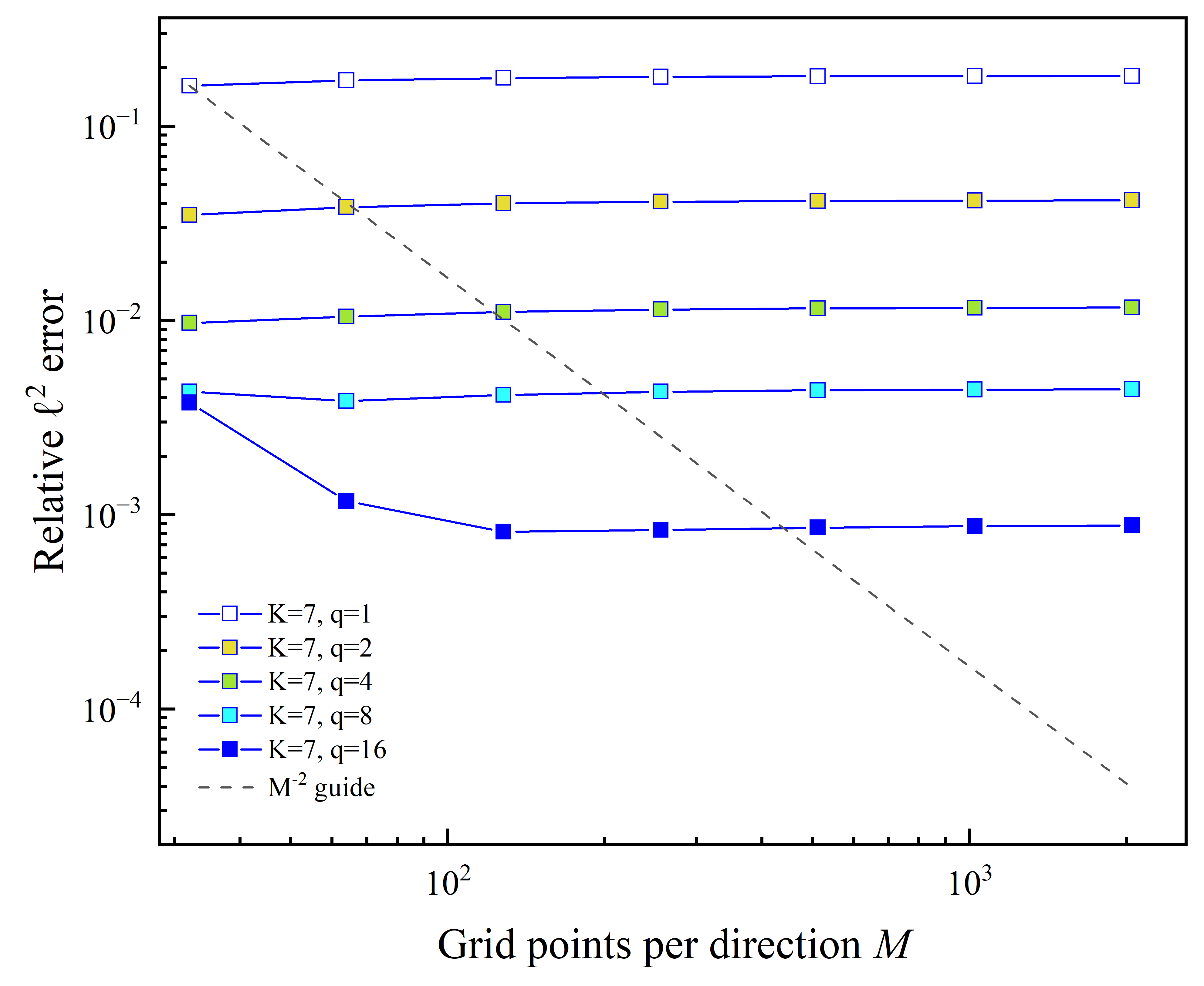}} \\[-2pt]
        \multicolumn{2}{c}{\small (c) $K = 7$}
    \end{tabular}
    \caption{Triangle, as in Fig.~\ref{fig:s_grid_disc}.}
    \label{fig:s_grid_triangle}
\end{figure}

\begin{figure}[!htbp]
    \centering
    \setlength{\tabcolsep}{2pt}
    \begin{tabular}{@{}cc@{}}
        \includegraphics[width=0.45\textwidth]{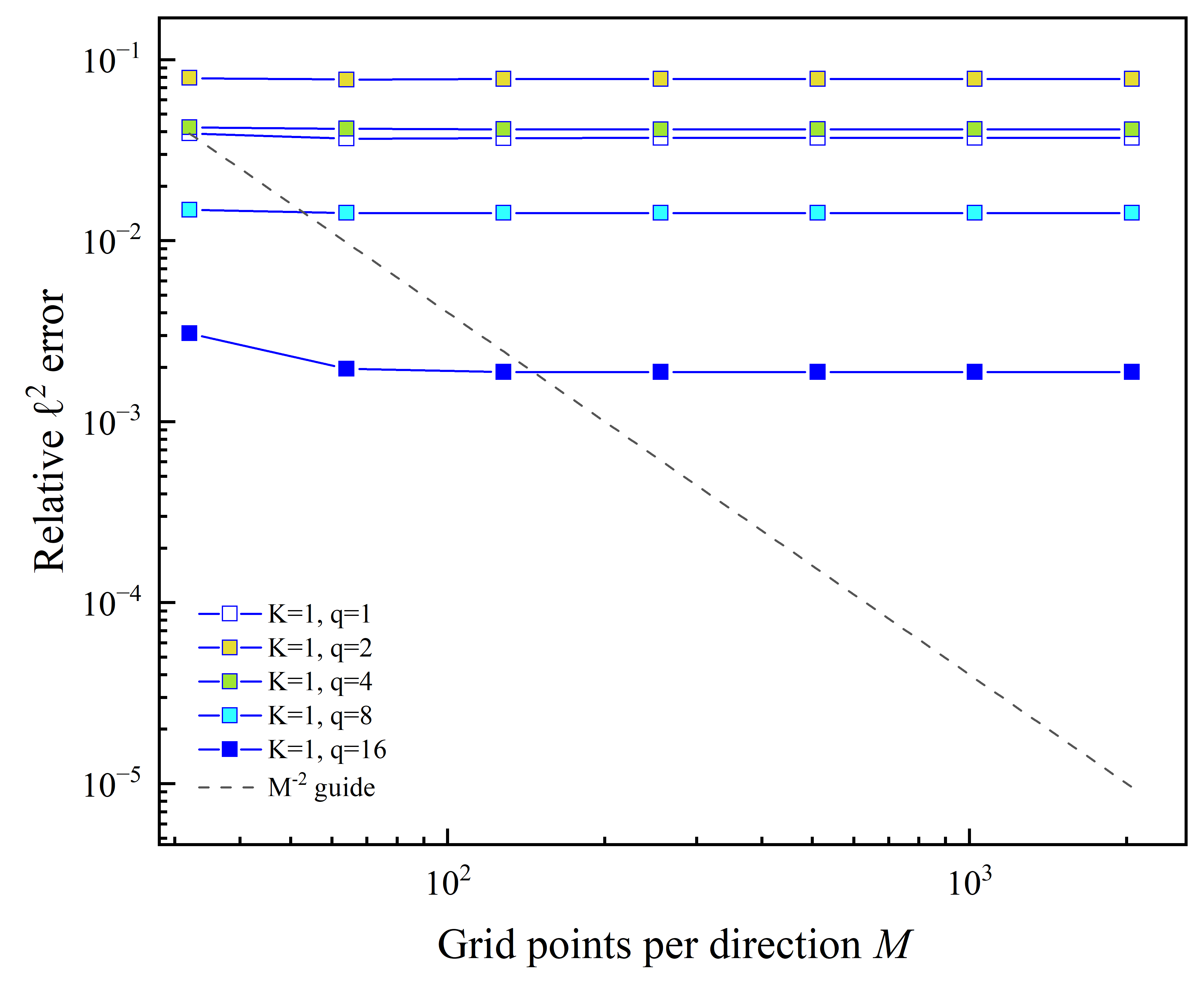} &
        \includegraphics[width=0.45\textwidth]{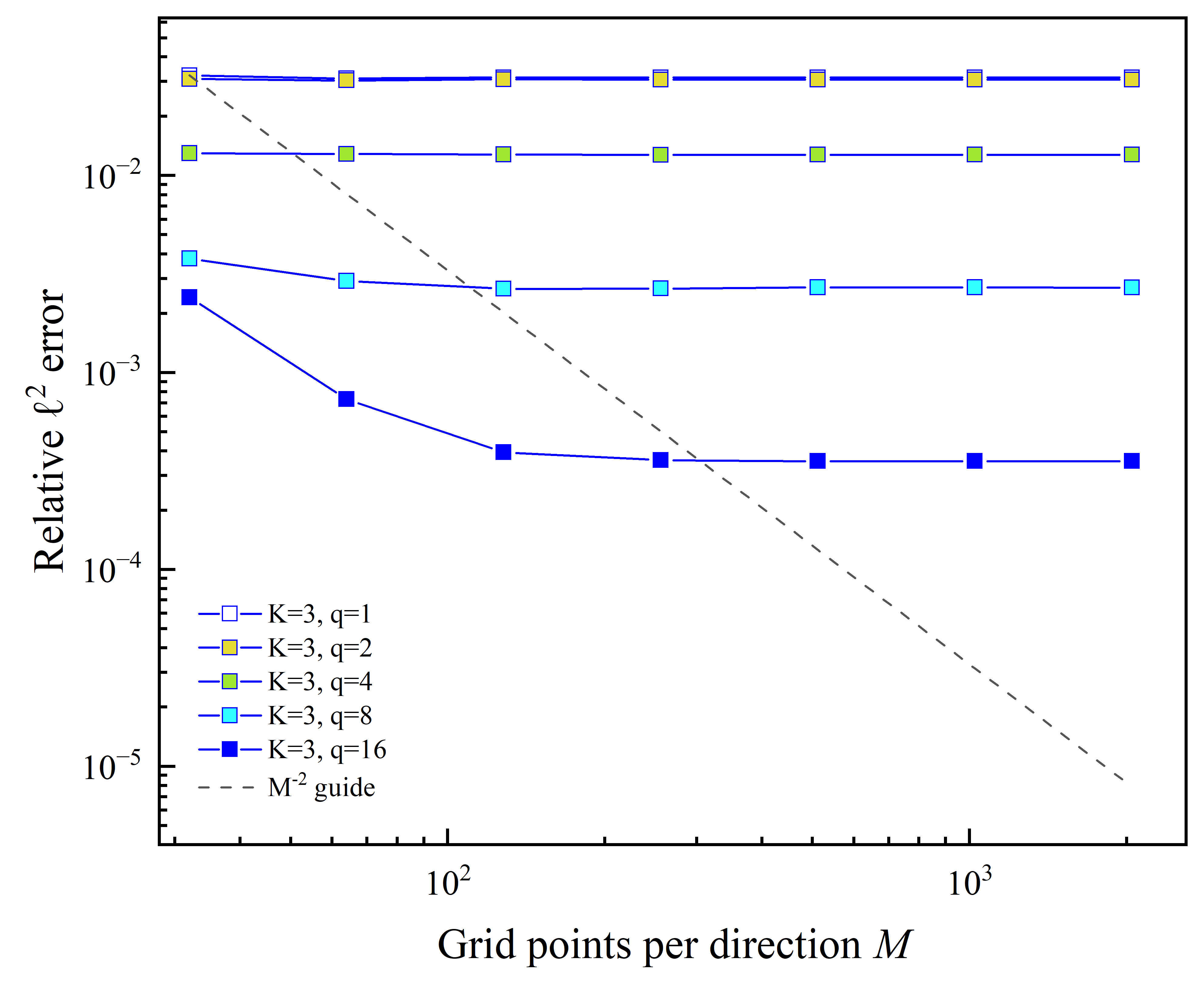} \\[-2pt]
        {\small (a) $K = 1$} & {\small (b) $K = 3$} \\[2pt]
        \multicolumn{2}{c}{\includegraphics[width=0.45\textwidth]{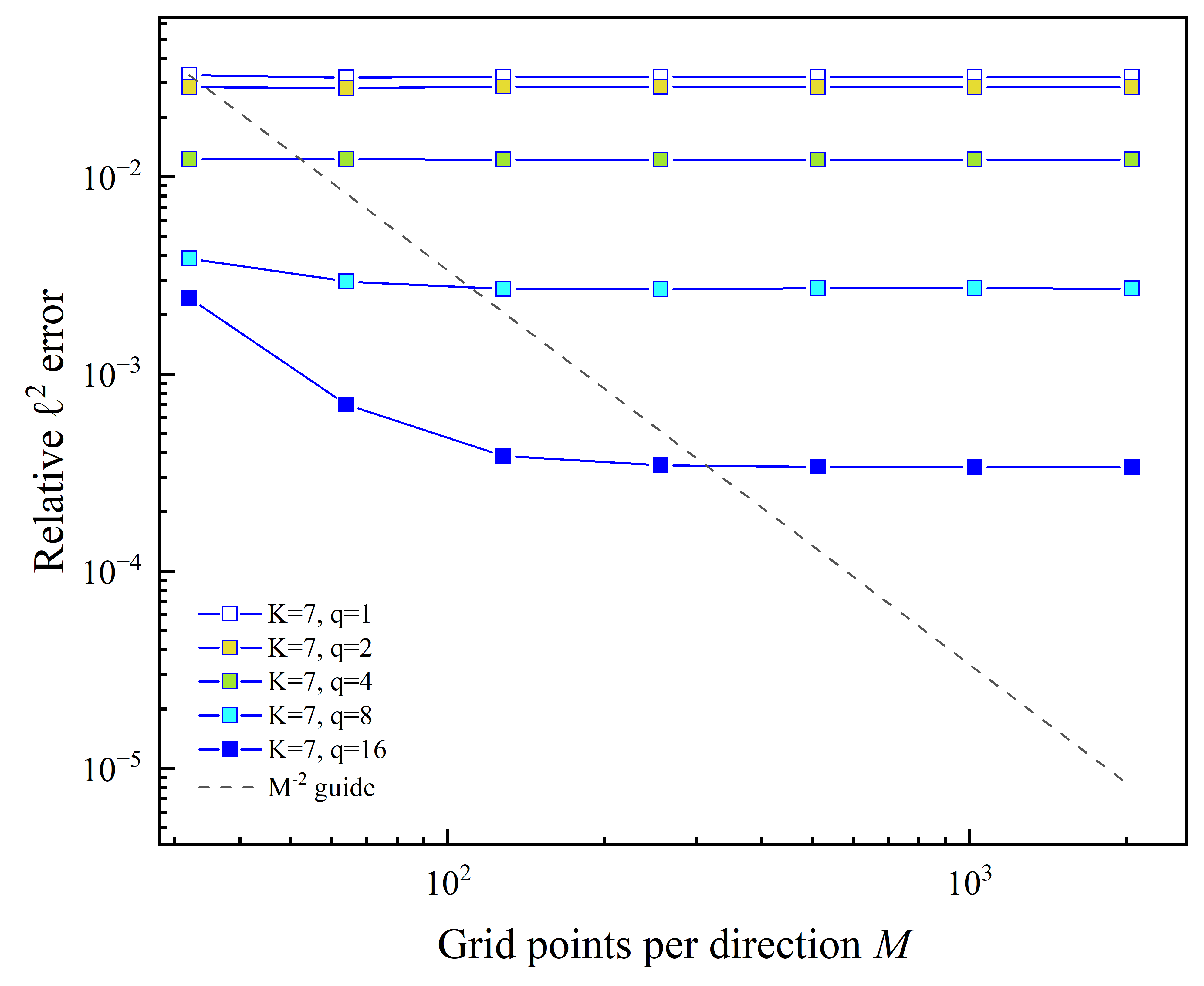}} \\[-2pt]
        \multicolumn{2}{c}{\small (c) $K = 7$}
    \end{tabular}
    \caption{Heptagon, as in Fig.~\ref{fig:s_grid_disc}.}
    \label{fig:s_grid_heptagon}
\end{figure}

\begin{figure}[!htbp]
    \centering
    \setlength{\tabcolsep}{2pt}
    \begin{tabular}{@{}cc@{}}
        \includegraphics[width=0.45\textwidth]{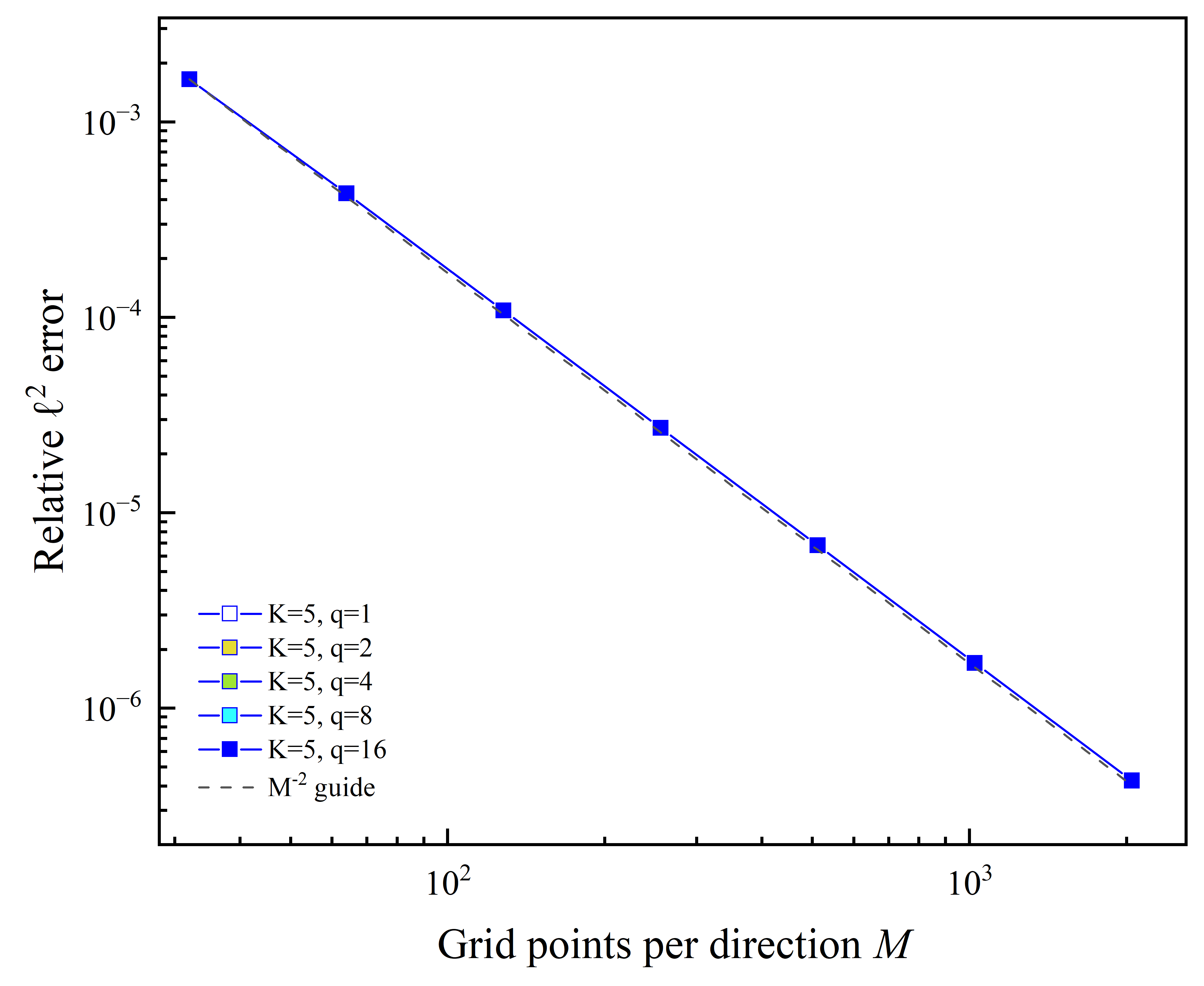} &
        \includegraphics[width=0.45\textwidth]{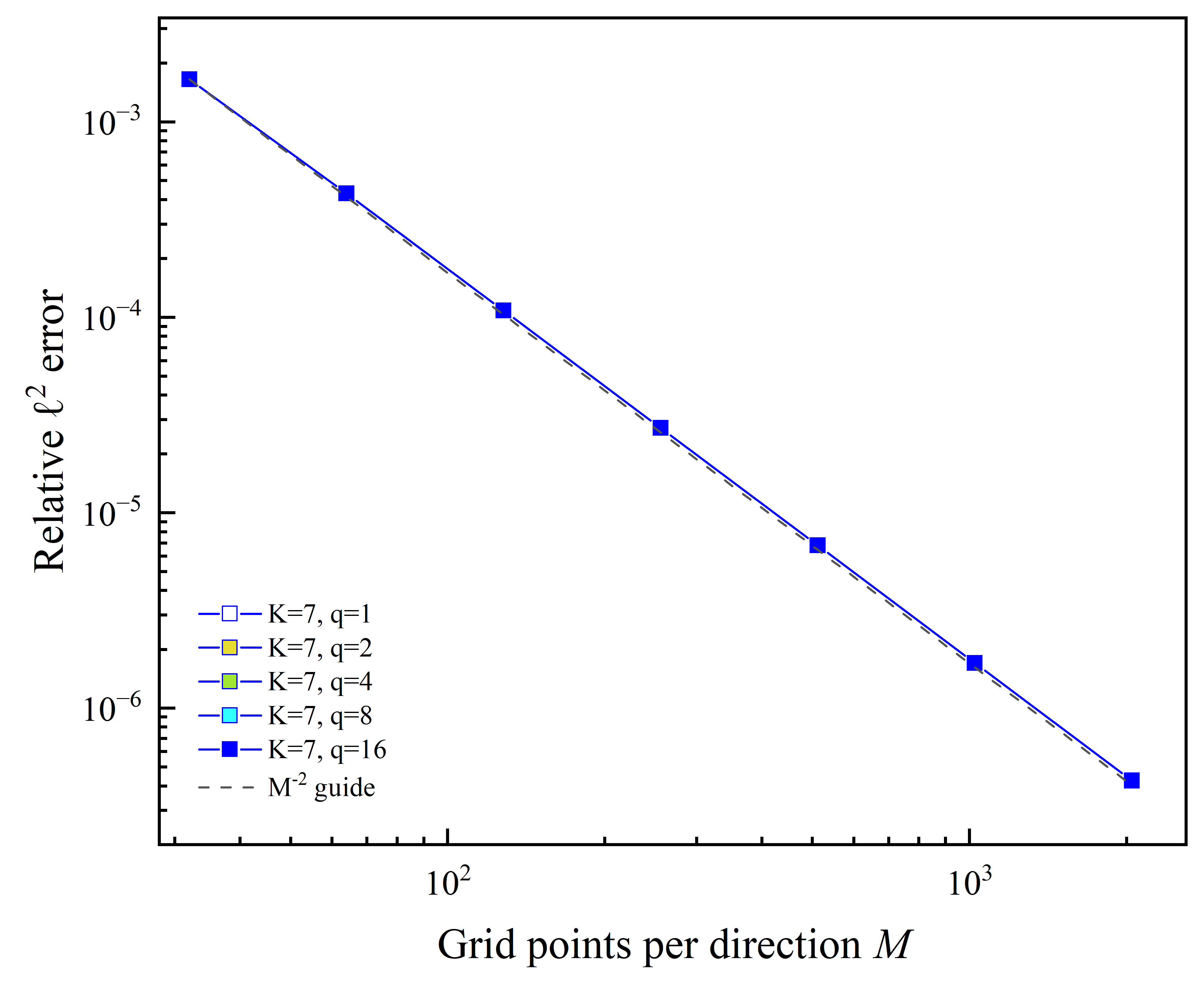} \\[-2pt]
        {\small (a) $K = 5$} & {\small (b) $K = 7$}
    \end{tabular}
    \caption{Square, as in Fig.~\ref{fig:s_grid_disc}, at $K = 5$ and $7$; Fig.~\ref{fig:grid_square} of the paper shows $K = 1$ and $3$.}
    \label{fig:s_grid_square}
\end{figure}

\section{Finite-difference references on the heptagon and the bracket}
\label{sec:s_refs}

The point-load references on the heptagon and the bracket are cell-centered finite-difference solutions on the box, selected from the grids $M = 100, 200, \dotsc, 1000$ by the relative change of the Green's function at a fixed monitor point falling below $2 \times 10^{-3}$ for two consecutive refinements (Appendix~\ref{app:domains}). Figure~\ref{fig:s_refs} shows the monitor values and the retained grids.

\begin{figure}[!htbp]
    \centering
    \setlength{\tabcolsep}{2pt}
    \begin{tabular}{@{}cc@{}}
        \includegraphics[width=0.45\textwidth]{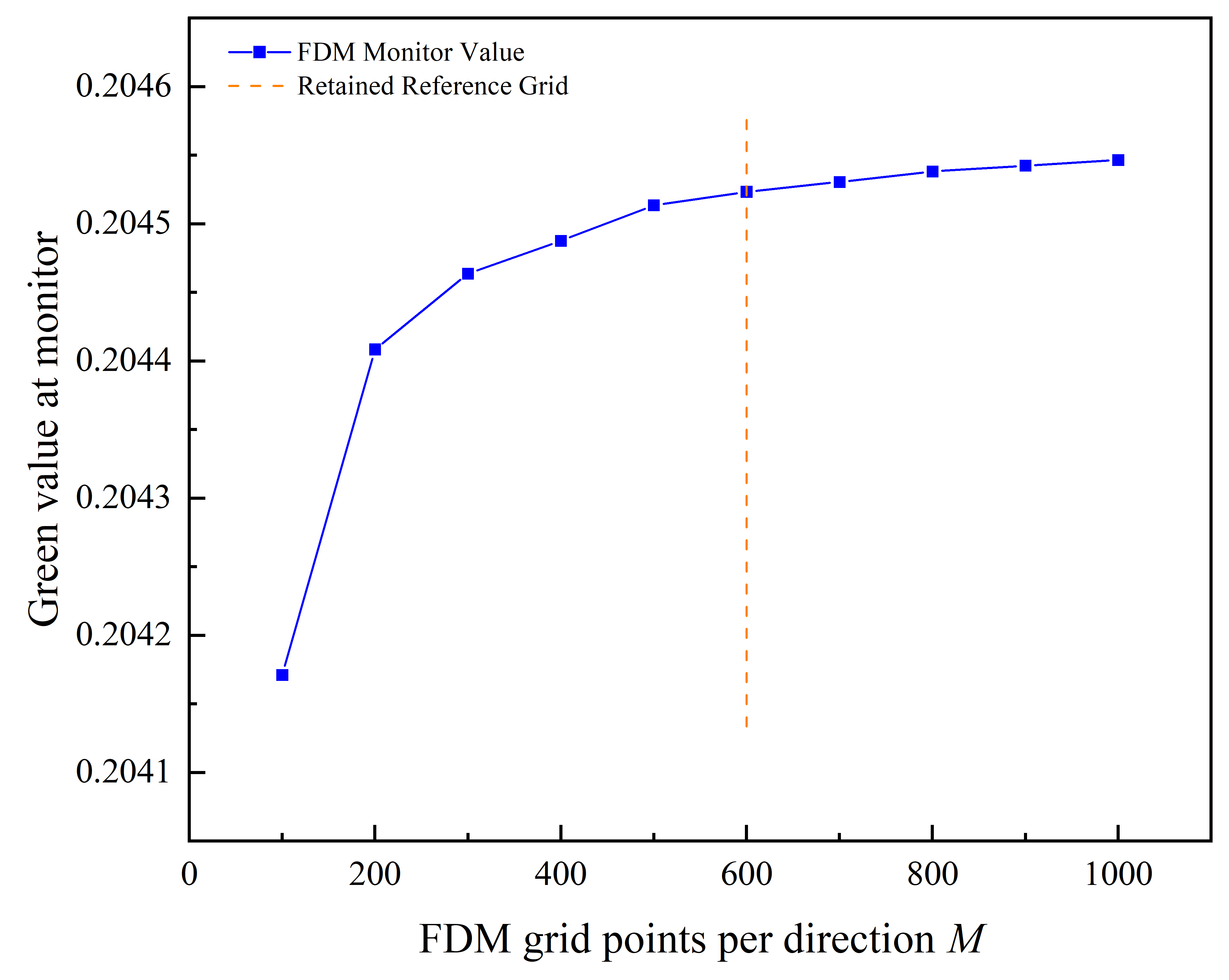} &
        \includegraphics[width=0.45\textwidth]{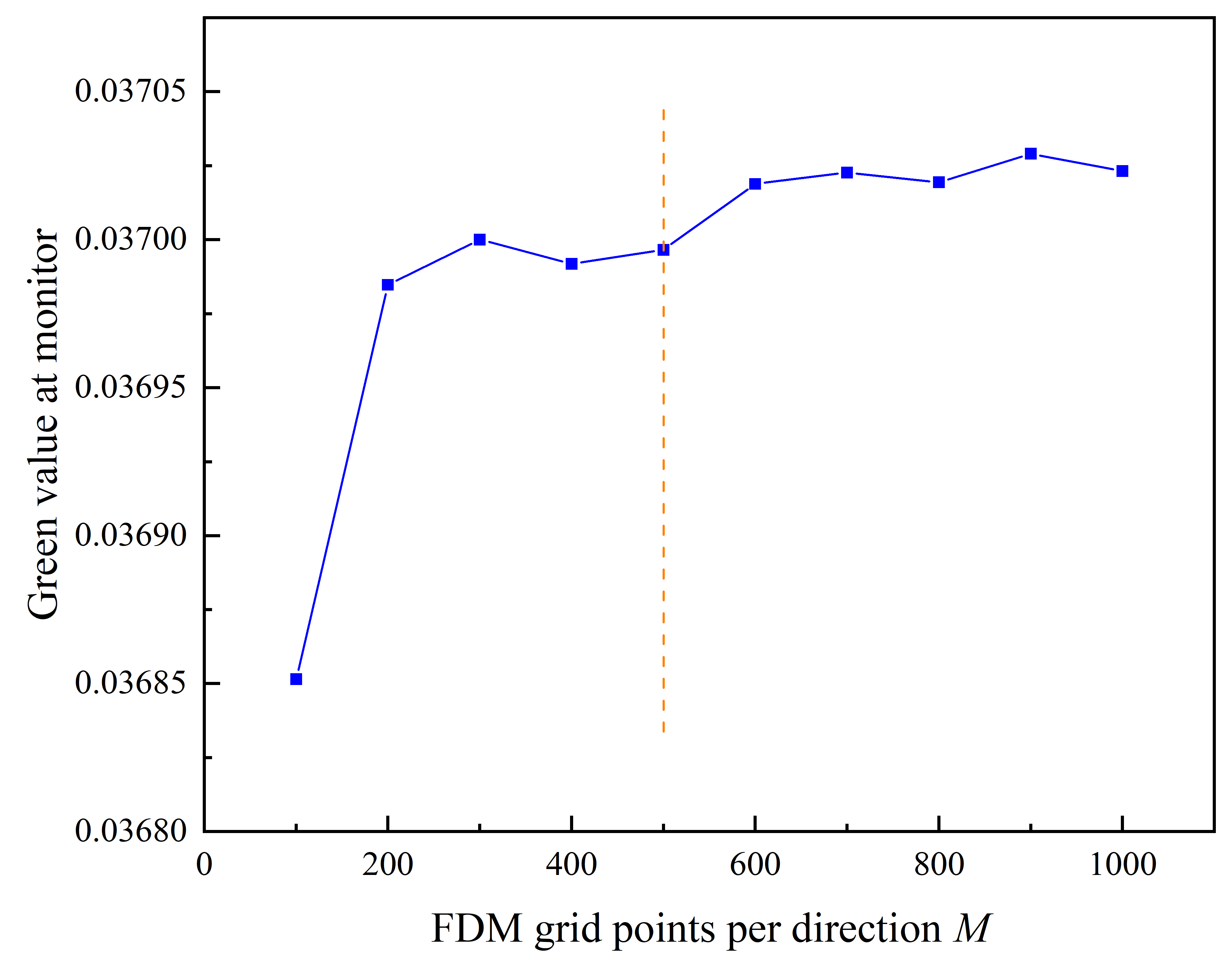} \\[-2pt]
        {\small (a) Heptagon, $M = 600$ retained} & {\small (b) Bracket, $M = 500$ retained}
    \end{tabular}
    \caption{Green's function at the monitor point against the finite-difference grid. The dashed line marks the retained reference grid.}
    \label{fig:s_refs}
\end{figure}

\section{Solver comparison}
\label{sec:s_solver_comparison}

Figures~\ref{fig:s_solver_disc} to~\ref{fig:s_solver_triangle} complete Fig.~\ref{fig:solver_comparison} of the paper with the disc at $q = 2$ and with the square and the triangle, on which the concentrated-load field is scored against a $512$-term Fourier series. On every domain the training residual and the field error of all solvers level off at the same layer index, and the level falls as $q$ increases.

\begin{figure}[!htbp]
    \centering
    \setlength{\tabcolsep}{2pt}
    \begin{tabular}{@{}ccc@{}}
        \includegraphics[width=0.31\textwidth]{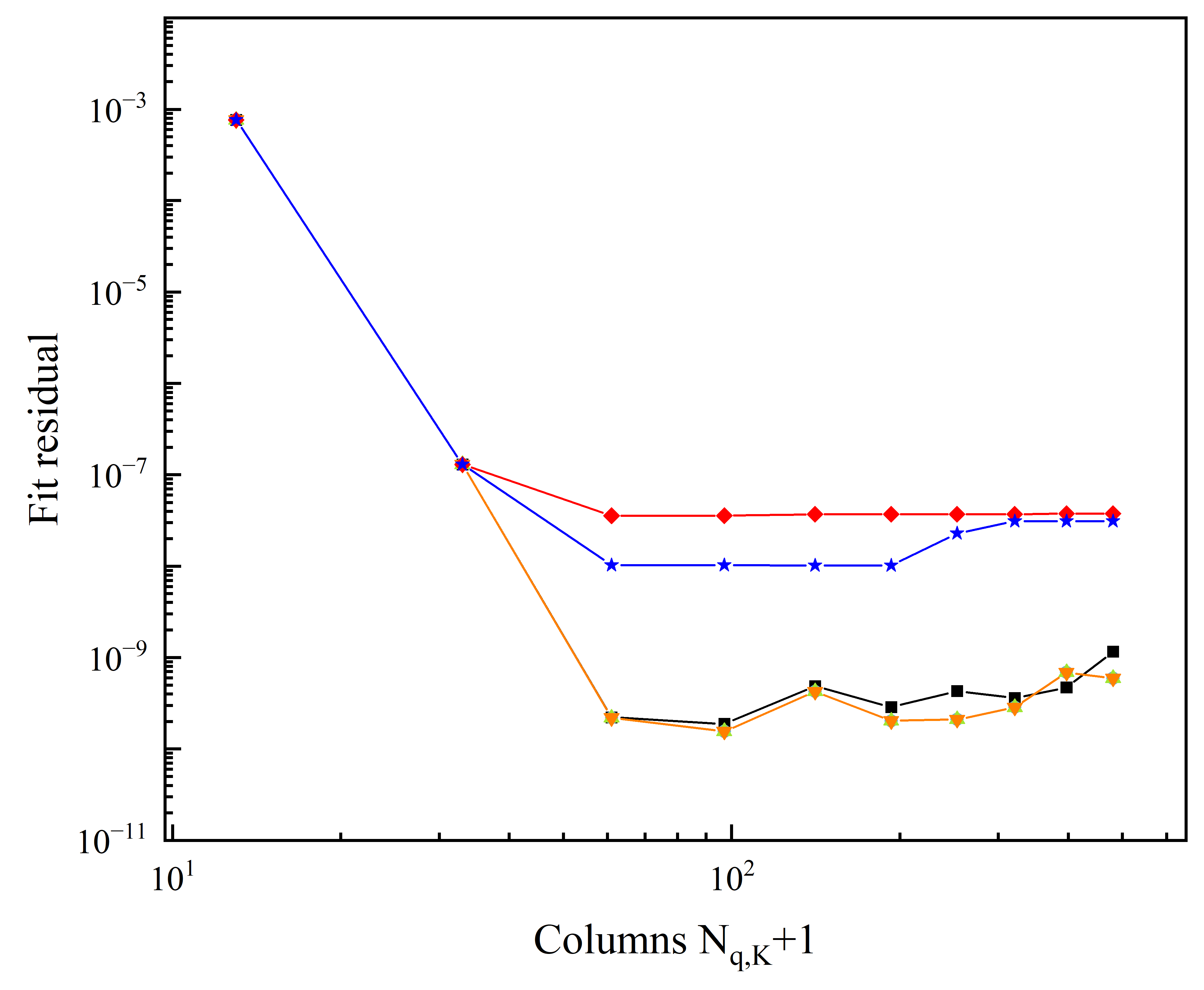} &
        \includegraphics[width=0.31\textwidth]{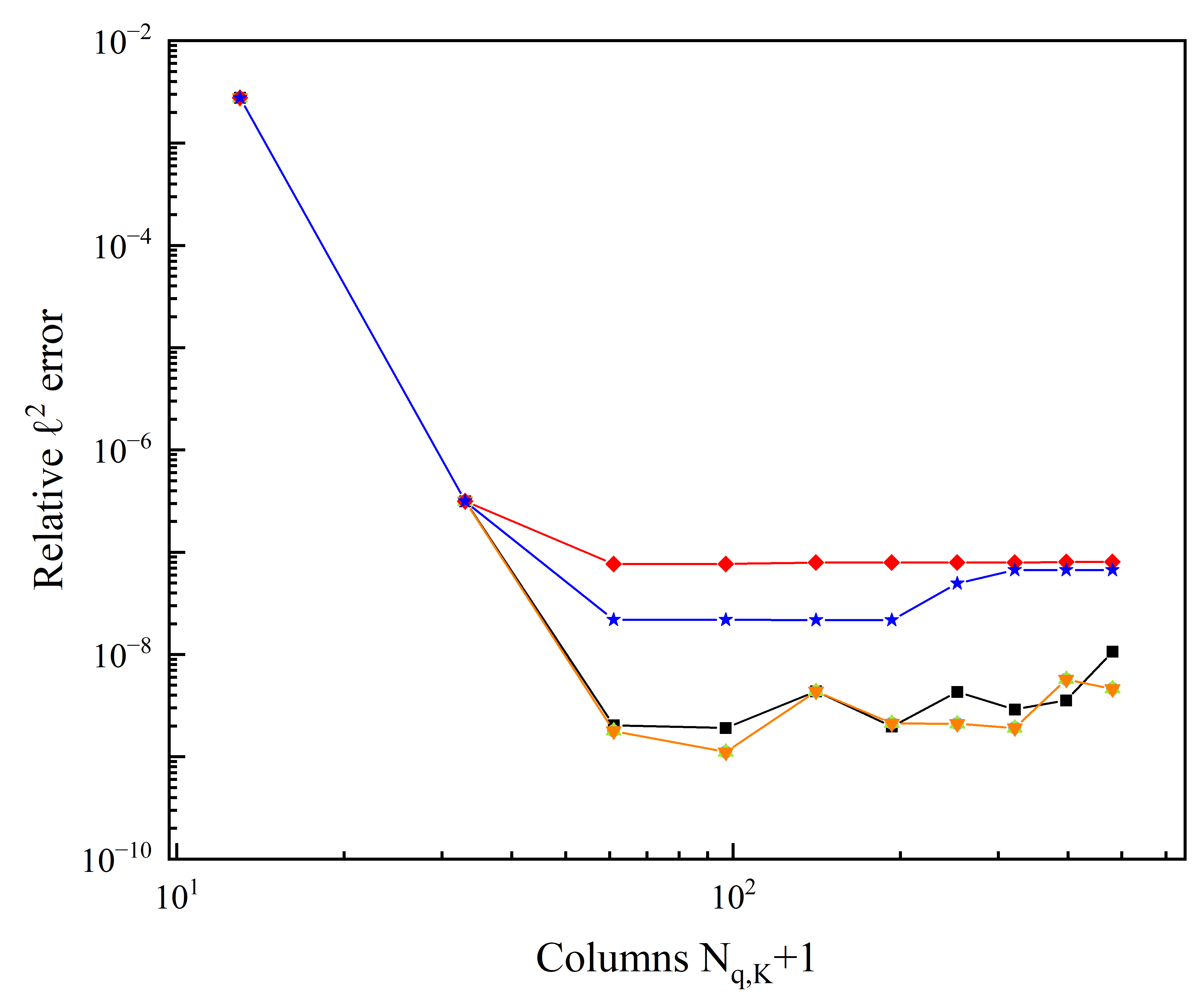} &
        \includegraphics[width=0.31\textwidth]{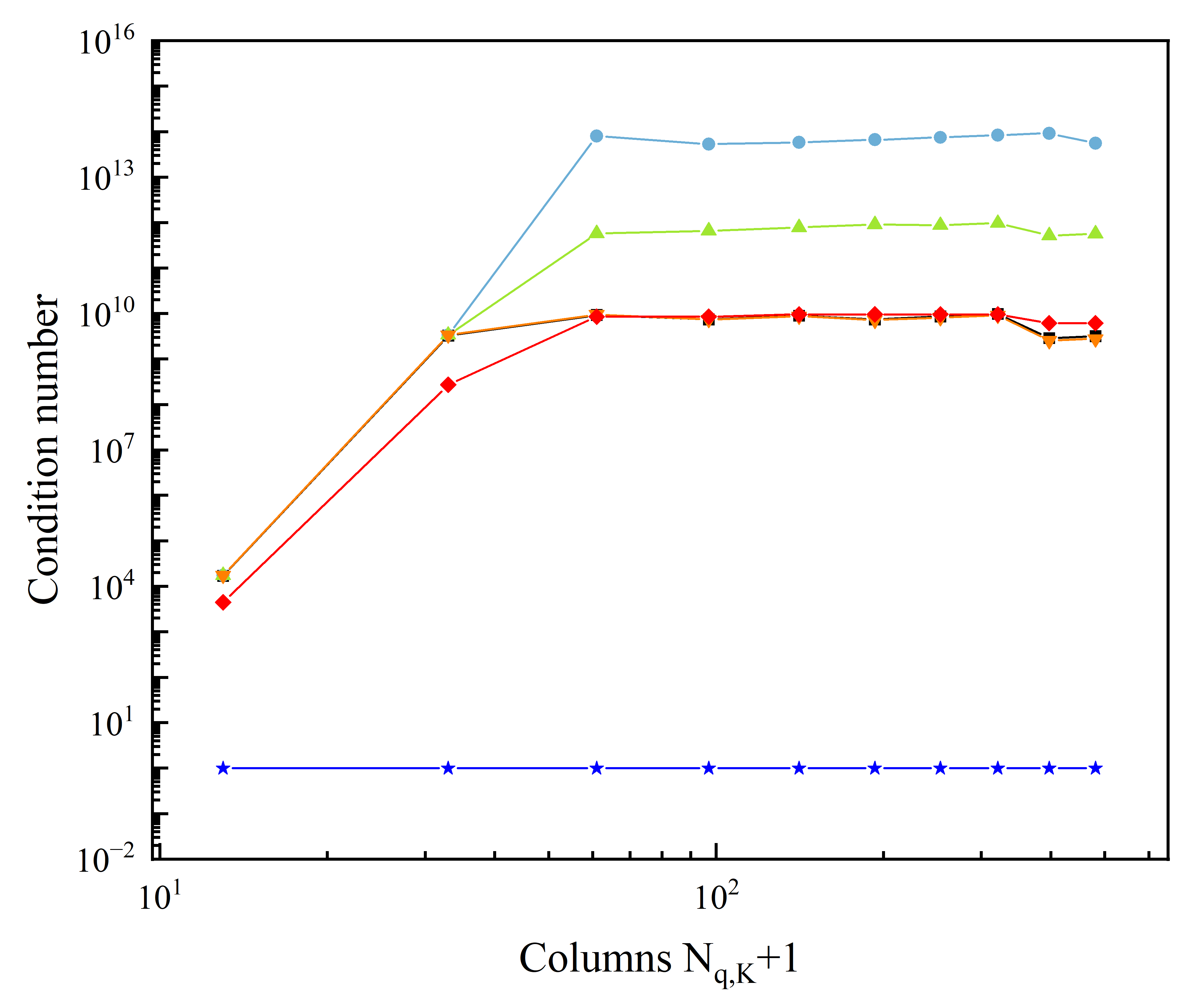} \\[-2pt]
        \multicolumn{3}{c}{\small (a) $q = 2$} \\[2pt]
    \end{tabular}
    \caption{Disc, $q = 2$: training residual, masked field error and condition number of the retained subproblem against the single-source column count $N_{q,K} + 1$, for the solvers of Appendix~\ref{app:solver} of the paper. The condition numbers are measured on the matrices each solver forms; for pivoted $QR$ the plotted value is the diagonal ratio $|R_{11}|/|R_{rr}|$, a lower bound.}
    \label{fig:s_solver_disc}
\end{figure}

\begin{figure}[!htbp]
    \centering
    \setlength{\tabcolsep}{2pt}
    \begin{tabular}{@{}ccc@{}}
        \includegraphics[width=0.31\textwidth]{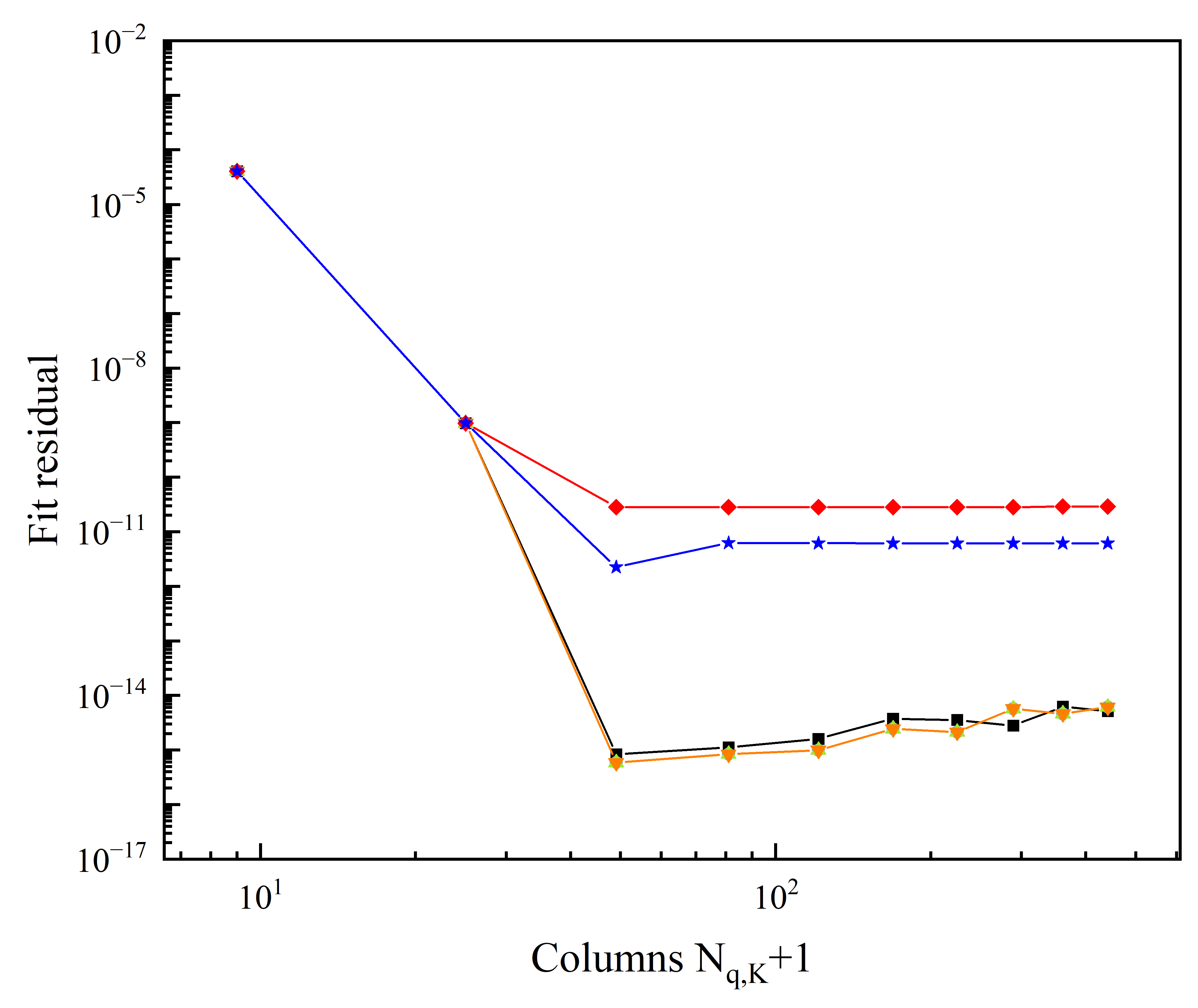} &
        \includegraphics[width=0.31\textwidth]{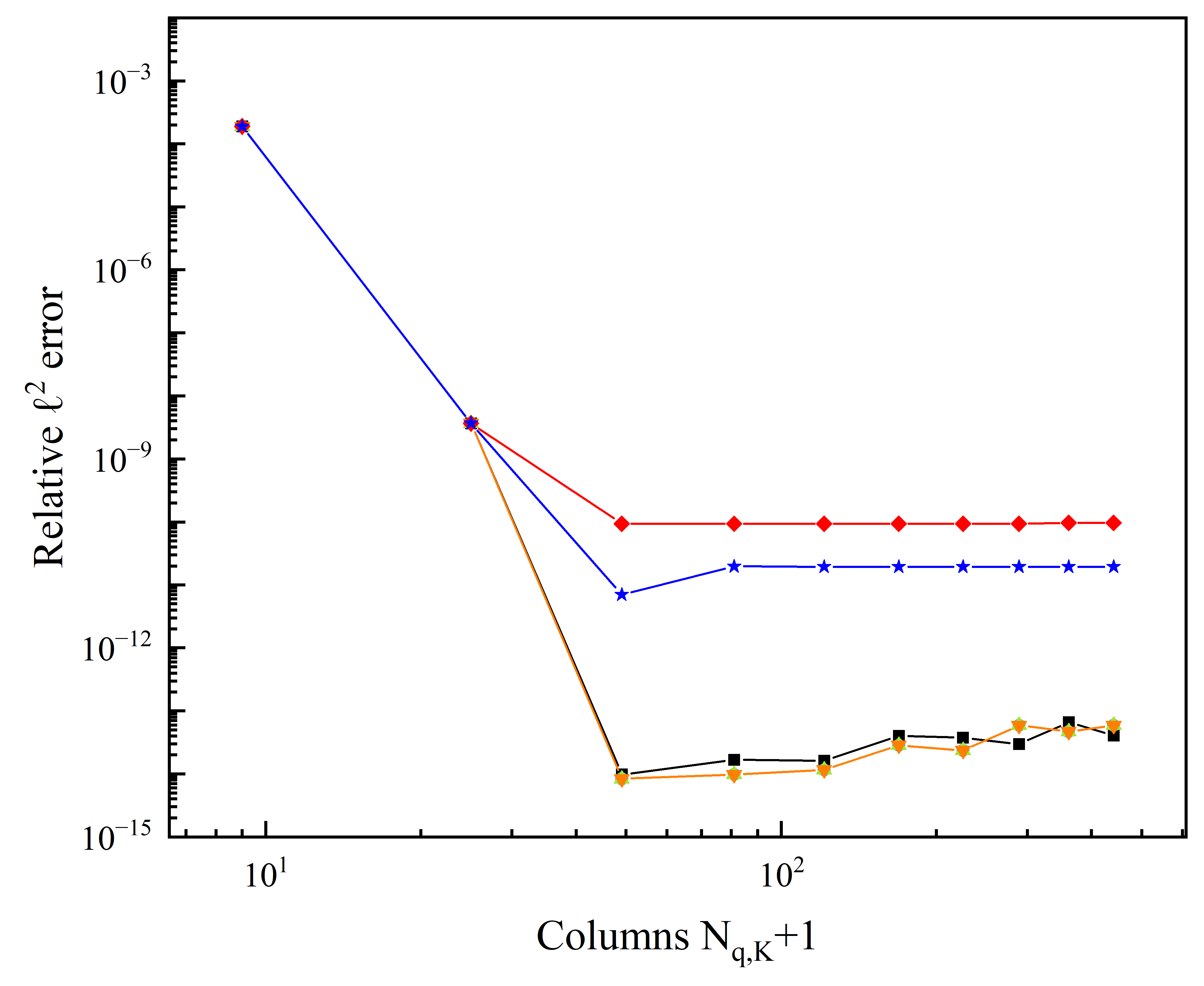} &
        \includegraphics[width=0.31\textwidth]{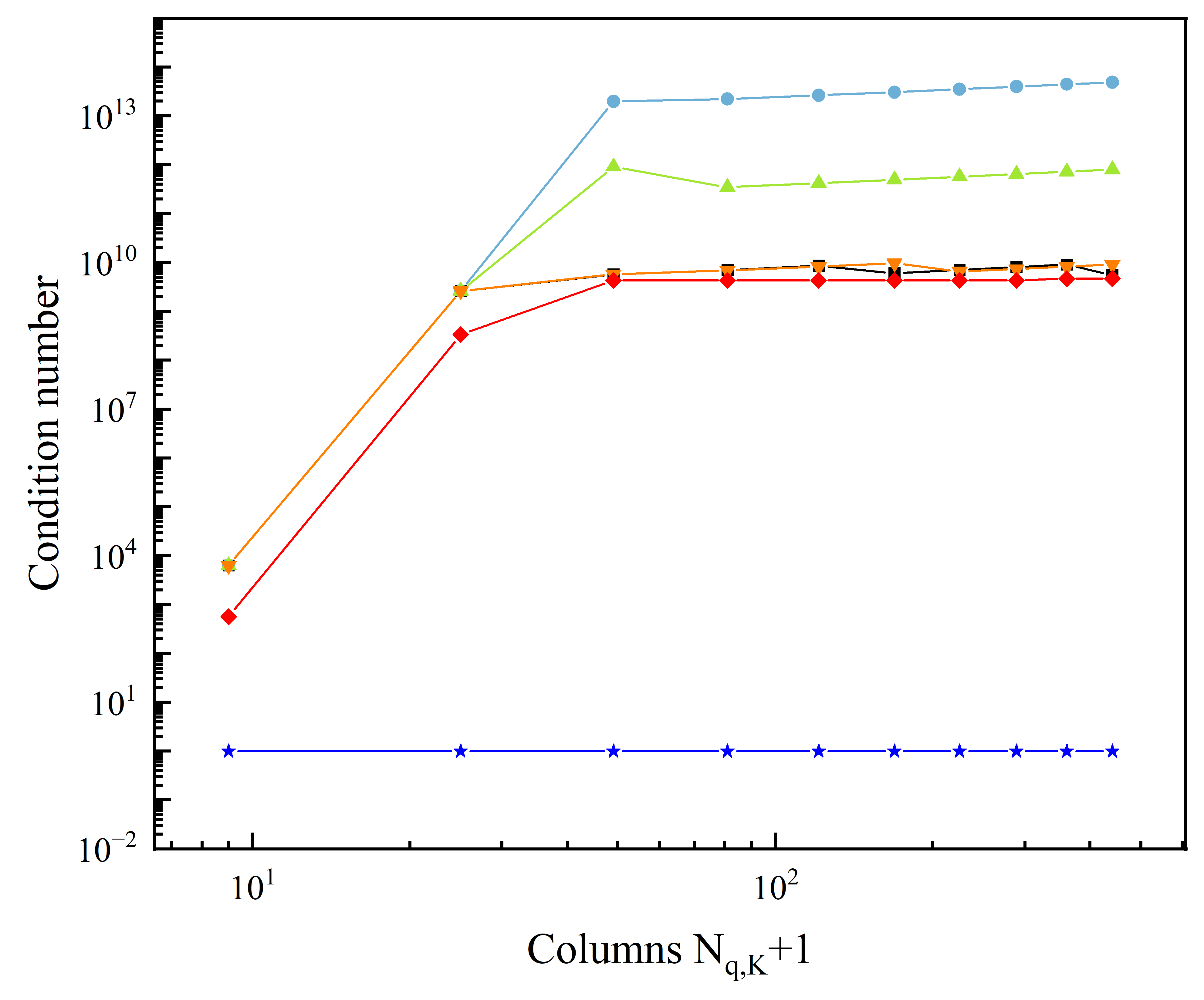} \\[-2pt]
        \multicolumn{3}{c}{\small (a) $q = 1$} \\[2pt]
        \includegraphics[width=0.31\textwidth]{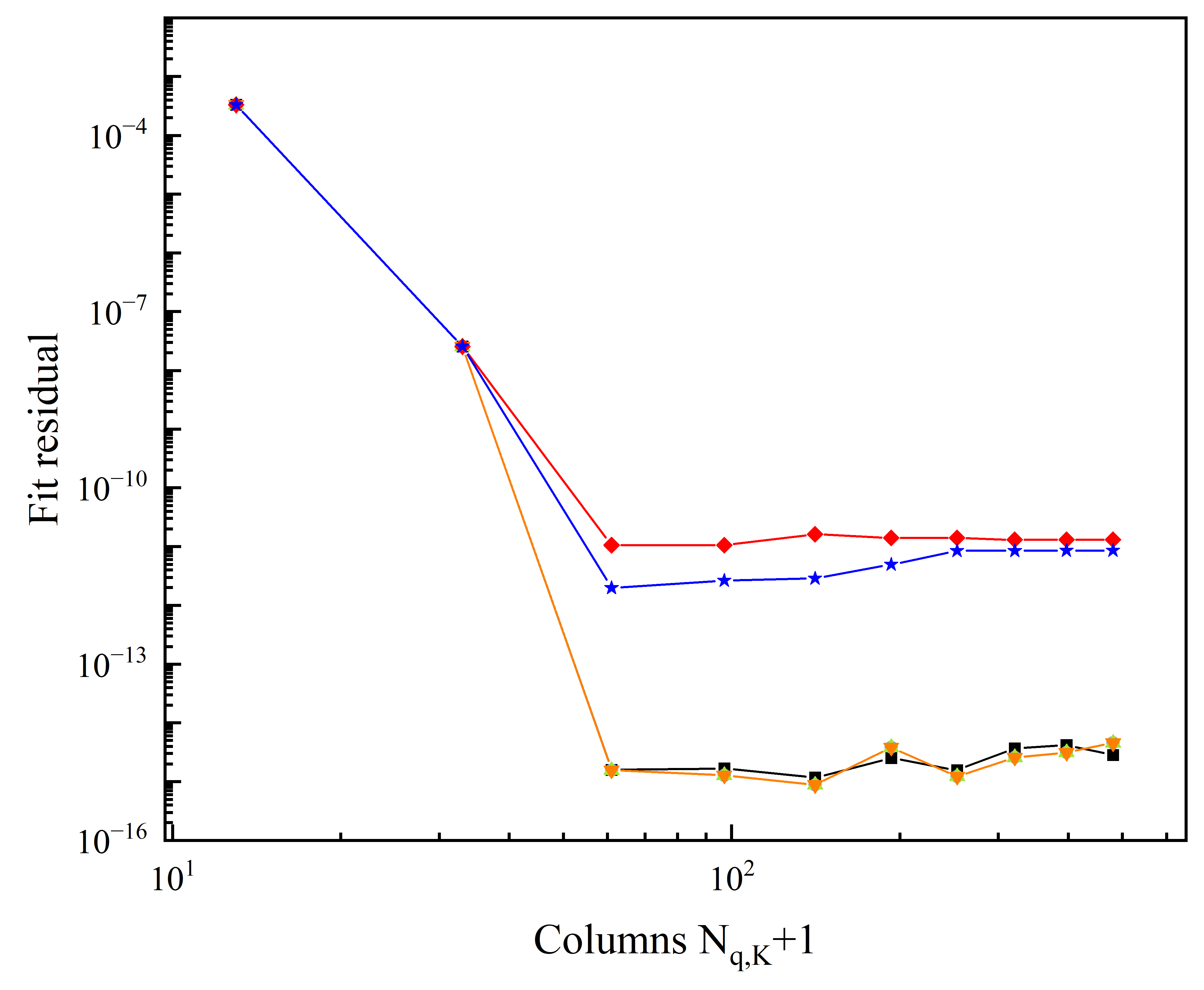} &
        \includegraphics[width=0.31\textwidth]{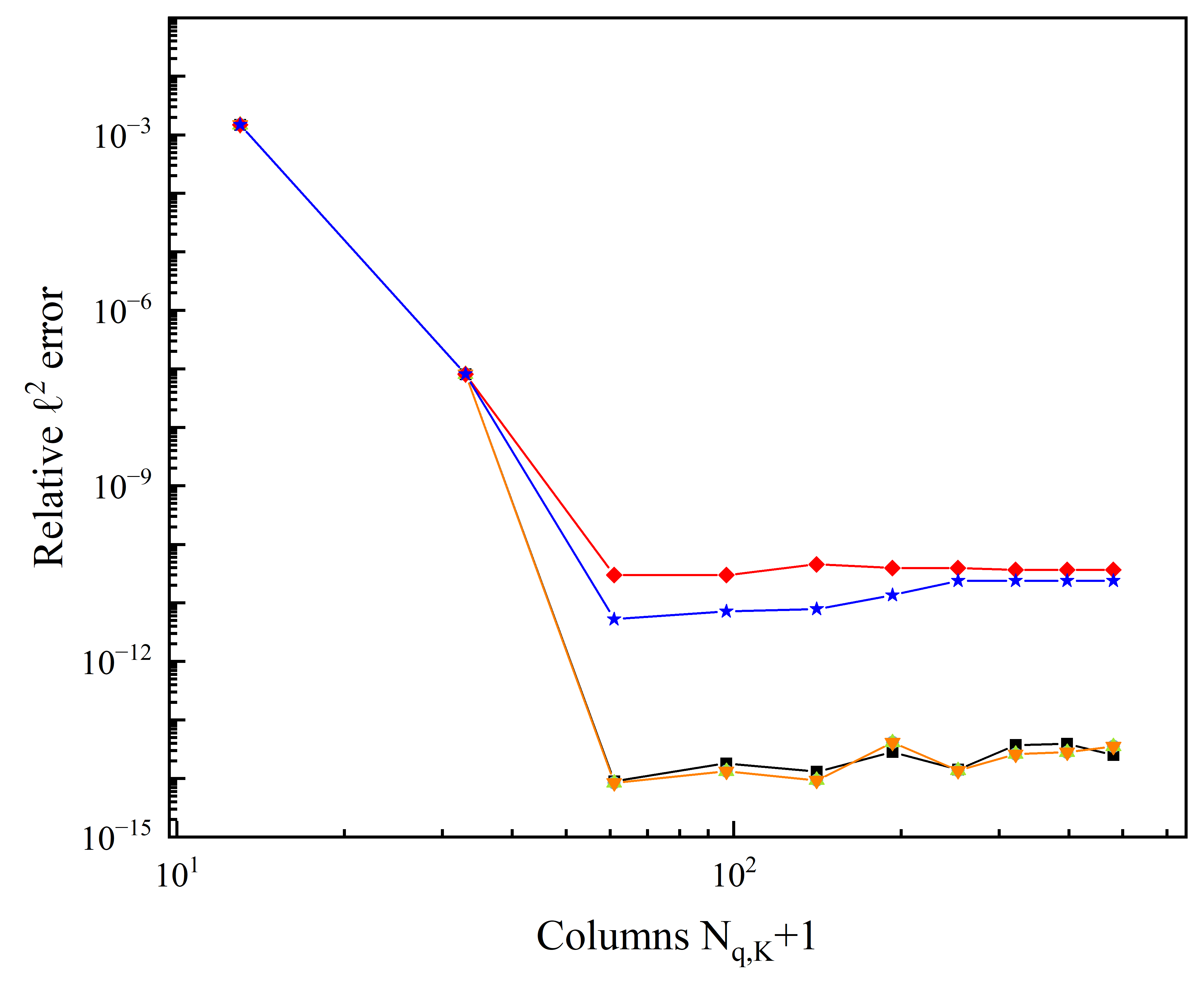} &
        \includegraphics[width=0.31\textwidth]{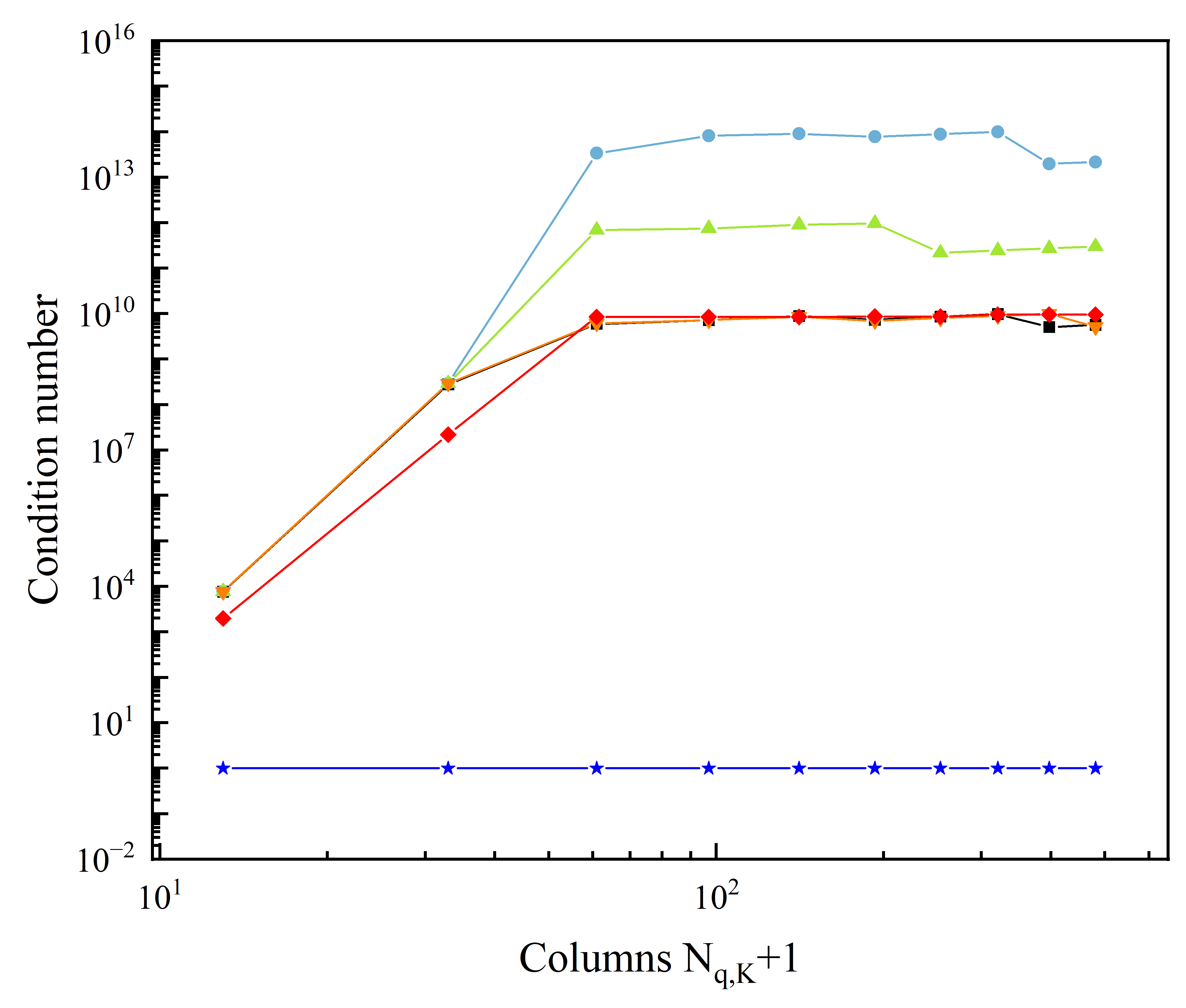} \\[-2pt]
        \multicolumn{3}{c}{\small (b) $q = 2$} \\[2pt]
        \includegraphics[width=0.31\textwidth]{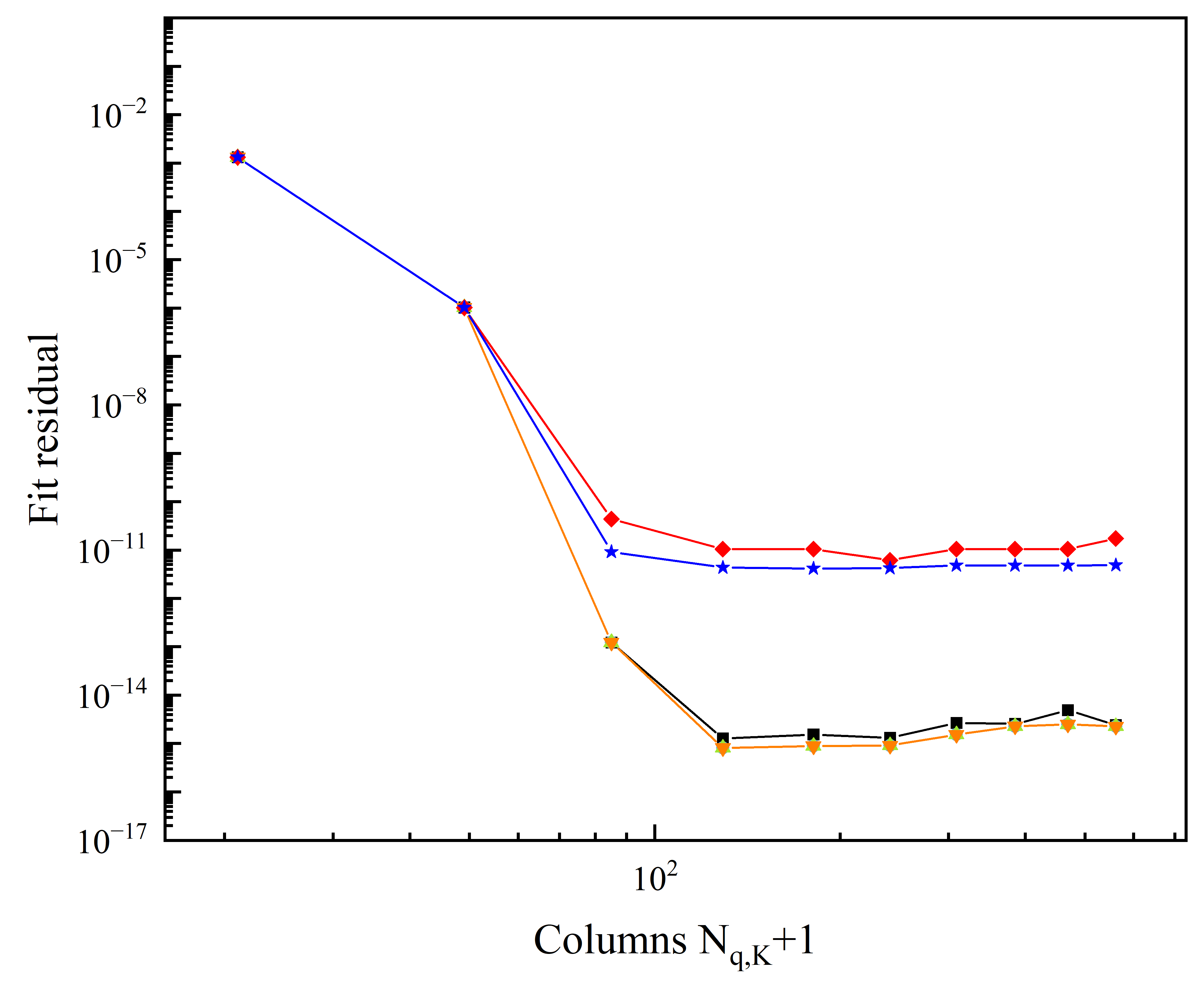} &
        \includegraphics[width=0.31\textwidth]{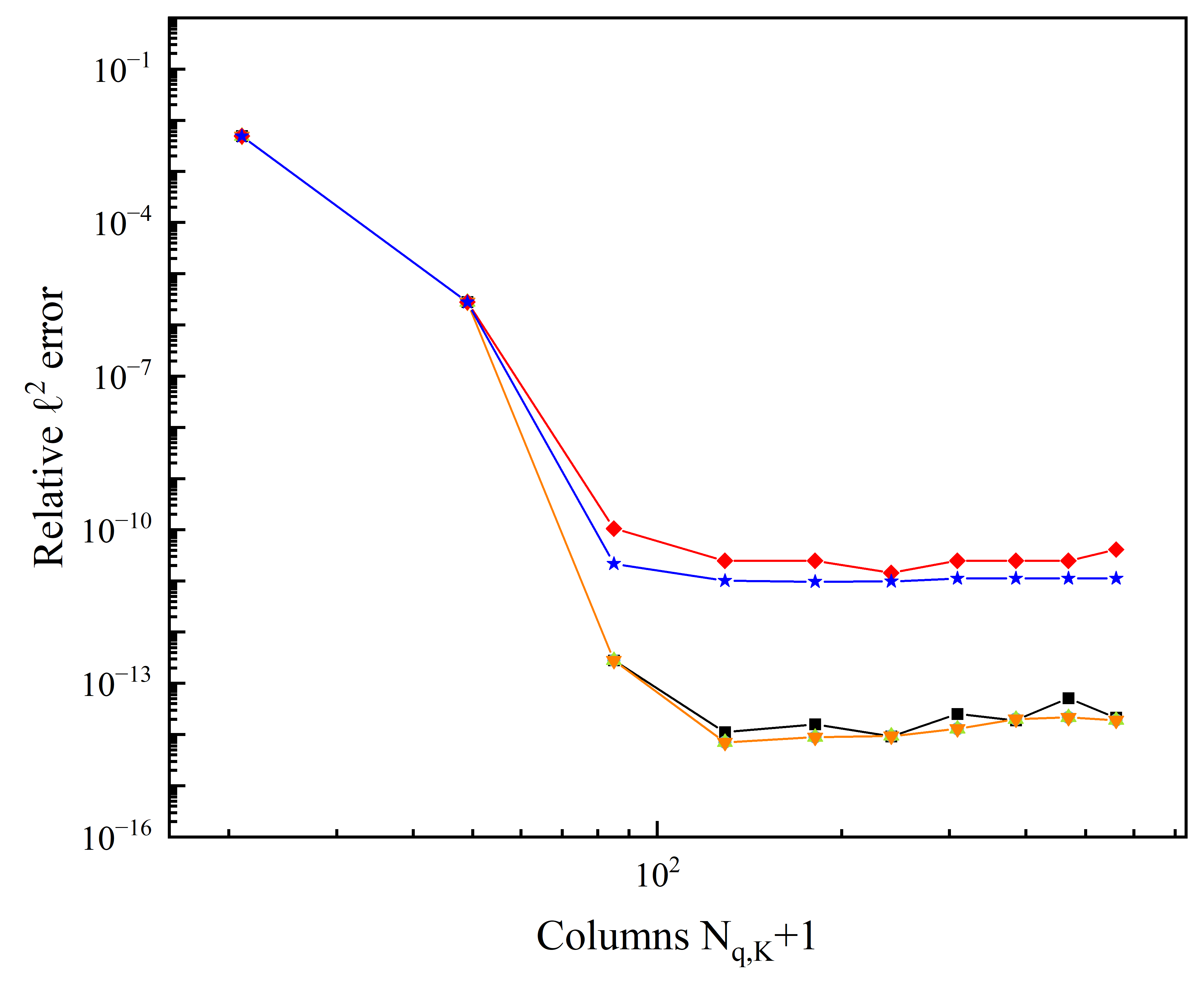} &
        \includegraphics[width=0.31\textwidth]{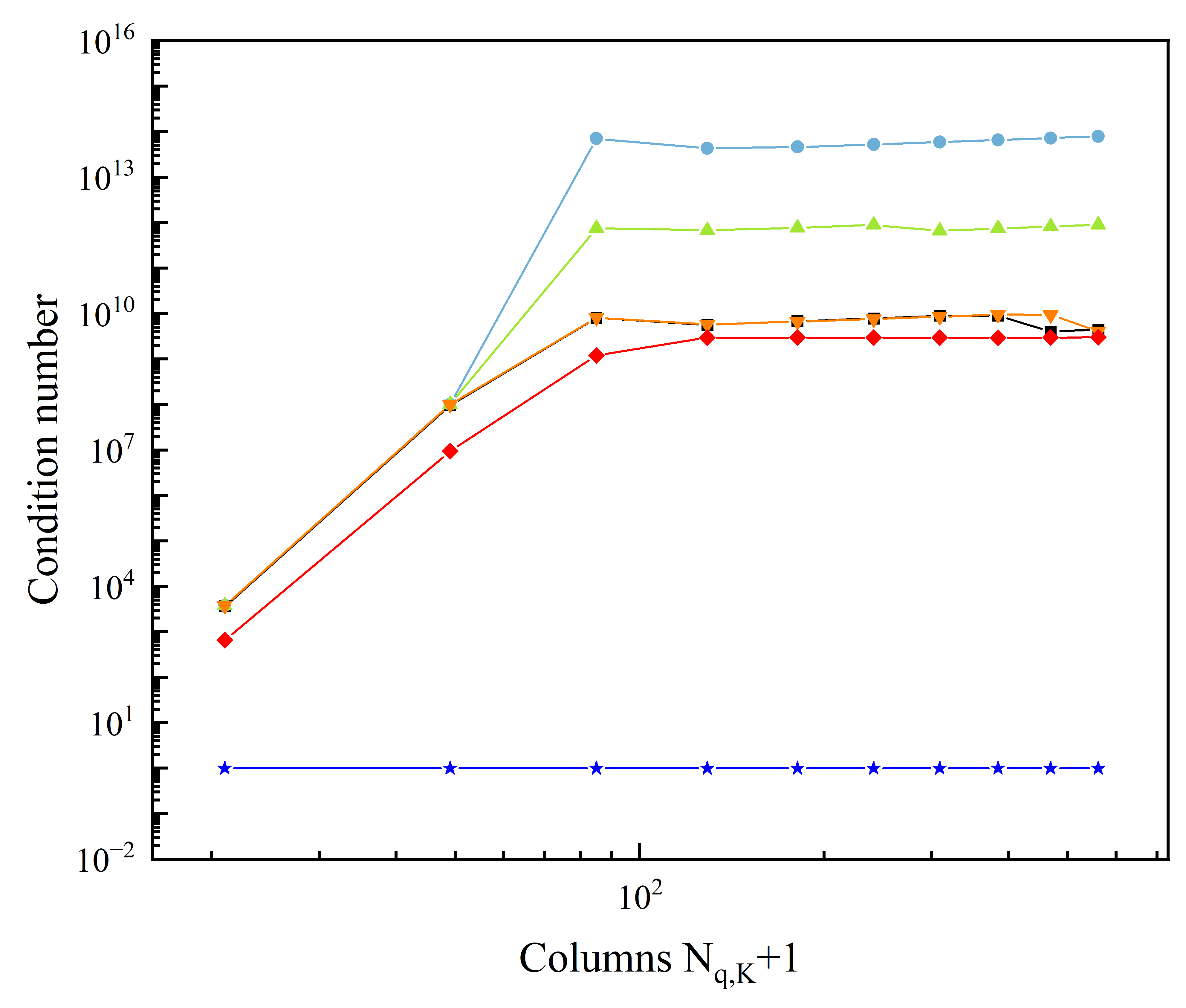} \\[-2pt]
        \multicolumn{3}{c}{\small (c) $q = 4$} \\[2pt]
    \end{tabular}
    \caption{Square: training residual, masked field error and condition number of the retained subproblem against the single-source column count $N_{q,K} + 1$, for the solvers of Appendix~\ref{app:solver} of the paper. The condition numbers are measured on the matrices each solver forms; for pivoted $QR$ the plotted value is the diagonal ratio $|R_{11}|/|R_{rr}|$, a lower bound.}
    \label{fig:s_solver_square}
\end{figure}

\begin{figure}[!htbp]
    \centering
    \setlength{\tabcolsep}{2pt}
    \begin{tabular}{@{}ccc@{}}
        \includegraphics[width=0.31\textwidth]{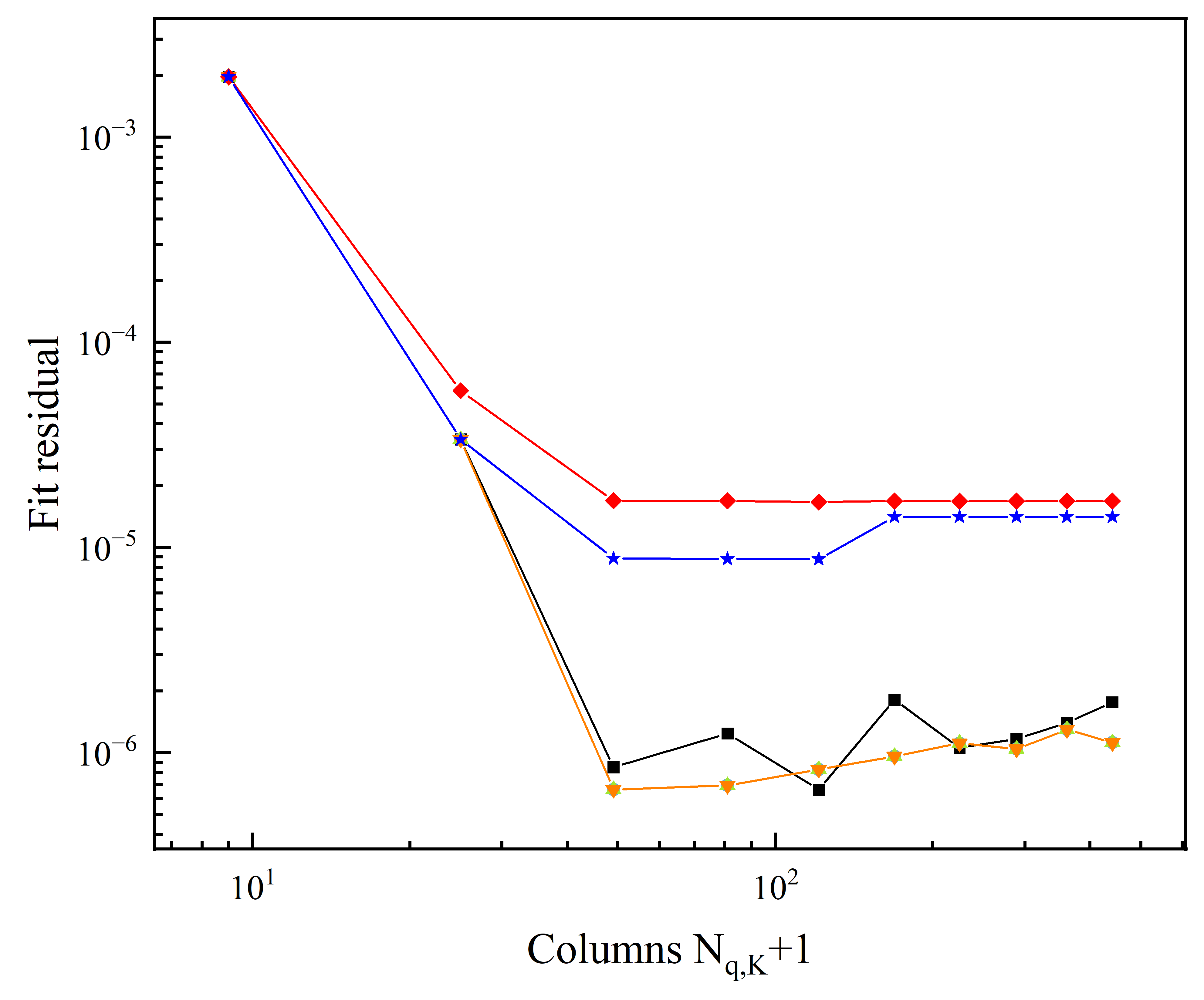} &
        \includegraphics[width=0.31\textwidth]{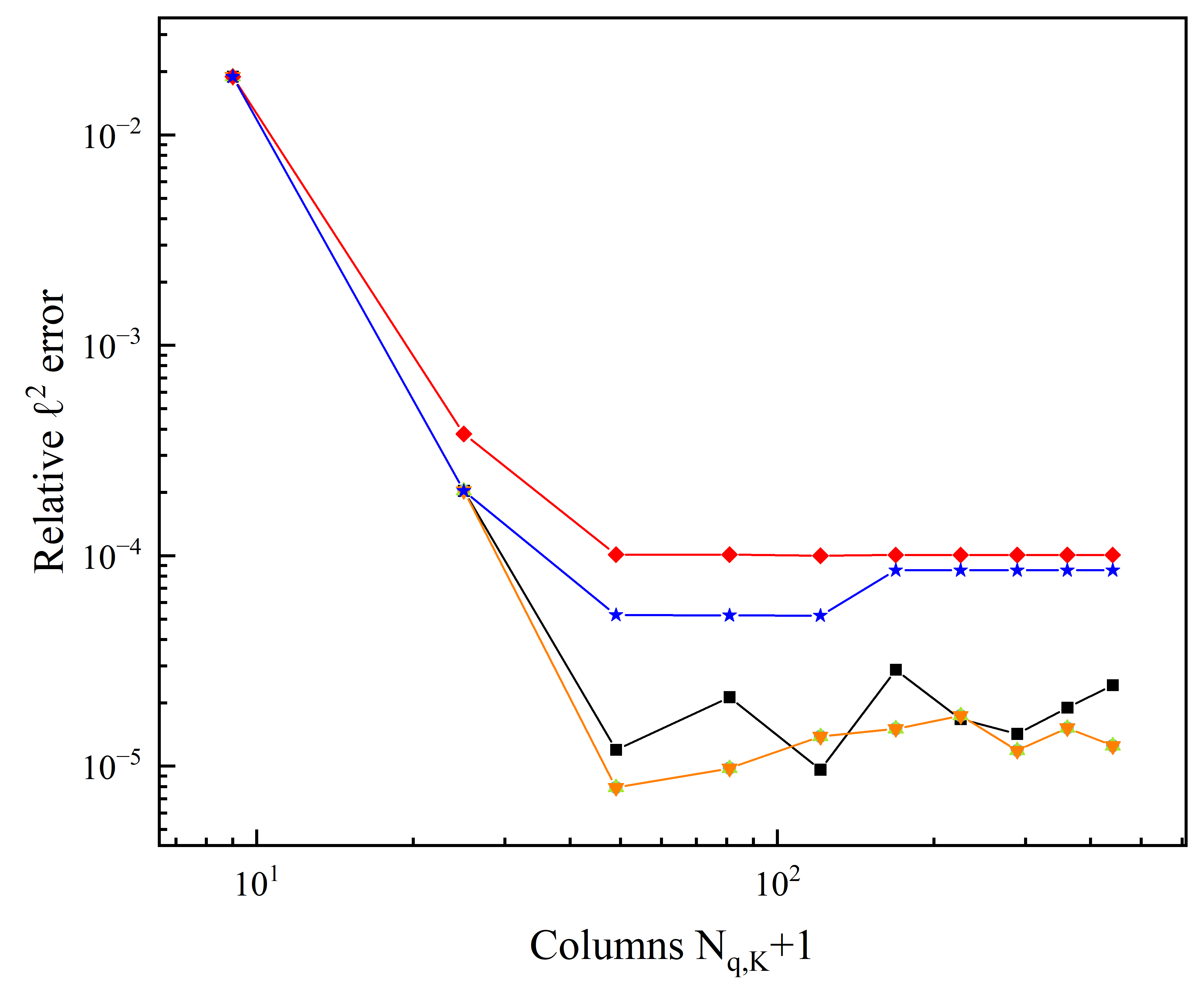} &
        \includegraphics[width=0.31\textwidth]{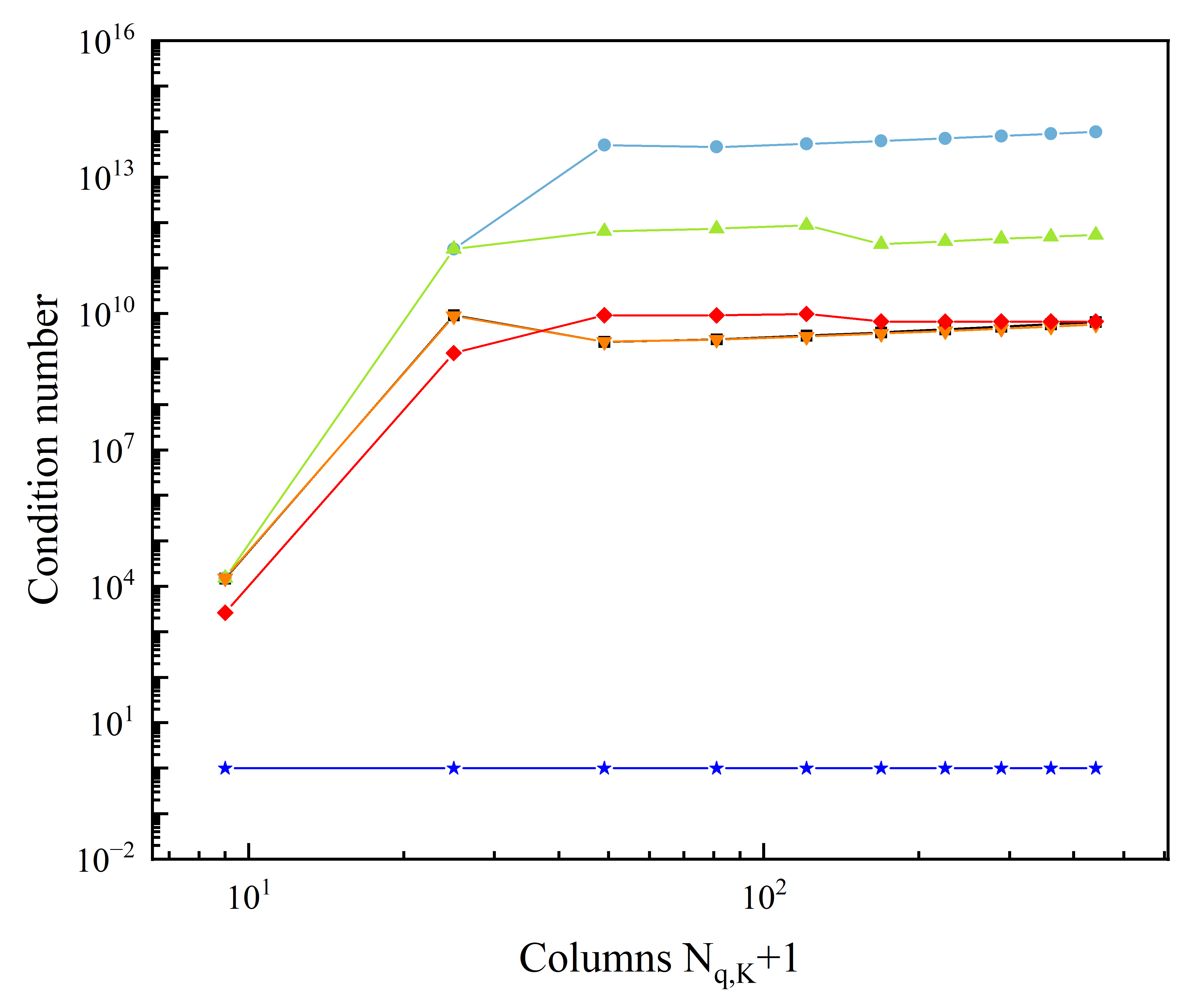} \\[-2pt]
        \multicolumn{3}{c}{\small (a) $q = 1$} \\[2pt]
        \includegraphics[width=0.31\textwidth]{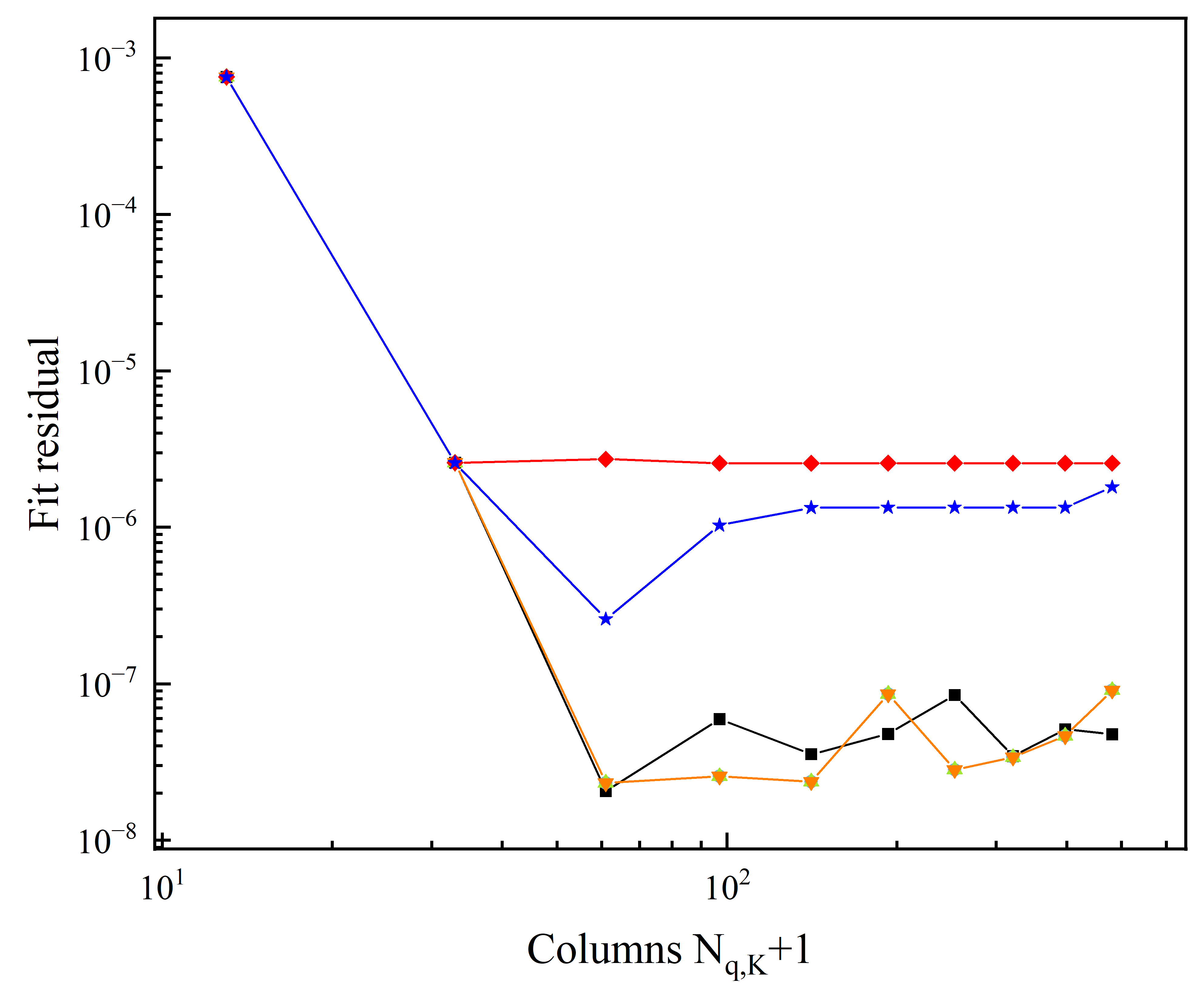} &
        \includegraphics[width=0.31\textwidth]{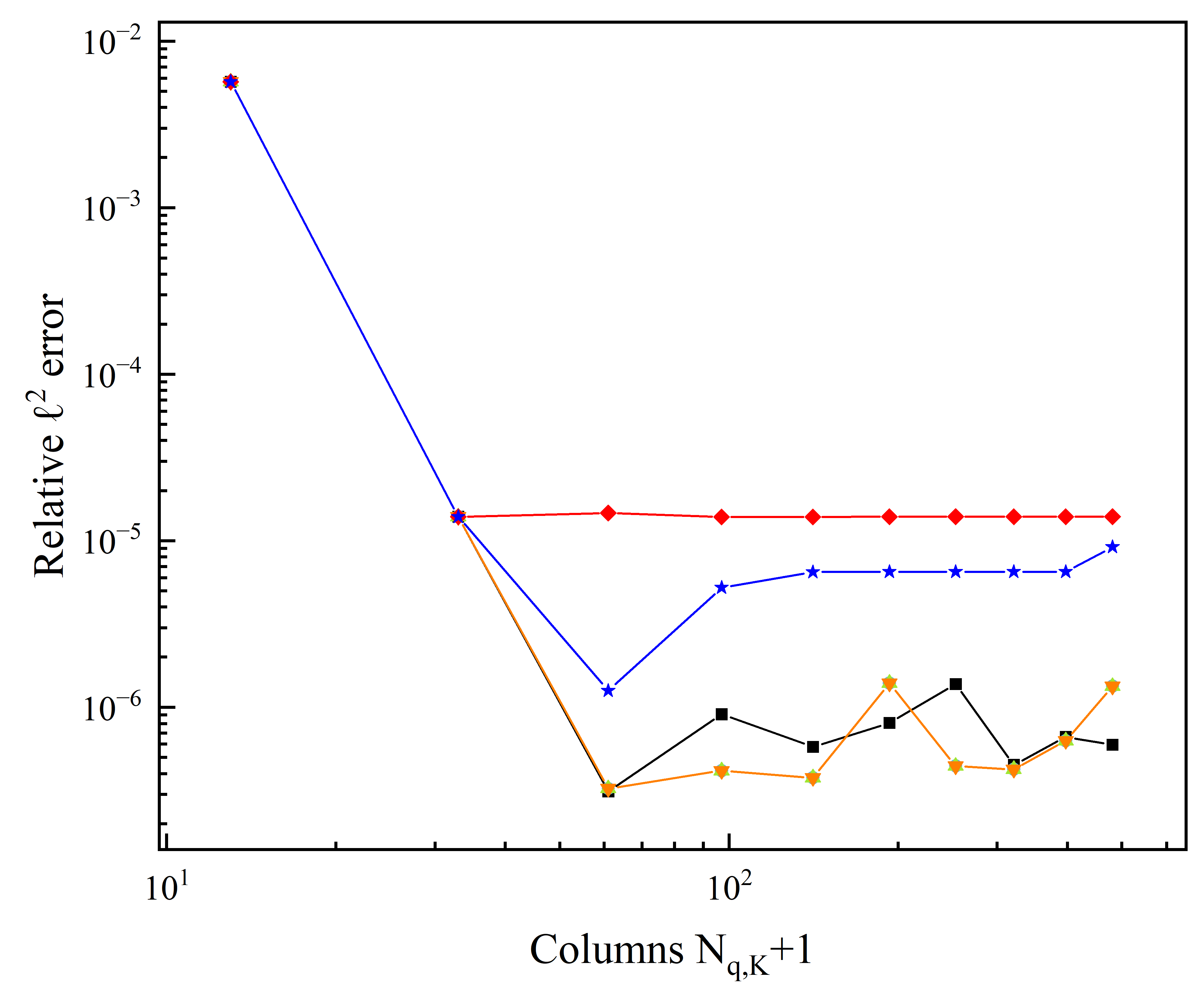} &
        \includegraphics[width=0.31\textwidth]{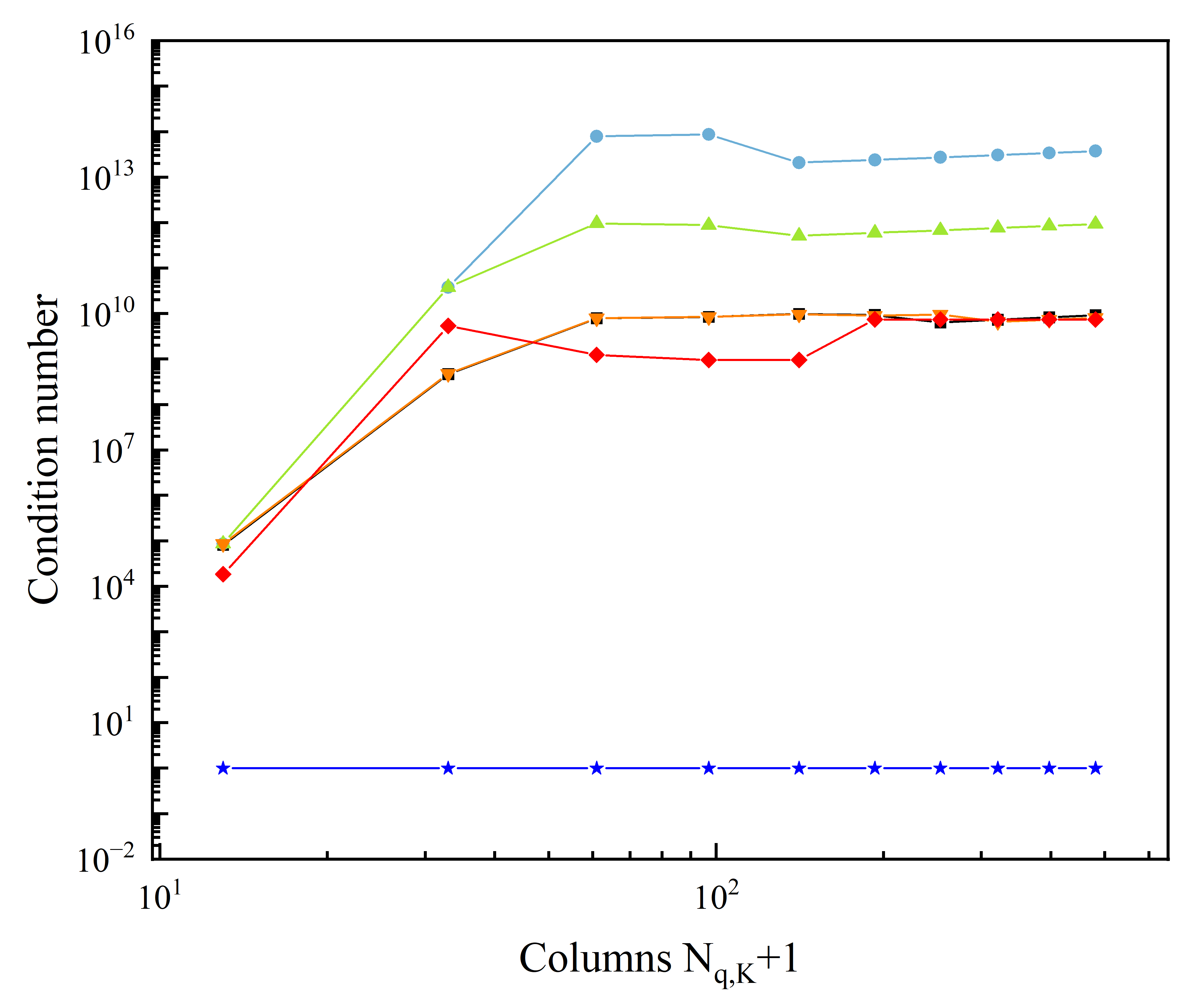} \\[-2pt]
        \multicolumn{3}{c}{\small (b) $q = 2$} \\[2pt]
        \includegraphics[width=0.31\textwidth]{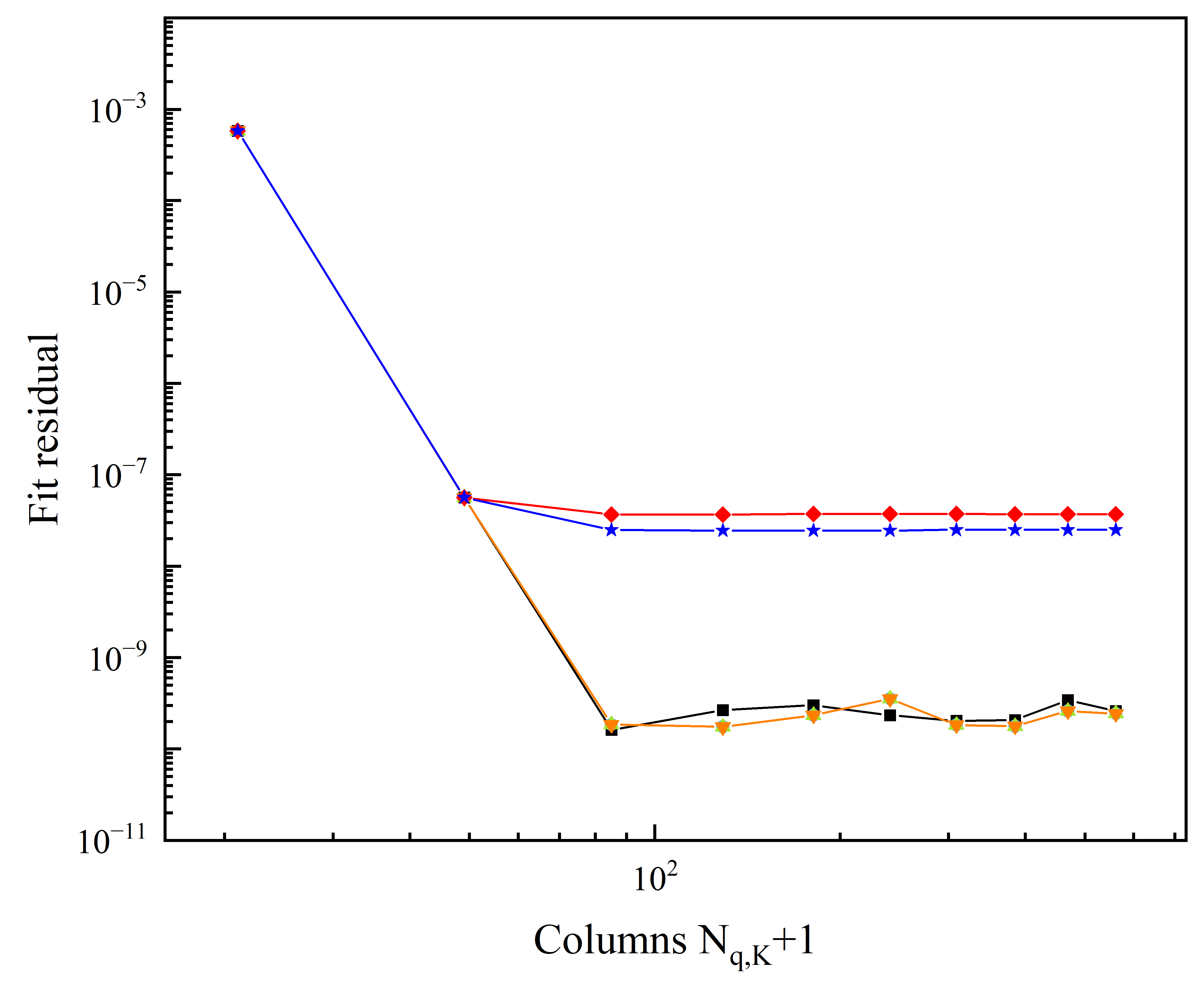} &
        \includegraphics[width=0.31\textwidth]{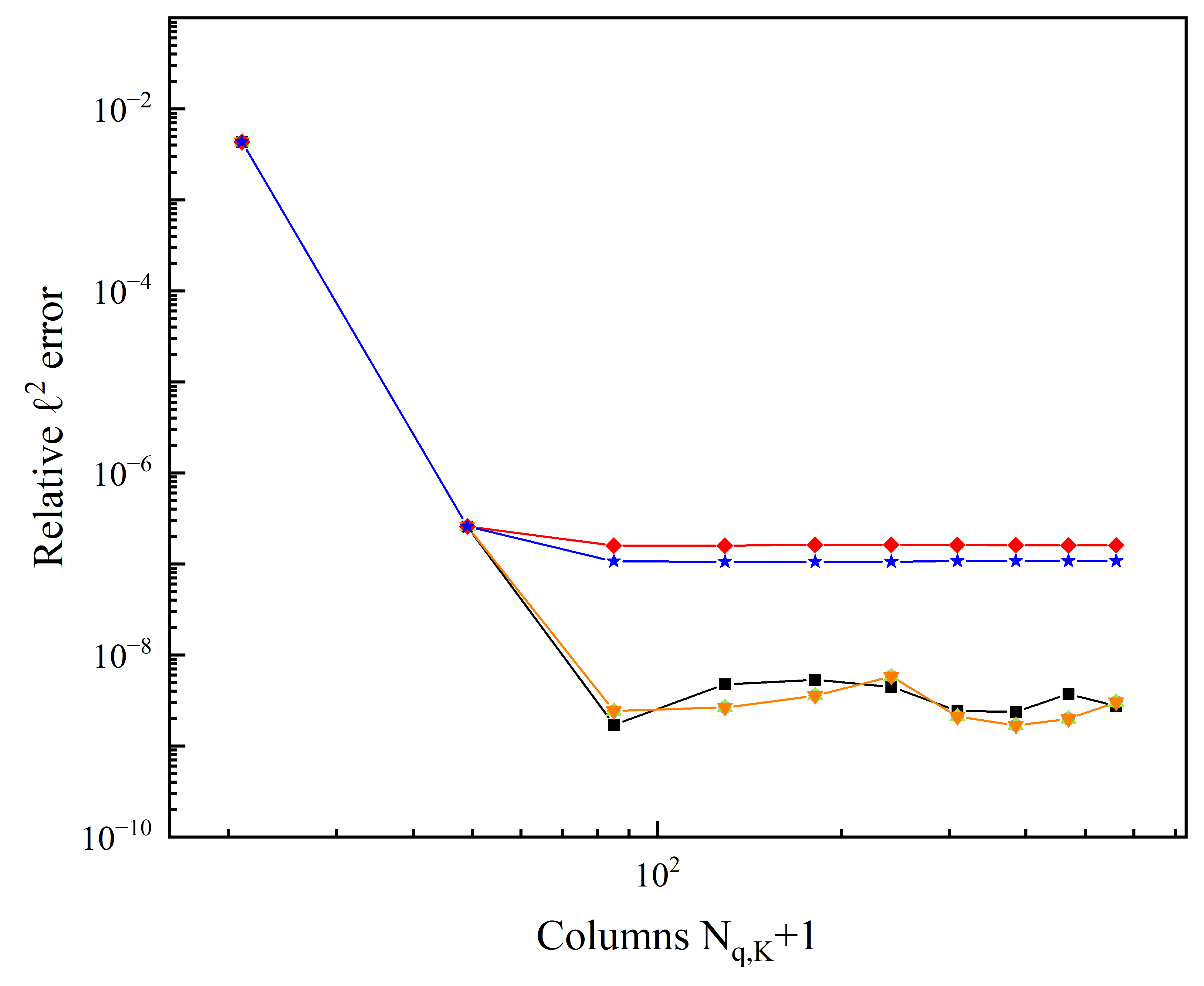} &
        \includegraphics[width=0.31\textwidth]{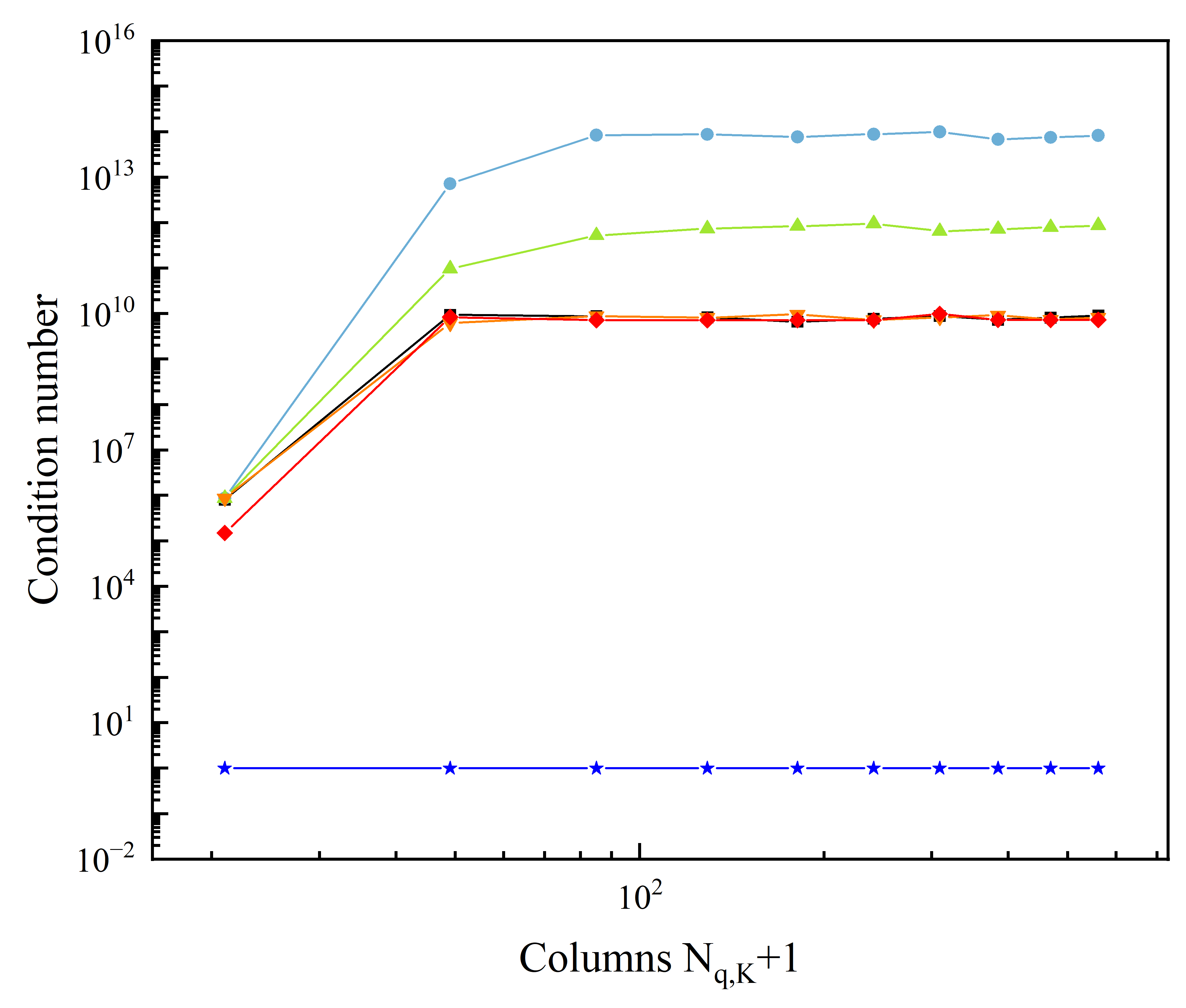} \\[-2pt]
        \multicolumn{3}{c}{\small (c) $q = 4$} \\[2pt]
    \end{tabular}
    \caption{Triangle: training residual, masked field error and condition number of the retained subproblem against the single-source column count $N_{q,K} + 1$, for the solvers of Appendix~\ref{app:solver} of the paper. The condition numbers are measured on the matrices each solver forms; for pivoted $QR$ the plotted value is the diagonal ratio $|R_{11}|/|R_{rr}|$, a lower bound.}
    \label{fig:s_solver_triangle}
\end{figure}

\FloatBarrier

\section{Numerical rank}

Table~\ref{tab:s_rank} gives the numerical rank of the matrix of one source and of the matrix stacked over the training sources of its cell, for three sources per model, each column-scaled and truncated at the relative threshold $10^{-12}$, with the rank of the unscaled single-source matrix at $10^{-10}$ used in Fig.~\ref{fig:lattice_maps} of the paper. Compression by $\mathbf{Q}_b$ leaves every rank unchanged. The rank of one source stays well below the column count, as Theorem~\ref{thm:effective_dimension} allows, whereas the stacked matrix of a disc cell has full rank (Fig.~\ref{fig:s_spectra}). The sensitivity of the fit to the size of the trace basis is reported in Table~\ref{tab:basis} of the paper.

\begin{table}[!htbp]
    \centering
    \footnotesize
    \setlength{\tabcolsep}{4pt}
    \caption{Numerical rank of the single-source and stacked cell matrices for three sources per model. $n_{Q}$: columns of $\mathbf{Q}_b$; Columns: images plus the constant; $r_{\mathrm{single}}$ and $r_{\mathrm{cell}}$: column-scaled, threshold $10^{-12}$, equal with and without compression; $r_{10}$: unscaled single-source matrix at $10^{-10}$, the convention of Fig.~\ref{fig:lattice_maps} of the paper; $\rho_y$: part of the right-hand side of the source outside the range of $\mathbf{Q}_b$. On the square, $q = 1$ has one cell, and the second source lies on $\partial\Omega$.}
    \label{tab:s_rank}
    \begin{tabular}{@{} l l r r r r r c @{}}
        \toprule
        Model & Source & $n_Q$ & Columns & $r_{\mathrm{single}}$ & $r_{\mathrm{cell}}$ & $r_{10}$ & $\rho_y$ \\
        \midrule
        Disc, $(16,3)$ & cell center & $257$ & $229$ & $160$ & $229$ & $144$ & $5.9 \times 10^{-16}$ \\
        Disc, $(16,3)$ & near $\partial\Omega$ & $257$ & $229$ & $164$ & $229$ & $140$ & $9.9 \times 10^{-3}$ \\
        Disc, $(16,3)$ & near a cell face & $257$ & $229$ & $138$ & $229$ & $118$ & $5.9 \times 10^{-16}$ \\
        Triangle, $(16,5)$ & cell center & $437$ & $421$ & $161$ & $348$ & $137$ & $2.0 \times 10^{-8}$ \\
        Triangle, $(16,5)$ & near $\partial\Omega$ & $437$ & $421$ & $153$ & $347$ & $132$ & $7.0 \times 10^{-3}$ \\
        Triangle, $(16,5)$ & near a cell face & $437$ & $421$ & $152$ & $350$ & $121$ & $1.4 \times 10^{-15}$ \\
        Square, $(1,3)$ & cell center & $516$ & $49$ & $33$ & $49$ & $28$ & $2.4 \times 10^{-16}$ \\
        Square, $(1,3)$ & near $\partial\Omega$ & $516$ & $49$ & $29$ & $49$ & $26$ & $1.0 \times 10^{-2}$ \\
        \bottomrule
    \end{tabular}
\end{table}

\begin{figure}[!htbp]
    \centering
    \setlength{\tabcolsep}{2pt}
    \begin{tabular}{@{}ccc@{}}
        \includegraphics[width=0.32\textwidth]{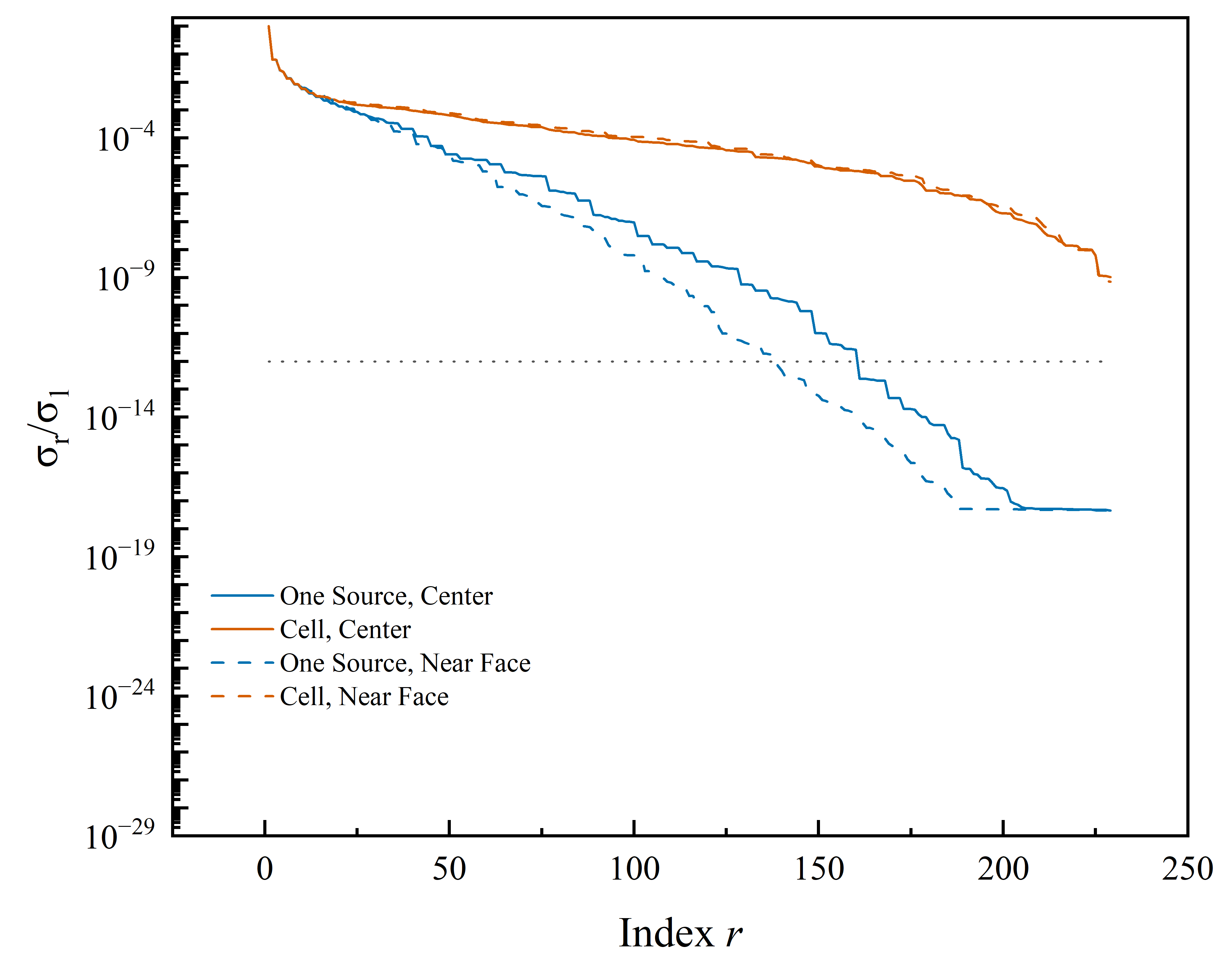} &
        \includegraphics[width=0.32\textwidth]{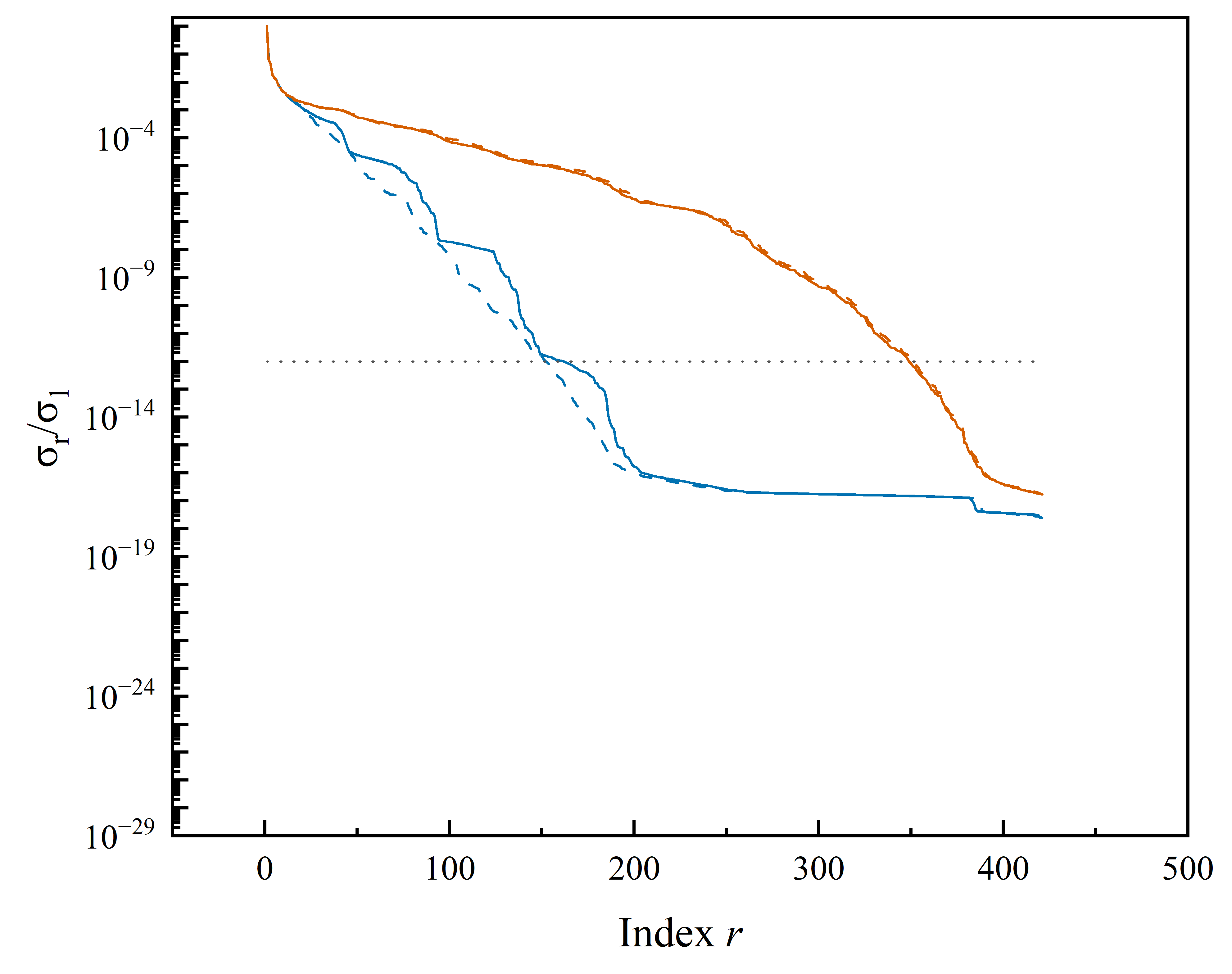} &
        \includegraphics[width=0.32\textwidth]{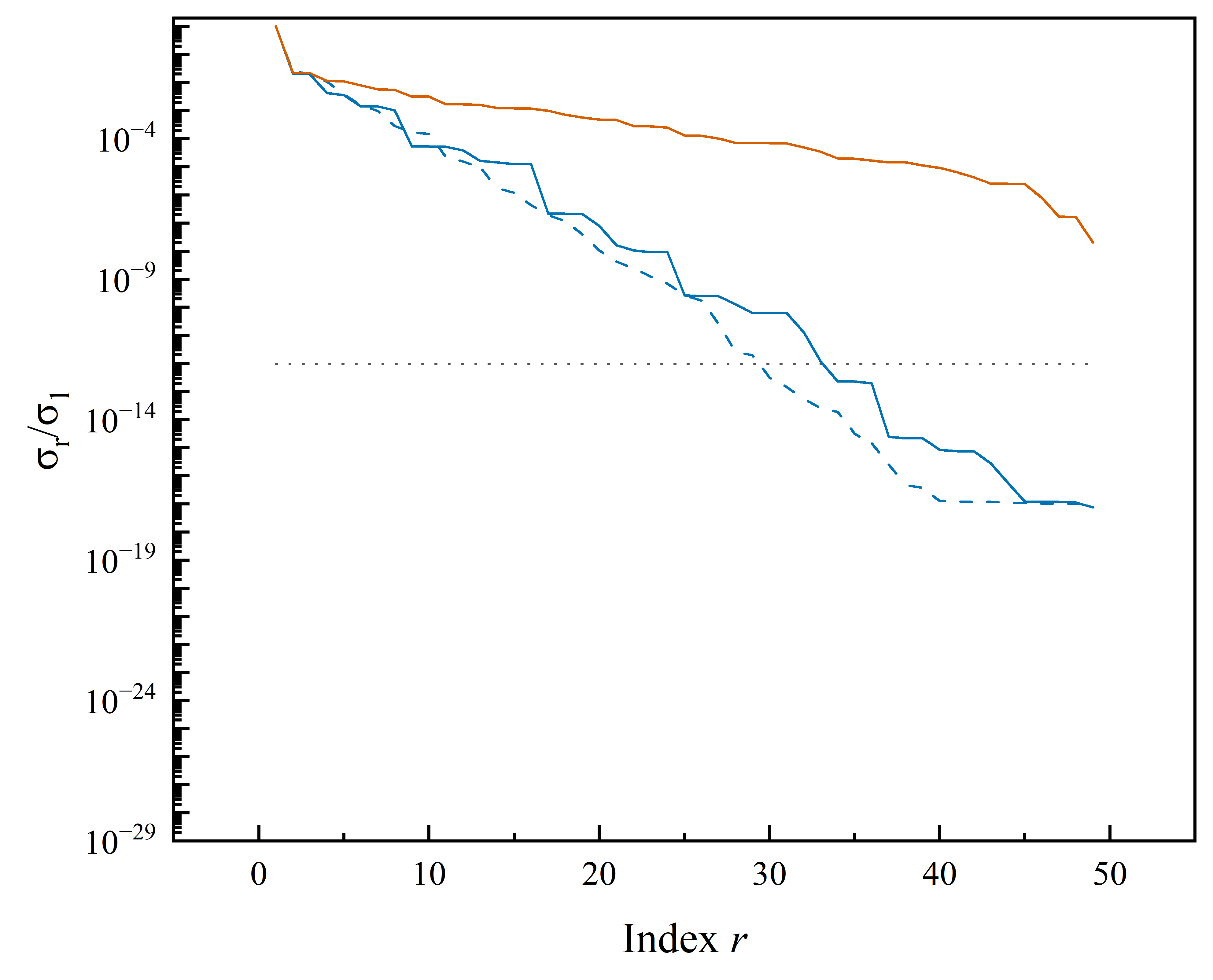} \\[-2pt]
        {\small (a) Disc, $(16, 3)$} & {\small (b) Triangle, $(16, 5)$} & {\small (c) Square, $(1, 3)$}
    \end{tabular}
    \caption{Normalized singular values of the column-scaled matrix of one source and of the matrix stacked over the training sources of its cell, for a source at a cell center and one near a cell face. The dotted line is the threshold $10^{-12}$; the legend in (a) applies to all panels.}
    \label{fig:s_spectra}
\end{figure}

\section{Shared and per-source errors}

In the weight-sharing study in Section~\ref{sec:weight_sharing} of the paper, each of the $1000$ test sources is fitted on its own, with the images, collocation points and solver of the shared model and its own constant, for comparison with the shared fit. Table~\ref{tab:s_groups} gives the medians and 95th percentiles by group and Fig.~\ref{fig:s_persource} the errors of all sources against the distance to the boundary. On the square and the triangle the references are $1024$-term series, and per-source errors below about $10^{-7}$ there are limited by them.

\begin{table}[!htbp]
    \centering
    \footnotesize
    \setlength{\tabcolsep}{3.5pt}
    \caption{Corrector error of the shared model and of each source fitted on its own, $1000$ test sources, $128 \times 128$ receivers. Near: within $15$ of $\partial\Omega$. Groups of fewer than $20$ sources are indicative.}
    \label{tab:s_groups}
    \begin{tabular}{@{} l l r c c c c @{}}
        \toprule
        & & & \multicolumn{2}{c}{Median} & \multicolumn{2}{c}{95th percentile} \\
        \cmidrule(lr){4-5} \cmidrule(lr){6-7}
        Model & Group & $n$ & Shared & Per source & Shared & Per source \\
        \midrule
        Disc, $(16, 3)$ & far & $898$ & $1.2 \times 10^{-4}$ & $1.4 \times 10^{-12}$ & $8.4 \times 10^{-4}$ & $2.5 \times 10^{-7}$ \\
        Disc, $(16, 3)$ & near & $102$ & $1.5 \times 10^{-3}$ & $7.3 \times 10^{-5}$ & $3.8 \times 10^{-3}$ & $8.4 \times 10^{-4}$ \\
        Disc, $(16, 3)$ & Kelvin point inside the box, $(5, 15]$ & $38$ & $1.5 \times 10^{-3}$ & $5.6 \times 10^{-5}$ & $3.0 \times 10^{-3}$ & $1.7 \times 10^{-4}$ \\
        Disc, $(16, 3)$ & Kelvin point outside the box, $(5, 15]$ & $28$ & $5.3 \times 10^{-4}$ & $6.7 \times 10^{-6}$ & $1.4 \times 10^{-3}$ & $6.2 \times 10^{-5}$ \\
        Triangle, $(16, 5)$ & far & $791$ & $1.3 \times 10^{-4}$ & $2.1 \times 10^{-7}$ & $1.2 \times 10^{-3}$ & $1.3 \times 10^{-4}$ \\
        Triangle, $(16, 5)$ & near & $209$ & $1.4 \times 10^{-4}$ & $4.5 \times 10^{-6}$ & $4.2 \times 10^{-3}$ & $2.3 \times 10^{-3}$ \\
        Triangle, $(16, 5)$ & within $2$ of a leg & $14$ & $1.0 \times 10^{-5}$ & $2.2 \times 10^{-7}$ & $4.6 \times 10^{-4}$ & $1.1 \times 10^{-4}$ \\
        Triangle, $(16, 5)$ & within $2$ of the hypotenuse & $14$ & $3.6 \times 10^{-3}$ & $1.7 \times 10^{-3}$ & $6.1 \times 10^{-3}$ & $3.8 \times 10^{-3}$ \\
        Square, $(16, 3)$ & far & $896$ & $1.2 \times 10^{-5}$ & $8.5 \times 10^{-9}$ & $5.9 \times 10^{-5}$ & $8.7 \times 10^{-6}$ \\
        Square, $(16, 3)$ & near & $104$ & $9.8 \times 10^{-6}$ & $9.7 \times 10^{-9}$ & $5.0 \times 10^{-5}$ & $1.7 \times 10^{-5}$ \\
        Square, $(1, 3)$ & far & $896$ & $1.3 \times 10^{-7}$ & $8.5 \times 10^{-9}$ & $8.7 \times 10^{-6}$ & $8.7 \times 10^{-6}$ \\
        Square, $(1, 3)$ & near & $104$ & $3.7 \times 10^{-7}$ & $9.7 \times 10^{-9}$ & $1.7 \times 10^{-5}$ & $1.7 \times 10^{-5}$ \\
        \bottomrule
    \end{tabular}
\end{table}

\begin{figure}[!htbp]
    \centering
    \setlength{\tabcolsep}{2pt}
    \begin{tabular}{@{}ccc@{}}
        \includegraphics[width=0.32\textwidth]{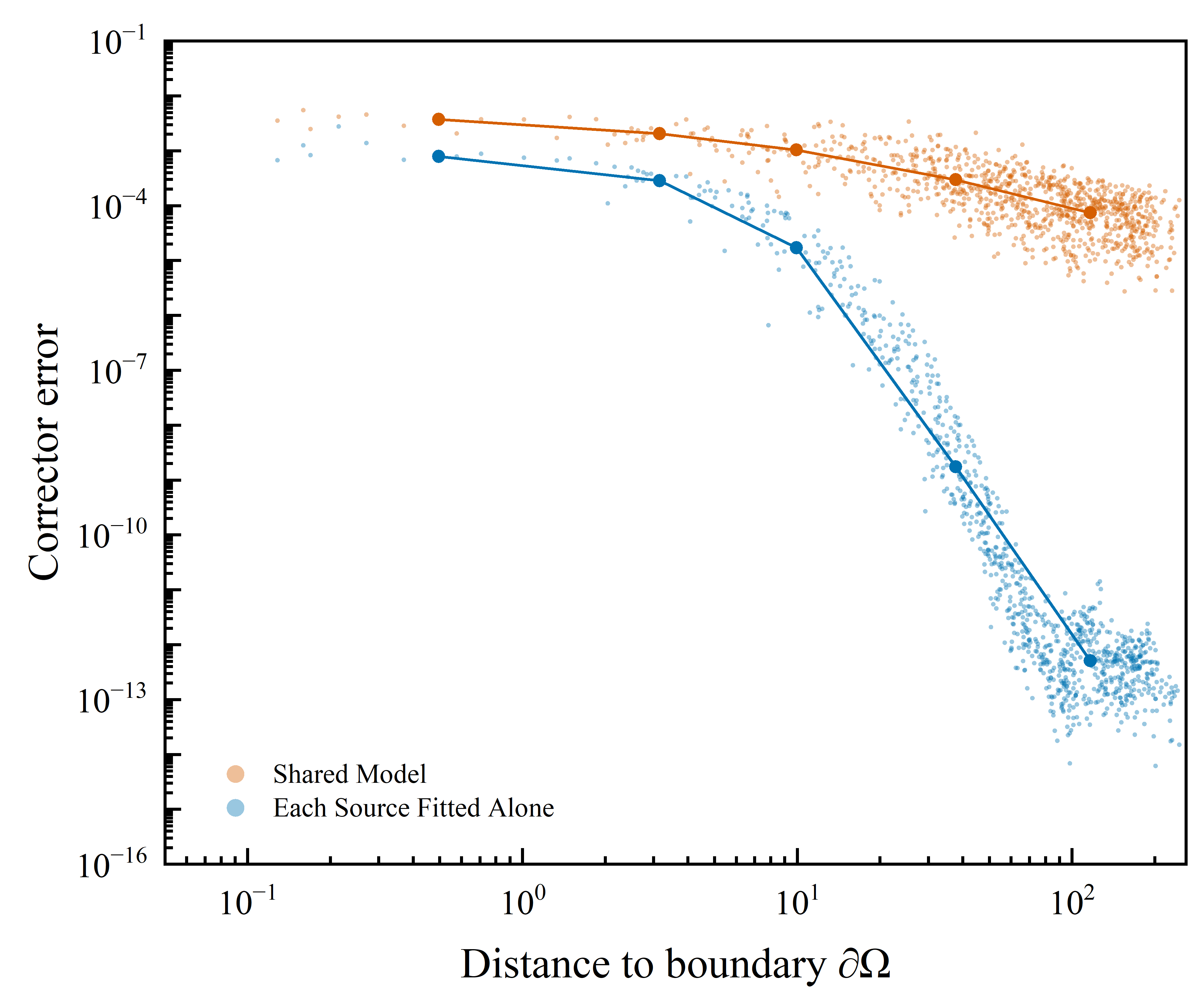} &
        \includegraphics[width=0.32\textwidth]{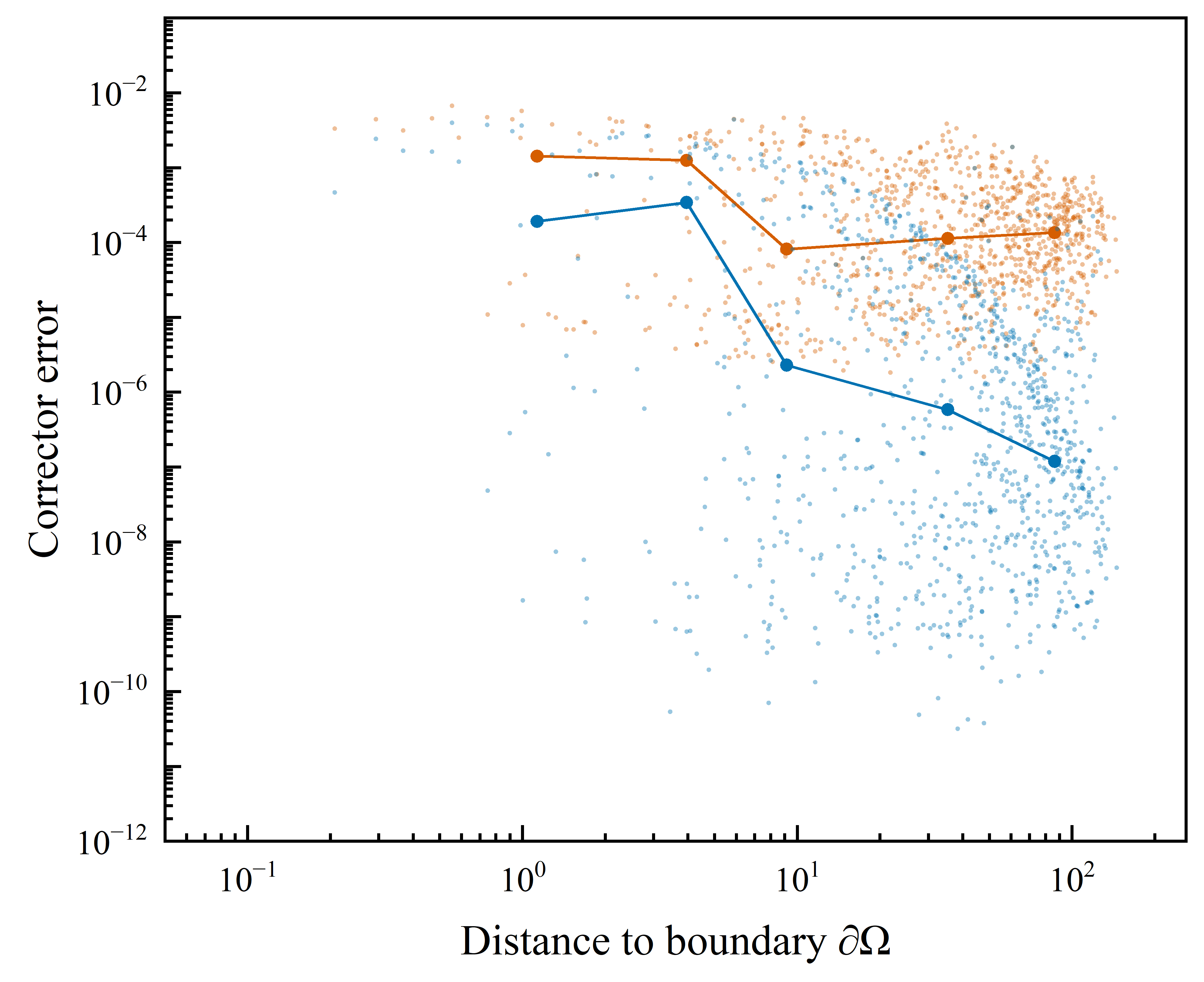} &
        \includegraphics[width=0.32\textwidth]{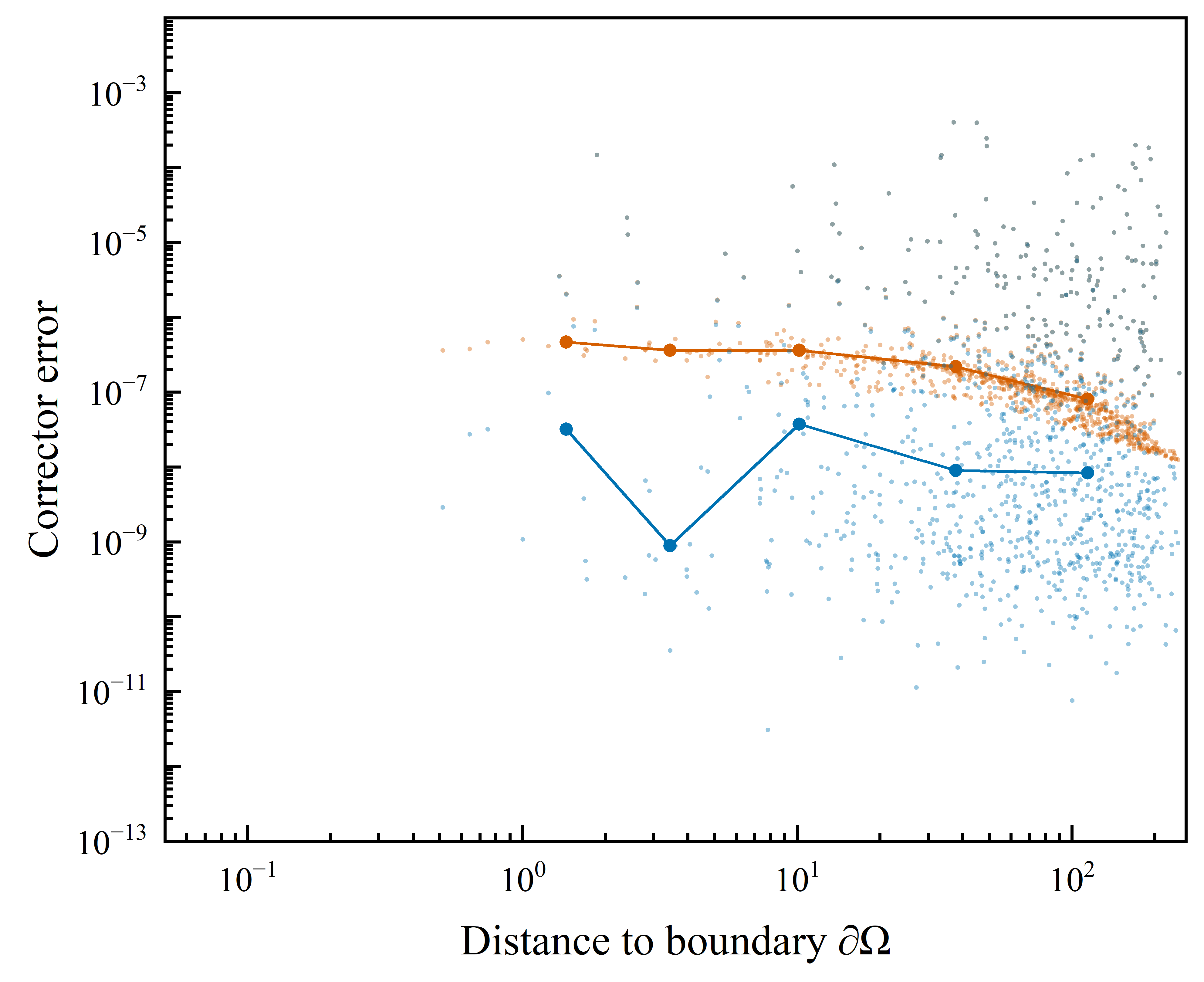} \\[-2pt]
        {\small (a) Disc, $(16, 3)$} & {\small (b) Triangle, $(16, 5)$} & {\small (c) Square, $(16, 3)$}
    \end{tabular}
    \caption{Corrector error of the $1000$ test sources against the distance to $\partial\Omega$, for the shared model and for each source fitted on its own, with band medians over $(0, 2]$, $(2, 5]$, $(5, 15]$, $(15, 60]$ and $(60, 250]$. The legend in (a) applies to all panels.}
    \label{fig:s_persource}
\end{figure}

\FloatBarrier

\section{Offline cost profile}

Table~\ref{tab:s_profile} splits the offline cost of three reusable models into stages, each synchronized and timed separately in a cold process, median of three. The singular value decompositions of the compressed cell blocks take $84\%$ of the cost on the disc and $80\%$ on the triangle. The profile includes the synchronization overhead and is not a replacement for the costs reported in the paper.

\begin{table}[!htbp]
    \centering
    \footnotesize
    \caption{Stage profile of the offline cost $A$ at $M = 128$, in seconds.}
    \label{tab:s_profile}
    \begin{tabular}{@{} l r r r @{}}
        \toprule
        Stage & Disc, $(16, 3)$ & Triangle, $(16, 5)$ & Square, $(1, 3)$ \\
        \midrule
        Start-up, imports and CUDA initialization$^{a}$ & $4.31$ & $4.20$ & $4.20$ \\
        Geometry, sampling, cells, collocation and $\mathbf{Q}_b$ & $1.96$ & $12.8$ & $0.263$ \\
        Image generation & $0.498$ & $0.288$ & $4.58 \times 10^{-2}$ \\
        Kernel and right-hand-side assembly & $2.31$ & $2.52$ & $0.182$ \\
        Row compression & $7.62$ & $13.3$ & $1.02$ \\
        SVD, truncation and pseudoinverse & $82.4$ & $176$ & $0.392$ \\
        Residual Gram matrix and shared constant & $0.711$ & $0.644$ & $5.69 \times 10^{-2}$ \\
        Held-out residuals & $2.64$ & $13.5$ & $3.76 \times 10^{-2}$ \\
        Kernel sampling and FFT preparation & $3.65 \times 10^{-2}$ & $3.18 \times 10^{-2}$ & $3.34 \times 10^{-2}$ \\
        Scatter-map preparation & $1.54 \times 10^{-2}$ & $2.74 \times 10^{-2}$ & $3.61 \times 10^{-3}$ \\
        Model file output$^{a}$ & $5.85 \times 10^{-3}$ & $5.83 \times 10^{-3}$ & $4.85 \times 10^{-3}$ \\
        Unassigned & $2.58 \times 10^{-3}$ & $2.66 \times 10^{-3}$ & $4.60 \times 10^{-3}$ \\
        \midrule
        Total $A$ & $98.2$ & $219$ & $2.03$ \\
        \bottomrule
    \end{tabular}

    \smallskip
    \raggedright $^{a}$\,Not included in $A$.
\end{table}

\section{Variable coefficients: every field and grid}
\label{sec:s_variable_coefficients}

Table~\ref{tab:s_fields} lists the $30$ coefficient fields of Section~\ref{sec:variable} of the paper with the error of \kgnetv{} at $(16, 5)$ on every grid, the GMRES iterations and the error of Geo-FNO-a. The fields with $\ell_Z = 0.1$ were also evaluated at $M = 256$. Table~\ref{tab:s_bands} gives the corrector error of the point sources by distance to the boundary at $M = 128$; the band $(0, 0.06]$ is the near group defined in Appendix~\ref{app:vc_setup} of the paper. On H1 the medians at $M = 64$ differ from those at $M = 128$ by less than $6\%$.

\begin{table}[!htbp]
    \centering
    \footnotesize
    \setlength{\tabcolsep}{3.5pt}
    \caption{Coefficient fields on the flower: contrast $a_{\max}/a_{\min}$, $\|V\|_\infty/\Lambda_1$, mean relative error $E$ of \kgnetv{} over the distributed test loads ($50$ for H1 to H3, $10$ for H4) at $M = 64$, $128$ and $256$, median GMRES iterations at $M = 64$, and mean error of Geo-FNO-a at $M = 64$ pooled over three seeds.}
    \label{tab:s_fields}
    \begin{tabular}{@{} l c c c c c r c @{}}
        \toprule
        & & & \multicolumn{3}{c}{\kgnetv{}, $E$} & & Geo-FNO-a \\
        \cmidrule(lr){4-6}
        Field & $a_{\max}/a_{\min}$ & $\|V\|_\infty/\Lambda_1$ & $M = 64$ & $M = 128$ & $M = 256$ & Iter. & $E$ \\
        \midrule
        H1 & $1.9$ & $9.4 \times 10^{-2}$ & $1.8 \times 10^{-3}$ & $1.9 \times 10^{-3}$ &  & $4$ & $1.5 \times 10^{-2}$ \\
        H2, $\theta = 4$ & $4.6$ & $0.38$ & $1.7 \times 10^{-3}$ & $1.7 \times 10^{-3}$ &  & $5$ & $2.5 \times 10^{-2}$ \\
        H2, $\theta = 16$ & $15$ & $1.5$ & $1.6 \times 10^{-3}$ & $1.5 \times 10^{-3}$ &  & $7$ & $7.3 \times 10^{-2}$ \\
        H2, $\theta = 64$ & $58$ & $6.0$ & $1.5 \times 10^{-3}$ & $1.5 \times 10^{-3}$ &  & $9$ & $0.25$ \\
        H3, $\beta = 0.3$ & $3.2$ & $0.47$ & $2.2 \times 10^{-3}$ & $2.4 \times 10^{-3}$ &  & $6$ & $1.5 \times 10^{-2}$ \\
        H3, $\beta = 0.6$ & $13$ & $1.5$ & $2.5 \times 10^{-3}$ & $2.8 \times 10^{-3}$ &  & $6$ & $2.5 \times 10^{-2}$ \\
        H4, $\sigma_Z = 0.5$, $\ell_Z = 0.25$, no.~1 & $7.5$ & $3.1$ & $2.1 \times 10^{-3}$ & $2.2 \times 10^{-3}$ &  & $9$ & $2.4 \times 10^{-2}$ \\
        H4, $\sigma_Z = 0.5$, $\ell_Z = 0.25$, no.~2 & $4.4$ & $2.4$ & $2.1 \times 10^{-3}$ & $2.2 \times 10^{-3}$ &  & $8$ & $2.0 \times 10^{-2}$ \\
        H4, $\sigma_Z = 0.5$, $\ell_Z = 0.25$, no.~3 & $5.9$ & $2.7$ & $1.6 \times 10^{-3}$ & $1.8 \times 10^{-3}$ &  & $9$ & $1.8 \times 10^{-2}$ \\
        H4, $\sigma_Z = 0.5$, $\ell_Z = 0.25$, no.~4 & $13$ & $3.6$ & $2.0 \times 10^{-3}$ & $2.3 \times 10^{-3}$ &  & $10$ & $2.5 \times 10^{-2}$ \\
        H4, $\sigma_Z = 0.5$, $\ell_Z = 0.1$, no.~1 & $16$ & $23$ & $1.7 \times 10^{-2}$ & $4.7 \times 10^{-3}$ & $2.9 \times 10^{-3}$ & $19$ & $3.6 \times 10^{-2}$ \\
        H4, $\sigma_Z = 0.5$, $\ell_Z = 0.1$, no.~2 & $18$ & $21$ & $1.0 \times 10^{-2}$ & $3.3 \times 10^{-3}$ & $2.5 \times 10^{-3}$ & $16$ & $3.3 \times 10^{-2}$ \\
        H4, $\sigma_Z = 0.5$, $\ell_Z = 0.1$, no.~3 & $26$ & $25$ & $2.1 \times 10^{-2}$ & $5.0 \times 10^{-3}$ & $3.5 \times 10^{-3}$ & $19$ & $4.1 \times 10^{-2}$ \\
        H4, $\sigma_Z = 0.5$, $\ell_Z = 0.1$, no.~4 & $13$ & $17$ & $7.0 \times 10^{-3}$ & $3.1 \times 10^{-3}$ & $2.9 \times 10^{-3}$ & $16$ & $3.2 \times 10^{-2}$ \\
        H4, $\sigma_Z = 1$, $\ell_Z = 0.25$, no.~1 & $167$ & $6.1$ & $2.3 \times 10^{-3}$ & $2.6 \times 10^{-3}$ &  & $12$ & $8.2 \times 10^{-2}$ \\
        H4, $\sigma_Z = 1$, $\ell_Z = 0.25$, no.~2 & $134$ & $7.6$ & $4.0 \times 10^{-3}$ & $3.3 \times 10^{-3}$ &  & $13$ & $0.10$ \\
        H4, $\sigma_Z = 1$, $\ell_Z = 0.25$, no.~3 & $35$ & $4.8$ & $1.6 \times 10^{-3}$ & $1.8 \times 10^{-3}$ &  & $10$ & $3.9 \times 10^{-2}$ \\
        H4, $\sigma_Z = 1$, $\ell_Z = 0.25$, no.~4 & $316$ & $9.6$ & $4.5 \times 10^{-3}$ & $2.5 \times 10^{-3}$ &  & $14$ & $9.0 \times 10^{-2}$ \\
        H4, $\sigma_Z = 1$, $\ell_Z = 0.1$, no.~1 & $495$ & $47$ & $4.5 \times 10^{-2}$ & $1.3 \times 10^{-2}$ & $4.6 \times 10^{-3}$ & $29$ & $0.11$ \\
        H4, $\sigma_Z = 1$, $\ell_Z = 0.1$, no.~2 & $552$ & $46$ & $6.1 \times 10^{-2}$ & $1.6 \times 10^{-2}$ & $4.4 \times 10^{-3}$ & $28$ & $8.8 \times 10^{-2}$ \\
        H4, $\sigma_Z = 1$, $\ell_Z = 0.1$, no.~3 & $135$ & $52$ & $5.9 \times 10^{-2}$ & $1.7 \times 10^{-2}$ & $5.7 \times 10^{-3}$ & $32$ & $7.7 \times 10^{-2}$ \\
        H4, $\sigma_Z = 1$, $\ell_Z = 0.1$, no.~4 & $170$ & $54$ & $0.10$ & $2.9 \times 10^{-2}$ & $8.6 \times 10^{-3}$ & $31$ & $0.10$ \\
        H4, $\sigma_Z = 2$, $\ell_Z = 0.25$, no.~1 & $1.1 \times 10^{3}$ & $13$ & $7.4 \times 10^{-3}$ & $2.7 \times 10^{-3}$ &  & $16$ & $0.17$ \\
        H4, $\sigma_Z = 2$, $\ell_Z = 0.25$, no.~2 & $5.8 \times 10^{3}$ & $28$ & $3.4 \times 10^{-2}$ & $1.1 \times 10^{-2}$ &  & $20$ & $0.15$ \\
        H4, $\sigma_Z = 2$, $\ell_Z = 0.25$, no.~3 & $9.1 \times 10^{3}$ & $16$ & $1.0 \times 10^{-3}$ & $8.1 \times 10^{-4}$ &  & $16$ & $0.16$ \\
        H4, $\sigma_Z = 2$, $\ell_Z = 0.25$, no.~4 & $529$ & $14$ & $5.6 \times 10^{-3}$ & $3.8 \times 10^{-3}$ &  & $19$ & $0.15$ \\
        H4, $\sigma_Z = 2$, $\ell_Z = 0.1$, no.~1 & $4.6 \times 10^{4}$ & $162$ & $0.38$ & $0.24$ & $0.10$ & $46$ & $0.24$ \\
        H4, $\sigma_Z = 2$, $\ell_Z = 0.1$, no.~2 & $5.7 \times 10^{5}$ & $174$ & $0.26$ & $0.13$ & $3.8 \times 10^{-2}$ & $83$ & $0.42$ \\
        H4, $\sigma_Z = 2$, $\ell_Z = 0.1$, no.~3 & $1.7 \times 10^{5}$ & $164$ & $0.30$ & $0.12$ & $3.9 \times 10^{-2}$ & $68$ & $0.25$ \\
        H4, $\sigma_Z = 2$, $\ell_Z = 0.1$, no.~4 & $4.6 \times 10^{5}$ & $165$ & $0.19$ & $7.4 \times 10^{-2}$ & $2.4 \times 10^{-2}$ & $72$ & $0.33$ \\
        \bottomrule
    \end{tabular}
\end{table}

\begin{table}[!htbp]
    \centering
    \footnotesize
    \setlength{\tabcolsep}{4pt}
    \caption{Median corrector error of \kgnetv{} at $(16, 5)$ for the $1000$ test sources by distance to $\partial\Omega$, $128 \times 128$ receivers, for every field of H1 to H3 and the first field of each H4 pair. The number of sources in each band is given under its range.}
    \label{tab:s_bands}
    \begin{tabular}{@{} l c c c c c @{}}
        \toprule
        Field & $(0, 0.008]$ & $(0.008, 0.02]$ & $(0.02, 0.06]$ & $(0.06, 0.24]$ & $(0.24, 1]$ \\
        & $n = 31$ & $n = 35$ & $n = 97$ & $n = 445$ & $n = 392$ \\
        \midrule
        H1 & $3.4 \times 10^{-2}$ & $1.6 \times 10^{-2}$ & $1.0 \times 10^{-2}$ & $5.2 \times 10^{-3}$ & $4.2 \times 10^{-3}$ \\
        H2, $\theta = 4$ & $1.7 \times 10^{-2}$ & $1.6 \times 10^{-2}$ & $1.2 \times 10^{-2}$ & $5.6 \times 10^{-3}$ & $3.5 \times 10^{-3}$ \\
        H2, $\theta = 16$ & $1.5 \times 10^{-2}$ & $1.4 \times 10^{-2}$ & $1.0 \times 10^{-2}$ & $4.5 \times 10^{-3}$ & $2.8 \times 10^{-3}$ \\
        H2, $\theta = 64$ & $1.1 \times 10^{-2}$ & $1.2 \times 10^{-2}$ & $8.4 \times 10^{-3}$ & $3.6 \times 10^{-3}$ & $2.1 \times 10^{-3}$ \\
        H3, $\beta = 0.3$ & $2.0 \times 10^{-2}$ & $1.8 \times 10^{-2}$ & $1.4 \times 10^{-2}$ & $7.1 \times 10^{-3}$ & $5.5 \times 10^{-3}$ \\
        H3, $\beta = 0.6$ & $1.9 \times 10^{-2}$ & $1.8 \times 10^{-2}$ & $1.4 \times 10^{-2}$ & $7.2 \times 10^{-3}$ & $6.6 \times 10^{-3}$ \\
        H4, $\sigma_Z = 0.5$, $\ell_Z = 0.25$ & $1.9 \times 10^{-2}$ & $1.8 \times 10^{-2}$ & $1.4 \times 10^{-2}$ & $6.4 \times 10^{-3}$ & $5.0 \times 10^{-3}$ \\
        H4, $\sigma_Z = 0.5$, $\ell_Z = 0.1$ & $1.5 \times 10^{-2}$ & $1.8 \times 10^{-2}$ & $1.2 \times 10^{-2}$ & $6.0 \times 10^{-3}$ & $5.8 \times 10^{-3}$ \\
        H4, $\sigma_Z = 1$, $\ell_Z = 0.25$ & $2.1 \times 10^{-2}$ & $1.4 \times 10^{-2}$ & $1.1 \times 10^{-2}$ & $4.9 \times 10^{-3}$ & $2.8 \times 10^{-3}$ \\
        H4, $\sigma_Z = 1$, $\ell_Z = 0.1$ & $1.5 \times 10^{-2}$ & $1.4 \times 10^{-2}$ & $1.1 \times 10^{-2}$ & $6.3 \times 10^{-3}$ & $5.6 \times 10^{-3}$ \\
        H4, $\sigma_Z = 2$, $\ell_Z = 0.25$ & $9.1 \times 10^{-3}$ & $9.9 \times 10^{-3}$ & $6.5 \times 10^{-3}$ & $3.5 \times 10^{-3}$ & $3.6 \times 10^{-3}$ \\
        H4, $\sigma_Z = 2$, $\ell_Z = 0.1$ & $9.1 \times 10^{-3}$ & $8.0 \times 10^{-3}$ & $5.7 \times 10^{-3}$ & $6.9 \times 10^{-3}$ & $3.9 \times 10^{-2}$ \\
        \bottomrule
    \end{tabular}
\end{table}

\clearpage
\endgroup
\end{document}